\documentclass[11pt,reqno]{amsart}

\usepackage[T1]{fontenc}
\usepackage{lmodern}
\usepackage[margin=28mm]{geometry}
\usepackage{amsmath,amssymb,mathtools,mathrsfs,bm}
\usepackage{microtype}
\usepackage{xcolor}
\usepackage[colorlinks=true,linkcolor=blue!50!black,citecolor=blue!50!black,urlcolor=blue!50!black]{hyperref}
\usepackage[nameinlink,noabbrev]{cleveref}
\newtheorem{theorem}{Theorem}[section]
\newtheorem{proposition}[theorem]{Proposition}
\newtheorem{lemma}[theorem]{Lemma}
\newtheorem{corollary}[theorem]{Corollary}
\theoremstyle{definition}

\theoremstyle{definition}
\newtheorem{remark}[theorem]{Remark}
\numberwithin{equation}{section}
\allowdisplaybreaks[2]
\title[Quasi-periodic waves on the \(\beta\)-plane]
{Quasi-periodic traveling waves for the
quasi-geostrophic equation on the \(\beta\)-plane}
\author[J. Geng]{Jiansheng Geng}
\author[G. Zhou]{Guangzhao Zhou}
\address[J. Geng and G. Zhou]{School of Mathematics, Nanjing University,
Nanjing 210093, P.R. China}
\email[J. Geng]{jgeng@nju.edu.cn}
\email[G. Zhou]{602023210023@smail.nju.edu.cn}
\thanks{The first author is partially supported by NSFC grant 12571199.}
\thanks{Guangzhao Zhou is the corresponding author.}
\date{}
\begin{document}

\begin{abstract}
We construct small-amplitude analytic quasi-periodic traveling waves for the autonomous quasi-geostrophic equation on the \(\beta\)-plane with finite Rossby deformation radius, posed on the two-dimensional torus and featuring a highly degenerate, one-smoothing dispersion relation. For a fixed admissible set of tangential modes, the solutions
exist for a Cantor-like set of values of the 
deformation radius, of asymptotically full measure in a fixed
positive interval as the amplitude tends to zero. 
We combine transport straightening and KAM diagonalization with
an analytic Nash--Moser iteration that retains the cumulative
transport transformations in the nonlinear coordinates.
Difference estimates control the successive updates, while
parameter nondegeneracy of the linear frequencies and the
traveling-wave momentum restrictions yield the measure estimates.
\end{abstract}

\maketitle

\section{Introduction and main results}
\label{sec:introduction}

In a shallow rotating fluid layer with a deformable free surface,
changes in the layer thickness stretch and compress fluid columns.
The quasi-geostrophic approximation retains this effect through the
contribution \(-\mu\psi\) to the potential vorticity, where \(\psi\)
is the geostrophic stream function and \(\mu\) is the inverse square
of the Rossby deformation radius~\cite{Charney1948,Pedlosky1987}.
On the \(\beta\)-plane, the resulting Charney--Hasegawa--Mima (CHM)
equation takes the form
\[
 \partial_t(\Delta\psi-\mu\psi)
 +J(\psi,\Delta\psi)+\beta\partial_{x_1}\psi=0,
\]
where \(J(f,g)=\partial_{x_1}f\,\partial_{x_2}g
-\partial_{x_2}f\,\partial_{x_1}g\), and \(\beta\) is the meridional
gradient of the Coriolis parameter. An equation of the same form
was derived by Hasegawa and Mima~\cite{HasegawaMima1978} for the
electrostatic potential of drift waves in a nonuniform magnetized plasma.

We study small-amplitude time quasi-periodic solutions of the CHM
equation on the two-dimensional torus. Setting
\(v=(\Delta-\mu)\psi\), we write the equation as
\begin{equation}\label{eq:intro-CHM}
 \partial_t v+\mathbf u\cdot\nabla v
 -\beta\partial_{x_1}A_\mu^{-1}v=0,
 \qquad x\in\mathbb T^2,
\end{equation}
where
\begin{equation}\label{eq:intro-velocity}
 \mathbf u:=\nabla^\perp A_\mu^{-1}v,\qquad
 \nabla^\perp=(\partial_{x_2},-\partial_{x_1}),\qquad
 A_\mu:=-\Delta+\mu.
\end{equation}
Here \(\beta>0\) is fixed and
\(\mu\in\mathcal I=[\mu_1,\mu_2]\subset(0,\infty)\).

The relation with the usual \(\beta\)-plane vorticity equation is
seen by taking the formal infinite-deformation-radius limit \(\mu=0\).
In this case, \(v\) is the relative vorticity, and
\eqref{eq:intro-CHM}--\eqref{eq:intro-velocity} become
\[
 \partial_t v+\mathbf u\cdot\nabla v
 -\beta\partial_{x_1}(-\Delta)^{-1}v=0,
 \qquad \mathbf u=\nabla^\perp(-\Delta)^{-1}v,
\]
where the inverse Laplacian is defined on functions of zero spatial
mean. Thus, equation~\eqref{eq:intro-CHM} generalizes the usual
\(\beta\)-plane vorticity equation by allowing a finite Rossby
deformation radius. 

The linear oscillations around the rest state are Rossby waves, whose
dispersion is determined by the \(\beta\)-effect and the deformation
radius~\cite{Pedlosky1987}. We ask whether finitely many such oscillations
can persist as small-amplitude quasi-periodic traveling waves under the
autonomous nonlinear evolution. The parameter \(\mu\) supplies an external
parameter for selecting non-resonant frequencies, while \(\beta>0\) remains
fixed throughout the construction.

\subsection{Main result}
The linearization of~\eqref{eq:intro-CHM} at the origin has frequencies
\begin{equation}\label{li. fre. for CHM}
\Omega_j(\mu)=\frac{\beta j_1}{|j|_2^2+\mu},\qquad j\in\mathbb Z^2.    
\end{equation}
Thus the corresponding linear dispersive operator is one-smoothing, and the dispersion relation is highly degenerate: the frequencies vanish when \(j_1=0\) and accumulate at zero as \(|j|_2\to\infty\). Moreover, the symmetry
\[
\Omega_{(j_1,j_2)}(\mu)=\Omega_{(j_1,-j_2)}(\mu)
\]
produces repeated frequencies for distinct modes whenever \(j_2\ne0\).
We fix \(\nu\ge2\) tangential sites
\(\mathbb S^+=\{\jmath_k=(q_k,p_k):1\le k\le\nu\}\subset\mathbb Z^2\),
with \(q_k>0\), and write
\(\mathbf J=(\jmath_1\ \cdots\ \jmath_\nu)\). We assume
\begin{equation}\label{eq:intro-sites}
 \operatorname{rank}\mathbf J=2,\qquad
 |\jmath_k|_2^2\ne|\jmath_l|_2^2,\qquad
 |p_k|<\sqrt3\,q_k,\qquad
 |p_k|\ne|p_l|\quad(k\ne l).
\end{equation}
The corresponding tangential frequency vector is
\[
 \boldsymbol\Omega(\mu)
 =\left(\frac{\beta q_k}{|\jmath_k|_2^2+\mu}\right)_{k=1}^{\nu}.
\]
The tangential sites are chosen to exclude persistent Melnikov resonances compatible with the momentum constraints imposed by the traveling-wave structure. The condition \eqref{eq:intro-sites} is explained in Remark \ref{rem:melnikov-site-selection}. See Section \ref{sec:frequency-twist} for more details.

In the original variable \(v\), equation~\eqref{eq:intro-CHM}
has a noncanonical Hamiltonian formulation with a field-dependent
Poisson operator (see Section~\ref{subsec:hamiltonian-eta}).
Such structures arise naturally in Eulerian descriptions of
fluid dynamics~\cite{Morrison1998}.
For the action--angle and KAM constructions below, we first
transform this Poisson structure into a constant one.
This is the purpose of the procedure known as
beatification~\cite{MorrisonVanneste2016,ViscondiCaldasMorrison2017}.
In the present problem, this is achieved by the exact
Zakharov--Piterbarg transformation~\cite{ZakharovPiterbarg1988}.
Its construction and local invertibility in the periodic analytic
setting are established in Proposition \ref{trans. the Ham. to cons.}.
After restriction to the invariant space with zero average in
the first spatial variable, the resulting constant Poisson operator
defines the fixed symplectic structure used in our construction.
We therefore state the result in the transformed variable
\(\eta=\mathcal T v\), defined implicitly by
\[
 \eta(x)=v\left(x_1,x_2-\frac{\eta(x)}\beta\right).
\]
As proved in Proposition \ref{trans. the Ham. to cons.}, this map is locally invertible
for small analytic fields. Its inverse is denoted by \(\mathcal V\), and the
transformed equation is
\begin{equation}\label{eq:intro-eta}
 \partial_t\eta=\beta\partial_{x_1}\nabla\mathcal K(\eta),\qquad
 \mathcal K(\eta)
 =\tfrac12\langle A_\mu^{-1}\mathcal V\eta,\mathcal V\eta\rangle_{L_x^2}.
\end{equation}
We work on the invariant space
\(\mathcal H_0=\{\eta:\langle\eta\rangle_{x_1}=0\}\). For a periodic function on
\(\mathbb T^\nu\times\mathbb T^2\), the analytic norm is
\begin{equation}\label{analytic norm in intro}
 \|f\|_r
 =\sum_{\ell\in\mathbb Z^\nu,\ j\in\mathbb Z^2}
 |f_{\ell,j}|e^{r(|\ell|_1+|j|_1)},\qquad
 \mathcal{W}_r(\mathbb T^\nu\times\mathbb T^2;\mathbb R):=\{f:\|f\|_r<\infty\}.
\end{equation}

\begin{theorem}\label{thm:main}
Fix \(\beta>0\), \(0<\mu_1<\mu_2\), the tangential sites $\mathbb S^+$ satisfying
\eqref{eq:intro-sites}, and 
\(\xi\in[\xi_-,\xi_+]^\nu\), where \(0<\xi_-<\xi_+\).
There exist \(\varepsilon_*>0\) and \(r_*>0\) such that, for every
\(0<\varepsilon<\varepsilon_*\), there is a Cantor-like set
\(\mathcal G_\varepsilon\subset\mathcal I\) satisfying
\begin{equation}\label{eq:intro-measure}
 \lim_{\varepsilon\to0}|\mathcal I\setminus\mathcal G_\varepsilon|
 \to0.
\end{equation}
For every \(\mu\in\mathcal G_\varepsilon\), equation~\eqref{eq:intro-eta}
has a real analytic, linearly stable quasi-periodic solution
\[
 \eta(t,x)
 =\eta_\varepsilon(\omega_\varepsilon(\mu)t,x;\mu),
\]
with a Diophantine frequency vector satisfying
\begin{equation}\label{eq:intro-frequency}
 \begin{aligned}
 \lim_{\varepsilon\to0}\omega_\varepsilon(\mu)
 =\boldsymbol\Omega(\mu).
 \end{aligned}
\end{equation}
The solution satisfies
\begin{equation}\label{eq:intro-profile-estimate}
 \sup_{\mu\in\mathcal G_\varepsilon}
 \|\eta_\varepsilon(\varphi,x;\mu)
 -2\varepsilon\sum_{k=1}^{\nu}\sqrt{\beta q_k\xi_k}
      \sin(\varphi_k+\jmath_k\cdot x)\|_{r_*}
 =O(\varepsilon).
\end{equation}
Moreover, it is reversible and traveling:
\begin{equation}\label{eq:intro-structures}
 \begin{aligned}
 \eta_\varepsilon(-\varphi,-x;\mu)
 &=-\eta_\varepsilon(\varphi,x;\mu),\\
 \eta_\varepsilon(\varphi,x+\sigma;\mu)
 &=\eta_\varepsilon(\varphi+\mathbf J^T\sigma,x;\mu)
 \qquad(\sigma\in\mathbb T^2).
 \end{aligned}
\end{equation}
\end{theorem}
The nonzero reference amplitudes and
\eqref{eq:intro-profile-estimate} give small invariant tori close to the selected
linear oscillations. The solutions of the original equation~\eqref{eq:intro-CHM}
are recovered by
\begin{equation}\label{eq:intro-original-solution}
 v(t,\cdot)
 =\mathcal V\bigl(\eta_\varepsilon(
        \omega_\varepsilon(\mu)t,\cdot;\mu)\bigr).
\end{equation}
On a fixed smaller analytic strip, these solutions are real analytic, reversible,
and traveling, with the same frequency vector.
Theorem \ref{thm:main} follows from Theorem \ref{thm:limiting-torus-bounds}
and Proposition \ref{final good set measure}, which give the existence of a linearly stable quasi-periodic torus embedding and the measure estimate, respectively.\\

\noindent\textbf{Related work on rotating flows.}
For the CHM equation, Larichev and Reznik~\cite{LarichevReznik1976}
constructed solitary Rossby waves with a finite deformation radius.
Constantin, Shao, and Zhu~\cite{ConstantinShaoZhu2025} proved rigidity
results for traveling waves in a zonal channel and exhibited non-shear
traveling waves. For the spatially periodic initial-value problem,
Karakazian and Nassif~\cite{KarakazianNassif2017} proved global
existence of weak solutions and local existence and uniqueness of
strong solutions.

Time quasi-periodic solutions have also been constructed in the
vortex-patch setting. Hmidi and Roulley~\cite{HmidiRoulley2021} obtained
quasi-periodic deformations of a circular patch for the planar
quasi-geostrophic shallow-water equation with constant Coriolis
parameter, using the inverse Rossby deformation length as an external
parameter. For the generalized surface quasi-geostrophic equation,
Hassainia, Hmidi, and Masmoudi~\cite{HassainiaHmidiMasmoudi2025}
constructed quasi-periodic patches near the disk by varying the
exponent \(\alpha\) on Cantor sets in \((0,\tfrac12)\).
G\'omez-Serrano, Ionescu, and Park~\cite{GomezSerranoIonescuPark2026}
obtained quasi-periodic patches near the disk for each fixed
\(\alpha\in(1,2)\), using the amplitudes of the selected modes as
parameters.

For the forced \(\beta\)-plane vorticity equation on \(\mathbb{T}^2\),
Bianchini, Franzoi, Montalto, and Terracina~\cite{BFMT}
constructed large-amplitude traveling waves with the frequency vector
of a rapidly oscillating quasi-periodic force. Feola, Franzoi, and
Montalto~\cite{FFM2026} subsequently studied their nonlinear long-time
stability. Here we construct small-amplitude analytic quasi-periodic
traveling waves near the rest state of the autonomous
equation~\eqref{eq:intro-CHM}, with leading Rossby modes spanning two
spatial directions and with \(\mu>0\) as the parameter used to select
non-resonant frequencies.\\

\noindent\textbf{Quasi-periodic solutions and KAM for PDEs.}
KAM theory for PDEs studies the persistence of finite-dimensional invariant tori
in infinite-dimensional Hamiltonian systems. For a PDE, the tangential
frequencies interact with infinitely many normal frequencies, producing small
divisors and possible losses of regularity. Early contributions include
Kuksin~\cite{Kuksin1987} and Wayne~\cite{Wayne1990}. Quasi-periodic oscillations
for nonlinear Schr\"odinger and wave equations were constructed by Kuksin and
P\"oschel~\cite{KuksinPoschel1996} and Chierchia and You~\cite{ChierchiaYou2000};
see also the abstract infinite-dimensional KAM theorem of
P\"oschel~\cite{Poschel1996}.

In higher space dimensions, spectral multiplicities and resonant mode
interactions require additional analysis. Representative results on
quasi-periodic solutions of Schr\"odinger equations include
Bourgain~\cite{Bourgain1998}, Eliasson and Kuksin~\cite{EliassonKuksin2010},
Geng, Xu, and You~\cite{GengXuYou2011}, and Procesi and
Procesi~\cite{ProcesiProcesi2015}. A complementary approach combines a
Nash--Moser iteration with estimates for finite-dimensional restrictions of the
linearized operator; Berti and Bolle~\cite{BertiBolle2013} used this method to
construct quasi-periodic solutions with Sobolev regularity for nonlinear
Schr\"odinger equations with a multiplicative potential. 

For quasi-linear equations, the perturbation contains unbounded operators,
and constructing an inverse of the linearization requires a reduction of its
variable coefficients. At high spatial frequencies, the order of the linear
dispersion relative to that of the variable-coefficient terms determines
which terms enter the principal part of the linearized operator. The dispersion relation also
provides the leading approximation to the normal frequencies, whose
differences enter the small divisors in the subsequent KAM diagonalization. 

For equations with superlinear dispersion, the cubic dispersion of KdV-type equations
provides a model for the reduction of variable coefficients in
quasi-linear problems. Baldi, Berti, and Montalto constructed
quasi-periodic solutions for forced quasi-linear and fully nonlinear
perturbations of the Airy equation~\cite{BBM2014Airy} and for autonomous
quasi-linear Hamiltonian perturbations of KdV~\cite{BBM}.
Giuliani~\cite{Giuliani2017} treated generalized KdV equations with
quasi-linear quadratic nonlinearities, while Berti, Kappeler, and
Montalto~\cite{BKM2021} proved the persistence of finite-gap KdV tori,
including large-amplitude ones, under small quasi-linear Hamiltonian
perturbations. With quadratic dispersion, Feola and Procesi~\cite{FeolaProcesi2015}
obtained quasi-periodic solutions for fully nonlinear forced reversible
Schr\"odinger equations. Surface tension gives
gravity--capillary water waves linear frequencies of order
$|j|^{3/2}$. In this setting, Berti and Montalto~\cite{BertiMontalto2020}
constructed infinite-depth standing waves,
and Berti, Franzoi, and Maspero~\cite{BFM2021} constructed traveling waves with
constant vorticity in finite and infinite depth.

For asymptotically linear dispersion, Feola, Giuliani, and Procesi~\cite{FGP2020}
constructed reducible KAM tori for quasi-linear Hamiltonian
perturbations of the dispersive Degasperis--Procesi equation.
Wu, Fu, and Qu~\cite{WFQ2025} obtained
quasi-periodic solutions for quasi-linear Hamiltonian perturbations
of the dispersive Camassa--Holm equation. In the
normalizations used in these works, the linear frequencies consist
of a term proportional to $j$ and a correction of order $-1$.
For the planar Euler equation, Berti, Hassainia, and
Masmoudi~\cite{BertiHassainiaMasmoudi2023} constructed time quasi-periodic
vortex patches near uniformly rotating Kirchhoff ellipses. For the incompressible Euler equation on $\mathbb{T}^3$,
Baldi and Montalto~\cite{BaldiMontalto2021} constructed time quasi-periodic response
solutions near constant velocity fields under a small time quasi-periodic
external force. 
The quasi-linear Kirchhoff equation is another example
with linear frequencies of order $|j|$. Montalto~\cite{Montalto2017Kirchhoff}
constructed linearly stable quasi-periodic solutions on the circle by reducing
the linearized evolution to time-independent $2\times 2$ blocks.
On $\mathbb{T}^d$, Corsi and Montalto~\cite{CorsiMontalto2018}
obtained small-amplitude quasi-periodic solutions by
combining regularization of the linearized operator with multiscale
analysis in a Nash--Moser scheme.
The Kirchhoff nonlinearity also permits a direct KAM reduction.
The coefficient of the Laplacian depends on the solution through
a spatial integral, so the principal perturbation is diagonal in
the spatial Fourier basis. Chen and Geng exploited this structure
to treat the order-one terms within the KAM iteration itself.
By exciting internal modes, they constructed linearly stable
non-response quasi-periodic solutions for Kirchhoff equations on
higher-dimensional tori~\cite{ChenGeng2022} and for the one-dimensional forced
Kirchhoff equation with Dirichlet boundary conditions~\cite{ChenGeng2024}.
Chen, Geng, and Zhou~\cite{ChenGengZhou2025}
extended the latter construction to periodic boundary conditions,
where the nonzero eigenvalues of the Laplacian have multiplicity
two.

For pure gravity water waves, the linear frequencies grow
sublinearly, as $|j|^{1/2}$, and the first-order transport term in
the linearization is of higher order than the dispersion.
Baldi, Berti, Haus, and Montalto~\cite{BBHM2018} constructed finite-depth
standing waves, and Feola and Giuliani~\cite{FeolaGiuliani2024} constructed
infinite-depth traveling waves.
Berti, Franzoi, and Maspero~\cite{BFM2024} obtained traveling waves with constant
vorticity in finite and infinite depth. 

Linear frequencies can also tend to zero as the spatial wave number tends
to infinity. An example is the \(\beta\)-plane vorticity equation on
\(\mathbb{T}^2\) studied by Bianchini, Franzoi, Montalto, and
Terracina~\cite{BFMT}. Its Rossby frequencies have magnitude
\(\lvert\beta j_1\rvert/\lvert j\rvert_2^2\) for \(j\ne 0\). The modes
with \(j_1=0\) span an infinite-dimensional kernel of the linear
dispersive operator. The authors exploited the momentum constraints
imposed by the traveling-wave structure to construct large-amplitude
quasi-periodic traveling waves under strong, rapidly oscillating
quasi-periodic forcing. 
The same spectral degeneracy persists at a finite Rossby deformation
radius, where the CHM frequencies are given by \eqref{li. fre. for CHM}.

\subsection{Ideas of the proof and organization}
We summarize our ideas as follows.\\

\noindent\textbf{Reduction to the normal operator.}
We construct the invariant torus by a Nash--Moser iteration for
the invariance equation
\[
 \mathcal F(i,\alpha)
 :=D_\omega i-X_{H_\alpha}(i)=0,
 \qquad D_\omega=\omega\cdot\partial_\varphi,
\]
where \(i=(\theta,I,w)\) is the torus embedding and the tangential
counterterm \(\alpha\) allows us to prescribe a Diophantine frequency
\(\omega\) (see \eqref{eq:Halpha} and \eqref{eq:F}). This is the invariance equation in action-angle variables. The main step is to construct an approximate right inverse
of the linearized operator at each approximate torus. Its inversion
error must be controlled by the current invariance defect, so that
applying the approximate inverse to this defect produces a smaller
error at the next step.

For an autonomous Hamiltonian equation, the linearized problem
contains coupled tangential and normal components.
We use the geometric approach of Berti and
Bolle~\cite{BertiBolle2015} to reduce this problem to inversion in the
normal directions. The underlying observation is that an invariant
torus carrying a nonresonant Hamiltonian flow is isotropic.
An approximate invariant torus need not have this property, but
its failure of isotropy is controlled by its invariance defect.
We therefore first correct its action component to obtain an
isotropic torus \(i_\delta\), and then construct symplectic coordinates
in which \(i_\delta\) becomes the zero torus (see Section \ref{The isotropic correction}).

In these coordinates, the linearized invariance equation has
a triangular structure up to terms controlled by the invariance
defect and its derivatives. Consequently, once the normal
operator has an inverse with suitable estimates on the appropriate
nonresonance set, the geometric construction gives an approximate
right inverse of the full linearization. 

For the present equation, Section~\ref{subsec:explicit-normal}
identifies the operator acting on the normal component in the triangularized linearized system explicitly as
\[
 \mathcal N(i,\alpha)
 =\Pi_{\mathbb S}^{\perp}
 \left[
 D_\omega+\partial_{x_1}(a_\delta\,\cdot)
 -\beta\partial_{x_1}L_\delta^{-1}
 \right]\Pi_{\mathbb S}^{\perp}
 +\mathscr F_\delta.
\]
We call \(\mathcal N\) the normal operator of the full linearization.
Here \(\Pi_{\mathbb S}^{\perp}\) is the normal projection,
\[
 L_\delta
 =-\nabla_x\cdot\mathscr A_\delta\nabla_x+\mu s_\delta,
 \qquad
 a_\delta=L_\delta^{-1}\partial_{x_2}T_\delta,
 \qquad
 T_\delta=\varepsilon A_\xi(i_\delta),
\]
and the coefficients \(\mathscr A_\delta\) and \(s_\delta\) are
explicit functions of the reconstructed field \(T_\delta\), given
in~\eqref{eq:normal-elliptic-coefficients}.
The operator \(L_\delta\) is uniformly elliptic for small fields,
while \(\mathscr F_\delta\) is the finite rank correction generated by the isotropic correction.

The principal difficulty is already visible in this representation.
The variable-coefficient transport term
\(\partial_{x_1}(a_\delta\,\cdot)\) has order one, whereas
\(-\beta\partial_{x_1}L_\delta^{-1}\) has order minus one.
We therefore first straighten
the transport part,
and then apply KAM diagonalization to the remaining smoothing
perturbation. The straightening requires the composition operator
\(\mathcal A_\alpha\), with the properties proved in Section \ref{subsec:density-calculus}. Its action on analytic spaces determines
how the linear reductions must be incorporated into the nonlinear
iteration, as we explain next.\\

\noindent\textbf{An iteration on analytic scales.}
We construct the invariant tori directly in analytic  spaces.
The organization of the iteration is dictated by the changes of variables
needed to reduce the linearized equation. 
As we stated, its transport part requires the composition operator
\[
 \mathcal A_\vartheta h
 =(1+\partial_{x_1}\vartheta)
 h(\varphi,x_1+\vartheta(\varphi,x),x_2).
\]
Its composition part,
however, consumes analytic width: the estimates between strips separated
by a width $\sigma$ require the displacement to be small relative to
$\sigma$ (see Lemma \ref{prop:density-estimates}). 

This creates a difficulty that is absent from the corresponding
Sobolev case. In a Sobolev Nash--Moser construction, such as
\cite{BBM}, losses of finitely many derivatives are handled through tame
estimates and Fourier smoothing. 
For analytic composition, estimating 
\(\mathcal A_\vartheta\) used in the reduction on functions truncated
at frequency \(N\) generally produces a factor
\(\exp(CN\|\vartheta\|)\), rather than a fixed power of \(N\).
If the full reduction is reconstructed at every nonlinear step,
the available displacement bound $\|\vartheta\|$ remains of the fixed size
\(O(\sigma_0)\), without inheriting the decay of the current defect.
This is the obstruction to directly transplanting
the Sobolev cutoff-compensation mechanism. 

We overcome this difficulty by retaining the transport transformations
in the nonlinear equation. This choice is inspired by the analytic
iteration of Corsi, Montalto, and Procesi
~\cite{CMP2021}. 
More precisely, Section~\ref{sec:nash-moser} works with the transformed
nonlinear maps
\[
 F_n(u,\mathrm a)
 =(T^{(n)})^{-1}
 \mathcal F(i_n+T^{(n)}u,\alpha_n+\mathrm a)
 =f_n+L_n(u,\mathrm a)+Q_n(u,\mathrm a)
\]
at each iteration step $n$, where $T^{(n)}$ is the lift of the cumulative symplectic
transport transformation and $Q_n(0)=dQ_n(0)=0$.
An approximate right inverse $R_n$ of $L_n$ gives the correction
\[
 h_n=(u_n,\mathrm a_n)=-R_nf_n,\qquad
 i_{n+1}=i_n+T^{(n)}u_n,\qquad
 \alpha_{n+1}=\alpha_n+\mathrm a_n.
\]
To construct the next approximate right inverse, we must treat
the updated linearization
\[
 dF_n(h_n)=L_n+dQ_n(h_n)=(T^{(n)})^{-1}\mathcal L(i_{n+1},\alpha_{n+1})\widehat T^{(n)}.
\]
After the geometric reduction at the updated torus, its normal
operator in the current transport coordinates is
\[
 \begin{aligned}
 \mathscr N_{n+1}
 &=(U^{(n)})^{-1}
   \mathcal N(i_{n+1},\alpha_{n+1})U^{(n)}\\
 &=\mathfrak N_n+(U^{(n)})^{-1}
   \bigl[
   \mathcal N(i_{n+1},\alpha_{n+1})
   -\mathcal N(i_n,\alpha_n)
   \bigr]U^{(n)},
 \end{aligned}
\]
where \(U^{(n)}\) is the normal block of \(T^{(n)}\), and
\[\mathfrak N_n=D_\omega+\mathfrak m_n\partial_{x_1}+\mathfrak R_n\] 
is the normal operator already straightened
at the preceding steps.
The transport part already straightened at earlier steps is retained.
Only the new variable coefficient arising from the difference
between the two normal operators has to be removed.
Its size is controlled by the current correction, which allows
the new straightening displacement to fit within the current
analytic width budget.
Hence the width losses are summable, leaving
a positive analytic strip in the limit. The KAM transformations used
for diagonalization enter the construction of the normal inverses, but are not retained in the nonlinear equation for preserving the PDE structure.\\

\noindent\textbf{Difference estimates in the iteration scheme.}
The geometric reduction in Sections \ref{Hamiltonian vector field and perturbation estimates}-\ref{subsec:explicit-normal} applies in both analytic and Sobolev settings.
The issue here is how its estimates interact with the changing
analytic coordinates. In a Sobolev implementation, one can organize
tame bounds for the coefficients and the approximate inverse in terms
of the displacement $i-i_0$ from the reference torus.
For our iteration, such bounds alone do not identify the small quantity
that drives the next transport reduction: $i_n-i_0$ generally converges
to a nonzero displacement, while $i_{n+1}-i_n$ tends rapidly to zero.

We therefore establish the successive difference estimates directly
in the retained coordinates. These estimates concern the physical
field, the isotropic correction, the elliptic coefficients and their
inverse, the transport coefficient, and the perturbation Hessian.
They also include the symplectic frame and the tangential--normal
couplings. In particular, after each update the error of the
approximate right inverse must be controlled by the current
invariance defect. 

For this reason, Section~\ref{sec:iteration} derives explicit formulas
at a general embedding and establishes the initial perturbation and
normal operator estimates at $i_0(\varphi)=(\varphi,0,0)$.
These formulas provide the basis for the successive difference
estimates in Section~\ref{sec:nash-moser}: they allow us to track
changes in the coefficients, their inverses, and the conjugated
operators directly in the cumulative coordinates.
The bounds required at later steps are then obtained from the
initial estimates through summable increments controlled by the
successive corrections.\\

\noindent\textbf{Analytic transport straightening and KAM diagonalization.}
A further difficulty is the disparity between transport and dispersion.
The variable transport term in the normal operator has order one,
whereas the Rossby-wave operator
$-\beta\partial_{x_1}A_\mu^{-1}$ has order minus one.
Thus the normal operator cannot be treated directly as a small bounded
perturbation of its constant dispersive part.
We therefore first straighten the transport term, an approach widely
used in the reducibility analysis of quasi-linear PDEs and the
construction of quasi-periodic solutions; see, for instance,
\cite{FGMP,FGP2020,BFMT}.
Here we carry out this step in the analytic setting, with explicit
control of the losses of analyticity width, as established in
Proposition~\ref{prop:transport}.

The straightening transformation must also be applied to the
dispersive part, whose smoothing properties must be controlled
in the matrix decay norm.
This requirement leads us to retain its representation through an
elliptic inverse and to establish the elliptic inverse estimates
and conjugation identities in
Lemmas~\ref{lem:elliptic-inverse} and~\ref{lem:elliptic-column}
of Section~\ref{sec:functional}.
These results allow us to track the transformed elliptic
coefficients and estimate the associated order-minus-one operators
and their differences.
Together with the symplectic correction on the normal space,
they yield the conjugation of the complete normal operator in
Proposition~\ref{prop:complete-normal-conjugation}.
Section~\ref{subsec:KAM} then performs a KAM diagonalization
of the remaining smoothing perturbation.

Both operations must preserve the structures needed at the next
nonlinear step. Although the composition operator $\mathcal A_\vartheta$
is symplectic on the zero-average space, it need not preserve the
normal space, and its projection need not be symplectic.
Following the construction of Baldi, Berti, and
Montalto~\cite[Section~8.1]{BBM}, we use a projected Hamiltonian
flow to obtain a symplectic transformation of the normal space.
The construction and the analytic estimates needed here are given
in Lemma~\ref{lem:normal-repair}.
The difference from the projected composition operator is represented
as a finite sum of integrals of rank-one operators.

The traveling-wave and reversible structures defined in
\eqref{eq:field-symmetry-spaces} play distinct roles in the KAM
diagonalization.
The traveling-wave structure imposes the momentum restriction,
\[
 j-k-\mathbf J\ell=0.
\]
For the time-independent coefficients, $\ell=0$ forces $j=k$.
Hence the time average is diagonal, even though the spatial variable
is two-dimensional and the normal frequencies need not be simple. 

Reversibility, together with reality, forces the averaged diagonal
coefficients to be purely imaginary.
The homological equation is solved by changes of variables preserving
both the reversible and traveling-wave structures, as verified in
Lemma~\ref{lem:KAM-iteration}.
Consequently, the corrected normal eigenvalues remain purely imaginary,
with real frequencies satisfying $d_{-j}^{\infty}=-d_j^{\infty}$
(see Proposition~\ref{prop:KAM}).

This also explains the role of these structures in normal linear
stability. The reduced normal dynamics consists of independent
oscillations,
\[
 \dot z_j+\mathrm i d_j^\infty z_j=0,
 \qquad d_j^\infty\in\mathbb R,
\]
and hence preserves the modulus of each Fourier coefficient.
Together with uniform-in-time bounds for the conjugating
transformation and its inverse in the relevant function spaces,
this yields linear stability in the normal directions.\\

\noindent\textbf{Linear frequencies, nondegeneracy, and measure estimates.}
The external parameter $\mu$ is used to control resonances.
The linear frequencies are
\[
 \Omega_j(\mu)=\frac{\beta j_1}{|j|_2^2+\mu},
 \qquad
 \boldsymbol\Omega(\mu)
 =\bigl(\Omega_{\jmath_k}(\mu)\bigr)_{k=1}^{\nu}.
\]
The linear frequencies are rational functions of the external
parameter $\mu$, which provides a direct algebraic route to their
nondegeneracy and transversality. The distinct squared lengths of the tangential sites
give distinct poles, so no nontrivial linear combination of the
tangential frequencies can vanish identically.
This yields the nondegeneracy of the tangential frequency curve
in Lemma~\ref{lem:no-persistent-melnikov}.
The admissibility conditions, together with the momentum restrictions,
also exclude the first and second Melnikov resonances (see Lemma~\ref{lem:no-persistent-melnikov} and
Remark~\ref{rem:melnikov-site-selection}).

For comparison, the nonrational frequency maps arising in
gravity-capillary and finite-depth gravity water waves are treated
through Vandermonde and Taylor-expansion arguments, respectively,
combined with analyticity and frequency asymptotics to obtain
finite-order transversality (see
\cite{BertiMontalto2020,BBHM2018}).
Here the rational structure allows us to clear denominators and
reduce the relevant combinations to nonzero polynomials.
For the Melnikov combinations, the momentum relation cancels the
leading coefficients, giving explicit degree bounds.
These yield derivative lower bounds through order $\nu-1$ for the
tangential and first Melnikov combinations, and through order $\nu$
for the second Melnikov combinations.
The decay of the normal frequencies and compactness for the remaining
finite families make these bounds uniform over all admissible indices,
as proved in Section~\ref{sec:frequency-twist}.

The nonlinear construction produces a torus for the Hamiltonian \eqref{eq:Halpha} with
the counterterm. To obtain a solution of the original system, we solve
\[
 \alpha_\infty(\omega_\varepsilon(\mu),\mu)
 =\boldsymbol\Omega(\mu).
\]
Thus the physical frequency lies on a perturbed curve
$\omega_\varepsilon(\mu)$, and the measure estimate must be proved along this curve. Bounds for the counterterm, the transport drift,
and the corrected normal frequencies through $\nu$ parameter
derivatives ensure that the linear transversality survives the
perturbation. The R\"ussmann theorem
\cite{Russmann2001} then controls the measure of each resonance set.

The second Melnikov resonance sets require particular care. The frequencies \(\Omega_j(\mu)\) accumulate at zero as \(|j|_2\to\infty\), so an estimate based on growing spectral gaps (as in the one-dimensional periodic KdV equation) is unavailable.
After the $n$-th normal reduction, the diagonal frequencies have
the form
\[
 d_{n,j}
 =\mathfrak m_n j_1-\Omega_j(\mu)+r_{n,j},
\]
where the correction $r_{n,j}$ has order minus one.
The second Melnikov divisor, restricted by
$j-k=\mathbf J\ell$, therefore satisfies
\[
 \omega_\varepsilon\cdot\ell+d_{n,j}-d_{n,k}
 =
 (\omega_\varepsilon+\mathfrak m_n\mathbf q)\cdot\ell
 -\Omega_j+\Omega_k+r_{n,j}-r_{n,k},
 \qquad
 \mathbf q=((\jmath_k)_1)_{k=1}^{\nu}.
\]
For fixed $\ell\ne0$, the momentum relation leaves at most $O(R^2)$
pairs with $\min\{|j|_2,|k|_2\}\le R$, whose resonance sets are
estimated individually. For the remaining pairs,
\[
 |\Omega_j-\Omega_k|
 \lesssim\frac{\langle\ell\rangle}{R^2}.
\]
Together with the decay of $r_{n,j}$, this makes all high-mode
divisors close to the same transport divisor
$(\omega_\varepsilon+\mathfrak m_n\mathbf q)\cdot\ell$.
The transport nonresonance condition therefore confines their
resonance sets to thin layers near its boundaries, 
\[
2\gamma\langle\ell\rangle^{-\tau}
\le |(\omega_\varepsilon+\mathfrak m_n\mathbf q)\cdot\ell|
<
2\gamma\langle\ell\rangle^{-\tau}
+C\left(
\frac{\langle\ell\rangle}{R^2}
+\frac{\varrho}{R}
\right),
\]
which allows
the entire high-mode union to be estimated (see Lemma \ref{lem:physical-second-melnikov} for more details).

The paper is organized as follows.
Section~\ref{sec:poisson} establishes the constant Hamiltonian
structure, the tangential sites, and the action--angle coordinates.
Section~\ref{sec:frequency-twist} establishes the nondegeneracy
of the tangential frequency curve and quantitative transversality estimates.
Section~\ref{sec:functional} develops the analytic calculus,
composition operators, and operator estimates.
Section~\ref{sec:iteration} formulates the invariance equation,
states the existence and measure results, and derives the geometric
and normal-operator identities together with the initial estimates.
Section~\ref{sec:normal-reducibility} treats transport straightening,
KAM diagonalization, and normal inversion.
Finally, Section~\ref{sec:nash-moser} constructs the nonlinear iteration
in cumulative analytic coordinates and proves the difference
estimates required for its convergence.\\

\noindent\textbf{Declaration of generative AI use.}
The authors used OpenAI's GPT-6 Astra as an exploratory and editorial aid in
clarifying mathematical questions, exploring possible approaches, and
preparing and typesetting the manuscript. The main mathematical ideas
of this work originated with the authors. The mathematical content,
the verification of the arguments, and all final decisions concerning
the mathematics and its presentation are the authors' own.
\section{Hamiltonian structure, tangential sites, and action--angle variables}
\label{sec:poisson}
This section puts the equation into a Hamiltonian form suited to the
construction of small-amplitude quasi-periodic traveling waves. 
We reduce the Poisson structure to a constant one, then introduce tangential
action--angle variables. We also describe the
traveling-wave and reversible structures in these coordinates.

\subsection{Hamiltonian structure and the fixed zero-average space}\label{subsec:hamiltonian-eta}

Let \(x=(x_1,x_2)\in{\mathbb{T}}^2=({\mathbb{R}}/2\pi{\mathbb{Z}})^2\), \(\beta>0\), and
\(\mu\in\mathcal I=[\mu_1,\mu_2]\subset(0,\infty)\).
For real functions we use the $L^2$ inner product
\[
  {\left\langle f,g\right\rangle_{L^2_x}}:=\frac1{(2\pi)^2}\int_{{\mathbb{T}}^2}f(x)g(x)\,{\mathrm{d}}x.
\]
The Hamiltonian structure of the system \eqref{eq:intro-CHM} is
\begin{equation}\label{eq:affine-Hamiltonian}
  \partial_t v={\mathcal{J}}(v)\nabla{\mathcal{H}}(v),
\end{equation}
with the Hamiltonian 
\begin{equation}\label{eq:energy-H}
  {\mathcal{H}}(v):=\frac12{\left\langle v,A_\mu^{-1}v\right\rangle_{L^2_x}},
\end{equation}
and the Poisson operator
\begin{equation}\label{eq:affine-Poisson-operator}
\mathcal{J}(v)h:
=(\beta+\partial_{x_2}v)\partial_{x_1}h
-(\partial_{x_1}v)\partial_{x_2}h.
\end{equation}
The associated Poisson bracket is
\begin{equation}\label{eq:affine-bracket}
  \{F,G\}(v)
  :={\left\langle \nabla F(v),{\mathcal{J}}(v)\nabla G(v)\right\rangle_{L^2_x}}.
\end{equation}

\begin{proposition}\label{trans. the Ham. to cons.}
Let \(\beta>0\), \(0<\mu_1<\mu_2\), and
\(\mu\in[\mu_1,\mu_2]\). Let \(r>0\) and \(0<\sigma<r\). We have:\\
$(i)$ For every real-valued \(v\in\mathcal W_r\) satisfying
\(
\|v\|_r<\frac{\beta\sigma}{4},
\)
the implicit relation
\begin{equation}\label{def. for eta sec.2}
\eta(x)
=
v\!\left(x_1,x_2-\frac{\eta(x)}{\beta}\right)
\end{equation}
uniquely determines a real-valued analytic function
\(\eta=\mathcal T v\), with
\[
\eta\in\mathcal W_{r-\sigma},
\qquad
\|\eta\|_{r-\sigma}\le\|v\|_r.
\]
$(ii)$ Conversely, for every real-valued \(\eta\in\mathcal W_r\)
satisfying
\(
\|\eta\|_r<\frac{\beta\sigma}{4},
\)
the inverse relation
\begin{equation}\label{rela. eta v}
  v(x)
=
\eta\!\left(x_1,x_2+\frac{v(x)}{\beta}\right)  
\end{equation}
uniquely determines a real-valued analytic function
\(v=\mathcal V\eta\), with
\[
v\in\mathcal W_{r-\sigma},
\qquad
\|v\|_{r-\sigma}\le\|\eta\|_r.
\]
$(iii)$
The change of variables
\(\eta(t)=\mathcal T v(t)\) makes the system
\eqref{eq:intro-CHM} equivalent to
\begin{equation}\label{trans. Ham. equ.}
\partial_t\eta
=
\mathcal J_0\nabla\mathcal K(\eta),
\qquad
\mathcal J_0:=\beta\partial_{x_1}, \qquad
\mathcal K(\eta)
:=
\frac12\langle A_\mu^{-1}\mathcal V\eta,\mathcal V\eta\rangle_{L^2_x}.
\end{equation}
\end{proposition}

\begin{proof}
We first establish the composition estimates needed for the
fixed-point construction. The Fourier convolution formula
and the inequality \(|j+k|_1\le |j|_1+|k|_1\) give
\[
\|fg\|_\rho\le\|f\|_\rho\|g\|_\rho.
\]
Consequently,
\[
\|e^{\mathrm i j_2a}\|_\rho
\le e^{|j_2|\|a\|_\rho}.
\]
Thus, whenever \(a\in\mathcal W_{r-\sigma}\) and
\(\|a\|_{r-\sigma}\le\sigma\), the Fourier expansion gives
\begin{equation}\label{comp. est. in sec 2}
\begin{aligned}
\left\|f(x_1,x_2+a(x))\right\|_{r-\sigma}
\le
\sum_{\ell\in\mathbb Z^\nu,j\in\mathbb Z^2}
|f_{\ell,j}|e^{({r-\sigma})(|\ell|_1+|j|_1)}e^{|j_2|\|a\|_{r-\sigma}}
\le\|f\|_r.
\end{aligned}
\end{equation}
We now give a fixed-point argument. Consider the map \[
\mathcal F(h)(x)
:=
v\left(x_1,x_2-\frac{h(x)}{\beta}\right),
\]
defined in the closed ball
\[
B
:=
\left\{
h\in\mathcal W_{r-\sigma}:
\|h\|_{r-\sigma}\le \frac{\beta\sigma}{4}
\right\}.
\]
The composition estimate \eqref{comp. est. in sec 2} therefore shows that
\(\mathcal F\) maps \(B\) into itself.
For \(h_0,h_1\in B\), the fundamental theorem of calculus
gives
\[
\begin{aligned}
\mathcal F(h_1)-\mathcal F(h_0)
&=
-\frac{h_1-h_0}{\beta}
\int_0^1
\partial_{x_2}v
\!\left(
x_1,
x_2-\frac{(1-\theta)h_0+\theta h_1}{\beta}
\right)
\,\mathrm d\theta.
\end{aligned}
\]
By \eqref{comp. est. in sec 2} and the Cauchy estimate,
\[
\begin{aligned}
&
\left\|
\partial_{x_2}v
\!\left(
x_1,
x_2-\frac{(1-\theta)h_0+\theta h_1}{\beta}
\right)
\right\|_{r-\sigma}\\
&\qquad\le
\|\partial_{x_2}v\|_{r-\sigma/2}
\le\frac{2}{\sigma}\|v\|_r.
\end{aligned}
\]
It follows that
\[
\|\mathcal F(h_1)-\mathcal F(h_0)\|_{r-\sigma}
\le
\frac{2\|v\|_r}{\beta\sigma}
\|h_1-h_0\|_{r-\sigma}
<
\frac12\|h_1-h_0\|_{r-\sigma}.
\]
Since \(\mathcal W_{r-\sigma}\) is a Banach space,
\(\mathcal F\) has a unique fixed point in \(B\). The proof of $(ii)$ is similar.

We next compute the transformed Hamiltonian. The chain rule gives 
\begin{equation*}
\begin{aligned}
\partial_t\eta
&=D\mathcal T(v)\,\mathcal J(v)\,\nabla\mathcal H(v)\\
&=D\mathcal T(v)\,\mathcal J(v)\,D\mathcal T(v)^*
  \nabla\mathcal K(\eta).
\end{aligned}
\end{equation*}
We next compute the Poisson operator $D\mathcal T(v)\,\mathcal J(v)\,D\mathcal T(v)^*$.
Set
\begin{equation}\label{eq:Phi-v}
  \Phi_v(x):=\left(x_1,x_2+\frac{v(x)}\beta\right),\qquad \Phi_v^{-1}(y):=\left(y_1,y_2-\frac{\eta(y)}\beta\right).
\end{equation}
Then by \eqref{def. for eta sec.2}, the new field is
\begin{equation}\label{eq:beatification-map}
  \eta={\mathcal{T}}(v)=v\circ\Phi_v^{-1}.
\end{equation}
Differentiating \eqref{eq:beatification-map} with respect to $v$ gives
\[
D\mathcal T(v)h
=
h\circ\Phi_v^{-1}
-\frac1\beta
\big((\partial_{x_2}v)\circ\Phi_v^{-1}\big)
D\mathcal T(v)h,
\]
which implies
\[
D\mathcal T(v)h
=
\left(\frac{h}{1+\beta^{-1}\partial_{x_2}v}\right)
\circ\Phi_v^{-1}.
\]
Change of variables gives 
\[
\begin{aligned}
\langle D\mathcal T(v)h,f\rangle
&=\frac1{(2\pi)^2}\int_{\mathbb T^2}
\frac{h(x)}{1+\beta^{-1}\partial_{x_2}v(x)}
f(\Phi_v(x))
\left(1+\beta^{-1}\partial_{x_2}v(x)\right)\mathrm dx\\
&=\langle h,f\circ\Phi_v\rangle.
\end{aligned}
\]
Hence the adjoint is 
\begin{equation}\label{adj. for D T}
D\mathcal T(v)^*f=f\circ\Phi_v.    
\end{equation}
Consequently, by \eqref{eq:affine-Poisson-operator}, the Poisson operator is 
\[
\begin{aligned}
D\mathcal T(v)\mathcal J(v)D\mathcal T(v)^*f
&=
\left[
\frac{
\beta(1+\beta^{-1}\partial_{x_2}v)
(\partial_{x_1}f)\circ\Phi_v
}{
1+\beta^{-1}\partial_{x_2}v
}
\right]\circ\Phi_v^{-1}\\
&=\beta\partial_{x_1}f.
\end{aligned}
\]
\end{proof}

\noindent\textbf{The transformed Hamiltonian.} 
Define the average in the first spatial variable and its kernel by
\begin{equation}\label{eq:symplectic-leaf}
 \langle\eta\rangle_{x_1}(x_2):=
       \frac1{2\pi}\int_{\mathbb{T}}\eta(x_1,x_2)\,{\mathrm{d}}x_1,
 \qquad
 \mathcal H_0:=\{\eta\in \mathcal W_r({\mathbb{T}}^2;{\mathbb{R}}):
                         \langle\eta\rangle_{x_1}=0\}.
\end{equation}
We consider the transformed system \eqref{trans. Ham. equ.} on this leaf since it is preserved by the evolution. 
\[{\Pi}_0\eta:=\langle\eta\rangle_{x_1},\qquad {\Pi}^\perp_0:={\operatorname{Id}}-{\Pi}_0.\]
The operator \({\mathcal{J}}_0=\beta\partial_{x_1}\) is invertible on
\(\mathcal H_0\), with
\begin{equation}\label{eq:J0-inverse}
 \partial_{x_1}^{-1}h:=\sum_{j_1\ne0}
                \frac{h_j}{{\mathrm{i}}j_1}e^{{\mathrm{i}}j\cdot x},
 \qquad {\mathcal{J}}_0^{-1}=\frac1\beta\partial_{x_1}^{-1}.
\end{equation}
The associated symplectic form is
\begin{equation}\label{eq:symplectic-form-eta}
 {\mathbb{W}}(u,v):={\left\langle {\mathcal{J}}_0^{-1}u,v\right\rangle_{L^2_x}}
       =\frac1\beta{\left\langle \partial_{x_1}^{-1}u,v\right\rangle_{L^2_x}},
 \qquad u,v\in\mathcal H_0.
\end{equation}
Set \({\mathbb{Z}}^2_+:=\{j\in{\mathbb{Z}}^2:j_1>0\}\). The real Fourier convention and
the corresponding expression for the form are
\begin{align}
 \eta(x)&=\sum_{j_1\ne0}\eta_j e^{{\mathrm{i}}j\cdot x},\qquad
       \eta_{-j}=\overline{\eta_j},\label{eq:real-fourier-section2}\\
 {\mathbb{W}}&=-{\mathrm{i}}\sum_{j\in{\mathbb{Z}}^2_+}\frac1{\beta j_1}
                    {\mathrm{d}}\eta_j\wedge{\mathrm{d}}\eta_{-j}.
                    \label{eq:symplectic-fourier-section2}
\end{align}

\subsection{Tangential sites, traveling structure, and reversibility}
\label{subsec:sites-symmetries}
Fix \(\nu\geq2\) and choose the sites
\begin{equation}\label{eq:tangential-sites-section2}
 \mathbb S^+:=\{\jmath_k=(q_k,p_k):1\leq k\leq\nu\}
       \subset{\mathbb{Z}}^2_+,\qquad
 r_k:=|\jmath_k|_2^2,\qquad
 {\mathbf{J}}:=(\jmath_1\ \cdots\ \jmath_\nu).
\end{equation}
We assume $\operatorname{rank}{\mathbf{J}}=2$ to avoid the trivial case and 
\begin{equation}\label{eq:site-admissibility-section2}
r_k\ne r_l,\qquad
|p_k|<\sqrt3\,q_k,\qquad
|p_k|\ne|p_l|,\qquad k\neq l.
\end{equation}
The full tangential and normal index sets are
\begin{equation}\label{eq:full-tangential-set}
 \mathbb S:=\mathbb S^+\cup(-\mathbb S^+),\qquad
 \mathbb S^\perp:=\{j\in{\mathbb{Z}}^2:j_1\ne0\}\setminus\mathbb S,
 \qquad
 \mathbb S_+^\perp:={\mathbb{Z}}^2_+\setminus\mathbb S^+.
\end{equation}

\begin{remark}[Choice of the tangential sites]
\label{rem:melnikov-site-selection}
The assumptions in \eqref{eq:site-admissibility-section2} have distinct roles in the non-degeneracy of the tangential frequency and the exclusion of Melnikov resonances (see Lemma \ref{lem:no-persistent-melnikov}). The pairwise distinctness of 
\(r_i\) guarantees the following algebraic fact:
\[
\sum_{k=1}^n\frac{a_k}{r_k+\mu}=0 \quad\forall \mu\in[\mu_1,\mu_2]\Longrightarrow
a_k=0\quad \forall k.
\]
This controls the number of distinct resonant modes, while the bound \(|p_k|<\sqrt{3}\,q_k\) controls their integer multiplicities. In other words, these conditions reduce all second Melnikov resonances to four-wave resonances. Then the condition $|p_k|\neq|p_l|$ 
excludes precisely this
remaining possibility. 
\end{remark}

Define the real spaces
\begin{equation}\label{eq:tangent-normal-spaces}
\begin{aligned}
 {\mathcal{H}}_{\mathbb S}
   &:=\operatorname{span}_{{\mathbb{R}}}
       \{\cos(\jmath_k\cdot x),\sin(\jmath_k\cdot x):1\leq k\leq\nu\},\\
 \mathcal H_{\mathbb S}^{\perp}
   &:=\{u\in\mathcal H_0:u_j=0\ \text{for every }j\in\mathbb S\}.
\end{aligned}
\end{equation}
Their Fourier projections are denoted by \({\Pi}_{\mathbb S}\) and
\({\Pi}_{\mathbb S}^{\perp}\), respectively. Thus
\(\mathcal H_0={\mathcal{H}}_{\mathbb S}\oplus\mathcal H_{\mathbb S}^{\perp}\).\\

\noindent\textbf{Traveling waves and Reversible structure.}
A field \(u:{\mathbb{T}}^\nu\times{\mathbb{T}}^2\to{\mathbb{R}}\) is traveling with respect to
\({\mathbf{J}}\) if
\begin{equation}\label{eq:traveling-profile-section2}
 u(\varphi,x)=U(\varphi+{\mathbf{J}}^Tx),
\end{equation}
where \(U:{\mathbb{T}}^\nu\to{\mathbb{R}}\) is periodic. In joint Fourier variables this
is exactly the momentum restriction
\begin{equation}\label{eq:momentum-section2}
 u(\varphi,x)=\sum_{\substack{\ell\in{\mathbb{Z}}^\nu,\ j\in{\mathbb{Z}}^2\\
                                  j-{\mathbf{J}}\ell=0}}
 u_{\ell,j}e^{{\mathrm{i}}(\ell\cdot\varphi+j\cdot x)}.
\end{equation}
For fields in \(\mathcal H_0\), all coefficients with \(j_1=0\) are
also zero. In particular, \(\ell=0\) forces \(j=0\).
For \(\sigma\in{\mathbb{T}}^2\), we define the translation 
\begin{equation}\label{def. trans. sigma}
    (\tau_\sigma u)(x):=u(x+\sigma).
\end{equation}
Note that the traveling wave restriction is equivalent to
\[
u(\varphi,x)=U(\varphi+{\mathbf{J}}^Tx)
 \quad\Longleftrightarrow\quad
 (\tau_\sigma u)(\varphi,x)=u(\varphi+{\mathbf{J}}^T\sigma,x),
 \quad\forall\sigma\in{\mathbb{T}}^2.
\]
By \eqref{rela. eta v}, we have $\mathcal{V}(\tau_\sigma u)=\tau_\sigma\mathcal{V}(u)$ for any $\sigma\in\mathbb T^2$. Hence the transformed Hamiltonian \eqref{trans. Ham. equ.} and the vector field $X_{\mathcal K}$ are translation invariant:
\begin{equation}\label{eq:translation-vectorfield-section2}
 {\mathcal{K}}(\tau_\sigma\eta)={\mathcal{K}}(\eta),\qquad
 X_{{\mathcal{K}}}(\tau_\sigma\eta)=\tau_\sigma X_{{\mathcal{K}}}(\eta).
\end{equation}

For field reversibility, define the involution
\begin{equation}\label{eq:reverser-physical}
 ({\mathcal{S}}u)(x):=-u(-x),\qquad {\mathcal{S}}^2={\operatorname{Id}}.
\end{equation}
By \eqref{rela. eta v}, we have ${\mathcal{V}}{\mathcal{S}}={\mathcal{S}}{\mathcal{V}}$. Then by \eqref{trans. Ham. equ.},
\begin{equation}\label{eq:reversibility-eta-section2}
\begin{gathered}
 {\mathcal{K}}({\mathcal{S}}\eta)={\mathcal{K}}(\eta),\qquad
 {\mathcal{S}}{\mathcal{J}}_0=-{\mathcal{J}}_0{\mathcal{S}},\qquad
 X_{{\mathcal{K}}}({\mathcal{S}}\eta)=-{\mathcal{S}}X_{{\mathcal{K}}}(\eta).
\end{gathered}
\end{equation}

\noindent\textbf{The linearized equation at the origin.}
The linearized equation at the origin is
\begin{equation}\label{eq:linear-eta-section2}
 \partial_t\eta=\beta\partial_{x_1}A_\mu^{-1}\eta,
 \qquad \dot\eta_j={\mathrm{i}}\Omega_j(\mu)\eta_j,
 \qquad \Omega_j(\mu):=\frac{\beta j_1}{|j|_2^2+\mu}.
\end{equation}
In particular, \(\Omega_{-j}=-\Omega_j\), and we define 
\begin{equation}\label{eq:tangential-frequency-section2}
 {\boldsymbol{\Omega}}(\mu):=(\Omega_{\jmath_k}(\mu))_{k=1}^\nu
       =\left(\frac{\beta q_k}{r_k+\mu}\right)_{k=1}^\nu.
\end{equation}
By \eqref{eq:translation-vectorfield-section2} and \eqref{eq:reversibility-eta-section2}, it is natural to consider the quasi-periodic solutions within the reversible and traveling spaces
\begin{equation}\label{eq:field-symmetry-spaces}
 \begin{aligned}
 \mathcal H_{\mathrm{rev}}^\pm
   &:
     =\{u:u(\varphi,x)=\mp u(-\varphi,-x)\},\\
 \mathcal H_{\mathrm{tw}}
   &:=\{u:\tau_\sigma u=u(\varphi+\mathbf J^T\sigma,\cdot),\ \forall\sigma\in\mathbb T^2\}.
 \end{aligned}
\end{equation}
We look for solutions close to the reversible and
traveling linear solution 
\begin{equation}\label{eq:reference-linear-solution-section2}
 \eta_{\rm lin}(t,x)
 =\sum_{k=1}^\nu a_k\sin(\Omega_{\jmath_k}t+\jmath_k\cdot x),\qquad a_k\in\mathbb R.
\end{equation}
This solves \eqref{eq:linear-eta-section2}.

\subsection{Action--angle variables}
\label{subsec:action-angle}
Fix reference actions
\(\xi=(\xi_1,\ldots,\xi_\nu)\in[\xi_-,\xi_+]^\nu\), where
\(0<\xi_-<\xi_+\). For \(\theta\in{\mathbb{T}}^\nu\),
\(|I_k|<\xi_-/2\), and a real field \(w\in\mathcal H_{\mathbb S}^{\perp}\),
define 
\begin{equation}\label{eq:AA-section2}
 A_\xi(\theta,I,w)(x)
   :=2\sum_{k=1}^\nu\sqrt{\beta q_k(\xi_k+I_k)}
            \sin(\theta_k+\jmath_k\cdot x)+w(x).
\end{equation} 
Equivalently,
\begin{equation}\label{eq:AA-fourier-section2}
\begin{aligned}
 (A_\xi)_{\jmath_k}
    &=-{\mathrm{i}}\sqrt{\beta q_k(\xi_k+I_k)}e^{{\mathrm{i}}\theta_k},&
 (A_\xi)_{-\jmath_k}
    &={\mathrm{i}}\sqrt{\beta q_k(\xi_k+I_k)}e^{-{\mathrm{i}}\theta_k},\\
 (A_\xi)_j&=w_j\quad(j\in\mathbb S^\perp),&
 w_{-j}&=\overline{w_j}.
\end{aligned}
\end{equation}
The pullback of the symplectic form is
\begin{equation}\label{eq:AA-form-section2}
 A_\xi^*{\mathbb{W}}=\mathbb W
   :=\sum_{k=1}^\nu{\mathrm{d}}\theta_k\wedge{\mathrm{d}}I_k+{\mathbb{W}}_\perp,
 \qquad
 {\mathbb{W}}_\perp:=-{\mathrm{i}}\sum_{j\in\mathbb S_+^\perp}
                   \frac1{\beta j_1}{\mathrm{d}}w_j\wedge{\mathrm{d}}\overline{w_j}.
\end{equation}
With \(\mathbb W(X_{\mathcal K},h):={\mathrm{d}}\mathcal K[h]\), the vector field in action--angle variables is
\begin{equation}\label{eq:AA-Hamilton-equations-section2}
 X_\mathcal K=(\partial_I\mathcal K,-\partial_\theta \mathcal K,\mathcal J_0\nabla_w\mathcal K).
\end{equation}
The quadratic Hamiltonian in these coordinates is
\begin{equation}\label{eq:quadratic-AA-section2}
 {\mathcal{K}}_{2,\mu}(A_\xi(\theta,I,w))
    ={\boldsymbol{\Omega}}(\mu)\cdot(\xi+I)+\frac12{\left\langle w,A_\mu^{-1}w\right\rangle_{L^2}}.
\end{equation}
For \(0<\varepsilon\ll1\), set
\begin{equation}\label{eq:amplitude-scaling-section2}
 \eta=\varepsilon A_\xi(\theta,I,w).
\end{equation}
In these coordinates and under the rescaling \eqref{eq:amplitude-scaling-section2}, the Hamiltonian \eqref{trans. Ham. equ.} transforms, with its parameter-dependent constant explicitly
subtracted, to
\begin{equation}\label{eq:Hphysical-section2}
\begin{aligned}
 H_{\varepsilon,\mu,\xi}(\theta,I,w)
  &:
  =N_\mu
          +P_{\varepsilon,\mu,\xi}(\theta,I,w).
\end{aligned}
\end{equation}
The normal form and perturbation are   
\begin{equation}\label{eq:exact-remainder-section2}
 N_\mu:=\boldsymbol{\Omega}(\mu)\cdot I
          +\frac12{\left\langle w,A_\mu^{-1}w\right\rangle_{L^2}},\qquad
 P_{\varepsilon,\mu,\xi}
 :=\varepsilon^{-2}{\mathcal{K}}(\varepsilon A_\xi)
                 -{\mathcal{K}}_{2,\mu}(A_\xi).
\end{equation} 
For \(\varepsilon=0\)  the
integrable Hamiltonian has the reference embedding
\begin{equation}\label{eq:reference-AA-section2}
 i_0(\varphi):=(\varphi,0,0),\qquad
 \omega\cdot\partial_\varphi i_0=X_{N_\mu}(i_0)
       \quad\text{when }\omega={\boldsymbol{\Omega}}(\mu).
\end{equation}
In the \(\eta\)-variable the corresponding linear solution \eqref{eq:reference-linear-solution-section2} reads
\begin{equation}\label{eq:reference-eta-section2}
 \eta(\varphi,x)
    :=\varepsilon A_\xi(i_0(\varphi))(x)
     =2\varepsilon\sum_{k=1}^\nu\sqrt{\beta q_k\xi_k}
                              \sin(\varphi_k+\jmath_k\cdot x).
\end{equation}

\noindent\textbf{Traveling and reversible structure in action--angle variables.}
By \eqref{eq:AA-fourier-section2} and \eqref{def. trans. sigma},
the field actions induce
\begin{equation}\label{eq:AA-symmetries-section2}
\begin{aligned}
 \widetilde\tau_\sigma(\theta,I,w)
    &:=(\theta+{\mathbf{J}}^T\sigma,I,\tau_\sigma w),\\
 \widetilde{\mathcal{S}}(\theta,I,w)&:=(-\theta,I,{\mathcal{S}}w).
\end{aligned}
\end{equation}
Write an embedding close to the reference torus as
\(i(\varphi)=(\varphi+\Theta(\varphi),I(\varphi),w(\varphi))\),
where \(\Theta\) is periodic. The desired traveling and reversible
conditions are
\begin{equation}\label{eq:embedding-symmetries-section2}
 i(\varphi+{\mathbf{J}}^T\sigma)=\widetilde\tau_\sigma i(\varphi),
 \qquad i(-\varphi)=\widetilde{\mathcal{S}}i(\varphi),
 \end{equation}
with component expressions
\begin{equation}\label{eq:embedding-components-section2}
\begin{aligned}
 \Theta(\varphi+{\mathbf{J}}^T\sigma)&=\Theta(\varphi),&
 \Theta(-\varphi)&=-\Theta(\varphi),\\
 I(\varphi+{\mathbf{J}}^T\sigma)&=I(\varphi),&
 I(-\varphi)&=I(\varphi),\\
 w(\varphi+{\mathbf{J}}^T\sigma,x)&=w(\varphi,x+\sigma),&
 w(-\varphi,x)&=-w(\varphi,-x).
\end{aligned}
\end{equation}
Hence for real periodic variations \(u=(u_\theta,u_I,u_w)\), with
\(u_w(\varphi,\cdot)\in\mathcal H_{\mathbb S}^{\perp}\), the reversible and traveling spaces \eqref{eq:field-symmetry-spaces} read
\begin{equation}\label{eq:variation-symmetry-spaces}
 \begin{aligned}
 \mathcal X_{\mathrm{rev}}^\pm&:=\{u:\pm u(\varphi)=(-u_\theta(-\varphi),u_I(-\varphi),-u_w(-\varphi,-\cdot))\},\\
 \mathcal X_{\mathrm{tw}}&:=\{u:\tilde{\tau}_\sigma u=u
                                    \text{ for every }\sigma\in\mathbb T^2\},\\
 \mathcal X^\pm&:=\mathcal X_{\mathrm{rev}}^\pm
                           \cap\mathcal X_{\mathrm{tw}}.
\end{aligned}
\end{equation}

\section{Linear frequency twist and external-parameter nondegeneracy}
\label{sec:frequency-twist}
In this section, we study the dependence of the linear frequencies on the external parameter \(\mu\). Under suitable assumptions on the tangential sites, we establish uniform derivative lower bounds for the first and second Melnikov combinations compatible with the momentum constraints. The following nondegeneracy of the linear frequencies provides the transversality needed for the subsequent measure estimate.

\begin{lemma}
\label{lem:no-persistent-melnikov}
Let the tangential sites \(\jmath_i=(q_i,p_i)\in\mathbb Z^2_+\)
satisfy \eqref{eq:site-admissibility-section2},
and let \(\Omega_j\) and \(\boldsymbol\Omega\) be defined by
\eqref{eq:linear-eta-section2} and
\eqref{eq:tangential-frequency-section2}, respectively.
Then, as functions of \(\mu\in[\mu_1,\mu_2]\), the following statements hold:
\begin{enumerate}
\item For every \(\ell\in\mathbb R^\nu\setminus\{0\}\),
\[
 \boldsymbol\Omega(\mu)\cdot\ell\not\equiv0.
\]
\item For every \(\ell\in\mathbb Z^\nu\setminus\{0\}\) and
\(j\in\mathbb S^\perp\) satisfying \(j-\mathbf J\ell=0\),
\[
 \boldsymbol\Omega(\mu)\cdot\ell-\Omega_j(\mu)
 \not\equiv0.
\]
\item For every \(\ell\in\mathbb Z^\nu\setminus\{0\}\) and
\(j,k\in\mathbb S^\perp\) satisfying \(j-k-\mathbf J\ell=0\),
\[
 \boldsymbol\Omega(\mu)\cdot\ell
 -\Omega_j(\mu)+\Omega_k(\mu)
 \not\equiv0.
\]
\end{enumerate}
\end{lemma}

\begin{proof}
We first observe that a finite identity
\begin{equation}\label{algeb. fact}
 \sum_{i=1}^n\frac{C_{i}}{R_i+\mu}\equiv0   
\end{equation}
with distinct positive numbers \(R_i\) implies \(C_i=0\) for
every \(i\). Indeed, multiplication by all the denominators gives
a polynomial that vanishes for every \(\mu\in\mathbb [\mu_1,\mu_2]\) and hence is the zero
polynomial on the real line. Evaluating this polynomial at \(\mu=-R_i\) gives $C_{i}=0$.

We show the nondegeneracy in $(1)$. Since the numbers \(r_i\) are pairwise distinct and \(q_i>0\),
the identity
\[
 \boldsymbol\Omega(\mu)\cdot\ell
 =\beta\sum_i\frac{q_i\ell_i}{r_i+\mu}\equiv0
\]
would imply \(\ell_i=0\) for every \(i\).
This proves the first assertion.

Suppose next that
\[
 \sum_i\frac{q_i\ell_i}{r_i+\mu}
 -\frac{j_1}{|j|_2^2+\mu}\equiv0.
\]
Since \(j_1\ne0\), \eqref{algeb. fact} forces
\[
 |j|_2^2=r_i,\qquad
 q_i\ell_i=j_1,\qquad \ell=te_i,\qquad  t\in\mathbb Z\setminus 0,
\]
for some \(i\).
The momentum condition gives \(j=\mathbf J^T\ell =t\jmath_i=t(q_i,p_i)\), and therefore
\[
 r_i=|j|_2^2=t^2r_i.
\]
Thus \(t=\pm1\), which implies \(j\in\mathbb S\), contradicting
\(j\in\mathbb S^\perp\). This proves the second assertion.

For the third assertion, suppose that
\begin{equation}\label{eq:melnikov-rational-identity}
 \sum_i\frac{q_i\ell_i}{r_i+\mu}
 -\frac{j_1}{|j|_2^2+\mu}
 +\frac{k_1}{|k|_2^2+\mu}\equiv0.
\end{equation}
We distinguish two cases.

Assume first that \(|j|_2^2\ne|k|_2^2\).
Since \(j_1,k_1\ne0\), cancellation in
\eqref{eq:melnikov-rational-identity} requires distinct indices
\(i,h\) such that
\[
 |j|_2^2=r_i,\qquad |k|_2^2=r_h,
\]
and
\[
 j_1=q_i\ell_i,\qquad
 k_1=-q_h\ell_h,\qquad
 \ell_m=0\quad(m\notin\{i,h\}).
\]
By \eqref{eq:site-admissibility-section2},
\[
 0<\ell_i^2q_i^2=j_1^2
 \le r_i=q_i^2+p_i^2<4q_i^2.
\]
Consequently \(\ell_i=\pm1\), and the same argument gives
\(\ell_h=\pm1\).
It follows that \(j_2^2=p_i^2\) and \(k_2^2=p_h^2\).
If \(p_i=0\), then \(j=\ell_i\jmath_i\in\mathbb S\),
which is impossible; similarly \(p_h\ne0\).
Since \(j,k\notin\mathbb S\), their second components must therefore
satisfy
\[
 j=(\ell_iq_i,-\ell_ip_i),\qquad
 k=(-\ell_hq_h,\ell_hp_h).
\]
The second component of \(j-k-\mathbf J\ell=0\) now gives
\[
 0=j_2-k_2-\ell_ip_i-\ell_hp_h
  =-2(\ell_ip_i+\ell_hp_h).
\]
Since \(\ell_i,\ell_h=\pm1\), this implies
\(|p_i|=|p_h|\), contradicting
\eqref{eq:site-admissibility-section2}.

Assume that \(|j|_2^2=|k|_2^2\) in \eqref{eq:melnikov-rational-identity}.
Since \(\ell,j_1,k_1\ne0\), cancellation in
\eqref{eq:melnikov-rational-identity} requires
\begin{equation}\label{condi. sec. res.}
    |j|_2^2=|k|_2^2=r_i,\qquad
 \ell=t e_i,\qquad t\in\mathbb Z\setminus\{0\},
\end{equation}
for some \(i\).
The momentum condition becomes
\begin{equation}\label{mom. condi. in sec. res.}
    j-k=t\jmath_i=t(q_i,p_i).
\end{equation}
Hence
\[
 |t|\sqrt{r_i}=|j-k|_2
 \le |j|_2+|k|_2=2\sqrt{r_i},
\]
so \(t\in\{\pm1,\pm2\}\).

If \(|t|=2\), \eqref{mom. condi. in sec. res.} and \eqref{condi. sec. res.} imply
\[
 |j+k|_2^2
 =2|j|_2^2+2|k|_2^2-|j-k|_2^2=4r_i-4r_i=0.
\]
Thus \(k=-j\), and
\[
 j=\frac t2\jmath_i,\qquad
 k=-\frac t2\jmath_i,
\]
contradicting \(j,k\in\mathbb S^\perp\).

If \(|t|=1\), then \(|j-k|_2=|j|_2=|k|_2=\sqrt{r_i}\), so the points \(0,j,k\) form an equilateral triangle with area equal to $\frac{\sqrt{3}}{4}r_i$. This contradicts the fact that every triangle with vertices in \(\mathbb Z^2\) has rational area.
This completes the proof.
\end{proof}

\begin{proposition}
\label{prop:twist}
Let \(\boldsymbol\Omega\) be defined by
\eqref{eq:tangential-frequency-section2}, with the tangential sites satisfying \eqref{eq:site-admissibility-section2}. Then
for every compact interval
\(\mathcal I=[\mu_1,\mu_2]\subset(0,\infty)\),
there exists \(c_*>0\), depending only on \(\beta\),
the tangential sites, and \(\mathcal I\), such that
\begin{equation}\label{eq:russmann}
 \max_{0\leq i\leq\nu-1}
 \left|
 \partial_\mu^i
 \bigl(\boldsymbol\Omega(\mu)\cdot\ell\bigr)
 \right|
 \geq c_*|\ell|,
 \qquad
 \mu\in\mathcal I,\quad \ell\in\mathbb Z^\nu\setminus\{0\}.
\end{equation}
\end{proposition}

\begin{proof}
Fix \(\ell\in\mathbb R^\nu\setminus\{0\}\), and set
\[
 F(\mu):=\boldsymbol\Omega(\mu)\cdot\ell/|\ell|
 =\frac\beta{|\ell|}\sum_{k=1}^{\nu}\frac{q_k\ell_k}{\mu+r_k}.
\]
Define the polynomial
\[
 P(\mu):=
 F(\mu)\prod_{k=1}^{\nu}(\mu+r_k),\qquad\mu\in\mathcal{I} .
\]
By Lemma \ref{lem:no-persistent-melnikov}, $P$ is a nonzero polynomial with \(\deg P\leq\nu-1\).
Suppose that, at some \(\mu_0\in\mathcal I\),
\[
 \partial_\mu^{i}F(\mu_0)=0,
 \qquad 0\leq i\leq\nu-1.
\]
Leibniz' rule gives, for every \(0\leq i\leq\nu-1\),
\begin{equation}\label{der. of P}
   \partial_\mu^iP(\mu_0)
 =
 \sum_{m=0}^{i}\binom{i}{m}\partial_\mu^mF(\mu_0)
 \left.
 \partial_\mu^{i-m}
 \left(\prod_{k=1}^{\nu}(\mu+r_k)\right)
 \right|_{\mu=\mu_0}
 =0. 
\end{equation}
Since \(\deg P\leq\nu-1\), Taylor's formula for \(P\)
would then imply \(P\equiv0\), a contradiction.
Consequently,
\begin{equation}\label{est. divi. ell}
 \max_{0\leq i\leq\nu-1}
 \left|
 \partial_\mu^i
 \bigl(\boldsymbol\Omega(\mu)\cdot\ell/|\ell|\bigr)
 \right|>0,   
\end{equation}
for every \(\mu\in\mathcal I\) and every \(\ell\ne0\). Since $f(\mu,\mathbf v):=\max_{0\leq i\leq\nu-1}
 \left|
 \partial_\mu^i
 \bigl(\boldsymbol\Omega(\mu)\cdot\mathbf v\bigr)
 \right|$ is continuous with respect to $(\mu,\mathbf v)$ in a compact set $\mathcal{I}\times \{|\mathbf v|=1\}$, we obtain a $c_*$ independent of $\ell,\mu$ such that \eqref{eq:russmann} holds.
\end{proof}

\begin{proposition}
\label{prop:linear-melnikov-nondegeneracy}
Assume \eqref{eq:site-admissibility-section2}, and let
\(\Omega_j\) and \(\boldsymbol\Omega\) be defined by
\eqref{eq:linear-eta-section2} and
\eqref{eq:tangential-frequency-section2}, respectively.
There exists a constant \(\tilde c_{\mathrm *}>0\) 
such that the following estimates hold for every
\(\mu\in\mathcal I\) and
\(\ell\in\mathbb Z^\nu\setminus\{0\}\):
\begin{enumerate}
\item
For every \(j\in\mathbb S^\perp\) satisfying
\(j-\mathbf J\ell=0\),
\begin{equation}
\label{eq:first-linear-melnikov-nondegeneracy}
\max_{0\leq i\leq\nu-1}
\left|
\partial_\mu^i
\bigl(\boldsymbol\Omega(\mu)\cdot\ell-\Omega_j(\mu)\bigr)
\right|
\geq \tilde c_{*}|\ell|.
\end{equation}

\item
For every \(j,k\in\mathbb S^\perp\) satisfying
\(j-k-\mathbf J\ell=0\),
\begin{equation}
\label{eq:second-linear-melnikov-nondegeneracy}
\max_{0\leq i\leq\nu}
\left|
\partial_\mu^i
\bigl(
\boldsymbol\Omega(\mu)\cdot\ell
-\Omega_j(\mu)+\Omega_k(\mu)
\bigr)
\right|
\geq \tilde c_{*}|\ell|.
\end{equation}
\end{enumerate}
\end{proposition}

\begin{proof}
We only prove the second case; the proof of $(1)$ is similar. Let 
\begin{equation}\label{def. F_2}
F_2(\mu)
:=
\boldsymbol\Omega(\mu)\cdot\ell-\Omega_j(\mu)+\Omega_k(\mu).    
\end{equation}
By 
\eqref{eq:linear-eta-section2} and
\eqref{eq:tangential-frequency-section2},
\[
F_2(\mu)
=
\beta\sum_{h=1}^{\nu}\frac{q_h\ell_h}{\mu+r_h}
-\frac{\beta j_1}{\mu+|j|_2^2}
+\frac{\beta k_1}{\mu+|k|_2^2}.
\]
Define the polynomial
\[
P_2(\mu)
:=
F_2(\mu)(\mu+|j|_2^2)(\mu+|k|_2^2)
\prod_{h=1}^{\nu}(\mu+r_h).
\]
The coefficient of the highest order term $\mu^{\nu+1}$ is
\[
\beta\sum_{h=1}^{\nu}q_h\ell_h-\beta j_1+\beta k_1.
\]
By the momentum condition, $
j_1-k_1=\sum_{h=1}^{\nu}q_h\ell_h,
$ which implies the coefficient is zero. This, together with Lemma \ref{lem:no-persistent-melnikov}, implies $P_2$ is a nonzero polynomial with degree at most $\nu$ (\(\deg P_2\le\nu\)). As in \eqref{der. of P}, we conclude 
\begin{equation}\label{der. F_2}
 \max_{0\le i\le\nu}|F_2^{(i)}(\mu)|>0,
\qquad \mu\in\mathcal I.   
\end{equation}

We next prove that the lower bounds are uniform over all
admissible indices. For every \(j\in\mathbb S^\perp\),
\(\mu\in\mathcal I\), and \(0\leq i\leq\nu\),
\[
\left|\partial_\mu^i\Omega_j(\mu)\right|
=
\frac{i!\beta|j_1|}
     {(|j|_2^2+\mu)^{i+1}}
\leq i!\beta|j|_2^{-2i-1}
\leq\frac{\beta\nu!}{|j|_2}.
\]
By \eqref{def. F_2} and
\eqref{eq:russmann}, 
\[
\max_{0\le i\le\nu}|F_2^{(i)}(\mu)|
\ge
c_*|\ell|
-\beta\nu!\left(\frac1{|j|_2}+\frac1{|k|_2}\right).
\]
Choose
\[
L\geq
\max\left\{
1,\frac{4\beta\nu!}{c_*}
\right\}.
\]
For \(|\ell|\geq L\), this yields
\[
\max_{0\le i\le\nu}|F_2^{(i)}(\mu)|
\ge
c_*|\ell|-{2\beta\nu!}
\ge\frac{c_*}{2}|\ell|.
\]
There remain only finitely many nonzero integer vectors
\(\ell\) with \(|\ell|<L\). If
\(\min\{|j|_2,|k|_2\}\geq L\), the preceding normal-frequency
estimate gives
\[
\begin{aligned}
\max_{0\leq i\leq\nu}
|\partial_\mu^iF(\mu)|
&\geq
c_*|\ell|-\frac{2\beta\nu!}{L}\\
&\geq c_*|\ell|-\frac{c_*}{2}
\geq\frac{c_*}{2}|\ell|,
\end{aligned}
\]
where we used \(|\ell|\geq1\).
Otherwise, the momentum relation implies
\[
\max\{|j|_2,|k|_2\}
\leq L+|\mathbf J\ell|_2.
\]
Since only finitely many \(\ell\) remain, this leaves only
finitely many admissible triples \((\ell,j,k)\) in \eqref{der. F_2}. As in \eqref{est. divi. ell}, we conclude that 
\[
\max_{0\le i\le\nu}|F_2^{(i)}(\mu)/|\ell||\geq c_{\ell,j,k},
\qquad \mu\in\mathcal I,
\]
for each $(\ell,j,k)$ in this finite set.
The finiteness ensures that there is a minimum lower bound $c:=\min_{\ell,j,k}c_{\ell,j,k}$.
Finally, taking $\tilde c_*:=\min\{c,c_*/2\}$ proves \eqref{eq:second-linear-melnikov-nondegeneracy}.
\end{proof}

\section{Preliminaries}\label{sec:functional}

\subsection{Functional setting}
Put \(|k|:=|k|_1=\sum_l|k_l|\) and
\(\langle k\rangle=1+|k|\).
The Euclidean norm is
\(|j|_2=(j_1^2+j_2^2)^{1/2}\).
For
\(r>0\) and a Fourier series on \({\mathbb{T}}^d\), define
\begin{equation}\label{eq:wiener}
 {\left\|u\right\|}_{r}:=\sum_{k\in{\mathbb{Z}}^d}|u_k|e^{r|k|},\qquad
 {\mathcal{W}}_{r}({\mathbb{T}}^d):=\{u:{\left\|u\right\|}_{r}<\infty\}.
\end{equation}
The real subspace is specified by \(u_{-k}=\overline{u_k}\).
For functions of \((\varphi,x)\in{\mathbb{T}}^\nu\times{\mathbb{T}}^2\), use
\(k=(\ell,j)\) and \(|k|=|\ell|+|j|\). Vector and matrix norms
are sums of component norms. 

~\\
\textbf{Whitney \(C^q\) parameter families.}
Fix an integer \(q\geq\nu+1\), \(0<\gamma\le1\) and \(\tau\ge\nu-1\). Let
\(\Omega\) be the Diophantine frequency set in the fixed bounded
frequency region, with the uniform condition
\[
 |\omega\cdot\ell|\ge\gamma\langle\ell\rangle^{-\tau},
 \qquad\omega\in\Omega,\quad\ell\in\mathbb Z^\nu\setminus\{0\}.
\]
The parameter set is
\begin{equation}\label{initial para. set}
    \mathcal P:=\Omega\times[\mu_1,\mu_2],\qquad
 \lambda:=(\omega,\mu),\qquad 0<\mu_1<\mu_2.
\end{equation}
For a multi-index \(\zeta\in\mathbb N_0^{\nu+1}\), put
\(|\zeta|=\sum_j \zeta_j\), \(\zeta!=\prod_j \zeta_j!\).
All parameter derivatives on a closed set
\(\mathcal G\subseteq\mathcal P\) are understood in the Whitney sense.
For a family \(\lambda\mapsto u(\lambda,\cdot)\in\mathcal W_r\), define
\begin{equation}\label{eq:parameter-norm}
 {\left\|u\right\|}_{r}^{q,\gamma;\mathcal G}
 :=\sum_{|\zeta|\leq q}\gamma^{|\zeta|}
       \sup_{\lambda\in\mathcal G}
       {\left\|\partial_\lambda^\zeta u(\lambda)\right\|}_{r}.
\end{equation}
The domain \(\mathcal G\) is omitted from the superscript when
the current closed admissible parameter set is clear. We say this parameter-dependent family belongs to $\mathcal W^{q,\gamma}_r$. For families independent of $(\varphi,x)$, we simply write $|\cdot|^{q,\gamma}$. 

Throughout the paper, for nonnegative quantities \(A\) and \(B\), we write \(A\lesssim_a B\) if \(A\leq CB\) for some constant \(C_a>0\) depending on $a$. Unless otherwise stated, \(C\) may depend on the fixed data of the problem, including \(q,\nu,\tau\). Such constants may change from one occurrence to another. The notation $\partial_1:=\partial_{x_1},\ \partial_2:=\partial_{x_2}$.

\begin{lemma}\label{lem:parameter-calculus}
For any $u,v\in\mathcal W^{q,\gamma}_r$, we have the Banach algebra estimate
\begin{equation}\label{eq:parameter-product}
 \|uv\|_{r}^{q,\gamma}
 \lesssim_q \|u\|_{r}^{q,\gamma}\|v\|_{r}^{q,\gamma}.
\end{equation}
For \(0<\sigma<r\), an integer \(m\ge0\), and a 
multi-index \(\alpha\) with \(|\alpha|=m\), let \(\Pi_Nu:=\sum_{|k|\le N} u_ke^{\mathrm{i}k\cdot (\varphi,x)}\). Then we have
\begin{align}
 \|\partial^\alpha u\|_{r-\sigma}^{q,\gamma}
 &\lesssim_m \sigma^{-m}\|u\|_{r}^{q,\gamma},\label{eq:cauchy}\\
 \|(\operatorname{Id}-\Pi_N)u\|_{r-\sigma}^{q,\gamma}
 &\le e^{-\sigma N}\|u\|_{r}^{q,\gamma}.\label{eq:tail}
\end{align}
\end{lemma}
\begin{proof}
For parameter-independent Fourier series, one has
\[
\begin{aligned}
\|uv\|_r
&=\sum_k e^{r|k|_1}\left|\sum_h u_{k-h}v_h\right|\\
&\le\sum_h |v_h|e^{r|h|_1}
          \sum_k |u_{k-h}|e^{r|k-h|_1}\\
&=\|v\|_r\,\|u\|_r.
\end{aligned}
\]
In a Leibniz term \(
\partial_\lambda^\zeta(uv)
=
\sum_{\zeta_1+\zeta_2=\zeta}
\binom{\zeta}{\zeta_1}
\bigl(\partial_\lambda^{\zeta_1}u\bigr)
\bigl(\partial_\lambda^{\zeta_2}v\bigr)
\), the Banach algebra gives
\[
 \|\partial_\lambda^\zeta(uv)\|_{r}
 \le\sum_{\zeta_1+\zeta_2=\zeta}\binom{\zeta}{\zeta_1}
       \|\partial_\lambda^{\zeta_{1}} u\|_{r}
       \|\partial_\lambda^{\zeta_2} v\|_{r}.
\]
Multiplying by \(\gamma^{|\zeta|}\) and using \(\binom{\zeta}{\zeta_1}\le2^q\), we get \eqref{eq:parameter-product}.
The inequalities
\(t^me^{-\sigma t}\lesssim_m \sigma^{-m}\)
and
\(e^{-\sigma|k|}\le e^{-\sigma N}\) for \(|k|>N\)
prove 
\eqref{eq:cauchy}--\eqref{eq:tail}. 
\end{proof}

\noindent\textbf{The Diophantine equation.}
Let \(D_\omega:=\omega\cdot\partial_\varphi\), let \(m:=m(\lambda)\) be a real
parameter family, and put \(\mathbf q=\mathbf J^Te_1\).
On the space of scalar traveling functions, the Fourier support is
\(j=\mathbf J\ell\). 
Impose on the closed set \(\mathcal G\) the non-resonance condition
\begin{equation}\label{eq:DC}
 d_\ell(\lambda):=(\omega+m(\lambda)\mathbf q)\cdot\ell,
 \qquad |d_\ell(\lambda)|\ge\gamma\langle\ell\rangle^{-\tau}
 \quad(\ell\ne0).
\end{equation}
For zero-average traveling \(g\), define directly on \(\mathcal G\)
\begin{equation}\label{eq:cohom}
 \big((D_\omega+m\partial_1)^{-1}g\big)_{\ell,\mathbf J\ell}
 =\frac{g_{\ell,\mathbf J\ell}}{\mathrm i d_\ell}
 \quad(\ell\ne0),\qquad
 \big((D_\omega+m\partial_1)^{-1}g\big)_{0,0}=0.
\end{equation}
Differentiating $M_\ell:=\frac1{\mathrm i d_\ell}$ with respect to $\lambda$ gives
\begin{equation}\label{eq:transport-multiplier}
 \begin{split}
 \partial_\lambda^\zeta M_\ell
 =-d_\ell^{-1}\sum_{0<\upsilon\le \zeta}\binom{\zeta}{\upsilon}
              (\partial_\lambda^{\upsilon} d_\ell)
              \partial_\lambda^{\zeta-\upsilon}M_\ell,\qquad 1\le |\zeta|\le q.
 \end{split}
\end{equation}

\begin{lemma}[Diophantine equation]\label{prop:parameter-cohom}
Let the real parameter family \(m\) on \(\mathcal G\) satisfy \(|m|^{q,\gamma}\lesssim \gamma\)
and assume \eqref{eq:DC}. If
\(g\in\mathcal W_{r}^{q,\gamma}(\mathcal G)\) is traveling
and has zero average with respect to $(\varphi,x)$, then for \(0<\sigma<\min\{1,r\}\) we have
\begin{equation}\label{eq:parameter-cohom}
 \|(D_\omega+m\partial_1)^{-1}g\|_{r-\sigma}^{q,\gamma}
 \lesssim \gamma^{-1}\sigma^{-\kappa}\|g\|_{r}^{q,\gamma},\qquad \kappa:=(q+1)\tau+q.
\end{equation}
\end{lemma}
\begin{proof}
For \(1\le|\zeta|\le q\), the hypotheses  give
\(\gamma^{|\zeta|}\sup_{\mathcal G}|\partial_\lambda^\zeta d_\ell|
\lesssim \gamma\langle\ell\rangle\).
By \eqref{eq:transport-multiplier}, every term in \(\partial_\lambda^\zeta M_\ell\) takes the form
\[
C\,d_\ell^{-k-1}
\prod_{j=1}^{k}\partial_\lambda^{\zeta_j}d_\ell,
\qquad
|\zeta_j|\ge1,\qquad
\zeta_1+\cdots+\zeta_k=\zeta.
\]
Using \eqref{eq:DC} gives
\begin{equation}\label{eq:denominator-derivatives}
 \gamma^{|\zeta|}\sup_{\mathcal G}|\partial_\lambda^\zeta M_\ell|
 \lesssim \gamma^{-1}
          \langle\ell\rangle^{(|\zeta|+1)\tau+|\zeta|},
 \qquad 1\le|\zeta|\le q.
\end{equation}
Note that when $\zeta=0$, the above estimate also holds. 
Then we have 
\[
\begin{aligned}
    \gamma^{|\zeta|}|\partial_\lambda^\zeta (g_{\ell,j}M_\ell)| e^{(r-\sigma)(|\ell|+|j|)}
&\lesssim \gamma^{-1}\langle\ell\rangle^{\kappa}e^{-\sigma(|\ell|+|j|)}\|g\|_{r}^{q,\gamma}\\
&\lesssim \gamma^{-1}\sigma^{-\kappa}\|g\|_r^{q,\gamma}.
\end{aligned}
\]
This proves \eqref{eq:parameter-cohom}.
\end{proof}

For \(m=0\) this is the usual inverse of \(D_\omega\) and
the non-resonance condition is already included in
\(\lambda\in\mathcal P\).

\subsection{Composition operator}
\label{subsec:density-calculus}
For a real scalar displacement
\(\alpha(\varphi,x)\), periodic in $(\varphi,x)$, define
\begin{equation}\label{eq:density-map}
 \begin{split}
 \Xi_\alpha(\varphi,x)&=(\varphi,x_1+\alpha(\varphi,x),x_2),\\
 J_\alpha&=1+\partial_1\alpha,\qquad
 \mathcal A_\alpha h=J_\alpha(h\circ\Xi_\alpha).
 \end{split}
\end{equation}
We also write \(\mathcal T_\alpha h=h\circ\Xi_\alpha\) for composition. 

\begin{lemma}
\label{prop:density-estimates}
There exists \(c(q,\nu)>0\) such that the following holds. Let
\(0<\sigma\le1\), \(2\sigma<r\), and assume that the real
parameter family \(\alpha\) on the current closed parameter set satisfies
\begin{equation}\label{eq:density-small}
 \sigma^{-1}\|\alpha\|_{r}^{q,\gamma}\le c.
\end{equation}
Then \(\Xi_\alpha\) is a real diffeomorphism and its inverse is
\(\Xi_{\widetilde\alpha}\), where
\begin{equation}\label{eq:density-inverse}
 \widetilde\alpha+\alpha\circ\Xi_{\widetilde\alpha}=0,\qquad
 \|\widetilde\alpha\|_{r-\sigma}^{q,\gamma}
 \lesssim \|\alpha\|_{r}^{q,\gamma},
 \qquad
 \mathcal A_\alpha^{-1}=\mathcal A_{\widetilde\alpha}.
\end{equation}
Let \(\mathcal A_\alpha^*\) denote
its spatial \(L^2\) adjoint on \(\mathcal H_0\) defined in \eqref{eq:symplectic-leaf}. Then
\(\mathcal A_\alpha^*h=\Pi_0^\perp\mathcal T_{\widetilde\alpha}h\), and
\begin{align}
 \|(\mathcal A_\alpha^{\pm1}-\operatorname{Id})h
       \|_{\rho-2\sigma}^{q,\gamma}
 &\lesssim \sigma^{-1}\|\alpha\|_{r}^{q,\gamma}
   \|h\|_{\rho}^{q,\gamma},\qquad 2\sigma<\rho\le r,
                                      \label{eq:density-near-identity}\\
 \|(\mathcal A_\alpha^*-\operatorname{Id})h\|_{\rho-\sigma}^{q,\gamma}
 &\lesssim \sigma^{-1}\|\alpha\|_{r}^{q,\gamma}\|h\|_\rho^{q,\gamma},
 \qquad \sigma<\rho\le r.
                                      \label{eq:density-adjoint-near-identity}
\end{align}
\end{lemma}
\begin{proof}
We first prove the composition estimates.
For \(\sigma<\rho\le r\), let \(\beta\) be a displacement satisfying
\(\sigma^{-1}\|\beta\|_{\rho-\sigma}^{q,\gamma}\le c\).
Writing the Taylor series of \(h\), we obtain
\[
(\mathcal T_\beta-\operatorname{Id})h
=
\sum_{n=1}^{\infty}
\frac{\beta^n}{n!}\partial_1^n h.
\]
The parameter product estimate \eqref{eq:parameter-product} and the Cauchy estimate \eqref{eq:cauchy} imply 
\[
\|\beta^n\partial_1^n h\|_{\rho-\sigma}^{q,\gamma}
\leq C^n\sigma^{-n}
\bigl(\|\beta\|_{\rho-\sigma}^{q,\gamma}\bigr)^n
\|h\|_{\rho}^{q,\gamma}.
\]
Then the Taylor sum gives
\begin{equation}\label{eq:composition-monomial}
\|(\mathcal T_\beta-\operatorname{Id})h\|_{\rho-\sigma}^{q,\gamma}
\le
\sum_{n=1}^{\infty}
\left(
{C\sigma^{-1}\|\beta\|_{\rho-\sigma}^{q,\gamma}}
\right)^n
\|h\|_\rho^{q,\gamma}
\lesssim \sigma^{-1}\|\beta\|_{\rho-\sigma}^{q,\gamma}
\|h\|_\rho^{q,\gamma}.   
\end{equation}
Consequently \(\|\mathcal T_\beta h\|_{\rho-\sigma}^{q,\gamma}
\lesssim (1+\sigma^{-1}\|\beta\|_{\rho-\sigma}^{q,\gamma})
\|h\|_\rho^{q,\gamma}\).

In order to show the existence of $\tilde\alpha$, we consider the fixed point of the map $F(\beta)=-\mathcal{T}_\beta\alpha$ on the closed ball
\(\|\beta\|_{r-\sigma}^{q,\gamma}\le2\|\alpha\|^{q,\gamma}_r\). 
For $c$ sufficiently small, \eqref{eq:composition-monomial} shows $F$ maps the ball into itself.
On the other hand, \(
F(\beta_1)-F(\beta_2)
=
-(\beta_1-\beta_2)
\int_0^1
\mathcal T_{\beta_2+t(\beta_1-\beta_2)}
(\partial_1\alpha)\,dt 
\) gives
\[
 \|F(\beta_1)-F(\beta_2)
                                      \|_{r-\sigma}^{q,\gamma}
 \lesssim \sigma^{-1}\|\beta_1-\beta_2\|_{r-\sigma}^{q,\gamma}
                         \|\alpha\|_r^{q,\gamma},
\]
which proves the contraction. 
Thus the fixed point satisfies \eqref{eq:density-inverse}.
Differentiating the identity $\widetilde\alpha+\alpha\circ\Xi_{\widetilde\alpha}=0$ in \(x_1\) gives
\[
 (1+\partial_1\widetilde\alpha)
       (J_\alpha\circ\Xi_{\widetilde\alpha})=1,
\]
and hence \(\mathcal A_\alpha^{-1}=\mathcal A_{\widetilde\alpha}\).
By definition,
\[
 (\mathcal A_\alpha-\operatorname{Id})h
 =(\mathcal T_\alpha-\operatorname{Id})h
     +(\partial_1\alpha)\mathcal T_\alpha h.
\]
Applying \eqref{eq:composition-monomial}
and using Cauchy's
estimate, we obtain the forward bound in \eqref{eq:density-near-identity}.
For the inverse, replace \(\alpha\) by \(\widetilde\alpha\) in the
same identity. 

For \(h,g\in\mathcal H_0\), the change of variable
\(y_1=x_1+\alpha(\varphi,x)\) gives
\[
 \langle\mathcal A_\alpha h,g\rangle_{L_x^2}
 =\langle h,\mathcal T_{\widetilde\alpha}g\rangle_{L_x^2}
 =\langle h,\Pi_0^\perp\mathcal T_{\widetilde\alpha}g\rangle_{L_x^2}.
\]
Hence \(\mathcal A_\alpha^*=\Pi_0^\perp\mathcal T_{\widetilde\alpha}\)
on \(\mathcal H_0\). The inverse
displacement bound and \eqref{eq:composition-monomial} yield \eqref{eq:density-adjoint-near-identity}.
\end{proof}

\begin{lemma}
\label{lem:density-structure}
The composition operator $\mathcal{A}_\alpha$ defined in \eqref{eq:density-map} is symplectic and preserves the zero $x_1$-average space $\mathcal{H}_0$. Moreover, in the definition \eqref{eq:field-symmetry-spaces},\\
$(i)$ $\mathcal{A}_\alpha$ is reversibility preserving if $\alpha\in \mathcal H_{\mathrm{rev}}^+$,\\
$(ii)$ $\mathcal{A}_\alpha$ is momentum preserving if $\alpha\in \mathcal{H}_{\mathrm tw}$.\\
The same conclusion holds for $\mathcal{A}^{-1}_{\alpha}$.
\end{lemma}

\begin{proof}
For \(h,k\in\mathcal H_0\), changing variables
\(y_1=x_1+\alpha(\varphi,x)\) gives
\[
 \begin{gathered}
 \Pi_0\mathcal A_\alpha h=\Pi_0h.
 \end{gathered}
\]
This proves zero-average preservation. For symplecticity, one has
\[
\begin{aligned}
    \mathcal{A}^{-1}_{\alpha}\mathcal{J}_0(\mathcal{A}_{\alpha}^{*})^{-1}h
   =\beta\mathcal{A}^{-1}_{\alpha}\partial_1 \mathcal{T}_\alpha h
   =\beta\partial_1 h,
\end{aligned}
\]
which proves $\mathcal{A}_\alpha$ is symplectic.

If \(\alpha\in \mathcal H_{\mathrm{rev}}^+\), then
\[
(\mathcal{T}_\alpha h)(-\varphi,-x)
=h(-\varphi,-x_1-\alpha(\varphi,x),-x_2),
\]
and
\(J_\alpha(-\varphi,-x)=J_\alpha(\varphi,x)\).
Substitution in the definition of \(\mathcal A_\alpha\) shows it's reversibility preserving.
If \(\alpha\in\mathcal H_{\mathrm{tw}}\) is a traveling wave, both \(\alpha\) and
\(J_\alpha\) satisfy the same traveling covariance,
so substitution gives
\(\tau_\sigma\mathcal A_\alpha(\varphi)=\mathcal A_\alpha(\varphi+\mathbf J^T\sigma)\tau_\sigma\).
\end{proof}

\noindent\textbf{Symplectic correction on the normal space.}
The composition operator $\mathcal{A}_\alpha$ in \eqref{eq:density-map} need not preserve the normal space since deleting the
tangential modes from a symplectic map does not by itself give a
symplectic map on that space. The following construction supplies the
normal map used in Section~\ref{sec:normal-reducibility}.
For a specified integral representation
\(\mathscr Fh=\sum_{i\leq C}\int_0^1\langle h,g_i(t)\rangle_{L_x^2}\chi_i(t)\,dt\), define
\begin{equation}\label{eq:integral-finite-rank-norm}
 \|\mathscr F\|_{\rho}^{q,\gamma}
 :=\sum_{i\le C}\int_0^1
       \|g_i(t)\|_{\rho}^{q,\gamma}
       \|\chi_i(t)\|_{\rho}^{q,\gamma}\,dt.
\end{equation}

\begin{lemma}[Symplectic correction]
\label{lem:normal-repair} 
Let  \(r>0\), \(0<\sigma\le1\), and \(3\sigma<r\).
Suppose that the displacement satisfies
\(\sigma^{-1}\|\alpha\|_{r}^{q,\gamma}\le c\). Consider the linear equation
\begin{equation}\label{eq:normal-flow}
 \begin{gathered}
 \partial_t h
 =\Pi_{\mathbb S}^{\perp}\partial_1(b_t\,\cdot)
       \Pi_{\mathbb S}^{\perp}\mathcal B_th,\qquad
 b_t=\frac{\alpha}{1+t\partial_1\alpha}.
 \end{gathered}
\end{equation}
The time-one flow $\mathcal{B}:=\mathcal B_1$ satisfies
\begin{equation}
    \mathcal{B}=\Pi_{\mathbb S}^{\perp}
                         \mathcal A_\alpha\Pi_{\mathbb S}^{\perp}+\mathcal K.
\end{equation}
The correction \(\mathcal K\) is a finite sum of integrals of
rank-one operators:
\begin{equation}\label{eq:normal-correction-integral}
 \mathcal Kh=-\sum_{j\in\mathbb S}\int_0^1
       \langle h,v_j(t)\rangle_{L_x^2}u_j(t)\,dt,
\end{equation}
with the estimate
\begin{equation}\label{eq:normal-profile-bounds}
 \|\mathcal K\|_{r-2\sigma}^{q,\gamma}
 \lesssim \sigma^{-1}
       \left(\|\alpha\|_{r}^{q,\gamma}\right)^2.
\end{equation}
The map \(\mathcal B\) is
real, invertible, and symplectic on \(\mathcal H_{\mathbb S}^{\perp}\).
If \(\alpha\in\mathcal H_{\mathrm{odd}}\), it's reversibility preserving; if \(\alpha\in\mathcal H_{\mathrm{tw}}\), it's momentum preserving. Moreover,
\begin{equation}\label{eq:normal-map-bound}
 \begin{split}
 &\|(\mathcal B^{\pm1}-\operatorname{Id})h\|_{\rho-\sigma}^{q,\gamma}
   +\|(\mathcal B^*-\operatorname{Id})h\|_{\rho-\sigma}^{q,\gamma}\\
 &\qquad\lesssim \sigma^{-1}\|\alpha\|_{r}^{q,\gamma}
                          \|h\|_{\rho}^{q,\gamma},\qquad \sigma<\rho\le r-2\sigma.
 \end{split}
\end{equation}
\end{lemma}

\begin{proof}
Since \(\mathcal A_{t\alpha}\) is
invertible for every \(t\in[0,1]\), differentiating
\(\mathcal A_{t\alpha}^{-1}\mathcal A_{t\alpha}=\operatorname{Id}\)
gives
\[
 \partial_t\mathcal A_{t\alpha}^{-1}
 =-\mathcal A_{t\alpha}^{-1}
     (\partial_t\mathcal A_{t\alpha})\mathcal A_{t\alpha}^{-1}
 =-\mathcal A_{t\alpha}^{-1}\partial_1(b_t\,\cdot).
\]
The last equality holds since 
$\mathcal{A}_{t\alpha}$ is the flow of the linear equation $\partial_t h
 =\partial_1(b_t\,\cdot)
       \mathcal A_{t\alpha}h$.
Thus
\begin{equation}\label{formu. partial_t(mathcal A_{t alpha}^{-1}mathcal B_t h)}
 \begin{aligned}
 \partial_t(\mathcal A_{t\alpha}^{-1}\mathcal B_t h)
 &=-\mathcal A_{t\alpha}^{-1}\partial_1(b_t\mathcal B_t h)
   +\mathcal A_{t\alpha}^{-1}\Pi_{\mathbb S}^{\perp}
                         \partial_1(b_t\mathcal B_t h)\\
 &=-\mathcal A_{t\alpha}^{-1}\Pi_{\mathbb S}
                         \partial_1(b_t\mathcal B_t h).
 \end{aligned}
\end{equation}
Integrating from \(0\) to \(t\) yields
\begin{equation}\label{formu. mathcal A_{t alpha}^{-1}mathcal B_t h-h}
 \mathcal A_{t\alpha}^{-1}\mathcal B_t h
 =h-\int_0^t\mathcal A_{s\alpha}^{-1}\Pi_{\mathbb S}
                         \partial_1(b_s\mathcal B_s h)\,ds.
\end{equation}
Consequently, for \(t=1,\ h=\Pi_{\mathbb S}^{\perp}h\),
\[
 \begin{aligned}
 \mathcal K h
 &:=(\mathcal B-\Pi_{\mathbb S}^{\perp}
                     \mathcal A_\alpha\Pi_{\mathbb S}^{\perp})h\\
 &=-\int_0^1\Pi_{\mathbb S}^{\perp}\mathcal A_\alpha
       \mathcal A_{t\alpha}^{-1}\Pi_{\mathbb S}
                         \partial_1(b_t\mathcal B_t h)\,dt.
 \end{aligned}
\]
This is the representation \eqref{eq:normal-correction-integral}, with
\begin{equation}\label{eq:normal-tangential-basis}
 u_j(t)=\Pi_{\mathbb S}^{\perp}\mathcal A_\alpha
                         \mathcal A_{t\alpha}^{-1}e^{\mathrm i j\cdot x},\qquad
 v_j(t)=\mathcal B_t^*\Pi_{\mathbb S}^{\perp}[-b_t\partial_1e^{\mathrm i j\cdot x}],
 \qquad j\in\mathbb S.
\end{equation}
Since \(\Pi_{\mathbb S}^{\perp}e^{\mathrm i j\cdot x}=0\),
\eqref{eq:density-near-identity} gives
\[
 \begin{aligned}
 \|u_j(t)\|_{r-2\sigma}^{q,\gamma}
 &=\|\Pi_{\mathbb S}^{\perp}
        (\mathcal A_\alpha\mathcal A_{t\alpha}^{-1}e^{\mathrm i j\cdot x}-e^{\mathrm i j\cdot x})
                                     \|_{r-2\sigma}^{q,\gamma}\\
 &\lesssim \sigma^{-1}\|\alpha\|_{r}^{q,\gamma}.
 \end{aligned}
\]
The bounds
\begin{equation}\label{eq:normal-flow-coefficient-bounds}
 \|b_t\|_{r-\sigma}^{q,\gamma}
 \lesssim \|\alpha\|_{r}^{q,\gamma},\qquad
 \|\partial_1b_t\|_{r-2\sigma}^{q,\gamma}
 \lesssim \sigma^{-1}\|\alpha\|_{r}^{q,\gamma},
\end{equation}
gives 
\begin{equation}\label{bounds. w_j}
w_j(t):=\mathcal A_{t\alpha}^*\Pi_{\mathbb S}^{\perp}
 [-b_t\partial_1e^{\mathrm i j\cdot x}],
\qquad
\|w_j(t)\|_{r-2\sigma}^{q,\gamma}
\lesssim \|\alpha\|_r^{q,\gamma}.    
\end{equation}
Since \(v_j(t)=(\mathcal A_{t\alpha}^{-1}\mathcal B_t)^*w_j(t)\), the adjoint of \eqref{formu. mathcal A_{t alpha}^{-1}mathcal B_t h-h} gives
\[
v_j(t)=\Pi_{\mathbb S}^{\perp}w_j(t)
-\sum_{k\in\mathbb S}\int_0^t
\big\langle w_j(t),\mathcal A_{s\alpha}^{-1}e^{\mathrm i k\cdot x}\big\rangle_{L_x^2}\,
v_k(s)\,ds .
\]
The bounds \eqref{bounds. w_j}
together with Gronwall's inequality, yield
\[
 \|v_j(t)\|_{r-2\sigma}^{q,\gamma}
 \lesssim \|\alpha\|_{r}^{q,\gamma}.
\]
The forward and adjoint estimates in \eqref{eq:normal-map-bound}
follow from \eqref{eq:normal-profile-bounds},
\eqref{eq:density-near-identity},
\eqref{eq:density-adjoint-near-identity}, and the identities
\[
 \mathcal B=\mathcal K+\Pi_{\mathbb S}^{\perp}
                          \mathcal A_\alpha\Pi_{\mathbb S}^{\perp},\qquad
 \mathcal B^*=\mathcal K^*+\Pi_{\mathbb S}^{\perp}
                          \mathcal A_\alpha^*\Pi_{\mathbb S}^{\perp}.
\]
The inverse estimate follows by applying the same argument to
the backward flow \(\mathcal B^{-1}\).
\end{proof}

\subsection{Matrix decay norms for linear operators}
\label{subsec:column-norms}
A family of spatial operators has the representation
\begin{equation}\label{eq:matrix-representation}
 (Rh)_j(\varphi)=
 \sum_{\ell\in\mathbb Z^\nu,\ k\in\mathbb Z^2}
       R_j^k(\ell)e^{\mathrm i\ell\cdot\varphi}h_k(\varphi).
\end{equation}
For \(m\in\{0,-1\}\), define
\begin{equation}\label{eq:matrix-norm}
 |R|_{m,r}
 :=\sup_{k\in\mathbb Z^2}\langle k\rangle^{-m}
   \sum_{\substack{\ell\in\mathbb{Z}^\nu\\j\in\mathbb Z^2}}
   |R_j^k(\ell)|\,
   e^{r(|\ell|+|j-k|)}.
\end{equation}
Equivalently, with
\(a_k(\varphi,x)=e^{-\mathrm{i} k\cdot x}(R(\varphi)e^{\mathrm{i} k\cdot x})\),
\begin{equation}\label{eq:matrix-column-symbol}
 R(\varphi)h=\sum_{k\in\mathbb Z^2} a_k(\varphi,x)h_k(\varphi)e^{\mathrm{i}k\cdot x},\qquad |R|_{m,r}=\sup_{k\in\mathbb Z^2}\langle k\rangle^{-m}
                   \left\|a_k\right\|_{r}
                   =
|R\langle D_x\rangle^{-m}|_{0,r}^{q,\gamma}.
\end{equation}
Here \(\langle D_x\rangle e^{\mathrm{i} j\cdot x}
=\langle j\rangle e^{\mathrm{i} j\cdot x}\).
The parameter norm follows \eqref{eq:parameter-norm}:
\begin{equation}\label{eq:matrix-parameter-norm}
 |R|_{m,r}^{q,\gamma;\mathcal G}
 :=\sum_{|\zeta|\le q}\gamma^{|\zeta|}
       \sup_{\lambda\in\mathcal G}
       |\partial_\lambda^\zeta R(\lambda)|_{m,r}
       =
 \sum_{|\zeta|\leq q}\gamma^{|\zeta|}
 \sup_{\lambda\in\mathcal G}
 \sup_{k\in\mathbb Z^2}
 \langle k\rangle^{-m}
 \sum_{\substack{\ell\in\mathbb Z^\nu\\j\in\mathbb Z^2}}
 \left|
 \partial_\lambda^\zeta R_j^k(\ell;\lambda)
 \right|
 e^{r(|\ell|+|j-k|)}.
\end{equation}
For a diagonal sequence $z:=\mathrm{diag}_{j\in\mathbb Z^2}z_j$, \eqref{eq:matrix-parameter-norm} reads
\begin{equation}\label{eq:diagonal-norm}
 |z|_{-1}^{q,\gamma;\mathcal G}
 :=\sum_{|\zeta|\le q}\gamma^{|\zeta|}\sup_{\lambda\in\mathcal G,j\in\mathbb Z^2}
          \langle j\rangle|\partial_\lambda^\zeta z_j(\lambda)|.
\end{equation}
For an operator $R$, we define the time-Fourier cutoff
\begin{equation}\label{time-Fourier cutoff for matrix}
(\Pi_N R)_j^k(\ell)
:=
\begin{cases}
R_j^k(\ell), & |\ell|\leq N,\\
0, & |\ell|>N,
\end{cases}
\qquad
\Pi_N^\perp R=R-\Pi_N R.    
\end{equation}
Then by the definition \eqref{eq:matrix-parameter-norm}, 
\begin{equation}\label{eq:matrix-tail}
 |\Pi_N^\perp R|_{-1,r-\sigma}^{q,\gamma}
 \le e^{-\sigma N}|R|_{-1,r}^{q,\gamma}.
\end{equation}

\begin{lemma}\label{lem:matrix-product}
Let \(q\in\mathbb N_0\), \(0<\gamma\leq 1\), \(r>0\). Suppose that
\(R_1=R_1(\lambda)\) and \(R_2=R_2(\lambda)\), \(\lambda\in\mathcal G\),
are Whitney \(C^q\) families of operators. 
Then \(R_1R_2\) has finite order-minus-one matrix decay norm and
\begin{equation}\label{eq:matrix-algebra}
|R_1R_2|_{m,r}^{q,\gamma}
\lesssim
|R_1|_{0,r}^{q,\gamma}|R_2|_{m,r}^{q,\gamma},
\qquad m\in\{0,-1\}.
\end{equation}
\end{lemma}

\begin{proof}
First fix \(\lambda\in\mathcal G\) and omit the parameter from the
notation. The matrix coefficients of the product are
\[
 (R_1R_2)_j^k(\ell)
 =
 \sum_{\substack{h\in\mathbb Z^2\\
                  \ell^{(1)}+\ell^{(2)}=\ell}}
 (R_1)_j^h(\ell^{(1)})(R_2)_h^k(\ell^{(2)}).
\]
Since
\[
 |\ell|_1+|j-k|_1
 \leq
 |\ell^{(1)}|_1+|j-h|_1
 +|\ell^{(2)}|_1+|h-k|_1,
\]
the exponential weight is submultiplicative. Summing first over
\((\ell^{(1)},j)\), we obtain
\[
 \begin{aligned}
 &\langle k\rangle^{-m}
 \sum_{\substack{\ell\in\mathbb Z^\nu\\j\in\mathbb Z^2}}
 |(R_1R_2)_j^k(\ell)|
 e^{r(|\ell|+|j-k|)}
 \\
 &\qquad\leq
 |R_1|_{0,r}\,
 \langle k\rangle^{-m}
 \sum_{\substack{\ell^{(2)}\in\mathbb Z^\nu\\h\in\mathbb Z^2}}
 |(R_2)_h^k(\ell^{(2)})|
 e^{r(|\ell^{(2)}|+|h-k|)}
 \\
 &\qquad\leq
 |R_1|_{0,r}|R_2|_{-1,r}.
 \end{aligned}
\]
Taking the supremum over \(k\) proves the estimate without parameter
derivatives.

For \(|\zeta|\leq q\), Leibniz's rule gives
\[
 \partial_\lambda^\zeta(R_1R_2)
 =
 \sum_{\varsigma\leq\zeta}
 \binom{\zeta}{\varsigma}
 (\partial_\lambda^\eta R_1)
 (\partial_\lambda^{\zeta-\varsigma}R_2).
\]
By \eqref{eq:matrix-parameter-norm}, applying the preceding estimate to
each term, multiplying by \(\gamma^{|\zeta|}\), taking the supremum over
\(\mathcal G\), and summing over \(|\zeta|\leq q\) yields
\eqref{eq:matrix-algebra}.
\end{proof}

\begin{corollary}
\label{cor:matrix-action}
Let \(q\in\mathbb N_0\), \(0<\gamma\leq1\), and \(r>0\).
Suppose that \(R\) is a Whitney \(C^q\) family of operators.
Then, for every Whitney \(C^q\) family
\(h\in\mathcal W_r^{q,\gamma}\),
\begin{equation}\label{eq:matrix-action}
 \|Rh\|_{r}^{q,\gamma}
 \lesssim
 |R|_{0,r}^{q,\gamma}\|h\|_{r}^{q,\gamma}.
\end{equation}
\end{corollary}

\begin{proof}
Let \(M_h\) be the multiplication operator defined by
\[
 M_hu=h\,u.
\]
Its matrix coefficients are
\[
 (M_h)_j^k(\ell)=h_{j-k}(\ell).
\]
Therefore, by \eqref{eq:matrix-column-symbol},
\[
 |M_h|_{0,r}^{q,\gamma}
 =
 \|h\|_r^{q,\gamma}.
\]
Moreover, since \(M_h1=h\), the column \(k=0\) of \(RM_h\)
consists of the Fourier coefficients of \(Rh\). Hence
\[
 \|Rh\|_r^{q,\gamma}
 \leq
 |RM_h|_{0,r}^{q,\gamma}.
\]
Applying Lemma~\ref{lem:matrix-product} with \(m=0\), we obtain
\[
 \|Rh\|_r^{q,\gamma}
 \leq
 |RM_h|_{0,r}^{q,\gamma}
 \lesssim_q
 |R|_{0,r}^{q,\gamma}|M_h|_{0,r}^{q,\gamma}
 =
 |R|_{0,r}^{q,\gamma}\|h\|_r^{q,\gamma}.
\]
\end{proof}

\begin{corollary}
\label{cor:finite-rank-matrix-decay}
Let \(q\in\mathbb N_0\), \(0<\gamma\leq1\), and \(\rho>0\).
Consider an operator of the form
\[
 \mathscr Fh
 =\sum_{i\leq C}\int_0^1
   \langle h,g_i(t)\rangle_{L_x^2}\,\chi_i(t)\,dt,
\]
where the vectors \(g_i(t)\) and \(\chi_i(t)\) are real Whitney
\(C^q\) parameter families. 
Then for \(0<\sigma\leq1\) and \(\sigma<r\),
\begin{equation}\label{est. finite rank matrix decay norm}
|\mathscr F|_{-1,r-\sigma}^{q,\gamma}
 \lesssim
 \sigma^{-1}\|\mathscr F\|_r^{q,\gamma},  
\end{equation}
where \(\|\mathscr F\|_r^{q,\gamma}\) is defined by \eqref{eq:integral-finite-rank-norm}.
\end{corollary}

\begin{proof}
For a function \(f\), let \(M_f\) denote the multiplication operator
\[
 M_fu=fu,
\]
and let \(\Pi_0\) be the projection onto the zero spatial Fourier mode.
For each \(i\) and \(t\in[0,1]\), set
\[
 R_1(t):=M_{\chi_i(t)}\Pi_0,
 \qquad
 R_2(t):=\Pi_0M_{g_i(t)}.
\]
Since \(g_i(t)\) is real-valued, the spatial \(L^2\) pairing gives
\[
 R_1(t)R_2(t)h
 =
 \langle h,g_i(t)\rangle_{L_x^2}\chi_i(t).
\]
By \eqref{eq:matrix-column-symbol},
\[
 |R_1(t)|_{0,r}^{q,\gamma}
 =
 \|\chi_i(t)\|_r^{q,\gamma},
\]
and by the self-adjointness of $\langle D_x\rangle$, we have $
R_2(t)\langle D_x\rangle
=
\Pi_0 M_{\langle D_x\rangle g_i(t)},
$
\[
\begin{aligned}
|R_2(t)|_{-1,r-\sigma}^{q,\gamma}
&=
|\Pi_0M_{\langle D_x\rangle g_i(t)}|_{0,r-\sigma}^{q,\gamma}
\lesssim_q
|M_{\langle D_x\rangle g_i(t)}|_{0,r-\sigma}^{q,\gamma}
\lesssim_q
\|\langle D_x\rangle g_i(t)\|_{r-\sigma}^{q,\gamma}.
\end{aligned}
\]
By Lemma~\ref{lem:matrix-product},
\[
 \begin{aligned}
 \left|
 \langle\,\cdot\ ,g_i(t)\rangle_{L_x^2}\chi_i(t)
 \right|_{-1,r-\sigma}^{q,\gamma}
 \lesssim_q
 \|\chi_i(t)\|_{r-\sigma}^{q,\gamma}
 \|\langle D_x\rangle g_i(t)\|_{r-\sigma}^{q,\gamma}.
 \end{aligned}
\]
Integrating in \(t\), summing over \(i\) and using the Cauchy estimate proves \eqref{est. finite rank matrix decay norm}.
\end{proof}

\subsection{Elliptic inverses and conjugation}

\begin{lemma}[Elliptic inverse]
\label{lem:elliptic-inverse}
Let \(q\in\mathbb N_0\), \(r>0\), \(0<\gamma\le1\), and
\(\mu\in[\mu_1,\mu_2]\). Let \(\mathscr C=\mathscr C^T\) and \(\mathfrak s\)
be real parameter families, and set
\[
 \mathscr E=-\operatorname{div}_x(\mathscr C\nabla_x)+\mu \mathfrak s,
 \qquad A_\mu=-\Delta+\mu.
\]
There exists \(c>0\) small enough, such that, if
\begin{equation}\label{eq:elliptic-inverse-small}
 \|\mathscr C-I\|_{r}^{q,\gamma}+\|\mathfrak s-1\|_{r}^{q,\gamma}\le c,
\end{equation}
then \(\mathscr E\) is invertible, with
\begin{equation}\label{eq:elliptic-inverse-bound}
 |\langle D_x\rangle(\mathscr E^{-1}-A_\mu^{-1})\langle D_x\rangle|_{0,r}^{q,\gamma}
 \lesssim\|\mathscr C-I\|_r^{q,\gamma}+\|\mathfrak s-1\|_r^{q,\gamma}.
\end{equation}
If \(\widehat{\mathscr E}=-\operatorname{div}_x
(\widehat{\mathscr C}\nabla_x)+\mu\widehat{\mathfrak s}\) satisfies the same
smallness condition, then
\begin{equation}\label{eq:elliptic-inverse-difference}
 |\langle D_x\rangle(\widehat{\mathscr E}^{-1}-\mathscr E^{-1})\langle D_x\rangle|_{0,r}^{q,\gamma}
 \lesssim\|\widehat{\mathscr C}-\mathscr C\|_r^{q,\gamma}
                      +\|\widehat{\mathfrak s}-\mathfrak s\|_r^{q,\gamma}.
\end{equation}
\end{lemma}
\begin{proof}
Introduce, within this proof, the normalized perturbation
\[
 \begin{split}
 \mathcal M&=A_\mu^{-1/2}(\mathscr E-A_\mu)A_\mu^{-1/2}\\
 &=-\sum_{i,j=1}^2(\partial_iA_\mu^{-1/2})
       (\mathscr C_{ij}-\delta_{ij})(\partial_jA_\mu^{-1/2})
       +\mu A_\mu^{-1/2}(\mathfrak s-1)A_\mu^{-1/2}.
 \end{split}
\]
The Fourier multipliers \(A_\mu^{-1/2}\),
\(\partial_iA_\mu^{-1/2}\), and their parameter derivatives are
uniformly bounded for \(\mu\in[\mu_1,\mu_2]\). The product estimate gives
\begin{equation}\label{eq:elliptic-normalized-bound}
 |\mathcal M|_{0,r}^{q,\gamma}
 \lesssim \|\mathscr C-I\|_{r}^{q,\gamma}+\|\mathfrak s-1\|_{r}^{q,\gamma}.
\end{equation}
By \eqref{eq:elliptic-inverse-small}, the Neumann series yields
\(|(\operatorname{Id}+\mathcal M)^{-1}|_{0,r}^{q,\gamma}\le C\).
Then \eqref{eq:elliptic-inverse-bound} follows from
\begin{equation}\label{eq:elliptic-inverse-normalization}
 \mathscr E^{-1}=A_\mu^{-1/2}(\operatorname{Id}+\mathcal M)^{-1}A_\mu^{-1/2},
 \quad
 \langle D_x\rangle\mathscr E^{-1}\langle D_x\rangle=\langle D_x\rangle A_\mu^{-1/2}
                   (\operatorname{Id}+\mathcal M)^{-1}A_\mu^{-1/2}\langle D_x\rangle.
\end{equation}
For the second operator define \(\widehat{\mathcal M}\) by the same
normalization. Subtracting their coefficient formulas gives
\[
 |\widehat{\mathcal M}-\mathcal M|_{0,r}^{q,\gamma}
 \lesssim \|\widehat{\mathscr C}-\mathscr C\|_{r}^{q,\gamma}
                       +\|\widehat{\mathfrak s}-\mathfrak s\|_{r}^{q,\gamma}.
\]
Use the exact identity
\[
 (\operatorname{Id}+\widehat{\mathcal M})^{-1}
       -(\operatorname{Id}+\mathcal M)^{-1}
 =(\operatorname{Id}+\widehat{\mathcal M})^{-1}
       (\mathcal M-\widehat{\mathcal M})(\operatorname{Id}+\mathcal M)^{-1}.
\]
Then \eqref{eq:elliptic-inverse-normalization} gives
\eqref{eq:elliptic-inverse-difference}.
\end{proof}

\begin{lemma}[Conjugations]
\label{lem:elliptic-column}
Let \(r>0\), \(0<\sigma\le1\), with \(2\sigma<r\).
Suppose that 
\begin{equation}\label{eq:elliptic-coefficient-small}
 \sigma^{-1}\|\alpha\|_{r}^{q,\gamma}\le c,
\end{equation}
for \(c>0\) sufficiently small. Let
\(\mathscr E=-\operatorname{div}_x(\mathscr C\nabla_x)+\mu \mathfrak s\) and
\(A_\mu=-\Delta+\mu\), with \(\mathscr C^T=\mathscr C\), \(\mu\in[\mu_1,\mu_2]\). Then the conjugation of $\mathscr E$ is also an elliptic operator
\begin{equation}\label{eq:transported-elliptic-coefficients}
 \mathscr E_+:=-\operatorname{div}_y(\mathscr C_+\nabla_y)+\mu \mathfrak s_+,\quad
 \mathscr C_+=\mathcal A_\alpha^{-1}
 \left(D_x\Xi_\alpha\mathscr C(D_x\Xi_\alpha)^T\right),\quad
 \mathfrak s_+=\mathcal A_\alpha^{-1}\mathfrak s,
\end{equation}
satisfying
\begin{equation}\label{eq:transported-elliptic-form}
 \mathcal T_\alpha^{-1}\mathscr E\mathcal T_\alpha
 =b_\alpha\mathscr E_+,\qquad
 b_\alpha:=\mathcal T_\alpha^{-1}(1+\partial_1\alpha),
\end{equation}
with coefficients
\begin{equation}\label{eq:elliptic-transformed-coefficient-bound}
 \|\mathscr C_+-\mathscr C\|_{r-2\sigma}^{q,\gamma}
 +\|\mathfrak s_+-\mathfrak s\|_{r-2\sigma}^{q,\gamma}
 \lesssim \sigma^{-1}
       \|\alpha\|_{r}^{q,\gamma}(\|\mathscr C\|_r^{q,\gamma}+\|\mathfrak s\|_r^{q,\gamma}).
\end{equation}
\end{lemma}
\begin{proof}
Denote \(y=\Xi_\alpha(x)\). We first compute
\(\mathcal A_\alpha^{-1}(-\nabla_x\cdot\mathscr C\nabla_x)\mathcal A_\alpha\).
By the definition of \(\mathcal A_\alpha\),
\begin{equation}\label{eq:density-elliptic-gradient}
 \nabla_x\mathcal A_\alpha h
 =\nabla_x\partial_1\alpha\,(h\circ\Xi_\alpha)
 +(1+\partial_1\alpha)(D_x\Xi_\alpha)^T
       \big((\nabla_yh)\circ\Xi_\alpha\big),
\end{equation}
where \(D_x\Xi_\alpha=
\begin{pmatrix}1+\partial_1\alpha&\partial_2\alpha\\0&1\end{pmatrix}\).
Let \(V=(V_1,V_2):=\mathscr C\nabla_x\mathcal A_\alpha h\).
Piola's formula gives
\[
 \mathcal A_\alpha^{-1}(-\nabla_x\cdot V)
 =-\nabla_y\cdot[\mathcal A_\alpha^{-1}(D_x\Xi_\alpha V)].
\]
Using \eqref{eq:density-elliptic-gradient}, we get
\[
 \begin{aligned}
 &\mathcal A_\alpha^{-1}(-\nabla_x\cdot\mathscr C\nabla_x)\mathcal A_\alpha h\\
 &=-\nabla_y\cdot\left(
 [D_x\Xi_\alpha\mathscr C(D_x\Xi_\alpha)^T]\circ\Xi_\alpha^{-1}\nabla_yh
 +\left[\frac{D_x\Xi_\alpha\mathscr C\nabla_x\partial_1\alpha}
                  {1+\partial_1\alpha}\right]\circ\Xi_\alpha^{-1}h\right)\\
 &=-\nabla_y\cdot\left[
 \mathcal A_\alpha^{-1}(D_x\Xi_\alpha\mathscr C(D_x\Xi_\alpha)^T)
 \nabla_y\left([(1+\partial_1\alpha)\circ\Xi_\alpha^{-1}]h\right)\right].
 \end{aligned}
\]
On the other hand, the multiplication part becomes
\[
 \mathcal A_\alpha^{-1}(\mu \mathfrak s)\mathcal A_\alpha h
 =\mu(\mathfrak s\circ\Xi_\alpha^{-1})h.
\]
Thus the original divergence-form operator transforms to
\[
 \mathcal A_\alpha^{-1}\mathscr E\mathcal A_\alpha h
 =\mathscr E_+\left([(1+\partial_1\alpha)\circ\Xi_\alpha^{-1}]h\right).
\]
Since \(\mathcal A_\alpha h=J_\alpha\mathcal T_\alpha h\),
the same identity also gives the
composition-operator formula in \eqref{eq:transported-elliptic-form}.
We next estimate the coefficients. Cauchy's estimate yields
\[
 \|D_x\Xi_\alpha-I\|_{r-\sigma}^{q,\gamma}
 +\|\partial_1\alpha\|_{r-\sigma}^{q,\gamma}
 \le C\sigma^{-1}
       \|\alpha\|_{r}^{q,\gamma}.
\]
By \eqref{eq:transported-elliptic-coefficients},
\[
 \begin{aligned}
 \mathscr C_+-\mathscr C
 &=(\mathcal A_\alpha^{-1}-\operatorname{Id})\mathscr C
 +\mathcal A_\alpha^{-1}\big(
 (D_x\Xi_\alpha-I)\mathscr C+\mathscr C(D_x\Xi_\alpha-I)^T\\
 &\hspace{45mm}+(D_x\Xi_\alpha-I)\mathscr C(D_x\Xi_\alpha-I)^T\big),\\
 \mathfrak s_+-\mathfrak s&=(\mathcal A_\alpha^{-1}-\operatorname{Id})\mathfrak s.
 \end{aligned}
\]
Applying Lemma~\ref{prop:density-estimates} to these terms gives
\eqref{eq:elliptic-transformed-coefficient-bound}.
\end{proof}

\section{The invariance equation and isotropic correction}
\label{sec:iteration}
In this section, we formulate the invariance equation with a tangential
counterterm and state the existence and linear stability theorem proved in
Section~\ref{sec:nash-moser}. To recover the original Hamiltonian, we match
the limiting counterterm to the linear tangential frequencies and estimate
the measure of the excluded parameter values along the resulting frequency
curve. We then estimate the Hamiltonian perturbation, correct an approximate
torus to make it isotropic, and construct symplectic coordinates near the
corrected torus. In these coordinates, the linearized equations are triangular
up to an error controlled by the invariance defect. We derive the normal
operator of this triangular system, which we reduce and invert in
Section~\ref{sec:normal-reducibility}.

\subsection{Embedding norms and the invariance equation}
An approximate embedding and the linear reference embedding have the form
\[
 i(\varphi)=(\theta(\varphi),I(\varphi),w(\varphi)),
 \qquad \theta(\varphi)=\varphi+\Theta(\varphi),
 \qquad i_0(\varphi):=(\varphi,0,0).
\]
The norm of an embedding is defined componentwise:
\[
 \|i\|_r^{q,\gamma}
 =\|\theta\|_r^{q,\gamma}+\|I\|_r^{q,\gamma}+\|w\|_r^{q,\gamma}.
\]
By \eqref{eq:AA-section2}, the physical field is
\begin{equation}\label{eq:field-reconstruction}
 \eta=\varepsilon A_\xi(i)=\varepsilon\left[
  2\sum_{k=1}^{\nu}\sqrt{\beta(\jmath_k)_1(\xi_k+I_k)}
       \sin(\theta_k+\jmath_k\cdot x)+w\right].
\end{equation}
After we divide the Hamiltonian by \(\varepsilon^2\), discard
a parameter constant, and introduce the tangential counterterm,
the Hamiltonian \eqref{eq:Hphysical-section2} in these coordinates is
\begin{equation}\label{eq:Halpha}
 H_\alpha(\theta,I,w)
 =\alpha\cdot I+\tfrac12\langle A_\mu^{-1}w,w\rangle_{L_x^2}
       +P(\theta,I,w).
\end{equation}
Note that the original Hamiltonian corresponds to
\(\alpha=(\Omega_{\jmath_k}(\mu))_{k=1}^{\nu}\), where
\(\Omega_j(\mu)=\beta j_1/(|j|_2^2+\mu)\),
and the exact perturbation is
\begin{equation}\label{eq:P-exact}
 P:=\varepsilon^{-2}\mathcal K(\varepsilon A_\xi)-\mathcal K_{2,\mu}(A_\xi).
\end{equation}
The Hamiltonian vector field associated with \(H_\alpha\) is
\begin{equation}\label{eq:XHalpha}
 X_{H_\alpha}:=\bigl(\alpha+\partial_I P,
          -\partial_\theta P,
          \beta\partial_{x_1}A_\mu^{-1}w
                         +\mathcal J_0\nabla_wP\bigr).
\end{equation}
The invariance equation and its error are
\begin{equation}\label{eq:F}
 \mathcal F(i,\alpha)=D_\omega i-X_{H_\alpha}(i)=0,
 \qquad Z:=\mathcal F(i,\alpha),\qquad
 D_\omega=\omega\cdot\partial_\varphi.
\end{equation}
We fix the initial width of \(i_0\) at \(r_0>0\), with \(\|Z_0\|_{r_0}^{q,\gamma}\lesssim\varepsilon\).
For a variation \(u=(u_\theta,u_I,u_w)\) and a counterterm
variation \(\mathrm{a}\in\mathbb R^\nu\), constant in \(\varphi\), the
full derivative of \(\mathcal F\) is
\begin{equation}\label{eq:fullL}
 \mathcal L(i,\alpha)[u,\mathrm{a}]
 :=D\mathcal F(i,\alpha)[u,\mathrm{a}]
 =D_\omega u-DX_{H_\alpha}(i)u-(\mathrm{a},0,0).
\end{equation}
In the spaces \(\mathcal X^\pm\) defined in
\eqref{eq:variation-symmetry-spaces}, the symmetry mapping is
\begin{equation}\label{eq:F-symmetry-mapping}
 \mathcal F:\mathcal X^+\times\mathbb R^\nu
                       \longrightarrow\mathcal X^-,\qquad
                       (i,\alpha)\mapsto \mathcal{F}(i,\alpha).
\end{equation}
\begin{theorem}\label{thm:limiting-torus-bounds}
There is $\varepsilon_*>0$ such that for any $0<\varepsilon< \varepsilon_*$, there is a Cantor-like set $\Lambda_\infty\subseteq\mathcal{P}$ 
and a Whitney $C^q$ family 
\[
i_\infty=i_0+(\Theta_\infty,I_\infty,w_\infty),
\qquad
\alpha_\infty\in\mathbb R^\nu,
\]
satisfying
\begin{equation}\label{est. real solu.}
   |\alpha_\infty-\omega|^{q,\gamma}+\|i_\infty-i_0\|_{r_*}^{q,\gamma}
\lesssim \varepsilon\gamma^{-1}\sigma_0^{-\kappa},
\end{equation}
for some $4\sigma_0<r_*<r_0$.
For any $\lambda\in\Lambda_\infty$, we have
\[
\mathcal F(i_\infty,\alpha_\infty)
=D_\omega i_\infty-X_{H_{\alpha_\infty}}(i_\infty)=0.
\]
The Cantor set satisfies $\Lambda_\infty:=\cap_{n\geq 0}\Lambda_n$ with $\Lambda_n$ defined in \eqref{eq:nm-normal-good-sets}. 

Moreover, these solutions are linearly stable in the following sense. In the symplectic coordinates \eqref{eq:G} at
\(i_\infty\), write \((p(t),y(t),z(t))\) for a variation along the orbit. For any \(y(0)\in\mathbb R^\nu\)
and \(z(0)\in\mathcal W_{r_*}(\mathbb T^2)\cap\mathcal H_{\mathbb S}^\perp\),
the linearized evolution satisfies
\begin{equation}\label{eq:nm-linear-stability}
 y(t)=y(0),\qquad
 \sup_{t\in\mathbb R}\|z(t)\|_{r_*-4\sigma_0}
 \lesssim \|z(0)\|_{r_*}
       +|y(0)|.
\end{equation}
\end{theorem}
We will prove Theorem \ref{thm:limiting-torus-bounds} in Section \ref{subsec:nm-normal-preparation} by a Nash-Moser iteration theorem.

\subsection{Measure estimate}
In order to recover the original system \eqref{eq:Hphysical-section2}, we put
\[
\alpha_\infty(\omega,\mu)
=\boldsymbol\Omega(\mu)
\]
in \eqref{eq:Halpha}. By \eqref{est. real solu.}, we have
\[
\omega_\varepsilon(\mu)
:=[\alpha_\infty(\,\cdot\,,\mu)]^{-1}
\bigl(\boldsymbol\Omega(\mu)\bigr),
\]
with 
\[
\alpha_\infty(\omega_\varepsilon(\mu),\mu)
=\boldsymbol\Omega(\mu),\qquad
|\omega_\varepsilon(\mu)-\boldsymbol\Omega(\mu)|
\lesssim \varepsilon\gamma^{-1}\sigma_0^{-\kappa}.
\]
It remains to prove that the set
\begin{equation}\label{final good set}
 \mathcal G_\varepsilon
=
\left\{
\mu\in[\mu_1,\mu_2]:
(\omega_\varepsilon(\mu),\mu)\in\Lambda_\infty
\right\}
\end{equation}
satisfies \(|\mathcal G_\varepsilon|\to\mu_2-\mu_1\) as
\(\varepsilon\to0\). Here
\(\Lambda_\infty:=\bigcap_{n\ge0}\Lambda_n\) and
\(\Lambda_{-1}:=\mathcal P\). Define the resonance sets by
\[
\begin{aligned}
\mathcal R_{\ell}
&:=
\left\{
\mu\in [\mu_1,\mu_2]:
|\omega_\varepsilon\cdot\ell|
<\gamma\langle\ell\rangle^{-\tau}
\right\},
\qquad \ell\in\mathbb Z^\nu\setminus\{0\}.\\
\mathcal R^{\mathrm{tr}}_{n,\ell}
&:=\Bigl\{\mu\in [\mu_1,\mu_2]:\;
(\omega_\varepsilon,\mu)\in\Lambda_{n-1},
\left|
(\omega_\varepsilon
+\mathfrak m_n\mathbf q)
\cdot\ell
\right|
<2\gamma\langle\ell\rangle^{-\tau}
\Bigr\},\quad\ell\in\mathbb Z^\nu\setminus\{0\}.
\end{aligned}
\]
For each $\ell\ne0,\ 
j,k\in\mathbb S^\perp,
j-k-\mathbf J\ell=0$, the second-order Melnikov resonance set is
\begin{equation}\label{eq:physical-second-resonances}
    \begin{aligned}
\mathcal R^{\mathrm{II}}_{n,\ell,j,k}
&:=\Bigl\{\mu\in [\mu_1,\mu_2]:\;
(\omega_\varepsilon,\mu)\in\mathcal C_n,
\left|
\omega_\varepsilon\cdot\ell
+d_{n,j}
-d_{n,k}
\right|
<2\gamma\langle\ell\rangle^{-\tau}
\Bigr\},
    \end{aligned}
\end{equation}
and for each \(
\ell\ne0,\
j\in\mathbb S^\perp,\
j-\mathbf J\ell=0,
\) the first-order Melnikov resonance set is
\[
\begin{aligned}
\mathcal R^{\mathrm I}_{n,\ell,j}
:=\Bigl\{\mu\in [\mu_1,\mu_2]:\;
(\omega_\varepsilon,\mu)\in\Gamma_n,
\left|
\omega_\varepsilon\cdot\ell
+d_{n,j}
\right|
<\gamma\langle\ell\rangle^{-\tau}
\Bigr\}.
\end{aligned}
\]
We estimate the measure of the following complementary set 
\[
\begin{aligned}
[\mu_1,\mu_2]\setminus\mathcal G_\varepsilon
={}&
\bigcup_{\ell\ne0}\mathcal R_{\ell}
\cup
\bigcup_{n\ge0}
\left[
\bigcup_{\ell\ne0}\mathcal R^{\mathrm{tr}}_{n,\ell}
\;\cup\!
\bigcup_{\substack{\ell\ne0,\ j,k\in\mathbb S^\perp\\
j-k-\mathbf J\ell=0}}
\mathcal R^{\mathrm{II}}_{n,\ell,j,k}
\;\cup\!
\bigcup_{\substack{\ell\ne0,\ j\in\mathbb S^\perp\\
j-\mathbf J\ell=0}}
\mathcal R^{\mathrm I}_{n,\ell,j}
\right].
\end{aligned}
\]

\begin{proposition}\label{final good set measure}
Assume $\tau>2\nu^3+\nu^2-1$ and
\begin{equation}\label{eq:physical-measure-smallness}
 \varepsilon\gamma^{-(\nu+1)}
 \sigma_0^{-(\kappa+2)}\le c,
\end{equation}
where \(c>0\) is sufficiently small. Let $\gamma:=\varepsilon^{
\frac{1}{2(\nu+1)}
}$, the measure of the set $\mathcal{G}_\varepsilon$ defined in \eqref{final good set} satisfies \(|\mathcal G_\varepsilon|\to\mu_2-\mu_1\) as
\(\varepsilon\to0\).
\end{proposition}
The following two lemmas are devoted to proving Proposition \ref{final good set measure}.

\begin{lemma}\label{lem:physical-tangential-measure}
    Assume \eqref{eq:physical-measure-smallness} and
\(\tau>\nu^2-1\).
Then the tangential resonance sets satisfy
    \begin{equation}\label{meas. tangential resonate set}
\left|\bigcup_{\ell\ne0}\mathcal R_\ell\right|
\lesssim \gamma^{\frac1\nu}.
    \end{equation}
\end{lemma}
\begin{proof}
Write \(\alpha_\infty=\omega+(\alpha_\infty-\omega)\).
By \eqref{est. real solu.} and
\eqref{eq:physical-measure-smallness},
\(\operatorname{Id}+\partial_\omega(\alpha_\infty-\omega)\)
has an inverse of norm at most \(2\). Let $a:=\alpha_\infty-\omega$.
Differentiating \(\omega_\varepsilon-\boldsymbol\Omega=-a(\omega_\varepsilon,\mu)\) \(k\) times with respect to \(\mu\) and collecting the highest-order terms gives
\[
\bigl(\operatorname{Id}+\partial_\omega a\bigr)
\partial_\mu^k(\omega_\varepsilon-\boldsymbol\Omega)
=
-(\partial_\omega a)\,\partial_\mu^k\boldsymbol\Omega
-\partial_\mu^k a
-\text{lower-order terms}.
\]
All derivatives of \(a\) are evaluated at \((\omega_\varepsilon(\mu),\mu)\) and each lower-order
takes the form 
\[
(\partial_\mu^r\partial_\omega^p a)
\bigl[\partial_\mu^{j_1}\omega_\varepsilon,\ldots,
\partial_\mu^{j_p}\omega_\varepsilon\bigr],\qquad
p\ge1,\ r+p\le k,\ j_i\le k-1,\ i=1,\cdots,p.
\]
Induction gives
    \begin{equation}\label{eq:physical-frequency-curve}
        |
\partial_\mu^k(\omega_\varepsilon-\boldsymbol\Omega)
|
\lesssim
\varepsilon\gamma^{-(k+1)}\sigma_0^{-\kappa},
\qquad 0\le k\le\nu.
    \end{equation}
Let 
\(
f_\ell(\mu)
:=
\frac{\omega_\varepsilon\cdot\ell}{|\ell|}.
\)
By \eqref{eq:russmann} and \eqref{eq:physical-frequency-curve}, we have
\[
\max_{0\le k\le\nu}|\partial_\mu^k f_\ell(\mu)|\ge c_*/2.
\]
The R\"ussmann theorem therefore gives
\[
|\mathcal R_\ell|
\lesssim
\left(
\frac{\gamma}{|\ell|\langle\ell\rangle^\tau}
\right)^{1/\nu}.
\]
Since
\(\sum_{\ell\ne0}\langle\ell\rangle^{-(\tau+1)/\nu}<\infty\)
when \(\tau+1>\nu^2\), summation proves
\eqref{meas. tangential resonate set}.
\end{proof}

\begin{lemma}
\label{lem:physical-second-melnikov}
Assume \eqref{eq:physical-measure-smallness} and
\begin{equation}\label{assm. for tau in 2 res. est.}
    \tau>2\nu^3+\nu^2-1.
\end{equation}
Then the resonance sets in \eqref{eq:physical-second-resonances}
satisfy
\begin{equation}\label{eq:physical-second-total-measure}
 \left|
 \bigcup_{\substack{
 n\ge0,\ \ell\in\mathbb Z^\nu\setminus\{0\}\\
 j,k\in\mathbb S^\perp,\ j-k-\mathbf J\ell=0}}
 \mathcal R^{\mathrm{II}}_{n,\ell,j,k}
 \right|
 \lesssim \gamma^{1/[\nu(\nu+1)]}.
\end{equation}
The summation for $\mathcal R^{\mathrm{tr}}_{n,\ell},\mathcal R^{\mathrm I}_{n,\ell,j}$ is bounded by $C\gamma^{1/\nu}$.
\end{lemma}
\begin{proof}
We only prove the most difficult case \eqref{eq:physical-second-total-measure}. Put
\[
 \varrho:=\varepsilon\gamma^{-1}
                 \sigma_0^{-(\kappa+2)},\qquad
                 \tilde\varrho_n:=\varepsilon\gamma^{-1}
                 \sigma_n^{-(\kappa+3)}H_n,
 \qquad n\ge0.
\]
The initial bounds
\eqref{eq:nm-initial-displacement} and
\eqref{eq:nm-initial-KAM-bound}, summed together with
\eqref{eq:nm-drift-increment} and
\eqref{eq:nm-normal-spectral-increments}, give
\[
 \sup_{n\ge0}|\mathfrak m_n|^{q,\gamma}\lesssim \varepsilon,
 \qquad
 \sup_{n\ge0}|r_n|_{-1}^{q,\gamma}
 \lesssim \varrho.
\]
The chain rule and \eqref{eq:physical-frequency-curve} imply
\begin{equation}\label{C nu bounds for mathfrak m_n}
    \sup_n|\partial_\mu^k\mathfrak m_n|
 \lesssim \varepsilon\gamma^{-k},
 \qquad
 \sup_{n,j}\langle j\rangle
 |\partial_\mu^kr_{n,j}|
 \lesssim \varrho\gamma^{-k},\qquad 0\le k\le\nu.
\end{equation}
For admissible indices, define
\[
 f_{n,\ell,j,k}:=
 \omega_\varepsilon\cdot\ell+d_{n,j}-d_{n,k},
 \qquad
 g_{n,\ell}:=
 (\omega_\varepsilon+\mathfrak m_n\mathbf q)\cdot\ell.
\]
The spectral formula in
\eqref{eq:nm-normal-spectral-increments} and the first component
of the momentum relation give
\[
 f_{n,\ell,j,k}
 =g_{n,\ell}-\Omega_j+\Omega_k+r_{n,j}-r_{n,k}.
\]
By \eqref{eq:physical-frequency-curve}, \eqref{C nu bounds for mathfrak m_n}, 
\eqref{eq:physical-measure-smallness},
\eqref{eq:russmann},
and \eqref{eq:second-linear-melnikov-nondegeneracy}, we have
\begin{equation}\label{lower bounds for f,g}
 \max_{0\le h\le\nu}|\partial_\mu^h f_{n,\ell,j,k}|
 \ge \frac {c_*} 2|\ell|,
 \qquad
 \max_{0\le h\le\nu}|\partial_\mu^h g_{n,\ell}|
 \ge \frac {c_*}2|\ell|.
\end{equation}
The R\"ussmann theorem gives
\[
|\mathcal R^{\mathrm{II}}_{n,\ell,j,k}|
\lesssim
(\frac{\gamma}{\langle\ell\rangle^{\tau+1}})
^{1/\nu}.
\]
On the other hand, 
by
\eqref{eq:nm-drift-increment} and
\eqref{eq:nm-normal-spectral-increments}, we have, on \(\mathcal C_{n}\),
\[
 \begin{aligned}
 |f_{n,\ell,j,k}-f_{n-1,\ell,j,k}|
 \lesssim\tilde\varrho_{n-1}\left(
 |\mathbf q\cdot\ell|
 +\langle j\rangle^{-1}+\langle k\rangle^{-1}\right)
 \lesssim \tilde\varrho_{n-1}|\ell|.
 \end{aligned}
\]
Note that
\(\mathcal C_{n}\subseteq\Lambda_{n-1}\subseteq\Gamma_{n-1}\).
Thus we have the inclusion
\[
 \mathcal R^{\mathrm{II}}_{n,\ell,j,k}\subseteq\left\{\mu:2\gamma \langle\ell\rangle^{-\tau}
 \le |f_{n-1,\ell,j,k}|
 <2\gamma \langle \ell\rangle^{-\tau}+C|\ell|\tilde\varrho_{n-1}\right\}.
\]
The R\"ussmann estimate for
\(f_{n-1,\ell,j,k}/|\ell|\mp2\gamma/\langle \ell\rangle^{\tau+1}\)
therefore gives
\[
 |\mathcal R^{\mathrm{II}}_{n,\ell,j,k}|
 \lesssim \tilde\varrho_{n-1}^{1/\nu}.
\]
Consequently we have, for a fixed $0<\eta\ll 1$,
\begin{equation}\label{est. 2 res. n,l,j,k}
|\mathcal R^{\mathrm{II}}_{n,\ell,j,k}|
\lesssim
\min\left\{
\frac{\gamma}{\langle\ell\rangle^{\tau+1}},\,
\tilde\varrho_{n-1}
\right\}^{1/\nu}
=
(\frac{\gamma}{\langle\ell\rangle^{\tau+1}})^{(1-\eta)/\nu}\tilde\varrho_{n-1}^{\eta/\nu}.
\end{equation}
Now we fix some $R\geq 1$ which will be chosen later. When \(\min\{|j|_2,|k|_2\}\le R\),
there are at most \(O(R^2)\) admissible pairs by the momentum relation \(j-k-\mathbf J\ell=0\). By \eqref{est. 2 res. n,l,j,k}, their union therefore has measure at most
\begin{equation}\label{low modes est. for 2 reso. set}
   \left|
\bigcup_{\substack{j-k-\mathbf J\ell=0\\
\min\{|j|_2,|k|_2\}\le R}}
\mathcal R^{\mathrm{II}}_{n,\ell,j,k}
\right|
\lesssim
R^2(\frac{\gamma}{\langle\ell\rangle^{\tau+1}})^{(1-\eta)/\nu}\tilde\varrho_{n-1}^{\eta/\nu}. 
\end{equation}
When \(\min\{|j|_2,|k|_2\}> R\), we have
\[
 |\Omega_j-\Omega_k|\lesssim \frac{|\ell|}{R^2},
 \qquad
 |r_{n,j}-r_{n,k}|\lesssim \frac{\varrho}{R},
\]
which implies 
\[
\left|
f_{n,\ell,j,k}
-g_{n,\ell}
\right|
\lesssim
\frac{\langle\ell\rangle}{R^2}+\frac{\varrho}{R}.
\]
Note that $(\omega_\varepsilon,\mu)\in\mathcal C_n$; 
\eqref{eq:nm-normal-good-sets} supplies
\(|g_{n,\ell}|\ge2\gamma \langle\ell\rangle^{-\tau}\).
Hence all the high-normal-mode resonance sets lie in
\[
 \left\{\mu:2\gamma \langle\ell\rangle^{-\tau}
 \le |g_{n,\ell}|
 <2\gamma \langle\ell\rangle^{-\tau}
   +C\left(\frac{\langle\ell\rangle}{R^2}+\frac{\varrho}{R}\right)\right\}.
\]
By \eqref{lower bounds for f,g} and the R\"ussmann estimate applied to
\(g_{n,\ell}/|\ell|\mp2\gamma/\langle\ell\rangle^{\tau+1}\),  we obtain
\begin{equation}\label{high modes est. for 2 reso. set}
\left|
\bigcup_{\substack{j-k-\mathbf J\ell=0\\
\min\{|j|_2,|k|_2\}> R}}
\mathcal R^{\mathrm{II}}_{n,\ell,j,k}
\right|
\lesssim
\left(R^{-2}+\frac{\varrho}{\langle\ell\rangle R}\right)^{1/\nu}.    
\end{equation}
Combining the
two parts \eqref{low modes est. for 2 reso. set} and \eqref{high modes est. for 2 reso. set}, we get
\[
\begin{aligned}
\left|
\bigcup_{\substack{j,k\in\mathbb S^\perp\\
j-k-\mathbf J\ell=0}}
\mathcal R^{\mathrm{II}}_{n,\ell,j,k}
\right|
&\lesssim
R^2\gamma^{(1-\eta)/\nu}
\tilde\varrho_{n-1}^{\eta/\nu}
\langle\ell\rangle^{-(1-\eta)(\tau+1)/\nu}
\\
&\quad+
R^{-2/\nu}
+\varrho^{1/\nu}\langle\ell\rangle^{-1/\nu}R^{-1/\nu}
.
\end{aligned}
\]
Choosing $R=\gamma^{-1/[2(\nu+1)]}(n+1)^{2\nu}\langle\ell\rangle^{\nu^2}$, using \eqref{assm. for tau in 2 res. est.}, and summing over $\ell,n$, we obtain 
\eqref{eq:physical-second-total-measure}.
\end{proof}

\subsection{Hamiltonian vector field and perturbation estimates}\label{Hamiltonian vector field and perturbation estimates}
We first express the Hamiltonian vector field
through a divergence-form equation. This supplies the gradient and Hessian
estimates used in the subsequent perturbation lemma.

\begin{lemma}[Vector field and elliptic estimates]
\label{lem:field-vectorfield-preliminary}
Assume \(\|\nabla_x\eta\|_r^{q,\gamma}\le c\) for a sufficiently small \(c\) and some \(r>0\).
Then the Hamiltonian \eqref{trans. Ham. equ.} satisfies
\begin{equation}\label{eq:field-vectorfield-general}
 \nabla_\eta\mathcal K(\eta)=L_\eta^{-1}(s_\eta\eta),
 \qquad \partial_\eta\nabla_\eta\mathcal K(\eta)[h]
      =L_\eta^{-1}h-\beta^{-1}a_\eta h,
\end{equation}
where 
\begin{equation}\label{eq:field-elliptic-general}
 a_\eta:=L_\eta^{-1}\partial_2\eta,\qquad
 L_\eta:=-\nabla_x\cdot\mathscr A_\eta\nabla_x+\mu s_\eta
\end{equation}
is an invertible elliptic operator, with coefficients
\begin{equation}\label{eq:field-coefficients-general}
 s_\eta=1-\beta^{-1}\partial_2\eta,\qquad
 \mathscr A_\eta=
 \begin{pmatrix}
 s_\eta&\beta^{-1}\partial_1\eta\\
 \beta^{-1}\partial_1\eta&
       \dfrac{1+\beta^{-2}(\partial_1\eta)^2}{s_\eta}
 \end{pmatrix}.
\end{equation}
They satisfy the estimates
\begin{equation}\label{eq:field-coefficient-bounds-general}
 \|a_\eta\|_r^{q,\gamma}+\|s_\eta-1\|_r^{q,\gamma}
       +\|\mathscr A_\eta-I\|_r^{q,\gamma}
       \lesssim\|\nabla_x\eta\|_r^{q,\gamma},
\end{equation}
and
\begin{equation}\label{eq:field-inverse-deviation}
 |\langle D_x\rangle(L_\eta^{-1}-A_\mu^{-1})\langle D_x\rangle|_{0,r}^{q,\gamma}
       \lesssim\|\nabla_x\eta\|_r^{q,\gamma}.
\end{equation}
\end{lemma}
\begin{proof}
Let \(\Phi_{\eta}^{-1}(x)=(x_1,x_2-\eta(x)/\beta)\), so
\(\mathcal V(\eta)\circ\Phi_{\eta}^{-1}=\eta\). Its Jacobian matrix is
\[
 D_x\Phi_{\eta}^{-1}=
 \begin{pmatrix}1&0\\-\beta^{-1}\partial_1\eta&s_\eta\end{pmatrix},
 \qquad \det D_x\Phi_{\eta}^{-1}=s_\eta.
\]
For \(g=f\circ\Phi_{\eta}^{-1}\), Piola's formula and the chain rule give
\[
 \begin{aligned}
 s_\eta(\Delta f)\circ\Phi_{\eta}^{-1}
 &=\nabla\cdot\left[s_\eta(D_x\Phi_{\eta}^{-1})^{-1}
                  \big((\nabla f)\circ\Phi_{\eta}^{-1}\big)\right]\\
 &=\nabla\cdot\left[s_\eta(D_x\Phi_{\eta}^{-1})^{-1}(D_x\Phi_{\eta}^{-1})^{-T}
                         \nabla(f\circ\Phi_{\eta}^{-1})\right].
 \end{aligned}
\]
Thus, recalling \(A_\mu=-\Delta+\mu\), we have
\begin{equation}\label{formu. change vari.}
\begin{aligned}
 s_\eta(A_\mu f)\circ\Phi_{\eta}^{-1}
 &=-\nabla\cdot\left[s_\eta(D_x\Phi_{\eta}^{-1})^{-1}(D_x\Phi_{\eta}^{-1})^{-T}
                         \nabla(f\circ\Phi_{\eta}^{-1})\right]
       +\mu s_\eta(f\circ\Phi_{\eta}^{-1})\\
       &=L_\eta(f\circ\Phi_{\eta}^{-1}),
\end{aligned}       
\end{equation}
with the elliptic operator \(L_\eta\) defined in \eqref{eq:field-elliptic-general}.
By the Hamiltonian \eqref{trans. Ham. equ.} and \eqref{adj. for D T} we have
\[
\nabla_\eta\mathcal K(\eta)
=D\mathcal V(\eta)^* (A_\mu^{-1}\mathcal{V}(\eta))=(A_\mu^{-1}\mathcal V(\eta))\circ\Phi_{\eta}^{-1}.
\] 
Taking $f=A_\mu^{-1}\mathcal{V}(\eta)$ in \eqref{formu. change vari.} we obtain
\(L_\eta \nabla_\eta\mathcal K(\eta)=s_\eta\eta\).
Differentiating \(\mathcal V(\eta)\circ\Phi_{\eta}^{-1}=\eta\), and using
\(\partial_2\eta=s_\eta(\partial_2\mathcal V(\eta))\circ\Phi_{\eta}^{-1}\), gives
\[
 D\mathcal V(\eta)[h]\circ\Phi_{\eta}^{-1}=h/s_\eta.
\]
Consequently
\[
 \begin{aligned}
 \partial_\eta \nabla_\eta\mathcal K(\eta)[h]
 &=(A_\mu^{-1}D\mathcal V(\eta)[h])\circ\Phi_{\eta}^{-1}
       -\frac h\beta(\partial_2A_\mu^{-1}\mathcal V(\eta))\circ\Phi_{\eta}^{-1}\\
 &=L_\eta^{-1}\big(s_\eta D\mathcal V(\eta)[h]\circ\Phi_{\eta}^{-1}\big)
       -\frac h\beta L_\eta^{-1}\big(s_\eta\partial_2\mathcal V(\eta)\circ\Phi_{\eta}^{-1}\big)\\
 &=L_\eta^{-1}h-L_\eta^{-1}\left(\frac{\partial_2\eta}{\beta}\right)h.
 \end{aligned}
\]
This proves \eqref{eq:field-vectorfield-general} once the inverse is constructed.

For the estimates, the definition \eqref{eq:field-coefficients-general}
and the series for \(s_\eta^{-1}\) yield \eqref{eq:field-coefficient-bounds-general};
then \eqref{eq:field-inverse-deviation} follows from Lemma~\ref{lem:elliptic-inverse},
which gives the invertibility of \(L_\eta\).
\end{proof}

The next lemma concerns the perturbation at arbitrary embeddings.
\begin{lemma}\label{lem:P-estimates}
For any embedding \(i=(\varphi+\Theta,I,w)\), we have
\begin{equation}\label{eq:P-hessian-exact}
 \begin{aligned}
 D^2P(i)u={}&DA_\xi(i)^*
       \left(L_\eta^{-1}-A_\mu^{-1}-\beta^{-1}a_\eta\right)DA_\xi(i)u\\
 &+\varepsilon^{-1}\left(D^2A_\xi(i)[u,\cdot]\right)^*
       \left(L_\eta^{-1}(s_\eta\eta)-A_\mu^{-1}\eta\right).
 \end{aligned}
\end{equation}
When \(i=i_0\),
\begin{equation}\label{eq:P-hessian-initial}
 \|D^2P(i_0)u\|_\rho^{q,\gamma}
       \lesssim\varepsilon\|u\|_\rho^{q,\gamma},\qquad 0<\rho\le r_0.
\end{equation}
\end{lemma}
\begin{proof}
Set \(\eta=\varepsilon A_\xi(i)\).
By the definition of \(P\) in \eqref{eq:P-exact} and the gradient \eqref{eq:field-vectorfield-general},
its gradient in the \((\theta,I,w)\) coordinates is
\begin{equation}\label{formu DP i}
 DP(i)=\varepsilon^{-1}DA_\xi(i)^*
       \left(\nabla_\eta\mathcal K(\eta)-A_\mu^{-1}\eta\right).
\end{equation}
Differentiating this expression in the direction \(u\), we obtain
\[
 \begin{aligned}
 D^2P(i)u={}&DA_\xi(i)^*
       \left(\partial_\eta \nabla_\eta\mathcal K(\eta)-A_\mu^{-1}\right)DA_\xi(i)u\\
 &+\varepsilon^{-1}\left(D^2A_\xi(i)[u,\cdot]\right)^*
       \left(\nabla_\eta\mathcal{K}(\eta)-A_\mu^{-1}\eta\right).
 \end{aligned}
\]
The formula for \(\partial_\eta \nabla_\eta\mathcal K(\eta)\) in \eqref{eq:field-vectorfield-general}
then gives \eqref{eq:P-hessian-exact}. To prove \eqref{eq:P-hessian-initial}, write
\(\eta_0:=\varepsilon A_\xi(i_0)\). By \eqref{eq:field-reconstruction},
\(\eta_0\) is a finite Fourier sum. Consequently, for every \(0<\rho\le r_0\),
\[
 \|\eta_0\|_\rho^{q,\gamma}+\|\nabla_x\eta_0\|_\rho^{q,\gamma}
       \lesssim\varepsilon.
\]
In particular, for sufficiently small \(\varepsilon\), the smallness hypothesis of
Lemma~\ref{lem:field-vectorfield-preliminary} holds and
\[
 \left\|\left(L_{\eta_0}^{-1}-A_\mu^{-1}-\beta^{-1}a_{\eta_0}\right)h\right\|_\rho^{q,\gamma}
       \lesssim\varepsilon\|h\|_\rho^{q,\gamma}.
\]
Moreover, \(\nabla_\eta\mathcal K(\eta_0)=L_{\eta_0}^{-1}(s_{\eta_0}\eta_0)\), so
\[
 \nabla_\eta\mathcal K(\eta_0)-A_\mu^{-1}\eta_0
       =(L_{\eta_0}^{-1}-A_\mu^{-1})(s_{\eta_0}\eta_0)
        +A_\mu^{-1}\big((s_{\eta_0}-1)\eta_0\big).
\]
The bounds \eqref{eq:field-coefficient-bounds-general} therefore imply
\[
 \|\nabla_\eta\mathcal K(\eta_0)-A_\mu^{-1}\eta_0\|_\rho^{q,\gamma}\lesssim\varepsilon^2.
\]
It remains to estimate the coordinate derivatives. By \eqref{eq:field-reconstruction},
\begin{equation}\label{formu. for DA}
    \begin{aligned}
DA_\xi(i)u
&=\sum_{k=1}^{\nu}
\partial_{\theta_k}A_\xi(i)u_{\theta,k}
+\sum_{k=1}^{\nu}
\partial_{I_k}A_\xi(i)u_{I,k}
+u_w\\
&=
\sum_{k=1}^{\nu}\sqrt{\beta(\jmath_k)_1}
\left[
2\sqrt{\xi_k+I_k}\cos(\theta_k+\jmath_k\cdot x)u_{\theta,k}
+\frac{\sin(\theta_k+\jmath_k\cdot x)}{\sqrt{\xi_k+I_k}}u_{I,k}
\right]+u_w.
\end{aligned}
\end{equation}
and 
\begin{equation}\label{formu. for D^2A}
\begin{aligned}
\bigl(D^2\mathscr A_\xi(i)[u,\cdot]\bigr)v
={}&\sum_{k=1}^{\nu}\sqrt{\beta(\jmath_k)_1}
\Bigg[
-2\sqrt{\xi_k+I_k}\sin(\theta_k+\jmath_k\cdot x)
\,u_{\theta,k}v_{\theta,k}\\
&\quad+\frac{\cos(\theta_k+\jmath_k\cdot x)}{\sqrt{\xi_k+I_k}}
\bigl(u_{I,k}v_{\theta,k}+u_{\theta,k}v_{I,k}\bigr)\\
&\quad-\frac{\sin(\theta_k+\jmath_k\cdot x)}
{2(\xi_k+I_k)^{3/2}}\,u_{I,k}v_{I,k}
\Bigg].
\end{aligned}
\end{equation}
Thus we have
\[
 \begin{gathered}
 \|DA_\xi(i_0)u\|_\rho^{q,\gamma}
       +\|DA_\xi(i_0)^*u\|_\rho^{q,\gamma}
       \lesssim\|u\|_\rho^{q,\gamma},\\
 \left\|\left(D^2A_\xi(i_0)[u,\cdot]\right)^*h\right\|_\rho^{q,\gamma}
       \lesssim\|u\|_\rho^{q,\gamma}\|h\|_\rho^{q,\gamma}.
 \end{gathered}
\]
Substitution into \eqref{eq:P-hessian-exact} gives \eqref{eq:P-hessian-initial}.
\end{proof}

\begin{lemma}[Difference estimate for perturbation]
\label{lem:P-hessian-pullback-difference}
Fix \(0<r\le r_0\). Let \(\mathcal T_\vartheta\) be an invertible
composition operator in \eqref{eq:density-map}. Set
\[
 b=\mathcal T_\vartheta^{-1}(1+\partial_{x_1}\vartheta),
 \qquad
 \mathfrak c=\mathcal T_\vartheta^{-1}\partial_{x_2}\vartheta,
\]
which are the elements of the Jacobian $D_x\Xi_\vartheta$ and let \(i^{(m)}=(\theta^{(m)},I^{(m)},w^{(m)})\), \(m=1,2\), be two embeddings, with \(\theta^{(m)}=\varphi+\Theta^{(m)}\).
Assume that, for some sufficiently small $c>0$,
\begin{equation}\label{assum. for mathcal T}
 \|b-1\|_r^{q,\gamma}+\|\mathfrak c\|_r^{q,\gamma}\le c,
 \qquad
 \sum_{j\in\mathbb S}
 \|\mathcal T_\vartheta^{-1}e^{\mathrm i j\cdot x}-e^{\mathrm{i}j\cdot x}\|_r^{q,\gamma}
 \le c,
\end{equation}
and
\begin{equation}\label{assum. two side bounds}
 \|\Theta^{(m)}\|_r^{q,\gamma}
 +\|I^{(m)}\|_r^{q,\gamma}
 +\|\mathcal T_\vartheta^{-1}w^{(m)}\|_r^{q,\gamma}
 +\|\mathcal T_\vartheta^{-1}\nabla_x w^{(m)}\|_r^{q,\gamma}
 \le c,
 \qquad m=1,2.
\end{equation}
Then, for sufficiently small \(\varepsilon>0\) and
every \(0<\rho\le r\), one has
\begin{equation}\label{eq:P-hessian-pullback-difference}
\begin{aligned}
 &\|\mathcal T_\vartheta^{-1}
 [D^2P(i^{(2)})-D^2P(i^{(1)})]v\|_\rho^{q,\gamma}\\
 &\quad\lesssim
 \varepsilon\Bigl(
   \|\theta^{(2)}-\theta^{(1)}\|_r^{q,\gamma}
   +\|I^{(2)}-I^{(1)}\|_r^{q,\gamma}
   +\|\mathcal T_\vartheta^{-1}(w^{(2)}-w^{(1)})\|_r^{q,\gamma}\\
   &\qquad+\|\mathcal T_\vartheta^{-1}\nabla_x(w^{(2)}-w^{(1)})\|_r^{q,\gamma}
 \Bigr)\|\mathcal T_\vartheta^{-1}v\|_\rho^{q,\gamma}.
\end{aligned}
\end{equation}
\end{lemma}

\begin{proof}
By \eqref{eq:P-hessian-exact}, we estimate
\(\mathcal T_\vartheta^{-1}[D^2P(i^{(2)})-D^2P(i^{(1)})]u\)
by establishing bounds at each embedding
\(i^{(1)}\) and \(i^{(2)}\), together with bounds for the corresponding
differences, for the following factors:
\[
\begin{gathered}
DA_\xi(i)^*,\qquad
L_\eta^{-1}-A_\mu^{-1}-\beta^{-1}a_\eta,\qquad
DA_\xi(i),\\[2pt]
\bigl(D^2A_\xi(i)[u,\cdot]\bigr)^*,\qquad
\nabla_\eta\mathcal{K}(\eta)-A_\mu^{-1}\eta,
\qquad \eta=\varepsilon A_\xi(i).
\end{gathered}
\]
Set
\[
\begin{aligned}
 H_0&:=\|\theta^{(2)}-\theta^{(1)}\|_r^{q,\gamma}
      +\|I^{(2)}-I^{(1)}\|_r^{q,\gamma}
      +\|\mathcal T_\vartheta^{-1}(w^{(2)}-w^{(1)})\|_r^{q,\gamma},\\
 H_1&:=\|\mathcal T_\vartheta^{-1}
              \nabla_x(w^{(2)}-w^{(1)})\|_r^{q,\gamma}.
\end{aligned}
\]

\noindent\textbf{Estimate for} \(DA_\xi\),
\((DA_\xi)^*\), and
\(\bigl(D^2A_\xi[v,\cdot]\bigr)^*\).
We claim that, for \(0<\rho\le r\),
\begin{equation}\label{abs. & diff. bou. for D mathscr A_xi and adjoint}
\begin{aligned}
\|\mathcal T_\vartheta^{-1}DA_\xi(i^{(m)})u\|_\rho^{q,\gamma}
+
\|\mathcal T_\vartheta^{-1}DA_\xi(i^{(m)})^*u\|_\rho^{q,\gamma}
&\lesssim \|\mathcal T_\vartheta^{-1}u\|_\rho^{q,\gamma},\qquad m=1,2,\\
\|\mathcal T_\vartheta^{-1}
[DA_\xi(i^{(2)})-DA_\xi(i^{(1)})]u\|_\rho^{q,\gamma}\\
+\|\mathcal T_\vartheta^{-1}
[DA_\xi(i^{(2)})^*-DA_\xi(i^{(1)})^*]u\|_\rho^{q,\gamma}
&\lesssim H_0\|\mathcal T_\vartheta^{-1}u\|_\rho^{q,\gamma},
\end{aligned}
\end{equation}
and
\[
\begin{aligned}
&
\left\|\mathcal T_\vartheta^{-1}
\bigl(D^2A_\xi(i^{(m)})[v,\cdot]\bigr)^*u
\right\|_\rho^{q,\gamma}
\lesssim
\|\mathcal T_\vartheta^{-1}v\|_\rho^{q,\gamma}
\|\mathcal T_\vartheta^{-1}u\|_\rho^{q,\gamma},\qquad m=1,2,\\
&\left\|\mathcal T_\vartheta^{-1}
\bigl([D^2A_\xi(i^{(2)})-D^2A_\xi(i^{(1)})]
[v,\cdot]\bigr)^*u\right\|_\rho^{q,\gamma}
\lesssim
H_0\|\mathcal T_\vartheta^{-1}v\|_\rho^{q,\gamma}
\|\mathcal T_\vartheta^{-1}u\|_\rho^{q,\gamma}.
\end{aligned}
\]
By \eqref{formu. for DA}, \eqref{formu. for D^2A}, we only prove the bounds for \(\mathcal T_\vartheta^{-1}DA_\xi(i^{(m)}),\ m=1,2\). The proofs of the others are similar.
By \eqref{formu. for DA},
\begin{equation}\label{formu. mathcal T D mathscr A_xi}
    \begin{aligned}
\mathcal T_\vartheta^{-1}DA_\xi(i^{(m)})u
={}&\sum_{k=1}^{\nu}
\bigl(\mathcal T_\vartheta^{-1}
\partial_{\theta_k}A_\xi(i^{(m)})\bigr)u_{\theta,k}\\
&+\sum_{k=1}^{\nu}
\bigl(\mathcal T_\vartheta^{-1}
\partial_{I_k}A_\xi(i^{(m)})\bigr)u_{I,k}
+\mathcal T_\vartheta^{-1}u_w.
\end{aligned}
\end{equation}
For the first coefficient, we have
\begin{equation}\label{formu. T_vartheta^{-1} partial_{theta_k}mathscr A}
\mathcal T_\vartheta^{-1}
\partial_{\theta_k}A_\xi(i^{(m)})
=
2\sqrt{\beta(\jmath_k)_1}\,
\sqrt{\xi_k+I_k^{(m)}}\,
\mathcal T_\vartheta^{-1}
\cos(\theta_k^{(m)}+\jmath_k\cdot x).
\end{equation}
Writing \(\theta_k^{(m)}=\varphi_k+\Theta_k^{(m)}\), we obtain from
\eqref{assum. two side bounds} that
\[
\|I_k^{(m)}\|_r^{q,\gamma}+\|\Theta_k^{(m)}\|_r^{q,\gamma}
\le c,
\]
which gives the boundedness $\|\sqrt{\xi_k+I_k^{(m)}}\|_r^{q,\gamma}\lesssim 1$. Moreover,
\[
\mathcal T_\vartheta^{-1}\cos(\theta_k^{(m)}+\jmath_k\cdot x)
=
\frac12\sum_{\sigma=\pm1}
e^{\mathrm i\sigma\varphi_k}
e^{\mathrm i\sigma\Theta_k^{(m)}}
\mathcal T_\vartheta^{-1}e^{\mathrm i\sigma\jmath_k\cdot x}.
\]
The three factors are bounded at width \(r\) by the exponential series, the smallness of \(\Theta_k^{(m)}\),
and \eqref{assum. for mathcal T}. Thus
\[
\|T_\vartheta^{-1}\cos(\theta_k^{(m)}+\jmath_k\cdot x)\|_r^{q,\gamma}\lesssim 1,\qquad m=1,2.
\]
By \eqref{formu. T_vartheta^{-1} partial_{theta_k}mathscr A}, we have
\begin{equation}\label{absolu. bou. for partial_{theta_k}mathscr A}
\|\mathcal T_\vartheta^{-1}
\partial_{\theta_k}A_\xi(i^{(m)})\|_r^{q,\gamma}
\lesssim1,\qquad m=1,2.
\end{equation}
For the difference, we have
\[
\begin{aligned}
&\mathcal T_\vartheta^{-1}
\bigl[
\partial_{\theta_k}A_\xi(i^{(2)})
-\partial_{\theta_k}A_\xi(i^{(1)})
\bigr]\\
&=2\sqrt{\beta(\jmath_k)_1}\Biggl[
\frac{I_k^{(2)}-I_k^{(1)}}
{\sqrt{\xi_k+I_k^{(2)}}+\sqrt{\xi_k+I_k^{(1)}}}\,
\mathcal T_\vartheta^{-1}
\cos\!\left(\theta_k^{(2)}+\jmath_k\cdot x\right)\\
&\qquad
-2\sqrt{\xi_k+I_k^{(1)}}\,
\sin\!\left(\frac{\theta_k^{(2)}-\theta_k^{(1)}}{2}\right)
\mathcal T_\vartheta^{-1}
\sin\!\left(\frac{\theta_k^{(2)}+\theta_k^{(1)}}{2}
+\jmath_k\cdot x\right)
\Biggr].
\end{aligned}
\]
The argument above
therefore gives
\begin{equation}\label{diff. boun. for partial_{theta_k}mathscr A}
\left\|
\mathcal T_\vartheta^{-1}
\bigl[
\partial_{\theta_k}A_\xi(i^{(2)})
-\partial_{\theta_k}A_\xi(i^{(1)})
\bigr]
\right\|_r^{q,\gamma}
\lesssim H_0.
\end{equation}
The same bounds \eqref{absolu. bou. for partial_{theta_k}mathscr A} and \eqref{diff. boun. for partial_{theta_k}mathscr A} also hold for \(\partial_{I_k}A_\xi\).
By \eqref{formu. mathcal T D mathscr A_xi}, \eqref{absolu. bou. for partial_{theta_k}mathscr A}, and \eqref{diff. boun. for partial_{theta_k}mathscr A}, we obtain the bounds for \(\mathcal T_\vartheta^{-1}DA_\xi\) in \eqref{abs. & diff. bou. for D mathscr A_xi and adjoint}.

\noindent\textbf{Estimate for \(L_\eta^{-1}-A_\mu^{-1}-\beta^{-1}a_\eta\).}
Set 
\[\eta_m=\varepsilon A_\xi(i^{(m)}), \qquad m=1,2.\]
By the estimates for the tangential coefficients, the reconstruction
formula \eqref{eq:field-reconstruction}, and the normal-field bounds
in \eqref{assum. two side bounds},
\begin{equation}\label{bounds for phy. field}
\begin{aligned}
 \|\mathcal T_\vartheta^{-1}\eta_m\|_r^{q,\gamma}
 +\|\mathcal T_\vartheta^{-1}\nabla_x\eta_m\|_r^{q,\gamma}
 &\lesssim\varepsilon,\\
 \|\mathcal T_\vartheta^{-1}(\eta_2-\eta_1)\|_r^{q,\gamma}
 &\lesssim\varepsilon H_0,\\
 \|\mathcal T_\vartheta^{-1}\nabla_x(\eta_2-\eta_1)\|_r^{q,\gamma}
 &\lesssim\varepsilon(H_0+H_1).
\end{aligned}
\end{equation}
For \(\zeta\in\{0,\eta_1,\eta_2\}\), with \(L_0:=A_\mu\), set
\[
 \mathscr E_\zeta
 =b^{-1}\mathcal T_\vartheta^{-1}L_\zeta\mathcal T_\vartheta
 =-\operatorname{div}(\mathscr C_\zeta\nabla)+\mu\mathfrak s_\zeta .
\]
The change-of-variables calculation in
\eqref{eq:transported-elliptic-coefficients} gives
\[
 \mathscr C_\zeta=b^{-1}D_x\Xi_\vartheta
     (\mathcal T_\vartheta^{-1}\mathscr A_\zeta)(D_x\Xi_\vartheta)^T,\qquad
 \mathfrak s_\zeta=b^{-1}\mathcal T_\vartheta^{-1}s_\zeta,\qquad
 D_x\Xi_\vartheta=\begin{pmatrix}b&\mathfrak c\\0&1\end{pmatrix}.
\]
By \eqref{assum. for mathcal T} and the field estimates above,
\(b^{-1}\) and \(\mathcal T_\vartheta^{-1}s_\zeta^{-1}\) are uniformly
bounded at width \(r\). By \eqref{eq:field-coefficients-general} and
the product estimate \eqref{eq:parameter-product}, for $\zeta,\hat\zeta\in\{0,\eta_1,\eta_2\}$,
\begin{equation}\label{est. ell. coef. mathscr E_zeta}
 \|\mathscr C_\zeta-\mathscr C_{\widehat\zeta}\|_r^{q,\gamma}
 +\|\mathfrak s_\zeta-\mathfrak s_{\widehat\zeta}\|_r^{q,\gamma}
 \lesssim
 \|\mathcal T_\vartheta^{-1}
       \nabla_x(\zeta-\widehat\zeta)\|_r^{q,\gamma}.
\end{equation}
For \(0<\rho\le r\), applying \eqref{eq:elliptic-inverse-difference}, \eqref{eq:matrix-action}, \eqref{est. ell. coef. mathscr E_zeta},
and
\[
 \mathcal T_\vartheta^{-1}(L_\zeta^{-1}-L_{\widehat\zeta}^{-1})h
 =(\mathscr E_\zeta^{-1}-\mathscr E_{\widehat\zeta}^{-1})
       (b^{-1}\mathcal T_\vartheta^{-1}h),
\]
we obtain
\[
 \|\mathcal T_\vartheta^{-1}
        (L_\zeta^{-1}-L_{\widehat\zeta}^{-1})h\|_\rho^{q,\gamma}
 \lesssim
 \|\mathcal T_\vartheta^{-1}
        \nabla_x(\zeta-\widehat\zeta)\|_r^{q,\gamma}
 \|\mathcal T_\vartheta^{-1}h\|_\rho^{q,\gamma}.
\]
By \(L_\zeta 1=\mu s_\zeta\) and \eqref{eq:field-vectorfield-general},
\[
 \beta^{-1}a_\zeta
 =L_\zeta^{-1}(1-s_\zeta)
 =(L_\zeta^{-1}-A_\mu^{-1})1 .
\]
Thus the same inverse difference estimate with \(h=1\) controls
\(\beta^{-1}(a_\zeta-a_{\widehat\zeta})\) in the pulled-back norm.
Using \eqref{eq:parameter-product} for multiplication by this
coefficient, and taking the pairs \((\eta_m,0)\) and
\((\eta_2,\eta_1)\), respectively, we obtain
\begin{equation}\label{est. L_{eta_m}^{-1}-A_mu^{-1}-beta^{-1}a_{eta_m}}
\begin{aligned}
 &\|\mathcal T_\vartheta^{-1}
    (L_{\eta_m}^{-1}-A_\mu^{-1}-\beta^{-1}a_{\eta_m})h
   \|_\rho^{q,\gamma}
 \lesssim \varepsilon\|\mathcal T_\vartheta^{-1}h\|_\rho^{q,\gamma},
 \qquad m=1,2,\\
 &\|\mathcal T_\vartheta^{-1}
    [L_{\eta_2}^{-1}-L_{\eta_1}^{-1}
       -\beta^{-1}(a_{\eta_2}-a_{\eta_1})]h\|_\rho^{q,\gamma}
 \lesssim \varepsilon(H_0+H_1)
       \|\mathcal T_\vartheta^{-1}h\|_\rho^{q,\gamma}.
\end{aligned}
\end{equation}

\noindent\textbf{Estimate for \(\nabla_\eta\mathcal{K}(\eta)-A_\mu^{-1}\eta\).}
By \eqref{eq:elliptic-inverse-bound}, \eqref{bounds for phy. field} and \eqref{est. ell. coef. mathscr E_zeta},
\(\mathscr E_{\eta_m}^{-1}-A_\mu^{-1}\) is uniformly bounded on
\(\mathcal W_\rho^{q,\gamma}\) for \(0<\rho\le r\). Since
\(A_\mu^{-1}\) is bounded on the same space and
\(\mathcal T_\vartheta^{-1}L_{\eta_m}^{-1}\mathcal T_\vartheta
=\mathscr E_{\eta_m}^{-1}b^{-1}\), we have
\[
 \|\mathcal T_\vartheta^{-1}L_{\eta_m}^{-1}h\|_\rho^{q,\gamma}
 \lesssim
 \|(\mathscr E_{\eta_m}^{-1}-A_\mu^{-1})b^{-1}\mathcal T_\vartheta^{-1}h\|_\rho^{q,\gamma}
 +\|A_\mu^{-1}b^{-1}\mathcal T_\vartheta^{-1}h\|_\rho^{q,\gamma}
 \lesssim
 \|\mathcal T_\vartheta^{-1}h\|_\rho^{q,\gamma}.
\]
By \eqref{eq:field-vectorfield-general},
\[
 \nabla_\eta\mathcal{K}(\eta_m)-A_\mu^{-1}\eta_m
 =(L_{\eta_m}^{-1}-A_\mu^{-1})\eta_m
   +L_{\eta_m}^{-1}\bigl((s_{\eta_m}-1)\eta_m\bigr).
\]
Hence by \eqref{bounds for phy. field} and \eqref{est. ell. coef. mathscr E_zeta}, we conclude that
\begin{equation}\label{est. p_{eta_m}-A_mu^{-1}eta_m}
\begin{aligned}
 &\|\mathcal T_\vartheta^{-1}
      (\nabla_\eta\mathcal{K}(\eta_m)-A_\mu^{-1}\eta_m)\|_\rho^{q,\gamma}
 \lesssim \varepsilon^2,\qquad m=1,2,\\
 &\|\mathcal T_\vartheta^{-1}
      [\nabla_\eta\mathcal{K}(\eta_2)-\nabla_\eta\mathcal{K}(\eta_1)-A_\mu^{-1}(\eta_2-\eta_1)]
   \|_\rho^{q,\gamma}
 \lesssim \varepsilon^2(H_0+H_1).
\end{aligned}
\end{equation}
Finally, \eqref{eq:P-hessian-pullback-difference} follows from \eqref{eq:P-hessian-exact}, \eqref{abs. & diff. bou. for D mathscr A_xi and adjoint}, \eqref{est. L_{eta_m}^{-1}-A_mu^{-1}-beta^{-1}a_{eta_m}}, and \eqref{est. p_{eta_m}-A_mu^{-1}eta_m}.
\end{proof}

\subsection{The isotropic correction}\label{The isotropic correction}
The symplectic form and its primitive are
\begin{equation}\label{eq:form}
 \mathbb W=\sum_{k=1}^{\nu}\mathrm d\theta_k\wedge\mathrm d I_k
                 +\mathbb W_\perp,\qquad
\Lambda_{(\theta,I,w)}(\hat\theta,\hat I,\hat w)
=-I\cdot\hat\theta
+\frac{1}{2\beta}\left\langle\partial_{x_1}^{-1}w,\hat w\right\rangle_{L_x^2},
 \qquad \mathrm d\Lambda=\mathbb W.
\end{equation}
The pullback of the symplectic form is the two-form
\begin{equation}\label{eq:isotropy-form}
 A:=i^*\mathbb W=\sum_{k<l}A_{kl}\,\mathrm d\varphi_k\wedge\mathrm d\varphi_l.
\end{equation}
Its coefficients and the coefficients of the pulled-back primitive are
\begin{equation}\label{eq:isotropy-coefficients}
 \begin{gathered}
 A_{kl}=\mathbb W(\partial_k i,\partial_l i)
       =\partial_k(i^*\Lambda)_l-\partial_l(i^*\Lambda)_k,\\
 (i^*\Lambda)_k=-I\cdot\partial_{\varphi_k}\theta
                          +\tfrac12\mathbb W_\perp(w,\partial_{\varphi_k}w).
 \end{gathered}
\end{equation}
Isotropy means \(A_{kl}=0\) for every \(k,l\) and it is the
closedness of \(i^*\Lambda\). 

Subtracting a constant one-form and a gradient does not change
an exterior derivative. We remove these two parts from
\(i^*\Lambda\), and use the remaining zero-mean divergence-free
part to correct the action. Define
\begin{equation}\label{eq:isocorrection}
 \mathfrak I=\mathcal P_\varphi(i^*\Lambda),\qquad
 I_\delta-I=(D_\varphi\theta)^{-T}\mathfrak I,\qquad
 i_\delta=(\theta,I_\delta,w),
\end{equation}
where $\mathcal{P}_\varphi$ is the Leray projection
\begin{equation}\label{eq:divergence-free-projection}
 \mathcal P_\varphi v=v-\langle v\rangle
       -\nabla_\varphi\Delta_\varphi^{-1}\operatorname{div}_\varphi v,
\end{equation}
denotes the divergence-free projection. Since
\((I_\delta-I)\cdot\mathrm d\theta=\mathfrak I\cdot\mathrm d\varphi\),
\begin{equation}\label{eq:corrected-primitive}
 i_\delta^*\Lambda=i^*\Lambda-\mathcal P_\varphi(i^*\Lambda).
\end{equation}
Thus the corrected primitive keeps exactly the closed part of
the original primitive.

\begin{lemma}\label{lem:isocorrection}
The torus \(i_\delta\) in \eqref{eq:isocorrection} is isotropic. We have
\begin{equation}\label{eq:correction-transport}
 \mathfrak I=D_\omega^{-1}\mathcal P_\varphi
       \left[\mathbb W(Z,\partial_{\varphi_k}i)_{k=1}^{\nu}\right]
\end{equation}
and the corrected defect \(Z_\delta:=\mathcal F(i_\delta,\alpha)\) is
\begin{equation}\label{eq:corrected-defect-identity}
 Z_\delta-Z=(0,D_\omega(I_\delta-I),0)
    -\int_0^1DX_P(i+t(i_\delta-i))[i_\delta-i]\,\mathrm dt.
\end{equation}
When \(i=i_0\), we have \(i_\delta=i_0\) and
\(\mathfrak I_0:=\mathfrak I(i_0)=0\),
\(Z_{\delta,0}:=\mathcal F(i_{\delta,0},\alpha)=Z_0\).
\end{lemma}
\begin{proof}
Equation~\eqref{eq:corrected-primitive} proves isotropy. It also proves that an already isotropic torus is unchanged
since a closed periodic one-form has only its constant and gradient parts, namely
\(\mathcal P_\varphi(i^*\Lambda)=0\) for isotropic \(i\).
We next relate the correction to the invariance error \(Z=\mathcal F(i,\alpha)\).
By the definition \eqref{eq:isocorrection},
\[
 D_\omega\mathfrak I=D_\omega\mathcal P_\varphi(i^*\Lambda)
       =\mathcal P_\varphi D_\omega(i^*\Lambda).
\]
By the definition \eqref{eq:isotropy-coefficients} of the one-form,
\[
 \begin{aligned}
 D_\omega(i^*\Lambda)_k={}&-D_\omega I\cdot\partial_{\varphi_k}\theta
       -I\cdot\partial_{\varphi_k}D_\omega\theta
       +\tfrac12\mathbb W_\perp(D_\omega w,\partial_{\varphi_k}w)
       +\tfrac12\mathbb W_\perp(w,\partial_{\varphi_k}D_\omega w)\\
 ={}&\partial_{\varphi_k}\left(-I\cdot D_\omega\theta
       +\tfrac12\mathbb W_\perp(w,D_\omega w)\right)
       +D_\omega\theta\cdot\partial_{\varphi_k}I
       -D_\omega I\cdot\partial_{\varphi_k}\theta\\
 &+\mathbb W_\perp(D_\omega w,\partial_{\varphi_k}w)\\
 ={}&\partial_{\varphi_k}\left(-I\cdot D_\omega\theta
       +\tfrac12\mathbb W_\perp(w,D_\omega w)\right)
       +\mathbb W(D_\omega i,\partial_{\varphi_k}i).
 \end{aligned}
\]
Since \(D_\omega i=X_{H_\alpha}(i)+Z\) and
\(\mathbb W(X_{H_\alpha},\cdot)=\mathrm dH_\alpha\), we have
\[
 \mathbb W(D_\omega i,\partial_{\varphi_k}i)
       =\mathbb W(X_{H_\alpha}+Z,\partial_{\varphi_k}i)
       =\partial_{\varphi_k}(H_\alpha\circ i)
        +\mathbb W(Z,\partial_{\varphi_k}i).
\]
Therefore
\[
 D_\omega(i^*\Lambda)_k
       =\partial_{\varphi_k}\left(-I\cdot D_\omega\theta
        +\tfrac12\mathbb W_\perp(w,D_\omega w)+H_\alpha\circ i\right)
        +\mathbb W(Z,\partial_{\varphi_k}i).
\]
Note that \(\langle\mathfrak I\rangle_\varphi=0\) by \eqref{eq:divergence-free-projection}.
Applying the divergence-free projection gives \eqref{eq:correction-transport}.
Equation~\eqref{eq:corrected-defect-identity} follows from the definition
\(Z_\delta:=\mathcal F(i_\delta,\alpha)\) and \eqref{eq:isocorrection}.
\end{proof}

\paragraph{A symplectic chart around the corrected torus.}
We seek symplectic coordinates in which the corrected torus becomes \(y=z=0\). Define
\begin{equation}\label{eq:Q}
 Qz:=-\left(\mathbb W_\perp(\partial_{\varphi_k}w,z)\right)_{k=1}^{\nu}
       =(\partial_\varphi w)^*\mathcal J_0^{-1}z.
\end{equation}
The required compensating action shift is \((D_\psi\theta)^{-T}Qz\). Thus set
\begin{equation}\label{eq:G}
 G_\delta(\psi,y,z)
 =\left(\theta(\psi),\
 I_\delta(\psi)+(D_\psi\theta)^{-T}(y+Qz),\
 w(\psi)+z\right).
\end{equation}
\begin{lemma}\label{lem:chart}
The map \(G_\delta\) is symplectic and sends the torus \((\psi,0,0)\) to \(i_\delta\).
Its derivative at \((\psi,0,0)\) is
\begin{equation}\label{eq:V}
 V=DG_\delta(\psi,0,0)=
 \begin{pmatrix}
 D_\psi\theta&0&0\\
 D_\psi I_\delta&(D_\psi\theta)^{-T}
                         &(D_\psi\theta)^{-T}Q\\
 D_\psi w&0&\operatorname{Id}_{\mathcal H_{\mathbb S}^\perp}
 \end{pmatrix}.
\end{equation}
For \(u=(u_\theta,u_I,u_w)\), the inverse \(V^{-1}u=(\psi,y,z)\) is
\begin{equation}\label{eq:Vinverse}
 \begin{gathered}
 \psi=(D_\varphi\theta)^{-1}u_\theta,\qquad
 z=u_w-(D_\varphi w)\psi,\\
 y=(D_\varphi\theta)^T(u_I-(D_\varphi I_\delta)\psi)-Qz.
 \end{gathered}
\end{equation}
For \(h_j=(p_j,y_j,z_j), j=1,2\), 
\begin{equation}\label{D^2G}
D^2G_\delta(\psi,0,0)[h_1,h_2]
=
\begin{pmatrix}
D_\psi^2\theta[p_1,p_2]\\[4pt]
\begin{aligned}
&D_\psi^2 I_\delta[p_1,p_2]\\
&\quad+D_\psi\!\left[(D_\psi\theta)^{-T}(y_2+Qz_2)\right][p_1]\\
&\quad+D_\psi\!\left[(D_\psi\theta)^{-T}(y_1+Qz_1)\right][p_2]
\end{aligned}\\[4pt]
D_\psi^2w[p_1,p_2]
\end{pmatrix}.
\end{equation}
When \(i=i_0\), we have \(G_\delta=\operatorname{Id}\).
\end{lemma}
\begin{proof}
By \eqref{eq:G}, the value at \((\psi,0,0)\) is \(i_\delta(\psi)\).
By \eqref{eq:form} and \eqref{eq:Q}, one has
\[
 \begin{aligned}
 G_\delta^*\mathbb W={}&\sum_k\mathrm d\theta_k\wedge\mathrm d(I_\delta)_k
       +\sum_k\mathrm d\psi_k\wedge\mathrm dy_k
       +\sum_k\mathrm d\psi_k\wedge\mathrm d(Qz)_k\\
 &-\mathrm i\sum_{j\in\mathbb S_+^\perp}\frac1{\beta j_1}
       \bigl(\mathrm dw_j+\mathrm dz_j\bigr)\wedge
       \bigl(\mathrm dw_{-j}+\mathrm dz_{-j}\bigr)\\
 ={}&\sum_k\mathrm d\psi_k\wedge\mathrm dy_k
       -\mathrm i\sum_{j\in\mathbb S_+^\perp}\frac1{\beta j_1}
       \mathrm dz_j\wedge\mathrm dz_{-j}
       +\sum_k\mathrm d\theta_k\wedge\mathrm d(I_\delta)_k\\
 &-\mathrm i\sum_{j\in\mathbb S_+^\perp}\frac1{\beta j_1}
       \mathrm dw_j\wedge\mathrm dw_{-j}\\
 ={}&\sum_k\mathrm d\psi_k\wedge\mathrm dy_k
       -\mathrm i\sum_{j\in\mathbb S_+^\perp}\frac1{\beta j_1}
       \mathrm dz_j\wedge\mathrm dz_{-j}+i_\delta^*\mathbb W\\
 ={}&\sum_k\mathrm d\psi_k\wedge\mathrm dy_k
       -\mathrm i\sum_{j\in\mathbb S_+^\perp}\frac1{\beta j_1}
       \mathrm dz_j\wedge\mathrm dz_{-j},
 \end{aligned}
\]
since \(i_\delta\) is isotropic. This proves symplecticity.
Differentiating \eqref{eq:G} at \(y=z=0\) gives \eqref{eq:V}, \eqref{eq:Vinverse} and \eqref{D^2G}.
\end{proof}

\paragraph{The triangular system.}
Let \(K_\alpha=H_\alpha\circ G_\delta\). Expand at \(y=z=0\):
\begin{equation}\label{eq:Kexp}
 \begin{aligned}
 K_\alpha(\psi,y,z)
 ={}&K_{00}(\psi)+K_{10}(\psi)\cdot y
       +\langle K_{01}(\psi),z\rangle_{L_x^2}
       +\tfrac12 y\cdot K_{20}(\psi)y\\
 &+\langle K_{11}(\psi)y,z\rangle_{L_x^2}
       +\tfrac12\langle K_{02}(\psi)z,z\rangle_{L_x^2}
       +O((|y|+\|z\|)^3).
 \end{aligned}
\end{equation}
Here \(K_{20}=K_{20}^T\), \(K_{02}=K_{02}^*\), and
\(K_{11}:\mathbb R^\nu\to\mathcal H_{\mathbb S}^\perp\).
The Hamilton equations in this chart are
\(\dot\psi=\partial_yK_\alpha\),
\(\dot y=-\partial_\psi K_\alpha\), and
\(\dot z=\mathcal J_0\nabla_zK_\alpha\). Thus the transformed defect is
\begin{equation}\label{eq:ZK}
 Z_K:=D_\omega i_0-X_{K_\alpha}(i_0)
   =(\omega-K_{10},\partial_\psi K_{00},-\mathcal J_0K_{01}),
 \qquad \mathcal F(i_\delta,\alpha)=VZ_K.
\end{equation}
Thus \(Z_K=V^{-1}Z_\delta\). The complete linearization of the \(K_\alpha\) invariance
equation at \(i_0\), in the direction \((p,y,z,\mathrm{a})\), is
\begin{equation}\label{eq:K-linearization}
 \begin{pmatrix}
 D_\omega p-(D_\psi K_{10})p-K_{20}y-K_{11}^*z-(\partial_\alpha K_{10})\mathrm{a}\\
 D_\omega y+(D_\psi^2K_{00})p+(D_\psi K_{10})^Ty
               +(D_\psi K_{01})^*z+(D_\psi\partial_\alpha K_{00})\mathrm{a}\\
 (D_\omega-\mathcal J_0K_{02})z-\mathcal J_0K_{11}y-\mathcal J_0(D_\psi K_{01})p
                                      -\mathcal J_0(\partial_\alpha K_{01})\mathrm{a}
 \end{pmatrix}.
\end{equation}
Note that at an exact invariant torus, \(Z_K=0\), hence
\[
 K_{10}=\omega,\qquad D_\psi K_{00}=0,\qquad K_{01}=0,
\]
so all terms containing \(D_\psi K_{10}\),
\(D_\psi^2K_{00}\), or \(D_\psi K_{01}\) disappear from
\eqref{eq:K-linearization}. At an approximate torus these
coefficients are derivatives of the defect. More precisely, we have the following result.

\begin{lemma}\label{lem:chart-Hessian-blocks}
The Hessian of the Hamiltonian \(K_\alpha=H_\alpha\circ G_\delta\) at \((\psi,0,0)\)
has the following explicit formulas:
\begin{equation}\label{eq:chart-defect-coefficients}
 \begin{aligned}
 \omega-K_{10}&=(D_\psi\theta)^{-1}(Z_\delta)_\theta,\\
 D_\psi K_{00}&=(D_\psi\theta)^T(Z_\delta)_I
       -(D_\psi I_\delta)^T(Z_\delta)_\theta-Q(Z_\delta)_w,\\
 K_{01}&=-\mathcal J_0^{-1}\left[(Z_\delta)_w
       -(D_\psi w)(D_\psi\theta)^{-1}(Z_\delta)_\theta\right],
 \end{aligned}
\end{equation}
and
\begin{equation}\label{eq:bridge-Hessian-blocks}
 \begin{aligned}
 K_{20}&=(D_\psi\theta)^{-1}P_{II}(i_\delta)(D_\psi\theta)^{-T},\\
 K_{11}&=P_{wI}(i_\delta)(D_\psi\theta)^{-T}+Q^*K_{20},\\
 K_{11}^*&=(D_\psi\theta)^{-1}P_{Iw}(i_\delta)+K_{20}Q.
 \end{aligned}
\end{equation}
When \(i=i_0\), we have the estimate
\begin{equation}\label{eq:chart-defect-initial}
 \|K_{10}(i_0)-\omega\|_{r_0}^{q,\gamma}
       +\|D_\psi K_{00}(i_0)\|_{r_0}^{q,\gamma}
       +\|K_{01}(i_0)\|_{r_0}^{q,\gamma}
       \lesssim\|Z_0\|_{r_0}^{q,\gamma},
\end{equation}
and for \(0<\rho\le r_0\),
\begin{equation}\label{eq:bridge-coupling-bound}
 \begin{gathered}
 \|K_{20}(i_0)y\|_\rho^{q,\gamma}
       +\|\mathcal J_0 K_{11}(i_0)y\|_\rho^{q,\gamma}
       \lesssim\varepsilon\|y\|_\rho^{q,\gamma},\\
 \|K_{11}^*(i_0)z\|_\rho^{q,\gamma}
       \lesssim\varepsilon\|z\|_\rho^{q,\gamma}.
 \end{gathered}
\end{equation}
\end{lemma}
\begin{proof}
Equation~\eqref{eq:chart-defect-coefficients} follows directly from \eqref{eq:ZK} and \eqref{eq:V}.
By \eqref{eq:G}, we have
\[
 \partial_yK_\alpha(\widehat i)
       =\partial_y(H_\alpha\circ G_\delta)(\widehat i)
       =(D_\psi\theta)^{-1}\partial_IH_\alpha(G_\delta(\widehat i)),
\]
and
\[
 \begin{aligned}
 \nabla_zK_\alpha(\widehat i)[h]
 &=\partial_z(H_\alpha\circ G_\delta)(\widehat i)[h]\\
 &=\partial_IH_\alpha(G_\delta(\widehat i))\cdot(D_\psi\theta)^{-T}Qh
       +\langle\nabla_wH_\alpha(G_\delta(\widehat i)),h\rangle_{L_x^2}\\
 &=\left\langle\nabla_wH_\alpha(G_\delta(\widehat i))
       +Q^*(D_\psi\theta)^{-1}\partial_IH_\alpha(G_\delta(\widehat i)),h\right\rangle_{L_x^2}.
 \end{aligned}
\]
Note that, by \eqref{eq:Halpha},
\[
 \partial_\theta H_\alpha(i_\delta)=\partial_\theta P(i_\delta),\qquad
 \partial_IH_\alpha(i_\delta)=\alpha+\partial_IP(i_\delta),\qquad
 \nabla_wH_\alpha(i_\delta)=A_\mu^{-1}w+\nabla_wP(i_\delta),
\]
so we have
\[
 K_{20}:=\left.\partial_y(\partial_yK_\alpha)\right|_{(\psi,0,0)}
       =(D_\psi\theta)^{-1}P_{II}(i_\delta)(D_\psi\theta)^{-T},
\]
and
\[
 \begin{aligned}
 K_{11}&:=\left.\partial_y(\nabla_zK_\alpha)\right|_{(\psi,0,0)}\\
 &=P_{wI}(i_\delta)(D_\psi\theta)^{-T}
       +Q^*(D_\psi\theta)^{-1}P_{II}(i_\delta)(D_\psi\theta)^{-T}\\
 &=P_{wI}(i_\delta)(D_\psi\theta)^{-T}+Q^*K_{20}.
 \end{aligned}
\]
The estimate \eqref{eq:bridge-coupling-bound} follows from Lemma~\ref{lem:P-estimates}.
\end{proof}

By Lemma~\ref{lem:chart-Hessian-blocks}, we retain the remaining triangular structure
and put precisely these defect-dependent terms in the error.
To obtain an approximate right inverse of the linearization \eqref{eq:K-linearization},
it is sufficient to consider the triangular system with its ``normal operator'' defined by
\begin{equation}\label{eq:D}
 \mathcal N=D_\omega-\mathcal J_0K_{02},\qquad
 \mathbb D(p,y,z,\mathrm{a})=
 \begin{pmatrix}
 D_\omega p-K_{20}y-K_{11}^*z-(\partial_\alpha K_{10}) \mathrm{a}\\
 D_\omega y+(D_\psi\partial_\alpha K_{00})\mathrm{a}\\
 \mathcal Nz-\mathcal J_0K_{11}y+(-\mathcal J_0\partial_\alpha K_{01})\mathrm{a}
 \end{pmatrix}.
\end{equation}
Here, by \eqref{eq:chart-defect-coefficients},
\begin{equation}\label{eq:counterterm-coefficients}
 \partial_\alpha K_{10}=(D_\varphi\theta)^{-1},\qquad
 D_\psi\partial_\alpha K_{00}=(D_\varphi I_\delta)^T,\qquad
 -\mathcal J_0\partial_\alpha K_{01}=(D_\varphi w)(D_\varphi\theta)^{-1}.
\end{equation}
The following proposition gives the exact relation between \(\mathbb D\) and the original linearization \eqref{eq:fullL}.

\begin{proposition}[Relation with the full derivative]\label{prop:factorization}
At the original approximate embedding, let
\(\widehat V=\operatorname{diag}(V,\operatorname{Id}_{\mathbb R^\nu})\).
Then
\begin{equation}\label{eq:factorization}
 \mathcal L(i,\alpha)=V\mathbb D\widehat V^{-1}+\mathcal E.
\end{equation}
The error is
\(\mathcal E=\mathcal E^{(0)}+\mathcal E^{(1)}+V\mathcal R_Z\widehat V^{-1}\), where
\begin{equation}\label{eq:error-terms}
 \begin{aligned}
 \mathcal E^{(0)}&=\mathcal L(i,\alpha)-\mathcal L(i_\delta,\alpha),\\
 \mathcal E^{(1)}[u,\mathrm{a}]&=D^2G_\delta(i_0)[V^{-1}u,Z_K],\\
 \mathcal R_Z[p,y,z,\mathrm{a}]&=
 \begin{pmatrix}
 -(D_\psi K_{10})p\\
 (D_\psi^2K_{00})p+(D_\psi K_{10})^Ty+(D_\psi K_{01})^*z\\
 -\mathcal J_0(D_\psi K_{01})p
 \end{pmatrix}.
 \end{aligned}
\end{equation}
When \(i=i_0\), we have \(\mathcal E_0:=\mathcal E(i_0,\alpha_0)=\mathcal R_{Z_0}\), satisfying
\begin{equation}\label{eq:full-error-bound}
 \|\mathcal E_0[u,\mathrm{a}]\|_\rho^{q,\gamma}
       \lesssim\sigma^{-1}\|Z_0\|_{r_0}^{q,\gamma}\|u\|_\rho^{q,\gamma},
       \qquad 0<\rho\le r_0-\sigma.
\end{equation}
\end{proposition}
\begin{proof}
There are two changes to track: replacing \(i\) by \(i_\delta\), and passing from the original coordinates
to the chart. We first establish the relation for the corrected embedding. For any embedding
\(\widehat i\) in the fixed chart, symplecticity gives
\(X_{H_\alpha}(G_\delta(\widehat i))=DG_\delta(\widehat i)X_{K_\alpha}(\widehat i)\).
The chain rule for \(D_\omega\) consequently yields
\begin{equation}\label{eq:chart-invariance-identity}
 \mathcal F(G_\delta(\widehat i),\alpha)
       =DG_\delta(\widehat i)\bigl(D_\omega\widehat i-X_{K_\alpha}(\widehat i)\bigr).
\end{equation}
Differentiating \eqref{eq:chart-invariance-identity} at \(i_0=(\varphi,0,0)\) gives
\begin{equation}\label{eq:chart-linearization-identity}
 \begin{aligned}
 \mathcal L(i_\delta,\alpha)[V(p,y,z),\mathrm{a}]
 ={}&V\left[D_\omega(p,y,z)-DX_{K_\alpha}(i_0)(p,y,z)
        -\partial_\alpha X_{K_\alpha}(i_0)\mathrm{a}\right]\\
 &+D^2G_\delta(i_0)[(p,y,z),Z_K].
 \end{aligned}
\end{equation}
The first bracket on the right-hand side is exactly the \(K_\alpha\)-system linearization
\eqref{eq:K-linearization}, namely \(\mathbb D+\mathcal R_Z\).
Compose \eqref{eq:chart-linearization-identity} with \(\widehat V^{-1}\). This proves
\[
 \mathcal L(i_\delta,\alpha)
       =V(\mathbb D+\mathcal R_Z)\widehat V^{-1}+\mathcal E^{(1)}.
\]
Adding \(\mathcal L(i,\alpha)-\mathcal L(i_\delta,\alpha)\) gives \eqref{eq:factorization}.
\end{proof}

\subsection{The operator in the normal direction}
\label{subsec:explicit-normal}
In this subsection, we derive an explicit form of the normal operator given in \eqref{eq:D}.
The physical beatified field of the corrected torus is
\begin{equation}\label{eq:physical-torus}
 T_\delta(\varphi,x):=\varepsilon A_\xi(i_\delta)
 =\varepsilon\left[
 2\sum_{k=1}^{\nu}
 \sqrt{\beta(\jmath_k)_1(\xi_k+I_{\delta,k}(\varphi))}
 \sin(\theta_k(\varphi)+\jmath_k\cdot x)+w(\varphi,x)\right].
\end{equation}
\begin{lemma}[Normal operator]
\label{lem:explicit-normal-estimates}
The normal Hessian in \eqref{eq:D} is
\begin{equation}\label{eq:normal-hessian-finite-rank}
 \begin{aligned}
 K_{02}
 &=\Pi_{\mathbb S}^{\perp}
       \partial_\eta\nabla_\eta\mathcal K(T_\delta)
       \Pi_{\mathbb S}^{\perp}+\mathscr R_\delta,\\
 \mathscr R_\delta
 &=P_{wI}(D_\varphi\theta)^{-T}Q
       +Q^*(D_\varphi\theta)^{-1}P_{Iw}\\
 &\quad+Q^*(D_\varphi\theta)^{-1}P_{II}
                         (D_\varphi\theta)^{-T}Q.
 \end{aligned}
\end{equation}
The Hessian blocks of \(H_\alpha\) are evaluated at \(i_\delta\), and \(Q\) is defined in \eqref{eq:Q}.
The correction \(\mathscr R_\delta\) has finite spatial rank and takes the form
\[
 \mathscr R_\delta h=\sum_{k=1}^{2\nu}\langle h,g_k\rangle_{L^2_x}\chi_k,
\]
with defining vectors
\begin{equation}\label{eq:normal-finite-rank-vectors}
 \begin{gathered}
 g_k:=Q^*(D_\varphi\theta)^{-1}e_k,\qquad
 \chi_k:=P_{wI}e_k+\sum_{l=1}^{\nu}g_l(P_{II})_{lk},\\
 g_{\nu+k}:=P_{wI}e_k,\qquad \chi_{\nu+k}:=g_k,\qquad 1\le k\le\nu.
 \end{gathered}
\end{equation}
The normal operator \(\mathcal N(i,\alpha)\) of \eqref{eq:D} is
\begin{equation}\label{eq:normal-operator-final}
 \mathcal N=\Pi_{\mathbb S}^{\perp}
       [D_\omega+\partial_1(a_\delta\,\cdot)-\beta\partial_1L_\delta^{-1}]
       \Pi_{\mathbb S}^{\perp}+\mathscr F_\delta,
\end{equation}
where
\begin{equation}\label{eq:normal-elliptic-coefficients}
 \begin{gathered}
 a_\delta:=L_\delta^{-1}\partial_2T_\delta,\qquad
 L_\delta^{-1}:=(-\nabla_x\cdot\mathscr A_\delta\nabla_x+\mu s_\delta)^{-1},\\
 s_\delta=1-\beta^{-1}\partial_2T_\delta,\qquad
 \mathscr A_\delta=
 \begin{pmatrix}
 s_\delta&\beta^{-1}\partial_1T_\delta\\
 \beta^{-1}\partial_1T_\delta&
 \dfrac{1+\beta^{-2}(\partial_1T_\delta)^2}{s_\delta}
 \end{pmatrix},\\
 \mathscr F_\delta=-\beta\partial_1\mathscr R_\delta,\qquad
 \mathscr F_\delta h=-\sum_{k=1}^{2\nu}\langle h,g_k\rangle_{L^2_x}\beta\partial_1\chi_k.
 \end{gathered}
\end{equation}
When \(i=i_0\), we have \(\mathscr F_{\delta,0}:=\mathscr F_\delta(i_0,\alpha_0)=0\) and the transport and elliptic coefficients
\(a_{\delta,0}:=a_\delta(i_0)\), \(\mathscr A_{\delta,0}:=\mathscr A_\delta(i_0)\),
\(s_{\delta,0}:=s_\delta(i_0)\), \(L_{\delta,0}:=L_\delta(i_0)\) satisfy
\begin{equation}\label{eq:normal-coefficient-bounds}
 \|a_{\delta,0}\|_{r_0}^{q,\gamma}
       +\|\mathscr A_{\delta,0}-I\|_{r_0}^{q,\gamma}
       +\|s_{\delta,0}-1\|_{r_0}^{q,\gamma}\lesssim\varepsilon,
\end{equation}
and
\begin{equation}\label{eq:normal-elliptic-initial}
 |\nabla_x(L_{\delta,0}^{-1}-A_\mu^{-1})|_{-1,r_0}^{q,\gamma}
       \lesssim\varepsilon.
\end{equation}
\end{lemma}
\begin{proof}
For normal vectors \(h,k\), one has
\[
 \langle H_{ww}(i_\delta)h,k\rangle_{L_x^2}
       =\langle\partial_\eta\nabla_\eta\mathcal K(T_\delta)[h],k\rangle_{L_x^2},
\]
or
\begin{equation}\label{eq:normal-Hww}
 H_{ww}(i_\delta)=\Pi_{\mathbb S}^{\perp}
       \partial_\eta\nabla_\eta\mathcal K(T_\delta)\Pi_{\mathbb S}^{\perp}.
\end{equation}
Differentiating \(K_\alpha=H_\alpha\circ G_\delta\) at \((\psi,0,0)\) twice in the normal direction consequently gives
\[
 \begin{aligned}
 \langle K_{02}h,k\rangle_{L_x^2}
 ={}&\langle H_{ww}h,k\rangle_{L_x^2}
       +\langle H_{wI}(D_\varphi\theta)^{-T}Qh,k\rangle_{L_x^2}\\
 &+\bigl(H_{Iw}h\bigr)\cdot(D_\varphi\theta)^{-T}Qk\\
 &+\bigl(H_{II}(D_\varphi\theta)^{-T}Qh\bigr)
                         \cdot(D_\varphi\theta)^{-T}Qk,
 \end{aligned}
\]
which proves \eqref{eq:normal-hessian-finite-rank}. Next, we prove that \(\mathscr R_\delta\) has finite rank.
For \(1\le k\le\nu\), set
\begin{equation}\label{eq:normal-finite-rank-auxiliary}
 g_k=Q^*(D_\varphi\theta)^{-1}e_k,\qquad v_k=H_{wI}e_k.
\end{equation}
Since \(H_{Iw}=H_{wI}^*\), we obtain
\[
 \mathscr R_\delta h
 =\sum_{k=1}^{\nu}\langle h,g_k\rangle_{L^2_x}v_k
  +\sum_{k=1}^{\nu}\langle h,v_k\rangle_{L^2_x}g_k
  +\sum_{k,l=1}^{\nu}(H_{II})_{lk}\langle h,g_k\rangle_{L^2_x}g_l.
\]
This proves \eqref{eq:normal-finite-rank-vectors}.
By \eqref{eq:D}, \(\mathcal J_0=\beta\partial_1\), and \eqref{eq:normal-Hww},
\[
 \mathcal N=D_\omega-\beta\partial_1K_{02}
       =D_\omega-\Pi_{\mathbb S}^\perp(\beta\partial_1
       \partial_\eta\nabla_\eta\mathcal K(T_\delta)+\beta\partial_1\mathscr R_\delta)\Pi_{\mathbb S}^\perp.
\]
Then \eqref{eq:normal-operator-final} follows from Lemma~\ref{lem:field-vectorfield-preliminary}
by taking \(\eta=T_\delta\). In the case \(i=i_0\), the field
\(T_{\delta,0}:=\varepsilon A_\xi(i_0)\) has finite Fourier support,
so \(\|\nabla_xT_{\delta,0}\|_{r_0}^{q,\gamma}\lesssim\varepsilon\),
and \eqref{eq:field-coefficient-bounds-general} implies
\eqref{eq:normal-coefficient-bounds} and \eqref{eq:normal-elliptic-initial}.
\end{proof}

\section{Transport straightening and KAM diagonalization}
\label{sec:normal-reducibility}

In this section, we consider the reducibility of a class of operators acting on the normal space
\(\mathcal H_{\mathbb S}^{\perp}\). The normal operator \eqref{eq:normal-operator-final} of
Section~\ref{sec:iteration} suggests that the class to be reduced is
\begin{equation}\label{eq:abstract-L}
 \begin{aligned}
 \mathscr N&=\Pi_{\mathbb S}^{\perp}\mathscr T\Pi_{\mathbb S}^{\perp}
       -\Pi_{\mathbb S}^{\perp}\beta\partial_1\mathscr E^{-1}\Pi_{\mathbb S}^{\perp}+\mathscr F,\\
 \mathscr T&=D_\omega+m(\lambda)\partial_1+\partial_1(a\,\cdot),\qquad
 \mathscr E=-\nabla_x\cdot\mathscr C\nabla_x+\mu \mathfrak s.
 \end{aligned}
\end{equation}
The term \(\mathscr F\) is a sum of integrals of finite-rank operators:
\begin{equation}\label{eq:abstract-smoothing-terms}
 \mathscr Fh=\sum_i\int_0^1\langle h,g_i(t)\rangle_{L_x^2}\chi_i(t)\,dt.
\end{equation}
Here \(m\) is constant in \((\varphi,x)\), \(a=a(\varphi,x)\) is the transport coefficient
 to be removed in the present application, \(\mathscr C(\varphi,x)\) is a \(2\times2\) matrix
 with \(\mathscr C^T=\mathscr C\), and \(\mathfrak s(\varphi,x)\) is scalar. These terms are assumed
 real Hamiltonian for \(\mathcal J_0\), reversible and momentum preserving, and defined
 at the analytic widths stated below. In particular, the transport coefficient is real, even
 and traveling. The parameter \(\lambda=(\omega,\mu)\) is assumed to be defined on a closed
 set \(\mathcal O\subseteq\mathcal P\).
In the next subsection, we first straighten \(\mathscr T\) on \(\mathcal H_0\) and then
 conjugate the whole operator \(\mathscr N\) on \(\mathcal H_{\mathbb S}^{\perp}\). This requires
 the symplectic correction for a composition operator introduced in Lemma~\ref{lem:normal-repair}
 and the conjugation properties of elliptic operators in Lemmas~\ref{lem:elliptic-inverse}
 and~\ref{lem:elliptic-column}. In Subsection~\ref{subsec:KAM}, we consider the KAM
 reducibility of another class of operators with a straightened transport part and a smoothing
 remainder on an analytic scale.

\subsection{Straightening the transport part}
\label{subsec:transport}
We use the change of variables \(\mathcal A_\alpha\) defined in \eqref{eq:density-map}
 to straighten the transport operator \(\mathscr T\) in \eqref{eq:abstract-L}. Its analytic
 width and inverse estimates are given in Lemma~\ref{prop:density-estimates}, and
 the displacement is chosen real, odd, and traveling in order to preserve the corresponding
 structures. The parameters for the straightening scheme are defined as
\begin{equation}\label{eq:transport-schedule}
 \begin{gathered}
 \tau>\nu-1,\qquad p>\tfrac32(\tau+1),\qquad \kappa=(q+1)\tau+q,\\
 N_0>0,\qquad N_n=N_0^{(3/2)^n},\qquad N_{-1}=1,\\
 \widetilde\sigma_n=\frac{\widetilde\sigma}{8}2^{-n},\qquad
 \widetilde r_0=\widetilde r,\qquad \widetilde r_{n+1}=\widetilde r_n-4\widetilde\sigma_n\quad(n\ge0).
 \end{gathered}
\end{equation}

\begin{proposition}[Analytic transport straightening]\label{prop:transport}
Fix the parameters in \eqref{eq:transport-schedule}. Let \(0<\widetilde\sigma\le1\) and
 \(3\widetilde\sigma<\widetilde r\). Choose \(N_0\) sufficiently large.
Assume \(|m|^{q,\gamma}\le\gamma/2\), and require the smallness condition
\begin{equation}\label{eq:transport-small}
 C\gamma^{-1}\widetilde\sigma^{-(\kappa+1)}N_0^p\|a\|_{\widetilde r}^{q,\gamma}\le c.
\end{equation}
Then there exist a parameter family \(m_\infty(\lambda)\) on \(\mathcal O\) and a real odd
 traveling displacement \(\alpha\) such that on
\begin{equation}\label{eq:transport-good}
 \mathcal G_{\mathrm{tr}}=\{\lambda\in\mathcal O:
 |(\omega+m_\infty(\lambda)\mathbf q)\cdot\ell|\ge2\gamma\langle\ell\rangle^{-\tau}
 \quad\text{for all }\ell\ne0\}
\end{equation}
one has
\begin{equation}\label{eq:straightening-equation}
 \begin{gathered}
 (D_\omega+m\partial_1)\alpha+a(1+\partial_1\alpha)=m_\infty-m,\\
 \mathcal A_\alpha^{-1}\mathscr T\mathcal A_\alpha=D_\omega+m_\infty\partial_1.
 \end{gathered}
\end{equation}
The following bounds hold on \(\mathcal G_{\mathrm{tr}}\):
\begin{align}
 \|\alpha\|_{\widetilde r-2\widetilde\sigma}^{q,\gamma}
 &\lesssim \gamma^{-1}\widetilde\sigma^{-\kappa}\|a\|_{\widetilde r}^{q,\gamma},\label{eq:alpha-bound}\\
 |m_\infty-m|^{q,\gamma}&\lesssim \|a\|_{\widetilde r}^{q,\gamma}.\label{eq:drift-bound}
\end{align}
On the indicated analytic spaces,
\begin{equation}\label{eq:pullback-bound}
 \|(\mathcal A_\alpha^{\pm1}-\operatorname{Id})h\|_{\widetilde r-3\widetilde\sigma}^{q,\gamma}
 \lesssim \gamma^{-1}\widetilde\sigma^{-(\kappa+1)}\|a\|_{\widetilde r}^{q,\gamma}\|h\|_{\widetilde r}^{q,\gamma}.
\end{equation}
The transformation is symplectic on \(\mathcal H_0\) and preserves reversibility and the
 traveling-wave structure.
\end{proposition}
We prove the proposition by an iteration lemma and a convergence lemma.

\begin{lemma}[Transport iteration]\label{lem:transport-iteration}
Under the assumptions of Proposition~\ref{prop:transport}, there are real \(m_n,a_n\) and
 displacements \(\alpha_{n-1}\) defined for \(\lambda\in\mathcal O\), \(n\ge1\), with
\[
 m_0=m,\quad a_0=a,\quad \mathscr T_n=D_\omega+\partial_1((m_n+a_n)\,\cdot),\quad
 \langle\alpha_{n-1}\rangle=0.
\]
The scalars \(m_n\), even traveling coefficients \(a_n\), and odd traveling displacements
 \(\alpha_{n-1}\) satisfy, for a fixed \(C_0\ge1\),
\begin{align}
 \|a_n\|_{\widetilde r_n}^{q,\gamma}&\le C_0\|a\|_{\widetilde r}^{q,\gamma}N_{n-1}^{-p}
 \quad(n\ge0),\label{eq:transport-envelope}\\
 |m_n-m_{n-1}|^{q,\gamma}&\lesssim \|a\|_{\widetilde r}^{q,\gamma}N_{n-2}^{-p},\quad
 \|\alpha_{n-1}\|_{\widetilde r_{n-1}-\widetilde\sigma_{n-1}}^{q,\gamma}
 \lesssim \gamma^{-1}\widetilde\sigma_{n-1}^{-\kappa}\|a\|_{\widetilde r}^{q,\gamma}N_{n-2}^{-p}
 \quad(n\ge1).\label{eq:transport-iterate-bounds}
\end{align}
Each \(\mathcal A_{\alpha_{n-1}}^{\pm1}\) is symplectic on \(\mathcal H_0\) and preserves
 the stated symmetry spaces. Set \(\mathcal G_0^{\mathrm{tr}}=\mathcal O\) and, for \(n\ge1\),
\begin{equation}\label{eq:transport-step-good}
 \mathcal G_n^{\mathrm{tr}}=\{\lambda\in\mathcal G_{n-1}^{\mathrm{tr}}:
 |(\omega+m_{n-1}(\lambda)\mathbf q)\cdot\ell|\ge\gamma\langle\ell\rangle^{-\tau}
 \quad(0<|\ell|\le N_{n-1})\}.
\end{equation}
For every \(n\ge1\), the \(n\)-th conjugation satisfies
\[
 \mathcal A_{\alpha_{n-1}}^{-1}\mathscr T_{n-1}\mathcal A_{\alpha_{n-1}}=\mathscr T_n,
 \quad\text{on }\mathcal G_n^{\mathrm{tr}}.
\]
\end{lemma}

\begin{proof}
In this proof, we denote \(e_n:=C_0\|a\|_{\widetilde r}^{q,\gamma}N_{n-1}^{-p}\)
 for any \(n\ge0\). The initial values satisfy \(\mathscr T_0=\mathscr T\) and
 \(\|a_0\|_{\widetilde r}^{q,\gamma}\le e_0\). Suppose the families have been constructed
 through \(n-1\), where \(n\ge1\), with the stated bounds and
 \(m_{n-1}=m+\sum_{j=0}^{n-2}\langle a_j\rangle\). Summability and
 \eqref{eq:transport-small} give
\[
 |m_{n-1}|^{q,\gamma}\le|m|^{q,\gamma}+\sum_{j=0}^{n-2}\|a_j\|_{\widetilde r_j}^{q,\gamma}
 \le\gamma/2+C\|a\|_{\widetilde r}^{q,\gamma}\le\gamma.
\]
Thus the smallness assumption in Lemma~\ref{prop:parameter-cohom} holds.
Applying the composition operator directly to \(\mathscr T_{n-1}\) yields
\[
 \begin{aligned}
 \mathscr T_{n-1}\mathcal A_{\alpha_{n-1}}h
 &=(1+\partial_1\alpha_{n-1})((D_\omega h)\circ\Xi_{\alpha_{n-1}})\\
 &\quad+\partial_1\Big(
 [m_{n-1}+(D_\omega+m_{n-1}\partial_1)\alpha_{n-1}
        +a_{n-1}+a_{n-1}\partial_1\alpha_{n-1}]
                     (h\circ\Xi_{\alpha_{n-1}})\Big).
 \end{aligned}
\]
Consequently,
\begin{equation}\label{eq:exact-conjugacy}
 \begin{aligned}
 \mathcal A_{\alpha_{n-1}}^{-1}\mathscr T_{n-1}
                     \mathcal A_{\alpha_{n-1}}
 &=D_\omega+m_{n-1}\partial_1\\
 &\quad+\partial_1\Big(
 \big([(D_\omega+m_{n-1}\partial_1)\alpha_{n-1}
        +a_{n-1}+a_{n-1}\partial_1\alpha_{n-1}]
             \circ\Xi_{\alpha_{n-1}}^{-1}\big)\,\cdot\Big).
 \end{aligned}
\end{equation}
Canceling the nonconstant low modes gives
the homological equation
\begin{equation}\label{eq:transport-homological}
 (D_\omega+m_{n-1}\partial_1)\alpha_{n-1}
 =-\Pi_{N_{n-1}}a_{n-1}+\langle a_{n-1}\rangle,
 \qquad \langle\alpha_{n-1}\rangle=0.
\end{equation}
Write \(d_{n-1,\ell}=(\omega+m_{n-1}\mathbf q)\cdot\ell\).
On \(\mathcal O\), define the nonzero coefficients by
\begin{equation}\label{eq:transport-inverse-ext}
 (\alpha_{n-1})_{\ell,\mathbf J\ell}
 :=-\frac{(a_{n-1})_{\ell,\mathbf J\ell}\chi(\frac{d_{n-1,\ell}}{\gamma\langle\ell\rangle^{-\tau}})}
            {\mathrm i d_{n-1,\ell}},
 \qquad0<|\ell|\le N_{n-1},
\end{equation}
and put all other coefficients equal to zero. Here \(\chi\in C^\infty(\mathbb R,[0,1])\) is an even cut-off function satisfying 
\begin{equation}\label{def. cutoff}
    \chi(s):=\begin{cases}
        0,\quad |s|\le\frac13,\\
        1,\quad |s|\ge \frac23, 
    \end{cases}
    \qquad \partial_s\chi(s)>0,\ \forall s\in(\frac 13,\frac23).
\end{equation}
Lemma~\ref{prop:parameter-cohom}, with
\(m=m_{n-1}\), gives
\[
 \|\alpha_{n-1}\|_{\widetilde r_{n-1}-\widetilde{\sigma}_{n-1}}^{q,\gamma}
 \lesssim \gamma^{-1}\widetilde{\sigma}_{n-1}^{-\kappa}
                  \|a_{n-1}\|_{\widetilde r_{n-1}}^{q,\gamma}
 \lesssim \gamma^{-1}\widetilde{\sigma}_{n-1}^{-\kappa}e_{n-1}.
\]
The required displacement smallness follows from
\eqref{eq:transport-envelope} and \eqref{eq:transport-small}:
\[
 \begin{aligned}
 \widetilde{\sigma}_{n-1}^{-1}
       \|\alpha_{n-1}\|_{\widetilde r_{n-1}-\widetilde{\sigma}_{n-1}}^{q,\gamma}
 &\lesssim \gamma^{-1}\widetilde{\sigma}^{-(\kappa+1)}
       \|a\|_{\widetilde r}^{q,\gamma}
       2^{(\kappa+1)(n-1)}N_{n-2}^{-p}\\
 &\le c.
 \end{aligned}
\]
Here \(N_{n-2}=N_{-1}=1\) when \(n=1\).
Lemma~\ref{prop:density-estimates} gives
\[
 \Xi_{\alpha_{n-1}}^{-1}=\Xi_{\widetilde\alpha_{n-1}},\qquad
 \|\widetilde\alpha_{n-1}\|_{\widetilde r_{n-1}-2\widetilde{\sigma}_{n-1}}^{q,\gamma}
 \lesssim \|\alpha_{n-1}\|_{\widetilde r_{n-1}-\widetilde{\sigma}_{n-1}}^{q,\gamma}.
\]
Substitution in \eqref{eq:exact-conjugacy} gives the next-step definitions
\begin{equation}\label{eq:transport-recursion}
 \begin{split}
 m_n&:=m_{n-1}+\langle a_{n-1}\rangle,\\
 a_n&:=\big(\Pi_{N_{n-1}}^\perp a_{n-1}
              +a_{n-1}\partial_1\alpha_{n-1}\big)
                                  \circ\Xi_{\widetilde\alpha_{n-1}}.
 \end{split}
\end{equation}
These definitions imply
\begin{equation}\label{eq:transport-step}
 \mathcal A_{\alpha_{n-1}}^{-1}\mathscr T_{n-1}
                   \mathcal A_{\alpha_{n-1}}=\mathscr T_n
 \qquad\text{on }\mathcal G_n^{\mathrm{tr}},
\end{equation}

We estimate the two terms in \(a_n\). The estimate \eqref{eq:tail} gives
\[
 \|\Pi_{N_{n-1}}^\perp a_{n-1}
                  \|_{\widetilde r_{n-1}-\widetilde{\sigma}_{n-1}}^{q,\gamma}
 \le e^{-\widetilde{\sigma}_{n-1}N_{n-1}}
                       \|a_{n-1}\|_{\widetilde r_{n-1}}^{q,\gamma}.
\]
Cauchy's estimate \eqref{eq:cauchy} yields
\[
 \begin{aligned}
 \|\partial_1\alpha_{n-1}
                     \|_{\widetilde r_{n-1}-2\widetilde{\sigma}_{n-1}}^{q,\gamma}
 &\lesssim \widetilde{\sigma}_{n-1}^{-1}
            \|\alpha_{n-1}\|_{\widetilde r_{n-1}-\widetilde{\sigma}_{n-1}}^{q,\gamma}\\
 &\lesssim \gamma^{-1}\widetilde{\sigma}_{n-1}^{-(\kappa+1)}
                         \|a_{n-1}\|_{\widetilde r_{n-1}}^{q,\gamma}.
 \end{aligned}
\]
Thus the parameter product estimate \eqref{eq:parameter-product}
on this strip gives
\[
 \begin{aligned}
 \|a_{n-1}\partial_1\alpha_{n-1}
                    \|_{\widetilde r_{n-1}-2\widetilde{\sigma}_{n-1}}^{q,\gamma}
 &\lesssim \|a_{n-1}\|_{\widetilde r_{n-1}}^{q,\gamma}
       \|\partial_1\alpha_{n-1}\|_{\widetilde r_{n-1}-2\widetilde{\sigma}_{n-1}}^{q,\gamma}\\
 &\lesssim \gamma^{-1}\widetilde{\sigma}_{n-1}^{-(\kappa+1)}
                         (\|a_{n-1}\|_{\widetilde r_{n-1}}^{q,\gamma})^2.
 \end{aligned}
\]

Applying Lemma~\ref{prop:density-estimates} to each term of \eqref{eq:transport-recursion} proves
\begin{equation}\label{eq:transport-step-bounds}
 \begin{split}
 \|a_n\|_{\widetilde r_n}^{q,\gamma}
 \le C\big(&e^{-\widetilde{\sigma}_{n-1}N_{n-1}}
                           \|a_{n-1}\|_{\widetilde r_{n-1}}^{q,\gamma}\\
 &+\gamma^{-1}\widetilde{\sigma}_{n-1}^{-(\kappa+1)}
                      (\|a_{n-1}\|_{\widetilde r_{n-1}}^{q,\gamma})^2\big).
 \end{split}
\end{equation}
For the high-frequency term,
\[
 \frac{Ce^{-\widetilde{\sigma}_{n-1}N_{n-1}}e_{n-1}}{e_n}
 =Ce^{-\widetilde{\sigma}_{n-1}N_{n-1}}N_{n-1}^{p/3}\le\tfrac12
\]
for sufficiently large \(N_0\). For the quadratic term,
\[
 \frac{C\gamma^{-1}\widetilde{\sigma}_{n-1}^{-(\kappa+1)}e_{n-1}^2}{e_n}
 \le CC_0\gamma^{-1}\widetilde{\sigma}^{-(\kappa+1)}
       \|a\|_{\widetilde r}^{q,\gamma}
       2^{(\kappa+1)(n-1)}N_{n-2}^{-p/2}
 \le\tfrac12.
\]
The last inequality follows from \eqref{eq:transport-small}.
Thus \(\|a_n\|_{\widetilde r_n}^{q,\gamma}\le e_n\).
Moreover,
\[
 |m_n-m_{n-1}|^{q,\gamma}\le\|a_{n-1}\|_{\widetilde r_{n-1}}^{q,\gamma}\le e_{n-1}.
\]
Finally, Lemma~\ref{prop:parameter-cohom} gives real odd traveling \(\alpha_{n-1}\),
 and \eqref{eq:transport-recursion} makes \(a_n\) real even and traveling.
This completes the induction.
\end{proof}

Define the composite displacements by
\begin{equation}\label{eq:transport-composite-displacement}
 \alpha^{(0)}:=0,\qquad \alpha^{(n)}:=\alpha^{(n-1)}
 +\alpha_{n-1}\circ\Xi_{\alpha^{(n-1)}}\quad(n\ge1).
\end{equation}
Then we have
\[
 \mathcal A_{\alpha^{(n)}}=\mathcal A_{\alpha_0}\cdots\mathcal A_{\alpha_{n-1}}
 \quad(n\ge1),\qquad \mathcal A_{\alpha^{(0)}}=\operatorname{Id}.
\]

\begin{lemma}[Convergence]\label{lem:transport-convergence}
There is \(m_\infty\) on \(\mathcal O\) such that
\begin{equation}\label{eq:transport-drift-tail}
 |m_\infty-m_n|^{q,\gamma}\lesssim\|a\|_{\widetilde r}^{q,\gamma}N_{n-1}^{-p}
 \quad(n\ge0).
\end{equation}
The composite displacements satisfy, uniformly for \(n\ge0\),
\begin{equation}\label{eq:transport-composite-bound}
 \|\alpha^{(n)}\|_{\widetilde r-2\widetilde\sigma}^{q,\gamma}
 \lesssim \gamma^{-1}\widetilde\sigma^{-\kappa}\|a\|_{\widetilde r}^{q,\gamma},
\end{equation}
and converge in this norm to a real odd traveling \(\alpha\). The composition operators
 \(\mathcal A_{\alpha^{(n)}}\) and their inverses converge to \(\mathcal A_\alpha^{\pm1}\),
 with limits satisfying \eqref{eq:alpha-bound}--\eqref{eq:pullback-bound}. Moreover, the final
 set defined in \eqref{eq:transport-good} satisfies
 \(\mathcal G_{\mathrm{tr}}\subseteq\bigcap_{n\ge0}\mathcal G_n^{\mathrm{tr}}\).
\end{lemma}
\begin{proof}
The estimate \eqref{eq:transport-iterate-bounds} proves convergence on \(\mathcal O\),
 \eqref{eq:transport-drift-tail}, and \eqref{eq:drift-bound} there.
For small-divisor stability at step \(n\), the drift tail gives
\[
 |m_\infty-m_{n-1}|\langle N_{n-1}\rangle^{\tau+1}
 \le C\|a\|_{\widetilde r}^{q,\gamma}
 \begin{cases}
 N_0^{\tau+1},&n=1,\\
 N_{n-2}^{-p+\frac32(\tau+1)},&n\ge2.
 \end{cases}
\]
Our choice of \(p\) makes the second power negative, and
\eqref{eq:transport-small} bounds both cases by a sufficiently
small multiple of \(\gamma\).
Fix \(\lambda\in\mathcal G_{\mathrm{tr}}\).
It belongs to \(\mathcal G_0^{\mathrm{tr}}=\mathcal O\).
If \(\lambda\in\mathcal G_{n-1}^{\mathrm{tr}}\), then for \(0<|\ell|\le N_{n-1}\),
\[
 \begin{aligned}
 |(\omega+m_{n-1}\mathbf q)\cdot\ell|
 &\ge2\gamma\langle\ell\rangle^{-\tau}
       -|m_\infty-m_{n-1}|\,|\mathbf q\cdot\ell|\\
 &\ge\gamma\langle\ell\rangle^{-\tau}.
 \end{aligned}
\]
Since \(\widetilde r_j-\widetilde\sigma_j>\widetilde r-\widetilde\sigma\), the defining
 recursion \eqref{eq:transport-composite-displacement}, Lemma~\ref{prop:density-estimates},
 and \eqref{eq:transport-iterate-bounds} give
\[
 \begin{aligned}
 \|\alpha^{(n)}\|_{\widetilde r-2\widetilde\sigma}^{q,\gamma}
 &\lesssim \sum_{j=0}^{n-1}\|\alpha_j\|_{\widetilde r_j-\widetilde\sigma_j}^{q,\gamma}\\
 &\lesssim \gamma^{-1}\widetilde\sigma^{-\kappa}\|a\|_{\widetilde r}^{q,\gamma}.
 \end{aligned}
\]
This proves the asserted uniform bound \eqref{eq:transport-composite-bound}. The same recursion gives
\[
 \|\alpha^{(n)}-\alpha^{(m)}\|_{\widetilde r-2\widetilde\sigma}^{q,\gamma}
 \lesssim \sum_{j=m}^{n-1}\|\alpha_j\|_{\widetilde r_j-\widetilde\sigma_j}^{q,\gamma}
 \quad(n>m),
\]
which proves the existence of the limit and \eqref{eq:alpha-bound}.
For the convergence of the changes of variables, a direct computation gives
\[
 \mathcal A_{\alpha^{(n)}}^{-1}\mathscr T\mathcal A_{\alpha^{(n)}}
 =D_\omega+m\partial_1+\partial_1\big(\big([(D_\omega+m\partial_1)\alpha^{(n)}
 +a+a\partial_1\alpha^{(n)}]\circ\Xi_{\alpha^{(n)}}^{-1}\big)\,\cdot\big),
\]
and then
\[
 D_\omega+m_n\partial_1+\partial_1(a_n\,\cdot)
 =D_\omega+m\partial_1+\partial_1\big(\big([(D_\omega+m\partial_1)\alpha^{(n)}
 +a+a\partial_1\alpha^{(n)}]\circ\Xi_{\alpha^{(n)}}^{-1}\big)\,\cdot\big),
\]
which gives
\[
 m_n-m+a_n=[(D_\omega+m\partial_1)\alpha^{(n)}+a+a\partial_1\alpha^{(n)}]
 \circ\Xi_{\alpha^{(n)}}^{-1}.
\]
Letting \(n\) tend to infinity, we obtain \eqref{eq:straightening-equation}.
\end{proof}
\begin{proof}[Proof of Proposition~\ref{prop:transport}]
Apply Lemma~\ref{lem:transport-iteration} with \((m_0,a_0)=(m,a)\), and then
 Lemma~\ref{lem:transport-convergence}.
\end{proof}

We next conjugate the whole normal operator \(\mathscr N\) acting on \(\mathcal H_{\mathbb S}^{\perp}\).
\begin{proposition}[Conjugation of the complete normal operator]
\label{prop:normal-reduction}\label{prop:complete-normal-conjugation}
Let \(\mathscr N\) be as in \eqref{eq:abstract-L}, and choose
\(\widetilde r>0\), \(0<\widetilde\sigma\le1\), and
\(6\widetilde\sigma<\widetilde r\). Suppose that
\eqref{eq:transport-small} holds and that
\begin{equation}\label{eq:normal-reduction-small}
 \|\mathscr C-I\|_{\widetilde r-2\widetilde\sigma}^{q,\gamma}
 +\|\mathfrak s-1\|_{\widetilde r-2\widetilde\sigma}^{q,\gamma}\le c,
\end{equation}
with \(c>0\) sufficiently small. For every
\(\lambda\in\mathcal G_{\mathrm{tr}}\), there is a map \(\mathcal B\) of the form
\begin{equation}\label{eq:normal-reduction-map}
 \mathcal B=\mathscr K+\Pi_{\mathbb S}^{\perp}\mathcal A_\alpha\Pi_{\mathbb S}^{\perp},\qquad
 \mathscr K h=-\sum_{i=1}^{2\nu}\int_0^1
       \langle h,v_i(t)\rangle_{L_x^2}u_i(t)\,dt,
\end{equation}
with
\begin{equation}\label{eq:normal-reduction-profile-bound}
 \|\mathscr K\|_{\widetilde r-4\widetilde\sigma}^{q,\gamma}
 \lesssim \widetilde\sigma^{-1}
       \left(\|\alpha\|_{\widetilde r-2\widetilde\sigma}^{q,\gamma}\right)^2,
\end{equation}
and
\begin{equation}\label{eq:normal-reduction-map-bound}
 \|(\mathcal B^{\pm1}-\operatorname{Id})h\|_{\rho-\widetilde\sigma}^{q,\gamma}
 +\|(\mathcal B^*-\operatorname{Id})h\|_{\rho-\widetilde\sigma}^{q,\gamma}
 \lesssim\widetilde\sigma^{-1}\|\alpha\|_{\widetilde r-2\widetilde\sigma}^{q,\gamma}
 \|h\|_\rho^{q,\gamma},\quad\widetilde\sigma<\rho\le\widetilde r-4\widetilde\sigma.
\end{equation}
The map \(\mathcal B\) conjugates \(\mathscr N\) to
\begin{equation}\label{eq:normal-transport}
 \mathcal B^{-1}\mathscr N\mathcal B
 =D_\omega+m_\infty\partial_1
    -\Pi_{\mathbb S}^{\perp}\beta\partial_1\mathscr E_+^{-1}\Pi_{\mathbb S}^{\perp}
    +\mathscr F_+,
\end{equation}
where \(m_\infty\) satisfies \eqref{eq:drift-bound}, and
\(\mathscr E_+\) has the coefficients \eqref{eq:transported-elliptic-coefficients}, satisfying
\begin{equation}\label{eq:normal-reduction-coefficients}
 \|\mathscr C_+-\mathscr C\|_{\widetilde r-4\widetilde\sigma}^{q,\gamma}
 +\|\mathfrak s_+-\mathfrak s\|_{\widetilde r-4\widetilde\sigma}^{q,\gamma}
 \le C\widetilde\sigma^{-1}
       \|\alpha\|_{\widetilde r-2\widetilde\sigma}^{q,\gamma}.
\end{equation}
The term \(\mathscr F_+\) is a finite sum of integrals of finite-rank operators,
with a representation
\[
 \mathscr F_+h=\sum_i\int_0^1
       \langle h,g_i^+(t)\rangle_{L_x^2}\chi_i^+(t)\,dt,
\]
such that the difference satisfies
\begin{equation}\label{eq:normal-remainder-increment}
 \|\mathscr F_+-\mathscr F\|_{\widetilde r-6\widetilde\sigma}^{q,\gamma}
 \lesssim \widetilde\sigma^{-1}
       \|\alpha\|_{\widetilde r-2\widetilde\sigma}^{q,\gamma}
       \left(1+\|a\|_{\widetilde r}^{q,\gamma}
               +\|\mathscr F\|_{\widetilde r-4\widetilde\sigma}^{q,\gamma}\right).
\end{equation}
They retain the stated Hamiltonian, reality, reversibility, and momentum structures.
\end{proposition}
\begin{proof}
Restrict all coefficients and maps to \(\mathcal G_{\mathrm{tr}}\), and apply
 Lemmas~\ref{lem:normal-repair} and~\ref{lem:elliptic-column}. The first gives the existence
 of \(\mathcal B\) and estimates \eqref{eq:normal-reduction-map}--\eqref{eq:normal-reduction-map-bound},
 and the second gives \eqref{eq:normal-reduction-coefficients}.
Lemma~\ref{lem:elliptic-inverse} provides the elliptic inverses, since
\eqref{eq:normal-reduction-small} and
\eqref{eq:normal-reduction-coefficients} keep both sets of coefficients
close to the identity. Inverting the elliptic identity in \eqref{eq:transported-elliptic-form} gives
\(\mathcal A_\alpha^{-1}[\beta\partial_1\mathscr E^{-1}]\mathcal A_\alpha
=\beta\partial_1\mathscr E_+^{-1}\).
By Proposition~\ref{prop:transport} and
\(\Pi_{\mathbb S}^{\perp}+\Pi_{\mathbb S}=\operatorname{Id}_{\mathcal H_0}\),
\[
 \begin{aligned}
 \mathscr N\mathcal B
 &=\Pi_{\mathbb S}^{\perp}(\mathscr T-\beta\partial_1\mathscr E^{-1})\Pi_{\mathbb S}^{\perp}
   (\Pi_{\mathbb S}^{\perp}\mathcal A_\alpha\Pi_{\mathbb S}^{\perp}+\mathscr K)
   +\mathscr F\mathcal B\\
 &=\Pi_{\mathbb S}^{\perp}(\mathscr T-\beta\partial_1\mathscr E^{-1})\mathcal A_\alpha\Pi_{\mathbb S}^{\perp}
 -\Pi_{\mathbb S}^{\perp}(\mathscr T-\beta\partial_1\mathscr E^{-1})\Pi_{\mathbb S}\mathcal A_\alpha\Pi_{\mathbb S}^{\perp}\\
 &\quad+\Pi_{\mathbb S}^{\perp}(\mathscr T-\beta\partial_1\mathscr E^{-1})\Pi_{\mathbb S}^{\perp}\mathscr K
 +\mathscr F\mathcal B.
 \end{aligned}
\]
Since \(D_\omega+m\partial_1\) commutes with the spatial projections,
\[
 \Pi_{\mathbb S}^{\perp}(D_\omega+m\partial_1)\Pi_{\mathbb S}=0,
 \qquad
 \Pi_{\mathbb S}^{\perp}\mathscr T\Pi_{\mathbb S}
 =\Pi_{\mathbb S}^{\perp}\partial_1(a\,\cdot)\Pi_{\mathbb S}.
\]
Using \eqref{eq:straightening-equation} and
the preceding elliptic conjugacy, we obtain
\[
 \begin{aligned}
 \mathscr N\mathcal B
 &=\Pi_{\mathbb S}^{\perp}\mathcal A_\alpha
       (D_\omega+m_\infty\partial_1-\beta\partial_1\mathscr E_+^{-1})\Pi_{\mathbb S}^{\perp}\\
 &\quad-\Pi_{\mathbb S}^{\perp}\partial_1(a\,\cdot)\Pi_{\mathbb S}\mathcal A_\alpha\Pi_{\mathbb S}^{\perp}
 +\Pi_{\mathbb S}^{\perp}\beta\partial_1\mathscr E^{-1}\Pi_{\mathbb S}\mathcal A_\alpha\Pi_{\mathbb S}^{\perp}\\
 &\quad+\Pi_{\mathbb S}^{\perp}(\mathscr T-\beta\partial_1\mathscr E^{-1})\Pi_{\mathbb S}^{\perp}\mathscr K
 +\mathscr F\mathcal B.
 \end{aligned}
\]
The first term can be rewritten as
\[
 \begin{aligned}
 &\Pi_{\mathbb S}^{\perp}\mathcal A_\alpha
       (D_\omega+m_\infty\partial_1-\beta\partial_1\mathscr E_+^{-1})\Pi_{\mathbb S}^{\perp}\\
 &=(\mathcal B-\mathscr K)
       (D_\omega+m_\infty\partial_1
             -\Pi_{\mathbb S}^{\perp}\beta\partial_1\mathscr E_+^{-1}\Pi_{\mathbb S}^{\perp})
   -\Pi_{\mathbb S}^{\perp}\mathcal A_\alpha\Pi_{\mathbb S}\beta\partial_1\mathscr E_+^{-1}\Pi_{\mathbb S}^{\perp}.
 \end{aligned}
\]
Consequently,
\[
 \mathscr N\mathcal B
 =\mathcal B(D_\omega+m_\infty\partial_1
        -\Pi_{\mathbb S}^{\perp}\beta\partial_1\mathscr E_+^{-1}\Pi_{\mathbb S}^{\perp})
   +\mathscr F\mathcal B+\mathcal E,
\]
where the correction is
\begin{equation}\label{eq:transported-remainder}
 \begin{aligned}
 \mathcal E={}&-\Pi_{\mathbb S}^{\perp}\partial_1(a\,\cdot)\Pi_{\mathbb S}\mathcal A_\alpha\Pi_{\mathbb S}^{\perp}
   +\Pi_{\mathbb S}^{\perp}\mathscr T\Pi_{\mathbb S}^{\perp}\mathscr K
   -\mathscr K(D_\omega+m_\infty\partial_1)\\
 &-\Pi_{\mathbb S}^{\perp}\mathcal A_\alpha\Pi_{\mathbb S}\beta\partial_1\mathscr E_+^{-1}\Pi_{\mathbb S}^{\perp}
   +\Pi_{\mathbb S}^{\perp}\beta\partial_1\mathscr E^{-1}\Pi_{\mathbb S}\mathcal A_\alpha\Pi_{\mathbb S}^{\perp}\\
 &-\Pi_{\mathbb S}^{\perp}\beta\partial_1\mathscr E^{-1}\Pi_{\mathbb S}^{\perp}\mathscr K
   +\mathscr K\Pi_{\mathbb S}^{\perp}\beta\partial_1\mathscr E_+^{-1}\Pi_{\mathbb S}^{\perp}.
 \end{aligned}
\end{equation}
Multiplying on the left by \(\mathcal B^{-1}\) proves
\eqref{eq:normal-transport} on \(\mathcal G_{\mathrm{tr}}\).
Define
\[
 \mathscr F_+=\mathcal B^{-1}\mathscr F\mathcal B
                 +\mathcal B^{-1}\mathcal E.
\]
The displayed correction is a finite sum of integrals of finite-rank
operators, by the representation of \(\mathscr K\).
We first estimate the change inherited from \(\mathscr F\). For its defining vectors,
\[
 \begin{aligned}
 (\mathcal B^{-1}\mathscr F\mathcal B-\mathscr F)h
 =\sum_i\int_0^1\big[&
 \langle h,\mathcal B^*g_i(t)\rangle_{L_x^2}
                   (\mathcal B^{-1}-\operatorname{Id})\chi_i(t)\\
 &+\langle h,(\mathcal B^*-\operatorname{Id})g_i(t)\rangle_{L_x^2}
                   \chi_i(t)\big]\,dt.
 \end{aligned}
\]
The estimate \eqref{eq:normal-map-bound} gives
\begin{equation}\label{eq:normal-inherited-increment}
 \|\mathcal B^{-1}\mathscr F\mathcal B-\mathscr F\|_{\widetilde r-5\widetilde\sigma}^{q,\gamma}
 \lesssim \widetilde\sigma^{-1}
       \|\alpha\|_{\widetilde r-2\widetilde\sigma}^{q,\gamma}
       \|\mathscr F\|_{\widetilde r-4\widetilde\sigma}^{q,\gamma}.
\end{equation}
Each term of \(\mathcal B^{-1}\mathcal E\) has defining vectors drawn from
\[
 \begin{gathered}
 \Pi_{\mathbb S}^{\perp}(-\beta\partial_1\mathscr E_+^{-1})^*e^{\mathrm i j\cdot x},\quad
 \Pi_{\mathbb S}^{\perp}\mathcal A_\alpha^*e^{\mathrm i j\cdot x},\quad v_i(t),\quad
 \Pi_{\mathbb S}^{\perp}(-\beta\partial_1\mathscr E_+^{-1})^*v_i(t)
                      -(D_\omega+m_\infty\partial_1)v_i(t),\\
 \mathcal B^{-1}\Pi_{\mathbb S}^{\perp}\mathcal A_\alpha e^{\mathrm i j\cdot x},\quad
 \mathcal B^{-1}\Pi_{\mathbb S}^{\perp}
                 [-\partial_1(ae^{\mathrm i j\cdot x})+\beta\partial_1\mathscr E^{-1} e^{\mathrm i j\cdot x}],\;
 -\mathcal B^{-1}\Pi_{\mathbb S}^{\perp}(\mathscr T-\beta\partial_1\mathscr E^{-1})u_i(t),\quad
 \mathcal B^{-1}u_i(t).
 \end{gathered}
\]
The fixed modes \(e^{\mathrm i j\cdot x}\) are uniformly bounded on these strips. The bounds for
\(u_i,v_i\) in Lemma~\ref{lem:normal-repair}, one Cauchy estimate for the
transport derivatives, and the normalized elliptic inverse used in
Lemma~\ref{lem:elliptic-inverse} give
\begin{equation}\label{eq:normal-geometric-increment}
 \|\mathcal B^{-1}\mathcal E\|_{\widetilde r-6\widetilde\sigma}^{q,\gamma}
 \lesssim \widetilde\sigma^{-1}
       (1+\|a\|_{\widetilde r}^{q,\gamma})
       \|\alpha\|_{\widetilde r-2\widetilde\sigma}^{q,\gamma}.
\end{equation}
Adding \eqref{eq:normal-inherited-increment} proves
\eqref{eq:normal-remainder-increment} on \(\mathcal G_{\mathrm{tr}}\).
\end{proof}

\subsection{KAM diagonalization and inversion of the normal operator}
\label{subsec:KAM}

We now consider an operator whose transport part has already been
straightened. In the application of the preceding subsection, we take \(m_*=m_\infty\). All input coefficients below depend on parameters in a closed
set \(\mathcal O\subseteq\mathcal P\). Let
\begin{equation}\label{eq:KAM-input}
 \widetilde{\mathscr N}=D_\omega+\mathcal D_0+\mathcal R_0,\qquad
 (\mathcal D_0h)_j=\mathrm i d_j^{(0)}h_j,\qquad
 d_j^{(0)}=m_* j_1-\frac{\beta j_1}{|j|_2^2+\mu}+\varrho_{*,j}.
\end{equation}
The real odd sequence \(\varrho_*\) is a previously obtained spectral
correction. We assume
\begin{equation}\label{eq:KAM-background-bounds}
 |m_*|^{q,\gamma}\le\gamma,\qquad
 |\varrho_*|_{-1}^{q,\gamma}\le c\gamma,
\end{equation}
where \(c>0\) is fixed and sufficiently small. The remainder is real
Hamiltonian, reversible, and momentum preserving. Namely,
\begin{equation}\label{eq:matrix-momentum}
 (\mathcal Rh)_j(\varphi)
 =\sum_{\ell\in\mathbb Z^\nu}\sum_{k\in\mathbb S^{\perp}}
       \mathcal R_j^k(\ell)e^{\mathrm i\ell\cdot\varphi}h_k(\varphi),\qquad
 \mathcal R_j^k(\ell)=0\quad\text{unless }j-k-\mathbf J\ell=0.
\end{equation}
Consequently, the time average is diagonal:
\(\mathcal R_j^k(0)=0\) for \(j\ne k\). We retain the parameters from \eqref{eq:transport-schedule} with any fixed \(\widetilde r_0>0\).

\begin{proposition}[KAM reduction]
\label{prop:KAM}\label{thm:direct-KAM}\label{thm:KAM-reduction}
Assume \eqref{eq:KAM-background-bounds}, \(\widetilde\sigma<\widetilde r_0\),
and \(0<\widetilde\sigma\le1\). Choose \(N_0\) sufficiently large and suppose
\begin{equation}\label{eq:KAM-small}
 C\gamma^{-1}\widetilde\sigma^{-\kappa}N_0^p
       |\mathcal R_0|_{-1,\widetilde r_0}^{q,\gamma}\le c,
\end{equation}
where \(c>0\) is sufficiently small. There are real parameter-dependent
sequences \(\varrho_j^\infty\) on \(\mathcal O\), with
\(\varrho_{-j}^\infty=-\varrho_j^\infty\), and invertible real
symplectic maps \(\Phi_\infty^{\pm1}\) preserving the normal space,
reversibility, and the traveling-wave structure, such that
\begin{align}
 d_j^\infty
 &=m_* j_1-\frac{\beta j_1}{|j|_2^2+\mu}+\varrho_j^\infty,
                                      \label{eq:final-eigenvalues}\\
 |\varrho^\infty-\varrho_*|_{-1}^{q,\gamma}
 &\lesssim |\mathcal R_0|_{-1,\widetilde r_0}^{q,\gamma},
                                      \label{eq:eigenvalue-bound}\\
 |\Phi_\infty^{\pm1}-\operatorname{Id}|_{-1,\widetilde r_0-\widetilde\sigma}^{q,\gamma}
 &\lesssim \gamma^{-1}\widetilde\sigma^{-\kappa}
                  |\mathcal R_0|_{-1,\widetilde r_0}^{q,\gamma}.
                                      \label{eq:KAM-map-bound}
\end{align}
Define
\begin{equation}\label{eq:KAM-good}
 \begin{split}
 \mathcal G_\infty=\big\{\lambda\in\mathcal O:\
 &|\omega\cdot\ell+d_j^\infty-d_k^\infty|
      \ge2\gamma\langle\ell\rangle^{-\tau}\\
 &\text{for all }\ell\ne0,\ j,k\in\mathbb S^{\perp},
                     \ j-k-\mathbf J\ell=0\big\}.
 \end{split}
\end{equation}
On this set,
\begin{equation}\label{eq:final-KAM}
 \Phi_\infty^{-1}\widetilde{\mathscr N}\Phi_\infty
 =\mathscr N_\infty
 :=D_\omega+\operatorname{diag}_{j\in\mathbb S^{\perp}}(\mathrm i d_j^\infty).
\end{equation}
\end{proposition}

We first prove an iteration lemma and then a convergence lemma.
The proof of Proposition~\ref{prop:KAM} is completed after these
two lemmas.

\begin{lemma}[KAM iteration]\label{lem:KAM-iteration}
Under the assumptions of Proposition~\ref{prop:KAM}, there are parameter families on \(\mathcal O\), with
\(\mathscr N_0=\widetilde{\mathscr N}\),
\[
 \mathscr N_n=D_\omega+\mathcal D_n+\mathcal R_n,\qquad
 \mathcal D_n=\operatorname{diag}_{j\in\mathbb S^{\perp}}
                       (\mathrm i d_j^{(n)}),\qquad
 d_j^{(n)}=d_j^{(0)}+\varrho_j^{(n)},\qquad \varrho^{(0)}=0,
\]
such that, for a fixed \(C_0\ge1\), the first two estimates
hold for \(n\ge0\) and the last for \(n\ge1\):
\begin{align}
 |\mathcal R_n|_{-1,\widetilde r_n}^{q,\gamma}
 &\le C_0|\mathcal R_0|_{-1,\widetilde r_0}^{q,\gamma}N_{n-1}^{-p},
                                      \label{eq:KAM-envelope}\\
 |\varrho^{(n)}|_{-1}^{q,\gamma}
 &\lesssim |\mathcal R_0|_{-1,\widetilde r_0}^{q,\gamma},
                                      \label{eq:KAM-drift-control}\\
 |\varrho^{(n)}-\varrho^{(n-1)}|_{-1}^{q,\gamma}
 &\le |\mathcal R_{n-1}|_{-1,\widetilde r_{n-1}}^{q,\gamma}.
                                      \label{eq:KAM-eigenincrement}
\end{align}
The remainders are real Hamiltonian, reversible, and momentum
preserving. The sequences \(\varrho_j^{(n)}\) are real and odd in \(j\).
Set \(\mathcal G_0=\mathcal O\) and, for \(n\ge1\),
\begin{equation}\label{eq:KAM-step-good}
 \begin{split}
 \mathcal G_n=\big\{\lambda\in\mathcal G_{n-1}:
 &|\omega\cdot\ell+d_j^{(n-1)}-d_k^{(n-1)}|
        \ge\gamma\langle\ell\rangle^{-\tau},\\
 &\forall\ 0<|\ell|\le N_{n-1},\ j,k\in\mathbb S^{\perp},
                         \ j-k-\mathbf J\ell=0\big\}.
 \end{split}
\end{equation}
Then, for every \(\lambda\in\mathcal G_n\),
\begin{equation}\label{eq:KAM-step}
 e^{-X_{n-1}}\mathscr N_{n-1}e^{X_{n-1}}=\mathscr N_n,
\end{equation}
with
\begin{equation}\label{eq:generator-bound}
 |X_{n-1}|_{-1,\widetilde r_n}^{q,\gamma}
 \lesssim \gamma^{-1}\widetilde{\sigma}_{n-1}^{-\kappa}
                    |\mathcal R_{n-1}|_{-1,\widetilde r_{n-1}}^{q,\gamma}.
\end{equation}
Each \(\Phi_{n-1}^{\pm1}:=e^{\pm X_{n-1}}\) is real symplectic
on the normal space and preserves reversibility and the
traveling-wave structure.
\end{lemma}

\begin{proof}
In this proof write
\(E_0=|\mathcal R_0|_{-1,\widetilde r_0}^{q,\gamma}\) and
\(e_n=C_0E_0N_{n-1}^{-p}\).
The initial families satisfy the stated estimates. Suppose they
have been constructed through step \(n\). Write
\[
 \Phi_n=\operatorname{Id}_{\mathcal H_{\mathbb S}^{\perp}}
             +X_n+(\Phi_n)_{\ge2},\qquad
 (\Phi_n)_{\ge2}=\sum_{i\ge2}\frac{(X_n)^i}{i!}.
\]
We first expand \(\mathscr N_n\Phi_n\):
\begin{equation}\label{eq:KAM-expansion}
 \mathscr N_n\Phi_n
 =\Phi_n(D_\omega+\mathcal D_n)+[D_\omega+\mathcal D_n,\Phi_n]
       +\mathcal R_n+\mathcal R_n(X_n+(\Phi_n)_{\ge2}).
\end{equation}
Consider the homological equation:
\begin{equation}\label{eq:KAM-homological}
 [D_\omega+\mathcal D_n,X_n]
 =-\Pi_{N_n}(\mathcal R_n-\overline{\mathcal R}_n),\qquad
 \overline{\mathcal R}_n
 :=\operatorname{diag}_{j\in\mathbb S^{\perp}}((\mathcal R_n)_j^j(0)).
\end{equation}
The cut-off is defined in \eqref{time-Fourier cutoff for matrix}.
Put \(\Delta_{n,\ell jk}=\omega\cdot\ell+d_j^{(n)}-d_k^{(n)}\).
On \(\mathcal O\), define
\begin{equation}\label{eq:KAM-inverse-ext}
 (X_n)_j^k(\ell)
 =-\frac{(\mathcal R_n)_j^k(\ell)\chi(\frac{\Delta_{n,\ell jk}}{\gamma\langle\ell\rangle^{-\tau}})}{\mathrm i\Delta_{n,\ell jk}},
\end{equation}
for \(0<|\ell|\le N_n\) and \(j-k-\mathbf J\ell=0\),
with all other coefficients set to zero. Here $\chi$ is given in \eqref{def. cutoff}. 
We next prove the estimate for \(X_n\).
Momentum gives \(j_1-k_1=\mathbf q\cdot\ell\), hence
\begin{equation}\label{eq:effective-frequency}
 \Delta_{n,\ell jk}
 =(\omega+m_*\mathbf q)\cdot\ell
 -\beta\left(\frac{j_1}{|j|_2^2+\mu}
              -\frac{k_1}{|k|_2^2+\mu}\right)
 +\varrho_{*,j}-\varrho_{*,k}+\varrho_j^{(n)}-\varrho_k^{(n)}.
\end{equation}
First, we estimate the parameter derivatives of the divisor.
The inductive bound on \(\varrho^{(n)}\) and \eqref{eq:KAM-small} give
\(|\varrho^{(n)}|_{-1}^{q,\gamma}\le CE_0\le c\gamma\).
For \(1\le|\zeta|\le q\), the frequency term has only first-order
\(\omega\)-derivatives. For the dispersion term
(recall \(\mu\ge\mu_1>0\)),
\[
 \gamma^i\left|\partial_\mu^i
              \frac{\beta j_1}{|j|_2^2+\mu}\right|
 =\gamma^i i!\beta\frac{|j_1|}{(|j|_2^2+\mu)^{i+1}}
 \lesssim \gamma,\qquad 1\le i\le q.
\]
The bounds \eqref{eq:KAM-background-bounds} control the
parameter derivatives of \(m_*\) and \(\varrho_*\). Therefore,
\[
 \gamma^{|\zeta|}|\partial_\lambda^\zeta\Delta_{n,\ell jk}|
 \lesssim \gamma\langle\ell\rangle,\qquad 1\le|\zeta|\le q.
\]
As in \eqref{eq:denominator-derivatives}, for \(0\le|\zeta|\le q\),
\[
 \gamma^{|\zeta|}\left|\partial_\lambda^\zeta
 \frac{\chi(\frac{\Delta_{n,\ell jk}}{\gamma\langle\ell\rangle^{-\tau}})}{\mathrm i\Delta_{n,\ell jk}}\right|
 \lesssim \gamma^{-1}
             \langle\ell\rangle^{(|\zeta|+1)\tau+|\zeta|}.
\]
Applying Leibniz's rule to \eqref{eq:KAM-inverse-ext} gives
\[
 \gamma^{|\zeta|}|\partial_\lambda^\zeta(X_n)_j^k(\ell)|
 \lesssim \gamma^{-1}\sum_{\varsigma\le \zeta}
 \langle\ell\rangle^{(|\varsigma|+1)\tau+|\varsigma|}
 \gamma^{|\zeta-\varsigma|}|\partial_\lambda^{\zeta-\varsigma}(\mathcal R_n)_j^k(\ell)|.
\]
Since
\[
 \langle\ell\rangle^{(|\varsigma|+1)\tau+|\varsigma|}e^{-\widetilde\sigma_n(|\ell|_1+|j-k|_1)}
 \lesssim \widetilde\sigma_n^{-((|\varsigma|+1)\tau+|\varsigma|)}\lesssim \widetilde\sigma_n^{-\kappa},\quad|\varsigma|\le q,
\]
we have
\[
 \begin{aligned}
 \gamma^{|\zeta|}\sup_{\lambda\in\mathcal G_{n+1}}
 |\partial_\lambda^\zeta X_n|_{-1,\widetilde r_n-\widetilde\sigma_n}
 &\lesssim \gamma^{-1}\widetilde\sigma_n^{-\kappa}
 \sum_{\varsigma\le \zeta}\gamma^{|\zeta-\varsigma|}\sup_{\lambda\in\mathcal G_{n+1}}
 |\partial_\lambda^{\zeta-\varsigma}\mathcal R_n|_{-1,\widetilde r_n},
 \end{aligned}
\]
which implies 
\begin{equation}\label{est. X_{n}}
    |X_{n}|_{-1,\widetilde r_{n+1}}^{q,\gamma}
 \lesssim \gamma^{-1}\widetilde{\sigma}_{n}^{-\kappa}
                    |\mathcal R_{n}|_{-1,\widetilde r_{n}}^{q,\gamma}.
\end{equation}
We verify the structures before updating the remainder.
Hamiltonian structure is expressed coefficientwise by
\[
 \frac{(\mathcal R_n)_j^k(\ell)}{j_1}
 +\frac{\overline{(\mathcal R_n)_k^j(-\ell)}}{k_1}=0.
\]
Since \(\Delta_{n,-\ell,kj}=-\Delta_{n,\ell jk}\), we have
\[
 \begin{aligned}
 \frac{(X_n)_j^k(\ell)}{j_1}
 +\frac{\overline{(X_n)_k^j(-\ell)}}{k_1}
 &=-\frac1{\mathrm i\Delta_{n,\ell jk}}
 \left(\frac{(\mathcal R_n)_j^k(\ell)}{j_1}
 +\frac{\overline{(\mathcal R_n)_k^j(-\ell)}}{k_1}\right)\\
 &=0.
 \end{aligned}
\]
Thus \(\Phi_n\) is symplectic. Reality and reversibility of
\(\mathcal R_n\) mean
\[
 (\mathcal R_n)_{-j}^{-k}(-\ell)=\overline{(\mathcal R_n)_j^k(\ell)},\qquad
 (\mathcal R_n)_{-j}^{-k}(-\ell)=-(\mathcal R_n)_j^k(\ell).
\]
The real odd frequencies give
\(\Delta_{n,-\ell,-j,-k}=-\Delta_{n,\ell jk}\).
Formula~\eqref{eq:KAM-inverse-ext} consequently gives
\[
 (X_n)_{-j}^{-k}(-\ell)=\overline{(X_n)_j^k(\ell)},\qquad
 (X_n)_{-j}^{-k}(-\ell)=(X_n)_j^k(\ell).
\]
Hence \(\Phi_n\) is real and preserves reversibility.
By its definition, \(X_n\) is momentum preserving;
therefore \(\Phi_n\) preserves the traveling-wave space.
Set
\begin{equation}\label{eq:KAM-update}
 \mathcal D_{n+1}=\mathcal D_n+\overline{\mathcal R}_n,
 \qquad
 \varrho_j^{(n+1)}=\varrho_j^{(n)}+\frac{(\mathcal R_n)_j^j(0)}{\mathrm i},
\end{equation}
which gives \eqref{eq:KAM-drift-control} and
\eqref{eq:KAM-eigenincrement}.
The Hamiltonian relation at \((0,j,j)\) makes the diagonal
coefficient purely imaginary. On \(\mathcal G_{n+1}\), substitution of
\eqref{eq:KAM-homological} into \eqref{eq:KAM-expansion} gives
\eqref{eq:KAM-step}, with
\begin{equation}\label{eq:KAM-remainder-exact}
 \begin{split}
 \mathcal R_{n+1}=\Phi_n^{-1}\big(&\Pi_{N_n}^{\perp}\mathcal R_n
       +\mathcal R_nX_n-X_n\overline{\mathcal R}_n
       +\mathcal R_n(\Phi_n)_{\ge2}
       -(\Phi_n)_{\ge2}\overline{\mathcal R}_n\\
       &+[D_\omega+\mathcal D_n,(\Phi_n)_{\ge2}]\big).
 \end{split}
\end{equation}
The exact conjugacy \eqref{eq:KAM-step} shows that the new spatial
operator is Hamiltonian because \(\Phi_n\) is symplectic. Subtracting
the Hamiltonian diagonal \(\mathcal D_{n+1}\) proves that
\(\mathcal R_{n+1}\) is Hamiltonian. The same conjugacy preserves
reality, reversibility, and momentum. 
We now estimate the remainder at \(\widetilde r_{n+1}=\widetilde r_n-\widetilde{\sigma}_n\).
The last commutator in
\eqref{eq:KAM-remainder-exact} can be expressed using the homological
equation, including its parameter derivatives. For each integer
\(k\ge2\), the product rule for commutators gives
\[
 [D_\omega+\mathcal D_n,X_n^k]
 =\sum_{i=0}^{k-1}X_n^i[D_\omega+\mathcal D_n,X_n]X_n^{k-1-i}.
\]
Consequently,
\begin{equation}\label{formu. D_omega+mathcal D_n,(Phi_n)_{ge2}}
[D_\omega+\mathcal D_n,(\Phi_n)_{\ge2}]
 =\sum_{k\ge2}\frac1{k!}\sum_{i=0}^{k-1}
          X_n^i[D_\omega+\mathcal D_n,X_n]X_n^{k-1-i}.    
\end{equation}
Let
\[
 E_n:=|\mathcal R_n|_{-1,\widetilde r_n}^{q,\gamma},\qquad
 x_n:=|X_n|_{-1,\widetilde r_{n+1}}^{q,\gamma}.
\]
Then by \eqref{eq:KAM-homological}, \eqref{est. X_{n}}, \eqref{formu. D_omega+mathcal D_n,(Phi_n)_{ge2}}, and Lemma \ref{lem:matrix-product},
\[
|[D_\omega+\mathcal D_n,(\Phi_n)_{\ge2}]|_{-1,\tilde r_{n+1}}
 \le E_n\sum_{k\ge2}\frac{kC^{k-1}x_n^{k-1}}{k!}
 \lesssim E_nx_n.
\]
By \eqref{eq:matrix-tail}, the high-frequency part satisfies
\[
 |\Pi_{N_n}^{\perp}\mathcal R_n|_{-1,\widetilde r_{n+1}}^{q,\gamma}
 \le e^{-\widetilde{\sigma}_nN_n}E_n.
\]
Combining these bounds with the estimates
\[
 |(\Phi_n)_{\ge2}|_{-1,\widetilde r_{n+1}}^{q,\gamma}
 \lesssim  x_n^2,\qquad
 |\Phi_n^{-1}-\mathrm{Id}|_{0,\widetilde r_{n+1}}^{q,\gamma}\lesssim x_n,
\]
in \eqref{eq:KAM-remainder-exact} gives 
\[
 |\mathcal R_{n+1}|_{-1,\widetilde r_{n+1}}^{q,\gamma}
 \lesssim e^{-\widetilde{\sigma}_nN_n}E_n+x_nE_n.
\]
Using the decay-norm estimate \eqref{est. X_{n}} for
\(X_n\), we conclude that
\begin{equation}\label{eq:KAM-quadratic}
 |\mathcal R_{n+1}|_{-1,\widetilde r_{n+1}}^{q,\gamma}
 \lesssim e^{-\widetilde{\sigma}_nN_n}|\mathcal R_n|_{-1,\widetilde r_n}^{q,\gamma}
       +\gamma^{-1}\widetilde{\sigma}_n^{-\kappa}
                      (|\mathcal R_n|_{-1,\widetilde r_n}^{q,\gamma})^2.
\end{equation}
It remains to close the estimates. For the high-frequency term,
\[
 \frac{Ce^{-\widetilde{\sigma}_nN_n}e_n}{e_{n+1}}
 =\begin{cases}
 Ce^{-\widetilde{\sigma}_0N_0}N_0^p,&n=0,\\
 Ce^{-\widetilde{\sigma}_nN_n}N_n^{p/3},&n\ge1.
 \end{cases}
\]
For \(N_0\) sufficiently large, both displayed cases are at
most \(1/2\). For the quadratic term, the two comparisons are
\[
 \frac{C\gamma^{-1}\widetilde{\sigma}_n^{-\kappa}e_n^2}
      {e_{n+1}}
 \le\begin{cases}
 CC_0\gamma^{-1}\widetilde{\sigma}^{-\kappa}E_0N_0^p,&n=0,\\
 CC_0\gamma^{-1}\widetilde{\sigma}^{-\kappa}E_0
       2^{\kappa n}N_{n-1}^{-p/2},&n\ge1.
 \end{cases}
\]
Condition~\eqref{eq:KAM-small} then bounds every case by \(1/2\).
Equation~\eqref{eq:KAM-quadratic} proves
\(|\mathcal R_{n+1}|_{-1,\widetilde r_{n+1}}^{q,\gamma}\le e_{n+1}\).
\end{proof}

\begin{lemma}[Convergence]\label{lem:KAM-convergence}
The spectral increments \(\varrho_j^{(n)}\) in Lemma~\ref{lem:KAM-iteration} converge on
 \(\mathcal O\) with respect to the norm \(|\cdot|_{-1}^{q,\gamma}\).
Letting \(\varrho_j^\infty=\varrho_{*,j}+\lim_n \varrho_j^{(n)}\), we have
\begin{equation}\label{eq:KAM-spectral-tail}
 |\varrho^\infty-\varrho_*-\varrho^{(n)}|_{-1}^{q,\gamma}
 \lesssim |\mathcal R_0|_{-1,\widetilde r_0}^{q,\gamma}N_{n-1}^{-p}\quad(n\ge0).
\end{equation}
The products
\[
 \Phi^{(n)}=e^{X_0}\cdots e^{X_{n-1}},\quad
 (\Phi^{(n)})^{-1}=e^{-X_{n-1}}\cdots e^{-X_0},\quad\Phi^{(0)}=\operatorname{Id},
\]
converge at width \(\widetilde r_0-\widetilde\sigma\) to maps \(\Phi_\infty,\Phi_\infty^{-1}\),
 respectively. Their limits satisfy \eqref{eq:eigenvalue-bound}--\eqref{eq:KAM-map-bound} and
 preserve all structures. Moreover, \(\mathcal G_\infty\subseteq\bigcap_{n\ge0}\mathcal G_n
 \subseteq\mathcal O\), and \eqref{eq:final-KAM} holds on this final set.
\end{lemma}
\begin{proof}
In this proof set \(E_0=|\mathcal R_0|_{-1,\widetilde r_0}^{q,\gamma}\) and
 \(e_n=C_0E_0N_{n-1}^{-p}\). The bound \eqref{eq:KAM-eigenincrement} gives convergence
 on \(\mathcal O\), \eqref{eq:KAM-spectral-tail}, and \eqref{eq:eigenvalue-bound}.
Reality and oddness pass to the limit after adding the fixed background \(\varrho_*\).
By \eqref{eq:KAM-spectral-tail}, when \(0<|\ell|\le N_n\),
\[
 \begin{aligned}
 |(d_j^\infty-d_k^\infty)-(d_j^{(n)}-d_k^{(n)})|
 &\lesssim e_n(\langle j\rangle^{-1}+\langle k\rangle^{-1}),\\
 Ce_n\langle N_n\rangle^\tau&\lesssim E_0
 \begin{cases}N_0^\tau,&n=0,\\N_{n-1}^{-p+\frac32\tau},&n\ge1.\end{cases}
 \end{aligned}
\]
The exponent on the second line is negative because \(p>\tfrac32(\tau+1)>\tfrac32\tau\).
The smallness condition \eqref{eq:KAM-small} makes both cases sufficiently small compared
 with \(\gamma\). Fix \(\lambda\in\mathcal G_\infty\). Initially \(\lambda\in\mathcal G_0=\mathcal O\).
If \(\lambda\in\mathcal G_n\), then for \(0<|\ell|\le N_n\),
\[
 \begin{aligned}
 |\omega\cdot\ell+d_j^{(n)}-d_k^{(n)}|
 &\ge|\omega\cdot\ell+d_j^\infty-d_k^\infty|
 -|(d_j^\infty-d_k^\infty)-(d_j^{(n)}-d_k^{(n)})|\\
 &\ge\gamma\langle\ell\rangle^{-\tau}.
 \end{aligned}
\]
Thus \(\lambda\in\mathcal G_{n+1}\) by \eqref{eq:KAM-step-good}. Induction proves
 \(\mathcal G_\infty\subseteq\bigcap_{n\ge0}\mathcal G_n=\mathcal G_*\subseteq\mathcal O\).
The convergence and invertibility of \(\Phi^{(n)}=
e^{X_0}\cdots e^{X_{n-1}}
\) follow from the summability
\[
 \sum_{n\ge0}|X_n|_{-1,\widetilde r_0-\widetilde\sigma}^{q,\gamma}
 \lesssim \gamma^{-1}\widetilde\sigma^{-\kappa}E_0.
\]
\end{proof}
\begin{proof}[Proof of Proposition~\ref{prop:KAM}]
Apply Lemma~\ref{lem:KAM-iteration} and then Lemma~\ref{lem:KAM-convergence}.
\end{proof}

We now invert the already straightened operator \(\widetilde{\mathscr N}\) of \eqref{eq:KAM-input}.
\begin{proposition}[Inverse]
\label{prop:normal-KAM-inverse}\label{prop:normal-inversion}
Assume Proposition~\ref{prop:KAM} and define
\begin{equation}\label{eq:normal-inverse-good}
 \begin{split}
 \mathcal G_{\mathrm{inv}}=\{\lambda\in\mathcal G_\infty:
 &|\omega\cdot\ell+d_j^\infty|\ge\gamma\langle\ell\rangle^{-\tau}\\
 &\text{for all }\ell\in\mathbb Z^\nu,\ j\in\mathbb S^\perp,\ j-\mathbf J\ell=0\}.
 \end{split}
\end{equation}
For \(\widetilde\sigma<\rho\le\widetilde r_0-\widetilde\sigma\), the inverse
 \(\widetilde{\mathscr N}^{-1}\) is a parameter family on \(\mathcal G_{\mathrm{inv}}\) with
\begin{equation}\label{eq:normal-KAM-inverse-estimate}
 \|\widetilde{\mathscr N}^{-1}h\|_{\rho-\widetilde\sigma}^{q,\gamma}
 \lesssim \gamma^{-1}\widetilde\sigma^{-\kappa}\|h\|_\rho^{q,\gamma}.
\end{equation}
\end{proposition}
\begin{proof}
On the traveling normal Fourier support define
\begin{equation}\label{eq:normal-diagonal-inverse-ext}
 (\mathscr N_\infty^{-1}g)_{\ell,j}=\frac{g_{\ell,j}}{\mathrm i(\omega\cdot\ell+d_j^\infty)},
\end{equation}
for any \(\lambda\in\mathcal G_{\mathrm{inv}}\). Because \(j=\mathbf J\ell\),
\[
 \omega\cdot\ell+d_j^\infty=(\omega+m_*\mathbf q)\cdot\ell
 -\frac{\beta j_1}{|j|_2^2+\mu}+\varrho_j^\infty.
\]
The bounds \eqref{eq:KAM-background-bounds} and \eqref{eq:eigenvalue-bound} on \(m_*\)
 and \(\varrho^\infty\) imply \(\gamma^{|\zeta|}|\partial_\lambda^\zeta(\omega\cdot\ell+d_j^\infty)|
 \le C\gamma\langle\ell\rangle\) for \(1\le|\zeta|\le q\). As in
 \eqref{eq:denominator-derivatives}, we have
 \(\gamma^{|\zeta|}|\partial_\lambda^\zeta(\frac1{\omega\cdot\ell+d_j^\infty})|
 \lesssim\gamma^{-1}\langle\ell\rangle^{(|\zeta|+1)\tau+|\zeta|}\), which proves
\begin{equation}\label{eq:normal-diagonal-inverse-bound}
 \|\mathscr N_\infty^{-1}g\|_{\rho-\widetilde\sigma}^{q,\gamma}
 \lesssim \gamma^{-1}\widetilde\sigma^{-\kappa}\|g\|_\rho^{q,\gamma}\quad(\widetilde\sigma<\rho).
\end{equation}
Define
\begin{equation}\label{eq:straightened-normal-inverse-formula}
 \widetilde{\mathscr N}^{-1}=\Phi_\infty\mathscr N_\infty^{-1}\Phi_\infty^{-1}.
\end{equation}
By \eqref{eq:KAM-map-bound} and the action estimate \eqref{eq:matrix-action}, the two
 KAM maps are bounded at every width \(0<\rho\le\widetilde r_0-\widetilde\sigma\). Consequently,
\begin{equation}\label{eq:straightened-normal-inverse-estimate}
 \|\widetilde{\mathscr N}^{-1}g\|_{\rho-\widetilde\sigma}^{q,\gamma}
 \lesssim \gamma^{-1}\widetilde\sigma^{-\kappa}\|g\|_\rho^{q,\gamma}
 \quad(\widetilde\sigma<\rho\le\widetilde r_0-\widetilde\sigma).
\end{equation}
\end{proof}

\section{Nash--Moser iteration}
\label{sec:nash-moser}

In this section, we develop a Nash--Moser iteration for the invariance equation. Combining the
triangular construction of the approximate right inverse with the reduction of the normal operator,
we construct successive corrections on nested good parameter sets and establish the estimates
needed to close the induction on decreasing analytic strips. The accumulated symplectic transport
transformations are retained in the nonlinear coordinates, while the KAM transformations are
used only to construct the normal inverses. 

\subsection{The initial step}
\label{subsec:nm-initialization}
The initial embedding and counterterm are
\[
 i_0=(\varphi,0,0),\qquad \alpha_0=\omega.
\]
The isotropic correction \eqref{eq:isocorrection} vanishes at \(i_0\), the frame
\eqref{eq:V} is the identity, and the physical field is
\[
 T_{\delta,0}(\varphi,x)=2\varepsilon\sum_{i=1}^{\nu}
 \sqrt{\beta(\jmath_i)_1\xi_i}\sin(\varphi_i+\jmath_i\cdot x).
\]
Let \(a_{\delta,0},L_{\delta,0}\) be given by \eqref{eq:normal-elliptic-coefficients}.
The normal operator is
\[
 \mathcal N_0:=\mathcal N(i_0,\alpha_0)=\Pi_{\mathbb S}^{\perp}
 \left[D_\omega+\partial_{x_1}(a_{\delta,0}\,\cdot)
 -\beta\partial_{x_1}L_{\delta,0}^{-1}\right]\Pi_{\mathbb S}^{\perp}.
\]
The finite-rank Hessian correction in \eqref{eq:normal-hessian-finite-rank} is zero since
\(Q=0\). Write \(U_0\) for the initial normal straightening transformation which will be chosen later and set its lift
\begin{equation}\label{eq:nm-initial-lift}
 T_0=\operatorname{diag}(\operatorname{Id}_{\mathbb R^\nu},\operatorname{Id}_{\mathbb R^\nu},U_0),
 \qquad \widehat T_0=\operatorname{diag}(T_0,\operatorname{Id}_{\mathbb R^\nu}).
\end{equation}
On the initial good set \eqref{eq:nm-initial-good}, the initialized nonlinear map and its derivative satisfy
\begin{equation}\label{eq:nm-initialized}
 \begin{aligned}
 F_0(u,\mathrm{a})&=T_0^{-1}\mathcal F(i_0+T_0u,\omega+\mathrm{a})=f_0+L_0 (u,\mathrm{a})+Q_0(u,\mathrm{a}),\\
 L_0[u,\mathrm{a}]&=T_0^{-1}\mathcal L(i_0,\omega)\widehat T_0[u,\mathrm{a}],\\
 Q_0(u,\mathrm{a})
&=-T_0^{-1}
\bigl[X_P(i_0+T_0u)-X_P(i_0)-DX_P(i_0)T_0u\bigr].
 \end{aligned}
\end{equation}
The initial defect is \(f_0=T_0^{-1}Z_0\), where Lemma~\ref{lem:P-estimates} gives
\begin{equation}\label{eq:nm-initial-defect}
 Z_0=\mathcal F(i_0,\omega),\qquad \|Z_0\|_{r_0}^{q,\gamma}\lesssim\varepsilon.
\end{equation}
We will prove in the next Lemma that the existence of $T_0$ which can straighten the normal operator of $\mathcal L(i_0,\omega)$ and then the approximate right inverse of $L_0$, since the linearization $\mathcal{L}(i_0,\omega)$ can be decoupled directly.

\begin{lemma}\label{lem:nm-initial-straightening}
Fix \(q\ge\nu\), \(r_0>0\), \(\tau>\nu-1\), \(p>32(\tau+1)\),
and \(\kappa=(q+1)\tau+q\). Let \(0<\gamma\le1\), \(0<\sigma_0\le1\),
\(72\sigma_0<r_0\), and let \(N_0\) be sufficiently large. If
\begin{equation}\label{eq:nm-initial-small}
 \varepsilon\gamma^{-2}\sigma_0^{-(2\kappa+2)}N_0^p\le c,
\end{equation}
then the following conclusions hold.

\textup{(1)} There are a real odd traveling displacement \(\vartheta_0\), a scalar drift
\(\mathfrak m_0\), and a real symplectic normal map
\(U_0=\Pi_{\mathbb S}^{\perp}\mathcal A_{\vartheta_0}\Pi_{\mathbb S}^{\perp}+\mathcal K_0\),
preserving reversibility and traveling structure, such that
\begin{equation}\label{eq:nm-initial-displacement}
 \|\vartheta_0\|_{r_0-2\sigma_0}^{q,\gamma}\lesssim\varepsilon\gamma^{-1}\sigma^{-\kappa},
 \qquad |\mathfrak m_0|^{q,\gamma}\lesssim\varepsilon,
\end{equation}
and
\begin{equation}\label{eq:nm-initial-integral}
 \mathcal K_0h=\sum_i\int_0^1\langle h,u_{0,i}(t)\rangle_{L_x^2}v_{0,i}(t)\,dt,
 \qquad \|\mathcal K_0\|_{r_0-5\sigma}^{q,\gamma}
 \lesssim\sigma^{-1}\bigl(\|\vartheta_0\|_{r_0-2\sigma}^{q,\gamma}\bigr)^2.
\end{equation}
For \(\sigma_0<\rho\le r_0-5\sigma_0\),
\begin{equation}\label{eq:nm-initial-map-bound}
 \begin{aligned}
 &\|(U_0^{\pm1}-\operatorname{Id})h\|_{\rho-\sigma_0}^{q,\gamma}
 +\|(U_0^*-\operatorname{Id})h\|_{\rho-\sigma_0}^{q,\gamma}\\
 &\hspace{35mm}\lesssim\varepsilon\gamma^{-1}\sigma_0^{-(\kappa+1)}\|h\|_\rho^{q,\gamma}.
 \end{aligned}
\end{equation}
The same bounds apply to the block lifts \(T_0\) defined in \eqref{eq:nm-initial-lift}. Set
\begin{equation}\label{eq:nm-initial-good}
 \mathcal C_0:=\{\lambda\in\mathcal P:|(\omega+\mathfrak m_0\mathbf q)\cdot\ell|
 \ge2\gamma\langle\ell\rangle^{-\tau},\ \ell\ne0\},
\end{equation}
where $\mathcal{P}$ is given in \eqref{initial para. set}.
On \(\mathcal C_0\), we have the conjugation
\[
 \mathfrak N_0=U_0^{-1}\mathcal N_0U_0,
\]
with
\begin{equation}\label{eq:nm-initial-normal}
 \mathfrak N_0:=D_\omega+\mathfrak m_0\partial_{x_1}
 -\Pi_{\mathbb S}^{\perp}\beta\partial_{x_1}\mathscr E_0^{-1}\Pi_{\mathbb S}^{\perp}
 +\mathscr F_0,\qquad
 \mathscr E_0:=b_0^{-1}\mathcal T_{\vartheta_0}^{-1}L_{\delta,0}\mathcal T_{\vartheta_0}.
\end{equation}
Here \(b_0=\mathcal T_{\vartheta_0}^{-1}(1+\partial_1\vartheta_0)\),
\(\mathscr E_0=-\operatorname{div}_x(\mathscr C_0\nabla_x)+\mu \mathfrak s_0\), and
\begin{equation}\label{eq:nm-initial-remainder}
 \mathscr F_0h=\sum_i\int_0^1\langle h,g_{0,i}(t)\rangle_{L_x^2}\chi_{0,i}(t)\,dt.
\end{equation}
With the norm of \eqref{eq:integral-finite-rank-norm},
\begin{equation}\label{eq:nm-initial-elliptic}
 \|\mathscr C_0-\operatorname{Id}\|_{r_0-5\sigma_0}^{q,\gamma}
 +\|\mathfrak s_0-1\|_{r_0-5\sigma_0}^{q,\gamma}+\|\mathscr F_0\|_{r_0-6\sigma_0}^{q,\gamma}
 \lesssim\varepsilon\gamma^{-1}\sigma_0^{-(\kappa+1)}.
\end{equation}

\textup{(2)} There are real symplectic maps \(\Phi_0^{\pm1}\) and real odd sequences
\(\mathfrak r_{0,j}\) satisfying
\begin{equation}\label{eq:nm-initial-KAM-bound}
 |\Phi_0^{\pm1}-\operatorname{Id}|_{-1,r_0-8\sigma_0}^{q,\gamma}
 \lesssim\varepsilon\gamma^{-2}\sigma_0^{-(2\kappa+2)},\qquad
 |\mathfrak r_0|_{-1}^{q,\gamma}\lesssim\varepsilon\gamma^{-1}\sigma_0^{-(\kappa+2)},
\end{equation}
such that on the set
\begin{equation}\label{eq:nm-initial-KAM-good}
 \Gamma_0:=\{\lambda\in\mathcal C_0:|\omega\cdot\ell+d_{0,j}-d_{0,k}|
 \ge2\gamma\langle\ell\rangle^{-\tau},\ \ell\ne0,\ j,k\in\mathbb S^\perp,\ j-k-\mathbf J\ell=0\},
\end{equation}
where \(d_{0,j}=\mathfrak m_0j_1-\frac{\beta j_1}{|j|_2^2+\mu}+\mathfrak r_{0,j}\),
we have the conjugation
\[
 \Phi_0^{-1}\mathfrak N_0\Phi_0=D_\omega+\operatorname{diag}_{j\in\mathbb S^\perp}(\mathrm i d_{0,j}).
\]
Finally, on the set
\begin{equation}\label{eq:nm-initial-inverse-good}
 \Lambda_0:=\{\lambda\in\Gamma_0:|\omega\cdot\ell+d_{0,j}|\ge\gamma\langle\ell\rangle^{-\tau},
 \ j\in\mathbb S^\perp,\ j-\mathbf J\ell=0\},
\end{equation}
the normal inverse satisfies
\begin{equation}\label{eq:nm-initial-normal-inverse}
 \|\mathfrak N_0^{-1}h\|_{\rho-\sigma_0}^{q,\gamma}\lesssim\gamma^{-1}\sigma_0^{-\kappa}\|h\|_\rho^{q,\gamma},
 \qquad \sigma_0<\rho\le r_0-9\sigma_0.
\end{equation}

\textup{(3)} On \(\Lambda_0\), \(L_0\) admits an approximate right inverse \(R_0\) with
\begin{equation}\label{eq:nm-initial-inverse}
 \begin{aligned}
 \|R_0g\|_{\rho-3\sigma_0}^{q,\gamma}&\lesssim\gamma^{-1}\sigma_0^{-\kappa}\|g\|_\rho^{q,\gamma},
 &&3\sigma_0<\rho\le r_0-9\sigma_0,\\
 \|(L_0R_0-\operatorname{Id})g\|_{\rho-4\sigma_0}^{q,\gamma}
 &\lesssim\gamma^{-1}\sigma_0^{-(\kappa+1)}\|Z_0\|_{r_0}^{q,\gamma}\|g\|_\rho^{q,\gamma},
 &&4\sigma_0<\rho\le r_0-9\sigma_0.
 \end{aligned}
\end{equation}

\textup{(4)} We have
\begin{equation*}
    F_0(v)=f_0+L_0v+Q_0(v),
\end{equation*}
with
\begin{equation}\label{eq:nm-initial-residual}
 f_0=T_0^{-1}Z_0,\qquad \|f_0\|_{r_0-6\sigma_0}^{q,\gamma}\lesssim\varepsilon,
\end{equation}
and the correction for approximate solution is defined by
\begin{equation}\label{eq:nm-initial-correction}
 h_0=(u_0,\mathrm{a}_0):=-R_0f_0,\qquad
 \|h_0\|_{r_0-12\sigma_0}^{q,\gamma}\lesssim\varepsilon\gamma^{-1}\sigma_0^{-\kappa}.
\end{equation}
The quadratic term satisfies
\begin{equation}\label{est. Q 0}
    \begin{aligned}
\|Q_0(u,\mathrm a)\|_{\rho-4\sigma_0}^{q,\gamma}
&\lesssim
\varepsilon\sigma_0^{-2}(\|u\|_\rho^{q,\gamma})^2,
\qquad 4\sigma_0<\rho\le\rho_0.
    \end{aligned}
\end{equation}
\end{lemma}
\begin{proof}
By \eqref{eq:normal-coefficient-bounds}, we can apply Proposition~\ref{prop:complete-normal-conjugation} with
\[
 \widetilde r=r_0,\quad \widetilde\sigma=\sigma_0,\quad m=0,\quad \mathfrak{a}=a_{\delta,0},\quad
 \mathscr E=L_{\delta,0},\quad \mathscr F=0,
\]
which gives part \textup{(1)}. Write
\[
 \mathfrak N_0=D_\omega+\mathfrak m_0\partial_{x_1}+\mathfrak R_0,\qquad
 \mathfrak R_0=-\Pi_{\mathbb S}^{\perp}\beta\partial_{x_1}\mathscr E_0^{-1}\Pi_{\mathbb S}^{\perp}
 +\mathscr F_0.
\]
Since the elliptic coefficients are close to the identity, applying \eqref{eq:elliptic-inverse-bound} gives
\[
 |\mathfrak R_0+\Pi_{\mathbb S}^{\perp}\beta\partial_{x_1}A_\mu^{-1}\Pi_{\mathbb S}^{\perp}|_{-1,r_0-7\sigma_0}^{q,\gamma}
 \lesssim\varepsilon\gamma^{-1}\sigma_0^{-(\kappa+2)}
\]
by Lemma~\ref{lem:elliptic-inverse}. Then we apply Proposition~\ref{thm:KAM-reduction} with
\(\widetilde r_0=r_0-7\sigma_0\); the straightened inverse in
Proposition~\ref{prop:normal-inversion} gives part \textup{(2)}.

It remains to prove the existence of an approximate right inverse of $L_0$. By \eqref{eq:nm-initialized} and \eqref{eq:factorization}, we have
\[
 L_0=\overline V_0\overline{\mathbb D}_0\widehat{\overline V}_0^{-1}+\overline{\mathcal E}_0
\]
with
\[
 \overline V_0:=T_0^{-1}V_0T_0,\qquad
 \overline{\mathbb D}_0:=T_0^{-1}\mathbb D_0\widehat T_0,\qquad
 \overline{\mathcal E}_0:=T_0^{-1}\overline{\mathcal E}_0\widehat T_0.
\]
Note that at the torus \((i_0,\alpha_0)=(\varphi,0,0,\omega)\),
\[
 i_{\delta,0}=i_0,\qquad G_{\delta,0}=\operatorname{Id},\qquad V_0=\operatorname{Id}.
\]
Thus, by \eqref{eq:D}, the triangular system to be solved is
\begin{equation}\label{eq:nm-initial-triangular}
 \overline{\mathbb D}_0\begin{pmatrix}p\\y\\z\\\mathrm{a}\end{pmatrix}
 =\begin{pmatrix}
 D_\omega p-K_{20}y-K_{11}^*U_0z-\mathrm{a}\\D_\omega y\\
 \mathfrak N_0z-U_0^{-1}\mathcal J_0 K_{11}y
 \end{pmatrix}.
\end{equation}
Thus the equation \(\overline{\mathbb D}_0(p,y,z,\mathrm{a})=(g_\theta,g_I,g_w)\) admits a solution
\[
 \begin{aligned}
 y&=D_\omega^{-1}g_I,\\
 z&=\mathfrak N_0^{-1}\left(g_w+U_0^{-1}\mathcal J_0 K_{11}y\right),\\
 p&=D_\omega^{-1}[g_\theta+K_{20}y+K_{11}^*U_0z+\mathrm{a}],\\
 \mathrm{a}&=-\langle g_\theta+K_{20}y+K_{11}^*U_0z\rangle_\varphi.
 \end{aligned}
\]
Then, by Lemma~\ref{lem:chart-Hessian-blocks}, \eqref{eq:nm-initial-normal-inverse},
and \eqref{eq:nm-initial-map-bound}, we obtain the first estimate in \eqref{eq:nm-initial-inverse}
by defining \(R_0:=\widehat{\overline V}_0\overline{\mathbb D}_0^{-1}\overline V_0^{-1}\).
For the second estimate, \eqref{eq:factorization} reads
\(\mathcal E(i_0,\alpha_0)=\mathcal R_{Z_0}\), and we have
\[
 L_0R_0-\operatorname{Id}=\overline{\mathcal E}_0R_0=T_0^{-1}\mathcal R_{Z_0}\widehat T_0R_0.
\]
Then the result follows from Lemma~\ref{lem:chart-Hessian-blocks} and \eqref{eq:error-terms}. 

In order to estimate $f_1$, we must give the bounds for the quartic terms. Note that one has
\[
Q_0(u,\mathrm a)
=-T_0^{-1}\mathcal J_0\int_0^1
[D^2P(i_0+tT_0u)-D^2P(i_0)]T_0u\,\mathrm dt.
\]
For any \(\sigma_0^{-1}\|u\|_{\rho_0}^{q,\gamma}\) small enough, the estimate \eqref{est. Q 0} follows by applying Lemma \ref{lem:P-hessian-pullback-difference} with 
\[
\vartheta=0,\qquad r=\rho_0-2\sigma_0,\qquad
i^{(1)}=i_0,\qquad i^{(2)}=i_0+tT_0u.
\]
\end{proof}

\subsection{The Nash--Moser iteration}\label{subsec:nm-exact-update}
We describe the iteration scheme. Choose the iteration parameters
\begin{equation}\label{eq:nm-schedule}
 \begin{gathered}
 \sigma_0=\min\{1,r_0/72\},\qquad \sigma_n=\sigma_0 2^{-n},\\
 \rho_0=r_0-12\sigma_0,\qquad \rho_{n+1}=\rho_n-12\sigma_n,\\
 \rho_n=r_0-36\sigma_0+24\sigma_0 2^{-n},\qquad \rho_\infty=r_0-36\sigma_0\ge\tfrac{r_0}{2},\\
 \varepsilon_0=\varepsilon\gamma^{-1}\sigma_0^{-\kappa},\qquad H_n=\varepsilon_0e^{-(3/2)^n},\\
 E_0=\varepsilon,\qquad E_n=\sigma_{n-1}^{-2}H_{n-1}^2\quad(n\ge1).
 \end{gathered}
\end{equation}
For \(n\ge1\), define the non-resonate sets
\begin{equation}\label{eq:nm-normal-good-sets}
 \begin{aligned}
 \mathcal C_n&=\{\lambda\in\Lambda_{n-1}:|(\omega+\mathfrak m_n(\lambda)\mathbf q)\cdot\ell|
 \ge2\gamma\langle\ell\rangle^{-\tau},\ \ell\ne0\},\\
 \Gamma_n&=\{\lambda\in\mathcal C_n:|\omega\cdot\ell+d_{n,j}-d_{n,k}|
 \ge2\gamma\langle\ell\rangle^{-\tau},\ \ell\ne0,\ j,k\in\mathbb S^\perp,\ j-k-\mathbf J\ell=0\},\\
 \Lambda_n&=\{\lambda\in\Gamma_n:|\omega\cdot\ell+d_{n,j}|\ge\gamma\langle\ell\rangle^{-\tau},
 \ j\in\mathbb S^\perp,\ j-\mathbf J\ell=0\}.
 \end{aligned}
\end{equation}
These are the sets for the \(n\)-th straightening, KAM diagonalization, and normal inversion,
respectively. The initial sets are given in Lemma~\ref{lem:nm-initial-straightening}.

Starting from the initialized germ \(F_0(v)=f_0+L_0v+Q_0(v)\) on \(\Lambda_0\),
write \(\widehat T=\operatorname{diag}(T,\operatorname{Id}_{\mathbb R^\nu})\) and set
\begin{equation}\label{eq:nm-cumulative-maps}
 \begin{gathered}
 U^{(0)}=U_0,\qquad U^{(n+1)}=U^{(n)}U_{n+1},\\
 T^{(n)}=\operatorname{diag}(\operatorname{Id}_{\mathbb R^\nu},\operatorname{Id}_{\mathbb R^\nu},U^{(n)}),\\
 T_{n+1}=\operatorname{diag}(\operatorname{Id}_{\mathbb R^\nu},\operatorname{Id}_{\mathbb R^\nu},U_{n+1}),
 \qquad T^{(n+1)}=T^{(n)}T_{n+1}.
 \end{gathered}
\end{equation}
Assume that the construction has been completed through \(n\ge0\). The nonlinear map
\begin{equation}\label{eq:nm-retained-equation}
 F_n(v)=f_n+L_nv+Q_n(v)=(T^{(n)})^{-1}\mathcal F(i_n+T^{(n)}u,\alpha_n+\mathrm{a}),\qquad v=(u,\mathrm{a}),
\end{equation}
is defined on the current good set \(\Lambda_n\), with \(Q_n(0)=dQ_n(0)=0\).
Let \(R_n\) be the constructed approximate right inverse of \(L_n\).
The approximate solutions have been constructed as
\begin{equation}\label{eq:nm-physical-update}
 \begin{gathered}
 h_n=(u_n,\mathrm{a}_n)=-R_nf_n,\\
 i_{n+1}=i_n+T^{(n)}u_n,\qquad \alpha_{n+1}=\alpha_n+\mathrm{a}_n,
 \end{gathered}
\end{equation}
with error
\begin{equation}\label{eq:nm-physical-defect}
 Z_{n+1}:=\mathcal F(i_{n+1},\alpha_{n+1})=T^{(n)}F_n(h_n).
\end{equation}
To construct the next correction, consider the linear equation
\(F_n(h_n)+dF_n(h_n)(v-h_n)=0\), that is,
\begin{equation}\label{eq:nm-next-linear-equation}
 (\operatorname{Id}-L_nR_n)f_n+Q_n(h_n)+(L_n+dQ_n(h_n))(v-h_n)=0.
\end{equation}
The next normal straightening supplies a transformation \(T_{n+1}\). On its good set define
\begin{equation}\label{eq:nm-next-equation}
 F_{n+1}(v)=T_{n+1}^{-1}F_n(h_n+\widehat T_{n+1}v)
 =f_{n+1}+L_{n+1}v+Q_{n+1}(v),
\end{equation}
where
\begin{equation}\label{eq:nm-derivative-recursion}
 L_{n+1}:=T_{n+1}^{-1}(L_n+dQ_n(h_n))\widehat T_{n+1},
\end{equation}
\begin{equation}\label{eq:nm-residual-recursion}
 f_{n+1}:=T_{n+1}^{-1}[(\operatorname{Id}-L_nR_n)f_n+Q_n(h_n)],
\end{equation}
and
\begin{equation}\label{eq:nm-remainder-recursion}
 \begin{aligned}
 Q_{n+1}(v)
 &=T_{n+1}^{-1}\bigl[Q_n(h_n+\widehat T_{n+1}v)-Q_n(h_n)
 -dQ_n(h_n)\widehat T_{n+1}v\bigr]\\
 &=-(T^{(n+1)})^{-1}
\bigl[X_P(i_{n+1}+T^{(n+1)}u)-X_P(i_{n+1})-DX_P(i_{n+1})T^{(n+1)}u\bigr]
 \end{aligned}
\end{equation}
Equation~\eqref{eq:nm-next-linear-equation} is equivalent to
\[
 f_{n+1}+L_{n+1}\widehat T_{n+1}^{-1}(v-h_n)=0.
\]
Once the next approximate inverse \(R_{n+1}\) is constructed, set
\(h_{n+1}=-R_{n+1}f_{n+1}\) and \(v=h_n+\widehat T_{n+1}h_{n+1}\),
which gives the next approximation.

\begin{theorem}[Nash--Moser iteration]\label{prop:nm-iteration}
Let the iteration parameters be \eqref{eq:nm-schedule}. Assume
\begin{equation}\label{eq:nm-iteration-small}
 \varepsilon\gamma^{-2}\sigma_0^{-(4\kappa+2)}N_0^p\le c
\end{equation}
for some sufficiently small \(c\). Then, for every \(n\ge0\):

\textup{(i)} There is a parameter family
\(h_n=(u_{n,\theta},u_{n,I},u_{n,w},\mathrm{a}_n)=-R_nf_n\) on the nested good set
\(\Lambda_n\) of \eqref{eq:nm-normal-good-sets}, with derivatives through order \(q\), such that
\begin{equation}\label{eq:nm-inductive-envelopes}
 \|h_n\|_{\rho_n}^{q,\gamma}\lesssim H_n.
\end{equation}

\textup{(ii)} The initial error satisfies \eqref{eq:nm-initial-residual}. The error defined in
\eqref{eq:nm-residual-recursion} satisfies
\begin{equation}\label{eq:nm-wide-residual-envelope}
 \|f_n\|_{\rho_{n-1}-9\sigma_{n-1}}^{q,\gamma}\lesssim E_n,\qquad n\ge1.
\end{equation}
\end{theorem}

\subsection{The normal operator and approximate right inverse}
\label{subsec:nm-normal-preparation}
We analyze the construction of \(T_{n+1}\) in \eqref{eq:nm-derivative-recursion}
and the approximate right inverse of \(L_{n+1}\). By \eqref{eq:nm-retained-equation},
the relation of the \(n\)-th step's linearized operator with the original one is
\begin{equation}\label{eq:nm-updated-derivative}
 L_n+dQ_n(h_n)
 =(T^{(n)})^{-1}\mathcal L(i_{n+1},\alpha_{n+1})\widehat T^{(n)},
\end{equation}
and, in the isotropic frame at the updated torus (see Proposition~\ref{prop:factorization}),
\begin{equation}\label{eq:nm-updated-frame}
 \mathcal L(i_{n+1},\alpha_{n+1})=V_{n+1}\mathbb D(i_{n+1},\alpha_{n+1})\widehat V_{n+1}^{-1}
 +\mathcal E(i_{n+1},\alpha_{n+1}).
\end{equation}
Its normal operator is \(\mathcal N(i_{n+1},\alpha_{n+1})\). In the current coordinates it becomes
\begin{equation}\label{eq:nm-updated-normal}
 \mathscr N_{n+1}:=(U^{(n)})^{-1}\mathcal N(i_{n+1},\alpha_{n+1})U^{(n)}.
\end{equation}
After the next straightening, on the good set \(\mathcal C_{n+1}\),
\begin{equation}\label{eq:nm-next-normal}
 \mathfrak N_{n+1}:=U_{n+1}^{-1}\mathscr N_{n+1}U_{n+1}
 =(U^{(n+1)})^{-1}\mathcal N(i_{n+1},\alpha_{n+1})U^{(n+1)}.
\end{equation}
This is the normal operator in \(L_{n+1}\). We give a more explicit expression for \(\mathscr N_{n+1}\).
Define
\begin{equation}\label{eq:nm-jacobian-definition}
 b_n=\mathcal T_{\alpha^{[n]}}^{-1}(1+\partial_{x_1}\alpha^{[n]}),\qquad
 \mathfrak c_n=\mathcal T_{\alpha^{[n]}}^{-1}\partial_{x_2}\alpha^{[n]},\qquad
 \mathfrak d_{n,k}=\mathcal T_{\alpha^{[n]}}^{-1}\partial_{\varphi_k}\alpha^{[n]},\quad 1\le k\le\nu.
\end{equation}
On \(\Lambda_n\), we assume the \(n\)-th step's normal operator is
\begin{equation}\label{eq:nm-saved-normal-structure}
 \begin{aligned}
 \mathfrak N_n&:=(U^{(n)})^{-1}\mathcal N(i_n,\alpha_n)U^{(n)}=D_\omega+\mathfrak m_n\partial_{x_1}+\mathfrak R_n,\\
 \mathfrak R_n&:=-\Pi_{\mathbb S}^{\perp}\beta\partial_{x_1}\mathscr E_n^{-1}\Pi_{\mathbb S}^{\perp}+\mathscr F_n,\\
 \mathscr E_n&:=b_n^{-1}\mathcal T_{\alpha^{[n]}}^{-1}L_{\delta,n}\mathcal T_{\alpha^{[n]}},\qquad
 L_{\delta,n}:=-\nabla_x\cdot\mathscr A_{\delta,n}\nabla_x+\mu s_{\delta,n},
 \end{aligned}
\end{equation}
where
\begin{equation}\label{eq:nm-cumulative-normal-map}
 U^{(n)}:=\Pi_{\mathbb S}^{\perp}\mathcal A_{\alpha^{[n]}}\Pi_{\mathbb S}^{\perp}+\mathcal K^{(n)},\qquad
 \mathcal K^{(n)}h=\sum_i\int_0^1\langle h,u_i^{(n)}(t)\rangle_{L_x^2}v_i^{(n)}(t)\,dt,
\end{equation}
is the symplectic correction on the normal space for \(\mathcal A_{\alpha^{[n]}}\)
(see Lemma~\ref{lem:normal-repair}). Note that \(\mathfrak R_n\) includes the constant dispersive operator
and the small KAM remainder is
\[
 \mathfrak R_n+\Pi_{\mathbb S}^{\perp}\beta\partial_{x_1}A_\mu^{-1}\Pi_{\mathbb S}^{\perp}.
\]
By \eqref{eq:nm-saved-normal-structure}, we can rewrite \eqref{eq:nm-updated-normal} in a difference form:
\[
 \mathscr N_{n+1}=\mathfrak N_n+(U^{(n)})^{-1}
 [\mathcal N(i_{n+1},\alpha_{n+1})-\mathcal N(i_n,\alpha_n)]U^{(n)}.
\]
In the original coordinates, the normal operator difference is
\[
 \mathcal N(i_{n+1},\alpha_{n+1})-\mathcal N(i_n,\alpha_n)
 =\Pi_{\mathbb S}^{\perp}\Delta\mathcal M_n\Pi_{\mathbb S}^{\perp}+\mathscr F_{\delta,n+1}-\mathscr F_{\delta,n},
\]
where the finite-rank correction in Section~\ref{sec:iteration} is denoted by \(\mathscr F_{\delta,k}\), and
\begin{equation}\label{eq:nm-physical-normal-difference}
 \Delta\mathcal M_n:=\partial_{x_1}((a_{\delta,n+1}-a_{\delta,n})\,\cdot)
 -\beta\partial_{x_1}(L_{\delta,n+1}^{-1}-L_{\delta,n}^{-1}).
\end{equation}
Conjugation by \(\mathcal A_{\alpha^{[n]}}\) gives
\begin{equation}\label{eq:nm-transport-increment-definition}
 \begin{aligned}
 \mathcal A_{\alpha^{[n]}}^{-1}[\partial_{x_1}((a_{\delta,n+1}-a_{\delta,n})\,\cdot)]\mathcal A_{\alpha^{[n]}}h
 &=\partial_{x_1}(\mathfrak{a}_{n+1}h),\\
 \mathfrak{a}_{n+1}&:=\mathcal T_{\alpha^{[n]}}^{-1}[(a_{\delta,n+1}-a_{\delta,n})(1+\partial_{x_1}\alpha^{[n]})].
 \end{aligned}
\end{equation}
By \eqref{eq:nm-physical-normal-difference} and \eqref{eq:nm-transport-increment-definition}, we define
\begin{equation}\label{eq:nm-conjugated-difference}
 \Delta\widetilde{\mathcal M}_n:=\mathcal A_{\alpha^{[n]}}^{-1}\Delta\mathcal M_n\mathcal A_{\alpha^{[n]}}
 =\partial_{x_1}(\mathfrak{a}_{n+1}\,\cdot)-\beta\partial_{x_1}(\widetilde{\mathscr E}_n^{-1}-\mathscr E_n^{-1}).
\end{equation}
Here
\begin{equation}\label{eq:nm-updated-elliptic-definition}
 \widetilde{\mathscr E}_n:=b_n^{-1}\mathcal T_{\alpha^{[n]}}^{-1}L_{\delta,n+1}\mathcal T_{\alpha^{[n]}}.
\end{equation}
Using \(\Pi_{\mathbb S}^{\perp}+\Pi_{\mathbb S}=\operatorname{Id}\), one obtains
\begin{equation}\label{eq:nm-before-straightening}
 \mathscr N_{n+1}=\Pi_{\mathbb S}^{\perp}
 [D_\omega+\mathfrak m_n\partial_{x_1}+\partial_{x_1}(\mathfrak{a}_{n+1}\,\cdot)
 -\beta\partial_{x_1}\widetilde{\mathscr E}_n^{-1}]\Pi_{\mathbb S}^{\perp}+\widetilde{\mathscr F}_{n+1},
\end{equation}
and
\begin{equation}\label{eq:nm-before-straightening-remainder}
 \begin{aligned}
 \widetilde{\mathscr F}_{n+1}={}&\mathscr F_n+(U^{(n)})^{-1}(\mathscr F_{\delta,n+1}-\mathscr F_{\delta,n})U^{(n)}\\
 &+(U^{(n)})^{-1}[\Pi_{\mathbb S}^{\perp}\mathcal A_{\alpha^{[n]}}\Pi_{\mathbb S}\Delta\widetilde{\mathcal M}_n\Pi_{\mathbb S}^{\perp}
 -\Pi_{\mathbb S}^{\perp}\Delta\mathcal M_n\Pi_{\mathbb S}\mathcal A_{\alpha^{[n]}}\Pi_{\mathbb S}^{\perp}]\\
 &+(U^{(n)})^{-1}[\Pi_{\mathbb S}^{\perp}\Delta\mathcal M_n\mathcal K^{(n)}
 -\mathcal K^{(n)}\Pi_{\mathbb S}^{\perp}\Delta\widetilde{\mathcal M}_n\Pi_{\mathbb S}^{\perp}].
 \end{aligned}
\end{equation}
We give the following iteration results for the normal operator \(\mathfrak N_n\) in \eqref{eq:nm-saved-normal-structure}.
\begin{proposition}\label{prop:nm-normal-step}
For any \(n\ge1\), assume the construction has been completed through index \(n-1\),
starting with Lemma~\ref{lem:nm-initial-straightening}. Then the following conclusions hold at index \(n\).

\textup{(1) (Normal straightening)} The normal operator on \(\mathcal C_n\) has the form
\begin{equation}\label{eq:nm-normal-straightening}
 \begin{aligned}
 \mathfrak N_n&:=D_\omega+\mathfrak m_n\partial_{x_1}+\mathfrak R_n,
 &\mathfrak R_n&:=-\Pi_{\mathbb S}^{\perp}\beta\partial_{x_1}\mathscr E_n^{-1}\Pi_{\mathbb S}^{\perp}+\mathscr F_n,\\
 \mathscr F_nh&:=\sum_i\int_0^1\langle h,g_{n,i}(t)\rangle_{L_x^2}\chi_{n,i}(t)\,dt,
 &\mathscr E_n&=-\operatorname{div}_x(\mathscr C_n\nabla_x)+\mu \mathfrak s_n.
 \end{aligned}
\end{equation}
The increments satisfy
\begin{align}
 |\mathfrak m_n-\mathfrak m_{n-1}|^{q,\gamma}&\lesssim\varepsilon\sigma_{n-1}^{-1}H_{n-1},\label{eq:nm-drift-increment}\\
 \|\mathscr C_n-\mathscr C_{n-1}\|_{\rho_{n-1}-6\sigma_{n-1}}^{q,\gamma}
 +\|\mathfrak s_n-\mathfrak s_{n-1}\|_{\rho_{n-1}-6\sigma_{n-1}}^{q,\gamma}
 &\lesssim\varepsilon\gamma^{-1}\sigma_{n-1}^{-(\kappa+2)}H_{n-1},\label{eq:nm-normal-geometric-increments}\\
 \|\mathscr F_n-\mathscr F_{n-1}\|_{\rho_{n-1}-7\sigma_{n-1}}^{q,\gamma}
 &\lesssim\varepsilon\gamma^{-1}\sigma_{n-1}^{-(\kappa+2)}H_{n-1}.\label{eq:nm-saved-integral-increment}
\end{align}
There are a real odd traveling displacement \(\vartheta_n\), with
\begin{equation}\label{eq:nm-step-displacement}
 \|\vartheta_n\|_{\rho_{n-1}-3\sigma_{n-1}}^{q,\gamma}
 \lesssim\varepsilon\gamma^{-1}\sigma_{n-1}^{-(\kappa+1)}H_{n-1},
\end{equation}
and a real symplectic normal map \(U_n\) such that
\[
 \mathfrak N_n=U_n^{-1}\mathscr N_nU_n=(U^{(n)})^{-1}\mathcal N(i_n,\alpha_n)U^{(n)},\qquad
 U^{(n)}=U^{(n-1)}U_n.
\]
Here \(U_n\) is the repaired density pullback of Lemma~\ref{lem:normal-repair}.
The cumulative map retains the form
\[
 U^{(n)}=\Pi_{\mathbb S}^{\perp}\mathcal A_{\alpha^{[n]}}\Pi_{\mathbb S}^{\perp}+\mathcal K^{(n)},\qquad
 \Xi_{\alpha^{[n]}}=\Xi_{\vartheta_n}\circ\Xi_{\alpha^{[n-1]}},
\]
with the integral representation and uniform bounds of Lemma~\ref{lem:nm-cumulative-map}.
The integral remainders are measured with their constructed representations in \eqref{eq:integral-finite-rank-norm}.

\textup{(2) (Normal inverse)} On \(\Gamma_n\), there is a real symplectic map \(\Phi_n\) satisfying
\begin{equation}\label{eq:nm-uniform-KAM-bound}
 |\Phi_n^{\pm1}-\operatorname{Id}|_{-1,\rho_{n-1}-9\sigma_{n-1}}^{q,\gamma}
 \lesssim\varepsilon\gamma^{-2}\sigma_0^{-(2\kappa+2)},
\end{equation}
such that
\begin{equation}\label{eq:nm-normal-diagonalization}
 \Phi_n^{-1}\mathfrak N_n\Phi_n=D_\omega+\operatorname{diag}_{j\in\mathbb S^\perp}(\mathrm i d_{n,j}),
\end{equation}
with
\begin{equation}\label{eq:nm-normal-spectral-increments}
 d_{n,j}=\mathfrak m_nj_1-\frac{\beta j_1}{|j|_2^2+\mu}+\mathfrak r_{n,j},\qquad
 |\mathfrak r_n-\mathfrak r_{n-1}|_{-1}^{q,\gamma}\lesssim\varepsilon\gamma^{-1}\sigma_{n-1}^{-(\kappa+3)}H_{n-1}.
\end{equation}
On \(\Lambda_n\), the normal operator has an inverse on the traveling normal space, and
\begin{equation}\label{eq:nm-normal-inverse}
 \|\mathfrak N_n^{-1}f\|_{\rho-\sigma_{n-1}}^{q,\gamma}
 \lesssim\gamma^{-1}\sigma_{n-1}^{-\kappa}\|f\|_\rho^{q,\gamma},\quad
 \sigma_{n-1}<\rho\le\rho_{n-1}-9\sigma_{n-1}.
\end{equation}

\textup{(3) (Approximate right inverse)} On \(\Lambda_n\), the linearized operator \(L_n\)
admits an approximate right inverse \(R_n\) with
\begin{equation}\label{eq:nm-normal-step-inverse}
 \|R_ng\|_{\rho-3\sigma_{n-1}}^{q,\gamma}\lesssim\gamma^{-1}\sigma_{n-1}^{-3\kappa}\|g\|_\rho^{q,\gamma},\quad
 3\sigma_{n-1}<\rho\le\rho_{n-1}-9\sigma_{n-1},
\end{equation}
and
\begin{equation}\label{eq:nm-normal-step-defect}
 \begin{aligned}
 &\|(L_nR_n-\operatorname{Id})g\|_{\rho-4\sigma_{n-1}}^{q,\gamma}\\
 &\quad\lesssim\gamma^{-2}\sigma_{n-1}^{-(4\kappa+3)}\|f_n\|_{\rho_{n-1}-9\sigma_{n-1}}^{q,\gamma}\|g\|_\rho^{q,\gamma},
 \qquad4\sigma_{n-1}<\rho\le\rho_{n-1}-9\sigma_{n-1}.
 \end{aligned}
\end{equation}

\textup{(4)} We have
\[
F_n(v)=f_n+L_n v+Q_n(v),\qquad v=(u,\mathrm{a}),
\]
with 
\begin{equation}\label{est. Q n}
    \begin{aligned}
\|Q_n(v)\|_{\rho-2\sigma_n}^{q,\gamma}
&\lesssim
\sigma_n^{-2}(\|u\|_\rho^{q,\gamma})^2,
\qquad 2\sigma_n<\rho\le\rho_n.
    \end{aligned}
\end{equation}
\end{proposition}

\noindent\textbf{Proof of Theorem~\ref{prop:nm-iteration}.}
\begin{proof}
The result follows by induction from Lemma~\ref{lem:nm-initial-straightening} and
Proposition~\ref{prop:nm-normal-step}, using the quadratic estimate for \(Q_n(h_n)\)
and the smallness conditions \eqref{eq:nm-iteration-small}.
\end{proof}

\noindent\textbf{Proof of Theorem~\ref{thm:limiting-torus-bounds}.}
\begin{proof}
Set
\[
 \Lambda_\infty:=\bigcap_{n\ge0}\Lambda_n.
\]
Since \(\sigma_0\le r_0/72\), the width
\[
 r_*:=\rho_\infty-2\sigma_0
\]
is positive.
We first control the cumulative transformations \(T^{(n)}\) on a fixed
analytic width. For \(k\ge1\), \eqref{eq:nm-step-displacement} gives
\[
 \sigma_k^{-1}
 \|\vartheta_k\|_{\rho_{k-1}-3\sigma_{k-1}}^{q,\gamma}
 \lesssim
 \varepsilon\gamma^{-1}
 \sigma_{k-1}^{-(\kappa+2)}H_{k-1},
\]
while \eqref{eq:nm-initial-displacement} gives
\[
 \sigma_0^{-1}\|\vartheta_0\|_{r_0-2\sigma_0}^{q,\gamma}
 \lesssim
 \varepsilon\gamma^{-1}\sigma_0^{-(\kappa+1)}.
\]
Then by the definition \eqref{eq:nm-cumulative-maps}, we have
\[
 \|T^{(n)}u\|_{\rho_n-\sum_{k=0}^n\sigma_k}^{q,\gamma}
 \lesssim
 \|u\|_{\rho_n}^{q,\gamma},
 \qquad n\ge0.
\]
As
\(\rho_n-\sum_{k=0}^n\sigma_n\ge \rho_n-2\sigma_0\ge r_*\),
it follows that
\begin{equation}\label{eq:nm-limit-cumulative-map}
 \|T^{(n)}u\|_{r_*}^{q,\gamma}
 \lesssim
 \|u\|_{\rho_n}^{q,\gamma},
 \qquad n\ge0.
\end{equation}
By \eqref{eq:nm-physical-update} and
\eqref{eq:nm-inductive-envelopes},
\[
 i_{n+1}-i_n=T^{(n)}u_n,
 \qquad
 \alpha_{n+1}-\alpha_n=\mathrm{a}_n,
\]
and therefore
\[
 \|i_{n+1}-i_n\|_{r_*}^{q,\gamma}
 +
 |\alpha_{n+1}-\alpha_n|^{q,\gamma}
 \lesssim H_n.
\]
Since
\[
 \sum_{n\ge0}H_n
 =
 \varepsilon_0\sum_{n\ge0}e^{-(3/2)^n}
 \lesssim\varepsilon_0,
\]
the sequences \(i_n\) and \(\alpha_n\) converge
uniformly on \(\Lambda_\infty\) at width \(r_*\). Denoting their
limits by \(i_\infty\) and \(\alpha_\infty\), we obtain
the corresponding bound:
\[
 |\alpha_\infty-\omega|^{q,\gamma}
 +
 \|i_\infty-i_0\|_{r_*}^{q,\gamma}
 \lesssim
 \varepsilon_0.
\]

We next prove the invariance equation. Setting \(v=0\) in
\eqref{eq:nm-retained-equation} gives
\[
 \mathcal F(i_n,\alpha_n)=T^{(n)}f_n.
\]
Hence \eqref{eq:nm-limit-cumulative-map} and
\eqref{eq:nm-wide-residual-envelope} imply
\[
 \begin{aligned}
 \|\mathcal F(i_n,\alpha_n)\|_{r_*}^{q,\gamma}
 \lesssim \|f_n\|_{\rho_n}^{q,\gamma}
 \le \|f_n\|_{\rho_{n-1}-9\sigma_{n-1}}^{q,\gamma}
 \lesssim E_n.
 \end{aligned}
\]
Finally, the continuity of the Hamiltonian
vector field on the corresponding analytic spaces therefore yields
\[
 \mathcal F(i_\infty,\alpha_\infty)=0
 \qquad\text{on }\Lambda_\infty.
\]
For linear stability, since \(\mathcal F(i_\infty,\alpha_\infty)=0\),
\eqref{eq:correction-transport} gives zero isotropic correction.
Lemma~\ref{lem:chart} therefore applies with \(i_\delta=i_\infty\).
In this chart let \(K_{20},K_{11},K_{02}\) be the blocks in
\eqref{eq:Kexp} for \(H_{\alpha_\infty}\circ G_\delta\).
Setting \(\mathrm{a}=0\) in \eqref{eq:K-linearization} and using
\(K_{10}=\omega\), \(\partial_\psi K_{00}=0\) and \(K_{01}=0\),
we obtain, with \(\psi(t)=\omega t\),
\[
 \begin{aligned}
  \dot p&=K_{20}(\psi(t))y+K_{11}(\psi(t))^*z,\\
  \dot y&=0,\\
  \dot z
        &=\mathcal J_0K_{02}(\psi(t))z+\mathcal J_0K_{11}(\psi(t))y(0).
 \end{aligned}
\]
On \(\Lambda_\infty\), put \(\mathcal B_n=U^{(n)}\Phi_n\).
By \eqref{eq:nm-initial-normal}, \eqref{eq:nm-normal-straightening}
and \eqref{eq:nm-normal-diagonalization}, with the initial
diagonalization supplied by Lemma~\ref{lem:nm-initial-straightening},
we have
\[
 \mathcal N(i_n,\alpha_n)\mathcal B_n
 =\mathcal B_n\bigl(D_\omega+
       \operatorname{diag}_{j\in\mathbb S^\perp}(\mathrm i d_{n,j})\bigr).
\]
The estimates
\eqref{eq:nm-initial-map-bound}, \eqref{eq:normal-map-bound},
and \eqref{eq:nm-step-displacement}, together with the matrix decay bounds \eqref{eq:nm-initial-KAM-bound},
\eqref{eq:nm-uniform-KAM-bound} and \eqref{eq:nm-relative-KAM},
give convergence of \(\mathcal B_n^{\pm1}\). The limits \(\mathcal B_\infty^{\pm1}\)
satisfy
\begin{equation}\label{eq:nm-stability-conjugacy-bound}
 \|\mathcal B_\infty^{\pm1}h\|_{\rho-2\sigma_0}\lesssim\|h\|_\rho,
 \qquad 2\sigma_0<\rho\le\rho_\infty .
\end{equation}
By \eqref{eq:nm-drift-increment} and
\eqref{eq:nm-normal-spectral-increments},
\(\mathfrak m_n\) and \(\mathfrak r_{n,j}\) converge, the latter in the
weighted sequence norm \(|\cdot|_{-1}\). Hence \(d_{n,j}\to d_j^\infty\)
with \(d_j^\infty\in\mathbb R\) and \(d_{-j}^\infty=-d_j^\infty\),
and we obtain
\[
 \mathcal N(i_\infty,\alpha_\infty)\mathcal B_\infty
 =\mathcal B_\infty\bigl(D_\omega+
        \operatorname{diag}_{j\in\mathbb S^\perp}(\mathrm i d_j^\infty)\bigr).
\]
In the variable \(z(t)=\mathcal B_\infty(\psi(t))u(t)\), the normal
equation is
\[
 \dot u_j+\mathrm i d_j^\infty u_j=f_j(\psi(t)),\qquad
 f=\mathcal B_\infty^{-1}\mathcal J_0K_{11}y(0).
\]
The estimate \eqref{eq:nm-retained-coupling-bound} together with
\eqref{eq:matrix-action} gives
\[
\|f\|_{\rho_\infty}\lesssim\varepsilon|y(0)|.
\]
Set \(u(0)=\mathcal B_\infty(0)^{-1}z(0)\). The solution of the homogeneous equation evolves by the multipliers
\(e^{-\mathrm i d_j^\infty t}\), which preserve the spatial analytic norm.
It follows from
\eqref{eq:nm-stability-conjugacy-bound} that
\[
 \sup_{t\in\mathbb R}\|u(t)\|_{r_*-2\sigma_0}
 \lesssim \|z(0)\|_{r_*}
       +|y(0)|.
\]
Applying \(\mathcal B_\infty(\psi(t))\) gives \eqref{eq:nm-linear-stability}.
\end{proof}

\subsection{Proof of Proposition~\ref{prop:nm-normal-step}}
\label{subsec:nm-step-proof}

We prove the following lemmas before proving the induction step of Proposition~\ref{prop:nm-normal-step}.

\begin{lemma}[The cumulative normal map]\label{lem:nm-cumulative-map}
Under the induction assumptions through step \(n\), the functions \(b_n,\mathfrak c_n,\mathfrak d_{n,k}\)
defined in \eqref{eq:nm-jacobian-definition} satisfy
\begin{equation}\label{eq:nm-jacobian-bound}
 \|b_n-1\|_{\rho_{n-1}-5\sigma_{n-1}}^{q,\gamma}
 +\|\mathfrak c_n\|_{\rho_{n-1}-5\sigma_{n-1}}^{q,\gamma}
 +\|\mathfrak d_{n,k}\|_{\rho_{n-1}-5\sigma_{n-1}}^{q,\gamma}
 \lesssim\varepsilon\gamma^{-1}\sigma_0^{-(\kappa+1)},
\end{equation}
and, for \(h=\Pi_{\mathbb S}^{\perp}h\) and \(0<\rho\le\rho_{n-1}-6\sigma_{n-1}\),
\begin{equation}\label{eq:nm-map-composition-bound}
 \begin{aligned}
 \|(\mathcal T_{\alpha^{[n]}}^{-1}U^{(n)}-\operatorname{Id})h\|_\rho^{q,\gamma}
 &\lesssim\varepsilon\gamma^{-1}\sigma_0^{-(\kappa+1)}\|h\|_\rho^{q,\gamma},\\
 \|(U^{(n)})^{-1}h\|_\rho^{q,\gamma}+\|(U^{(n)})^*h\|_\rho^{q,\gamma}
 &\lesssim\|\mathcal T_{\alpha^{[n]}}^{-1}h\|_\rho^{q,\gamma}.
 \end{aligned}
\end{equation}
\end{lemma}
\begin{proof}
For \(1\le k\le n\), write, locally in this proof,
\[
 D_k=\|\vartheta_k\|_{\rho_{k-1}-3\sigma_{k-1}}^{q,\gamma},\qquad\delta_k=\sigma_{k-1}^{-1}D_k.
\]
The identities
\[
 \alpha^{[k]}=\alpha^{[k-1]}+\mathcal T_{\alpha^{[k-1]}}\vartheta_k,\qquad
 \mathcal T_{\alpha^{[k]}}^{-1}=\mathcal T_{\vartheta_k}^{-1}\mathcal T_{\alpha^{[k-1]}}^{-1}
\]
imply
\[
 b_k-1=\mathcal T_{\vartheta_k}^{-1}(b_{k-1}-1)+\mathcal T_{\vartheta_k}^{-1}[(\partial_{x_1}\vartheta_k)b_{k-1}].
\]
The parameter composition estimate therefore gives
\[
 \|b_k-1\|_{\rho_{k-1}-5\sigma_{k-1}}^{q,\gamma}-\|b_{k-1}-1\|_{\rho_{k-2}-5\sigma_{k-2}}^{q,\gamma}
 \lesssim\delta_k(1+\|b_{k-1}-1\|_{\rho_{k-2}-5\sigma_{k-2}}^{q,\gamma}),\quad2\le k\le n.
\]
The initial displacement bound gives
\[
 \|b_0-1\|_{\rho_0}^{q,\gamma}\lesssim\sigma_0^{-1}\|\alpha^{[0]}\|_{r_0-2\sigma_0}^{q,\gamma}
 \lesssim\varepsilon\gamma^{-1}\sigma_0^{-(\kappa+1)}.
\]
Since \(\sum_k\delta_k\lesssim\varepsilon\gamma^{-1}\varepsilon_0\sigma_0^{-(\kappa+2)}\ll1\),
the product of the relative factors is bounded. Hence
\[
 \|b_n-1\|_{\rho_{n-1}-5\sigma_{n-1}}^{q,\gamma}
 \lesssim\|b_0-1\|_{\rho_0}^{q,\gamma}+\sum_{k=1}^n\delta_k,
\]
which proves \eqref{eq:nm-jacobian-bound}. The same smallness gives
\(\|b_n^{-1}\|_{\rho_{n-1}-5\sigma_{n-1}}^{q,\gamma}\lesssim1\) by the Neumann series.
For \(\partial=\partial_{x_2}\) or \(\partial_{\varphi_i}\), the chain rule gives
\[
 \mathcal T_{\alpha^{[k]}}^{-1}\partial\alpha^{[k]}
 =\mathcal T_{\vartheta_k}^{-1}[(1+\partial_{x_1}\vartheta_k)
 \mathcal T_{\alpha^{[k-1]}}^{-1}\partial\alpha^{[k-1]}+\partial\vartheta_k],
\]
and proves the other bounds in \eqref{eq:nm-jacobian-bound}.

The representation of \(U^{(n)}\) in \eqref{eq:nm-cumulative-normal-map} gives
\begin{equation}\label{eq:nm-cumulative-map-composition}
 \mathcal T_{\alpha^{[n]}}^{-1}U^{(n)}h=b_nh-\sum_{j\in\mathbb S}
 (\mathcal T_{\alpha^{[n]}}^{-1}e^{\mathrm i j\cdot x})
 \langle h,\mathcal T_{\alpha^{[n]}}^{-1}e^{\mathrm i j\cdot x}\rangle_{L_x^2}
 +\mathcal T_{\alpha^{[n]}}^{-1}\mathcal K^{(n)}h.
\end{equation}
For the projection term, use
\[
 \mathcal T_{\alpha^{[k]}}^{-1}e^{\mathrm i j\cdot x}-e^{\mathrm i j\cdot x}
 =\mathcal T_{\vartheta_k}^{-1}(\mathcal T_{\alpha^{[k-1]}}^{-1}e^{\mathrm i j\cdot x}-e^{\mathrm i j\cdot x})
 +\mathcal T_{\vartheta_k}^{-1}e^{\mathrm i j\cdot x}-e^{\mathrm i j\cdot x},
\]
which gives
\begin{equation}\label{eq:nm-finite-mode-bound}
 \sum_{j\in\mathbb S}\|\mathcal T_{\alpha^{[n]}}^{-1}e^{\mathrm i j\cdot x}-e^{\mathrm i j\cdot x}\|_{\rho_{n-1}-5\sigma_{n-1}}^{q,\gamma}
 \lesssim\sum_{j\in\mathbb S}\|\mathcal T_{\alpha^{[0]}}^{-1}e^{\mathrm i j\cdot x}-e^{\mathrm i j\cdot x}\|_{\rho_0}^{q,\gamma}
 +\sum_{k=1}^nD_k\lesssim\varepsilon\gamma^{-1}\sigma_0^{-\kappa}.
\end{equation}
Since \(\langle h,e^{\mathrm i j\cdot x}\rangle_{L_x^2}=0\), the second term in
\eqref{eq:nm-cumulative-map-composition} is bounded with a factor \(\varepsilon\gamma^{-1}\sigma_0^{-\kappa}\).

For the integral correction,
\begin{equation}\label{eq:nm-cumulative-integral-representation}
 \mathcal T_{\alpha^{[n]}}^{-1}\mathcal K^{(n)}h
 =\sum_i\int_0^1(\mathcal T_{\alpha^{[n]}}^{-1}v_i^{(n)}(t))\langle h,u_i^{(n)}(t)\rangle_{L_x^2}\,dt,
\end{equation}
we analyze the recurrence of the defining vectors \(v_i^{(n)},u_i^{(n)}\).
The change of variables gives
\begin{equation}\label{eq:nm-cumulative-integral-recursion}
 \mathcal K^{(k)}=\mathcal K^{(k-1)}U_k+\Pi_{\mathbb S}^{\perp}\mathcal A_{\alpha^{[k-1]}}\mathcal K_k
 -\Pi_{\mathbb S}^{\perp}\mathcal A_{\alpha^{[k-1]}}\Pi_{\mathbb S}\mathcal A_{\vartheta_k}\Pi_{\mathbb S}^{\perp}.
\end{equation}
The first term in \eqref{eq:nm-cumulative-integral-recursion} shows that the old defining vectors become
\(U_k^*u_i^{(k-1)}(t),v_i^{(k-1)}(t)\), respectively.
The other two terms bring new vectors from the defining vectors of Lemma~\ref{lem:normal-repair}
and from the finite projection, which can be written as
\[
 \begin{gathered}
 v_{k,i}^{(1)}(t)=\Pi_{\mathbb S}^{\perp}\mathcal A_{\alpha^{[k-1]}}v_{k,i}(t),\qquad u_{k,i}^{(1)}(t)=u_{k,i}(t),\\
 v_{k,j}^{(2)}=-\Pi_{\mathbb S}^{\perp}\mathcal A_{\alpha^{[k-1]}}e^{\mathrm i j\cdot x},\qquad
 u_{k,j}^{(2)}=\Pi_{\mathbb S}^{\perp}\mathcal A_{\vartheta_k}^*e^{\mathrm i j\cdot x},\quad j\in\mathbb S.
 \end{gathered}
\]
Constant pairs are regarded as functions constant in \(t\).
The bounds \eqref{eq:nm-step-displacement}, \eqref{eq:normal-profile-bounds},
and \eqref{eq:normal-map-bound} give the recurrence estimate for the defining vectors in
\eqref{eq:nm-cumulative-integral-representation}. For the first correction term,
\begin{equation}\label{eq:nm-cumulative-vectors}
 \begin{aligned}
 \|\mathcal T_{\alpha^{[k]}}^{-1}v_i^{(k-1)}(t)\|_{\rho_{k-1}-5\sigma_{k-1}}^{q,\gamma}
 &\lesssim(1+\delta_k)\|\mathcal T_{\alpha^{[k-1]}}^{-1}v_i^{(k-1)}(t)\|_{\rho_{k-2}-5\sigma_{k-2}}^{q,\gamma},\\
 \|(U_k^*-\operatorname{Id})u_i^{(k-1)}(t)\|_{\rho_{k-1}-6\sigma_{k-1}}^{q,\gamma}
 &\lesssim\delta_k\|u_i^{(k-1)}(t)\|_{\rho_{k-2}-5\sigma_{k-2}}^{q,\gamma}.
 \end{aligned}
\end{equation}
For the second,
\begin{equation}\label{eq:nm-new-integral-vectors}
 \|\mathcal T_{\alpha^{[k]}}^{-1}v_{k,i}^{(1)}(t)\|_{\rho_{k-1}-5\sigma_{k-1}}^{q,\gamma}\lesssim\delta_k,\qquad
 \|u_{k,i}^{(1)}(t)\|_{\rho_{k-1}-5\sigma_{k-1}}^{q,\gamma}\lesssim D_k,
\end{equation}
and the third,
\begin{equation}\label{eq:nm-new-projection-vectors}
 \begin{aligned}
 \|\mathcal T_{\alpha^{[k]}}^{-1}v_{k,j}^{(2)}\|_{\rho_{k-1}-5\sigma_{k-1}}^{q,\gamma}
 &\lesssim\|b_{k-1}-1\|_{\rho_{k-2}-5\sigma_{k-2}}^{q,\gamma}
 +\sum_{j\in\mathbb S}\|\mathcal T_{\alpha^{[k-1]}}^{-1}e^{\mathrm i j\cdot x}-e^{\mathrm i j\cdot x}\|_{\rho_{k-2}-5\sigma_{k-2}}^{q,\gamma},\\
 \|u_{k,j}^{(2)}\|_{\rho_{k-1}-5\sigma_{k-1}}^{q,\gamma}&\lesssim D_k.
 \end{aligned}
\end{equation}
Hence the preceding bounds imply
\[
 \begin{split}
 &\|\mathcal T_{\alpha^{[k]}}^{-1}\mathcal K^{(k)}\|_{\rho_{k-1}-6\sigma_{k-1}}^{q,\gamma}
 -\|\mathcal T_{\alpha^{[k-1]}}^{-1}\mathcal K^{(k-1)}\|_{\rho_{k-2}-6\sigma_{k-2}}^{q,\gamma}\\
 &\quad\lesssim\delta_k\|\mathcal T_{\alpha^{[k-1]}}^{-1}\mathcal K^{(k-1)}\|_{\rho_{k-2}-6\sigma_{k-2}}^{q,\gamma}+\delta_kD_k+D_k.
 \end{split}
\]
The initial representation from \eqref{eq:nm-initial-displacement} and \eqref{eq:nm-initial-integral} has
\[
 \|\mathcal T_{\vartheta_0}^{-1}\mathcal K_0\|_{\rho_0}^{q,\gamma}
 \lesssim\sigma_0^{-1}(\|\vartheta_0\|_{r_0-2\sigma_0}^{q,\gamma})^2.
\]
Therefore
\begin{equation}\label{eq:nm-cumulative-integral-bound}
 \|\mathcal T_{\alpha^{[n]}}^{-1}\mathcal K^{(n)}\|_{\rho_{n-1}-6\sigma_{n-1}}^{q,\gamma}
 \lesssim\left(\|\mathcal T_{\vartheta_0}^{-1}\mathcal K_0\|_{\rho_0}^{q,\gamma}
 +\sum_{k=1}^n(D_k+\delta_kD_k)\right)\lesssim\varepsilon\gamma^{-1}\sigma_0^{-(\kappa+1)}.
\end{equation}
The estimate above, together with \eqref{eq:nm-jacobian-bound} and \eqref{eq:nm-finite-mode-bound},
proves \eqref{eq:nm-map-composition-bound}. For the inverse and adjoint, use
\[
 (U^{(n)})^{-1}h=(\Pi_{\mathbb S}^{\perp}\mathcal T_{\alpha^{[n]}}^{-1}U^{(n)})^{-1}
 \Pi_{\mathbb S}^{\perp}\mathcal T_{\alpha^{[n]}}^{-1}h,\qquad
 (U^{(n)})^*h=(\mathcal T_{\alpha^{[n]}}^{-1}U^{(n)})^*(b_n^{-1}\mathcal T_{\alpha^{[n]}}^{-1}h),
\]
to prove the second line of \eqref{eq:nm-map-composition-bound}.
\end{proof}

\begin{lemma}\label{lem:nm-physical-increment}
For the increment \(h_n=(u_n,\mathrm{a}_n)=(\theta_{n+1}-\theta_n,I_{n+1}-I_n,
(U^{(n)})^{-1}(w_{n+1}-w_n),\mathrm{a}_n)\), we have for \(1\le k\le n+1\),
\begin{equation}\label{eq:nm-physical-increment-bound}
 \|\theta_k-\theta_{k-1}\|_{\rho_{k-1}}^{q,\gamma}+\|I_k-I_{k-1}\|_{\rho_{k-1}}^{q,\gamma}
 +\|\mathcal T_{\alpha^{[k-1]}}^{-1}(w_k-w_{k-1})\|_{\rho_{k-1}}^{q,\gamma}\lesssim H_{k-1},
\end{equation}
and
\begin{equation}\label{eq:nm-cumulative-torus-bound}
 \|D_\varphi\theta_k-\operatorname{Id}\|_{\rho_{k-1}-\sigma_{k-1}}^{q,\gamma}
 +\|D_\varphi I_k\|_{\rho_{k-1}-\sigma_{k-1}}^{q,\gamma}
 +\|\mathcal T_{\alpha^{[k]}}^{-1}w_k\|_{\rho_{k-1}-6\sigma_{k-1}}^{q,\gamma}\lesssim\varepsilon_0\sigma_0^{-1}.
\end{equation}
Moreover, for \(\partial=\partial_{x_1},\partial_{x_2},\partial_\varphi\),
\begin{equation}\label{eq:nm-physical-increment-derivative}
 \|\mathcal T_{\alpha^{[k-1]}}^{-1}\partial(w_k-w_{k-1})\|_{\rho_{k-1}-\sigma_{k-1}}^{q,\gamma}
 \lesssim\sigma_{k-1}^{-1}H_{k-1},\qquad1\le k\le n+1,
\end{equation}
and
\begin{equation}\label{eq:nm-cumulative-normal-derivative}
 \|\mathcal T_{\alpha^{[k]}}^{-1}\partial w_k\|_{\rho_{k-1}-6\sigma_{k-1}}^{q,\gamma}
 \lesssim\varepsilon_0\sigma_0^{-1},\qquad1\le k\le n+1.
\end{equation}
\end{lemma}
\begin{proof}
Applying \eqref{eq:nm-map-composition-bound} to \(h=u_{n,w}\), and using the assumed bound
for \(h_n\), proves \eqref{eq:nm-physical-increment-bound}.
This difference estimate, together with the recurrence
\[
 \begin{aligned}
 D_\varphi\theta_k-\operatorname{Id}&=D_\varphi\theta_{k-1}-\operatorname{Id}+D_\varphi(\theta_k-\theta_{k-1}),\\
 D_\varphi I_k&=D_\varphi I_{k-1}+D_\varphi(I_k-I_{k-1}),\\
 \mathcal T_{\alpha^{[k]}}^{-1}w_k&=\mathcal T_{\vartheta_k}^{-1}
 [\mathcal T_{\alpha^{[k-1]}}^{-1}w_{k-1}+\mathcal T_{\alpha^{[k-1]}}^{-1}(w_k-w_{k-1})],
 \end{aligned}
\]
gives \eqref{eq:nm-cumulative-torus-bound}. The derivative identities are
\begin{equation}\label{eq:nm-physical-derivative-identities}
 \begin{aligned}
 \mathcal T_{\alpha^{[k-1]}}^{-1}\partial_{x_1}(w_k-w_{k-1})
 &=b_{k-1}\partial_{x_1}\mathcal T_{\alpha^{[k-1]}}^{-1}(w_k-w_{k-1}),\\
 \mathcal T_{\alpha^{[k-1]}}^{-1}\partial_{x_2}(w_k-w_{k-1})
 &=(\partial_{x_2}+\mathfrak c_{k-1}\partial_{x_1})\mathcal T_{\alpha^{[k-1]}}^{-1}(w_k-w_{k-1}),\\
 \mathcal T_{\alpha^{[k-1]}}^{-1}\partial_{\varphi_i}(w_k-w_{k-1})
 &=(\partial_{\varphi_i}+\mathfrak d_{k-1,i}\partial_{x_1})\mathcal T_{\alpha^{[k-1]}}^{-1}(w_k-w_{k-1}).
 \end{aligned}
\end{equation}
Cauchy's estimate from \(\rho_{k-1}\) to \(\rho_{k-1}-\sigma_{k-1}\), together with
\eqref{eq:nm-jacobian-bound}, proves \eqref{eq:nm-physical-increment-derivative}.
Then \eqref{eq:nm-physical-increment-derivative} yields \eqref{eq:nm-cumulative-normal-derivative}
by the similar recurrence
\[
 \mathcal T_{\alpha^{[k]}}^{-1}\partial w_k=\mathcal T_{\vartheta_k}^{-1}
 [\mathcal T_{\alpha^{[k-1]}}^{-1}\partial w_{k-1}
 +\mathcal T_{\alpha^{[k-1]}}^{-1}\partial(w_k-w_{k-1})].
\]
\end{proof}

\begin{lemma}\label{lem:nm-isotropic-difference}
The action variables of the corrected embeddings satisfy
\begin{equation}\label{eq:nm-isotropic-difference}
 \begin{aligned}
 \|I_{\delta,n+1}-I_{\delta,n}\|_{\rho_n-\sigma_n}^{q,\gamma}&\lesssim H_n,\\
 \|I_{\delta,n}-I_n\|_{\rho_{n-1}-10\sigma_{n-1}}^{q,\gamma}&\lesssim\gamma^{-1}\sigma_{n-1}^{-\kappa}E_n.
 \end{aligned}
\end{equation}
\end{lemma}
\begin{proof}
By \eqref{eq:isocorrection}, the exact difference is
\begin{equation}\label{eq:nm-action-difference}
 \begin{aligned}
 I_{\delta,n+1}-I_{\delta,n}={}& I_{n+1}-I_n+(D_\varphi\theta_{n+1})^{-T}(\mathfrak I_{i_{n+1}}-\mathfrak I_{i_n})\\
 &+[(D_\varphi\theta_{n+1})^{-T}-(D_\varphi\theta_n)^{-T}]\mathfrak I_{i_n},
 \end{aligned}
\end{equation}
and
\[
 \begin{aligned}
 \mathfrak I_{i_{n+1}}-\mathfrak I_{i_n}
 =\mathcal P_\varphi\Bigl(&-(I_{n+1}-I_n)\cdot D_\varphi\theta_n
 +(\theta_{n+1}-\theta_n)\cdot D_\varphi I_n+(\mathbb W_\perp(w_{n+1}-w_n,\partial_{\varphi_k}w_n))_{k=1}^\nu\\
 &-(I_{n+1}-I_n)\cdot D_\varphi(\theta_{n+1}-\theta_n)
 +\tfrac12\big(\mathbb W_\perp( w_{n+1}-w_n,\partial_{\varphi_k}(w_{n+1}-w_n))\big)_{k=1}^\nu\Bigr).
 \end{aligned}
\]
By the symplecticity of \(\mathcal A_{\alpha^{[n]}}\) on \(\mathcal H_0\),
\[
 \mathbb W_\perp(w_{n+1}-w_n,\partial_{\varphi_k}w_n)
 =\mathbb W\left(\frac{\mathcal T_{\alpha^{[n]}}^{-1}(w_{n+1}-w_n)}{b_n},
 \frac{\mathcal T_{\alpha^{[n]}}^{-1}\partial_{\varphi_k}w_n}{b_n}\right).
\]
Therefore the product and pairing estimates, together with
\eqref{eq:nm-physical-increment-bound}--\eqref{eq:nm-cumulative-normal-derivative}, give
\begin{equation}\label{eq:nm-isotropic-primitive-difference}
 \|\mathfrak I_{i_{n+1}}-\mathfrak I_{i_n}\|_{\rho_n-\sigma_n}^{q,\gamma}\lesssim H_n+\sigma_n^{-1}H_n^2.
\end{equation}

It remains to bound the old primitive by the error \(f_n\). For \(n\ge1\), \eqref{eq:correction-transport} reads
\[
 \mathfrak I_{i_n}=D_\omega^{-1}\mathcal P_\varphi(\mathbb W(Z_n,\partial_{\varphi_i}i_n))_{i=1}^\nu,\qquad Z_n=T^{(n)}f_n.
\]
Denote \(f_n=(f_{n,\theta},f_{n,I},f_{n,w})\). One has
\[
 \mathbb W(Z_n,\partial_{\varphi_i}i_n)=f_{n,\theta}\cdot\partial_{\varphi_i}I_n
 -f_{n,I}\cdot\partial_{\varphi_i}\theta_n+\mathbb W_\perp(U^{(n)}f_{n,w},\partial_{\varphi_i}w_n).
\]
For the last term, symplecticity gives
\[
 \mathbb W_\perp(U^{(n)}f_{n,w},\partial_{\varphi_i}w_n)
 =\mathbb W\left(\frac{\mathcal T_{\alpha^{[n]}}^{-1}U^{(n)}f_{n,w}}{b_n},
 \frac{\mathcal T_{\alpha^{[n]}}^{-1}\partial_{\varphi_i}w_n}{b_n}\right).
\]
Thus \eqref{eq:nm-map-composition-bound} and \eqref{eq:nm-cumulative-normal-derivative} prove
\begin{equation}\label{eq:nm-isotropic-primitive-bound}
 \|\mathfrak I_{i_n}\|_{\rho_{n-1}-10\sigma_{n-1}}^{q,\gamma}
 \lesssim\gamma^{-1}\sigma_{n-1}^{-\kappa}\|f_n\|_{\rho_{n-1}-9\sigma_{n-1}}^{q,\gamma},\qquad n\ge1.
\end{equation}
This is the second estimate in \eqref{eq:nm-isotropic-difference}. Since \(\theta_{n+1}=\theta_n+\Delta\theta\),
\[
 \|D_\varphi\theta_{n+1}-\operatorname{Id}\|_{\rho_n-\sigma_n}^{q,\gamma}\lesssim\sum_{k=0}^n\sigma_k^{-1}H_k,
\]
which implies that \(D_\varphi\theta_n\) and \(D_\varphi\theta_{n+1}\) have uniformly bounded inverses on this strip.
The inverse-difference identity
\[
 (D_\varphi\theta_{n+1})^{-T}-(D_\varphi\theta_n)^{-T}
 =-(D_\varphi\theta_{n+1})^{-T}(D_\varphi(\theta_{n+1}-\theta_n))^T(D_\varphi\theta_n)^{-T}
\]
then yields
\begin{equation}\label{eq:nm-angle-inverse-difference}
 \|(D_\varphi\theta_{n+1})^{-T}-(D_\varphi\theta_n)^{-T}\|_{\rho_n-\sigma_n}^{q,\gamma}\lesssim\sigma_n^{-1}H_n.
\end{equation}
On \(\Lambda_n\), substituting \eqref{eq:nm-isotropic-primitive-difference},
\eqref{eq:nm-isotropic-primitive-bound}, and \eqref{eq:nm-angle-inverse-difference}
in \eqref{eq:nm-action-difference} proves \eqref{eq:nm-isotropic-difference}.
\end{proof}

\begin{lemma}[The physical field]\label{lem:nm-physical-field-difference}
For \(j=1,2\), the original physical fields satisfy
\begin{equation}\label{eq:nm-physical-field-difference}
 \begin{aligned}
 \|\mathcal T_{\alpha^{[n]}}^{-1}(T_{\delta,n+1}-T_{\delta,n})\|_{\rho_n-\sigma_n}^{q,\gamma}&\lesssim\varepsilon H_n,\\
 \|\mathcal T_{\alpha^{[n]}}^{-1}(\partial_{x_j}T_{\delta,n+1}-\partial_{x_j}T_{\delta,n})\|_{\rho_n-\sigma_n}^{q,\gamma}&\lesssim\varepsilon\sigma_n^{-1}H_n,\\
 \|\mathcal T_{\alpha^{[n]}}^{-1}T_{\delta,n}\|_{\rho_{n-1}-6\sigma_{n-1}}^{q,\gamma}
 +\|\mathcal T_{\alpha^{[n]}}^{-1}\partial_{x_j}T_{\delta,n}\|_{\rho_{n-1}-6\sigma_{n-1}}^{q,\gamma}&\lesssim\varepsilon.
 \end{aligned}
\end{equation}
\end{lemma}
\begin{proof}
The physical field \eqref{eq:physical-torus} is
\[
 T_{\delta,m}=\varepsilon\left[2\sum_{i=1}^\nu\sqrt{\beta(\jmath_i)_1(\xi_i+I_{\delta,m,i})}
 \sin(\theta_{m,i}+\jmath_i\cdot x)+w_m\right],\qquad m=n,n+1.
\]
Hence \eqref{eq:nm-physical-increment-bound} and \eqref{eq:nm-isotropic-difference} give
\[
 \begin{aligned}
 &\|\mathcal T_{\alpha^{[n]}}^{-1}(T_{\delta,n+1}-T_{\delta,n})\|_{\rho_n-\sigma_n}^{q,\gamma}\\
 &\quad\lesssim\varepsilon[\|I_{\delta,n+1}-I_{\delta,n}\|_{\rho_n-\sigma_n}^{q,\gamma}
 +\|\Delta\theta\|_{\rho_n}^{q,\gamma}+\|\mathcal T_{\alpha^{[n]}}^{-1}\Delta w\|_{\rho_n}^{q,\gamma}]
 \lesssim\varepsilon H_n.
 \end{aligned}
\]
For the spatial derivatives, use their explicit expression
\[
 \partial_{x_j}T_{\delta,m}=\varepsilon\left[2\sum_{i=1}^\nu(\jmath_i)_j
 \sqrt{\beta(\jmath_i)_1(\xi_i+I_{\delta,m,i})}\cos(\theta_{m,i}+\jmath_i\cdot x)+\partial_{x_j}w_m\right].
\]
The tangential part of its difference satisfies the bound \(\lesssim\varepsilon H_n\), while the normal part is
controlled by \eqref{eq:nm-physical-increment-derivative}.

To obtain the last estimate, start with
\(\|\mathcal T_{\alpha^{[0]}}^{-1}\partial_{x_j}T_{\delta,0}\|_{\rho_0}^{q,\gamma}\lesssim\varepsilon\),
which follows from \(i_0=(\varphi,0,0)\).
For \(1\le k\le n\), the exact recurrence is
\[
 \begin{aligned}
 \mathcal T_{\alpha^{[k]}}^{-1}\partial_{x_j}T_{\delta,k}=\mathcal T_{\vartheta_k}^{-1}
 [&\mathcal T_{\alpha^{[k-1]}}^{-1}\partial_{x_j}T_{\delta,k-1}\\
 &+\mathcal T_{\alpha^{[k-1]}}^{-1}(\partial_{x_j}T_{\delta,k}-\partial_{x_j}T_{\delta,k-1})].
 \end{aligned}
\]
The spatial-derivative difference estimate \eqref{eq:nm-physical-field-difference}, applied at step \(k-1\), gives
\[
 \|\mathcal T_{\alpha^{[n]}}^{-1}\partial_{x_j}T_{\delta,n}\|_{\rho_{n-1}-6\sigma_{n-1}}^{q,\gamma}
 \lesssim\varepsilon\left(1+\sum_{k=0}^{n-1}\sigma_k^{-1}H_k\right)\lesssim\varepsilon.
\]
\end{proof}

\begin{lemma}[Elliptic coefficients]\label{lem:nm-elliptic-coefficients}
The elliptic operators \(\mathscr E_n\) in \eqref{eq:nm-saved-normal-structure}
and \(\widetilde{\mathscr E}_n\) in \eqref{eq:nm-updated-elliptic-definition} have the forms
\[
 \mathscr E_n=-\operatorname{div}_x(\mathscr C_n\nabla_x)+\mu \mathfrak s_n,\qquad
 \widetilde{\mathscr E}_n=-\operatorname{div}_x(\widetilde{\mathscr C}_n\nabla_x)+\mu\widetilde{\mathfrak s}_n,
\]
where
\begin{equation}\label{eq:nm-elliptic-coefficients}
 \begin{aligned}
 \mathscr C_n&=\frac1{b_n}\begin{pmatrix}b_n&\mathfrak c_n\\0&1\end{pmatrix}
 (\mathcal T_{\alpha^{[n]}}^{-1}\mathscr A_{\delta,n})\begin{pmatrix}b_n&0\\\mathfrak c_n&1\end{pmatrix},
 &\mathfrak s_n&=\frac{\mathcal T_{\alpha^{[n]}}^{-1}s_{\delta,n}}{b_n},\\
 \widetilde{\mathscr C}_n&=\frac1{b_n}\begin{pmatrix}b_n&\mathfrak c_n\\0&1\end{pmatrix}
 (\mathcal T_{\alpha^{[n]}}^{-1}\mathscr A_{\delta,n+1})\begin{pmatrix}b_n&0\\\mathfrak c_n&1\end{pmatrix},
 &\widetilde{\mathfrak s}_n&=\frac{\mathcal T_{\alpha^{[n]}}^{-1}s_{\delta,n+1}}{b_n}.
 \end{aligned}
\end{equation}
These coefficients satisfy
\begin{equation}\label{eq:nm-elliptic-background-bound}
 \|\mathscr C_n-\operatorname{Id}\|_{\rho_{n-1}-6\sigma_{n-1}}^{q,\gamma}
 +\|\mathfrak s_n-1\|_{\rho_{n-1}-6\sigma_{n-1}}^{q,\gamma}\lesssim\varepsilon\gamma^{-1}\sigma_0^{-(\kappa+1)},
\end{equation}
and
\begin{equation}\label{eq:nm-elliptic-difference-bound}
 \|\widetilde{\mathscr C}_n-\mathscr C_n\|_{\rho_n-\sigma_n}^{q,\gamma}
 +\|\widetilde{\mathfrak s}_n-\mathfrak s_n\|_{\rho_n-\sigma_n}^{q,\gamma}\lesssim\varepsilon\sigma_n^{-1}H_n.
\end{equation}
One has
\begin{equation}\label{eq:nm-elliptic-column-difference}
 \begin{aligned}
 |\nabla_x(\mathscr E_n^{-1}-A_\mu^{-1})|_{-1,\rho_{n-1}-6\sigma_{n-1}}^{q,\gamma}
 +|\nabla_x(\widetilde{\mathscr E}_n^{-1}-A_\mu^{-1})|_{-1,\rho_n-\sigma_n}^{q,\gamma}
 &\lesssim\varepsilon\gamma^{-1}\sigma_0^{-(\kappa+1)},\\
 |\nabla_x(\widetilde{\mathscr E}_n^{-1}-\mathscr E_n^{-1})|_{-1,\rho_n-\sigma_n}^{q,\gamma}
 &\lesssim\varepsilon\sigma_n^{-1}H_n.
 \end{aligned}
\end{equation}
\end{lemma}
\begin{proof}
The change-of-variables calculation in \eqref{eq:transported-elliptic-coefficients}
gives the displayed divergence forms \eqref{eq:nm-elliptic-coefficients}. Then we compute
\[
 \begin{aligned}
 \mathscr C_n-\operatorname{Id}&=\frac1{b_n}\begin{pmatrix}b_n&\mathfrak c_n\\0&1\end{pmatrix}
 [\mathcal T_{\alpha^{[n]}}^{-1}(\mathscr A_{\delta,n}-\operatorname{Id})]
 \begin{pmatrix}b_n&0\\\mathfrak c_n&1\end{pmatrix}
 +\frac1{b_n}\begin{pmatrix}b_n^2-b_n+\mathfrak c_n^2&\mathfrak c_n\\\mathfrak c_n&1-b_n\end{pmatrix},\\
 \mathfrak s_n-1&=\frac{\mathcal T_{\alpha^{[n]}}^{-1}(s_{\delta,n}-1)-(b_n-1)}{b_n}.
 \end{aligned}
\]
By \eqref{eq:normal-elliptic-coefficients} and \eqref{eq:nm-physical-field-difference},
\[
 \|\mathcal T_{\alpha^{[n]}}^{-1}(s_{\delta,n}-1)\|_{\rho_n}^{q,\gamma}
 +\|\mathcal T_{\alpha^{[n]}}^{-1}(\mathscr A_{\delta,n}-\operatorname{Id})\|_{\rho_n}^{q,\gamma}\lesssim\varepsilon.
\]
Combining this with \eqref{eq:nm-jacobian-bound} proves \eqref{eq:nm-elliptic-background-bound}.
For the difference, first note that
\[
 \begin{aligned}
 s_{\delta,n+1}-s_{\delta,n}&=-\beta^{-1}\partial_{x_2}(T_{\delta,n+1}-T_{\delta,n}),\\
 \frac1{s_{\delta,n+1}}-\frac1{s_{\delta,n}}&=-\frac{s_{\delta,n+1}-s_{\delta,n}}{s_{\delta,n+1}s_{\delta,n}},\\
 (\partial_{x_1}T_{\delta,n+1})^2-(\partial_{x_1}T_{\delta,n})^2
 &=\partial_{x_1}(T_{\delta,n+1}-T_{\delta,n})(\partial_{x_1}T_{\delta,n+1}+\partial_{x_1}T_{\delta,n}).
 \end{aligned}
\]
After application of \(\mathcal T_{\alpha^{[n]}}^{-1}\), the three identities above, the product estimate and
\eqref{eq:nm-physical-field-difference} give
\[
 \|\mathcal T_{\alpha^{[n]}}^{-1}(\mathscr A_{\delta,n+1}-\mathscr A_{\delta,n})\|_{\rho_n-\sigma_n}^{q,\gamma}
 +\|\mathcal T_{\alpha^{[n]}}^{-1}(s_{\delta,n+1}-s_{\delta,n})\|_{\rho_n-\sigma_n}^{q,\gamma}
 \lesssim\varepsilon\sigma_n^{-1}H_n.
\]
Then using the bounds \eqref{eq:nm-jacobian-bound} for \(b_n,b_n^{-1},\mathfrak c_n\),
we prove \eqref{eq:nm-elliptic-difference-bound}. Estimate~\eqref{eq:nm-elliptic-column-difference}
follows from Lemma~\ref{lem:elliptic-column}.
\end{proof}

\begin{lemma}[Transport coefficient]\label{lem:nm-transport-coefficient}
The transport coefficient \(\mathfrak{a}_{n+1}\) defined in \eqref{eq:nm-transport-increment-definition} satisfies
\begin{equation}\label{eq:nm-transport-coefficient}
 \|\mathfrak{a}_{n+1}\|_{\rho_n-\sigma_n}^{q,\gamma}\lesssim\varepsilon\sigma_n^{-1}H_n.
\end{equation}
\end{lemma}
\begin{proof}
First, the expression \(a_{\delta,k}=\partial_{x_2}p_{\delta,k}/s_{\delta,k}\) in
\eqref{eq:normal-elliptic-coefficients} also satisfies
\[
 a_{\delta,k}=L_{\delta,k}^{-1}\partial_{x_2}T_{\delta,k},\qquad k=n,n+1.
\]
Thus by the definitions of \(\widetilde{\mathscr E}_n,\mathscr E_n\), one has
\begin{equation}\label{eq:nm-transport-coefficient-identity}
 \begin{aligned}
 \mathcal T_{\alpha^{[n]}}^{-1}(a_{\delta,n+1}-a_{\delta,n})
 &={}\mathcal T_{\alpha^{[n]}}^{-1}[(L_{\delta,n+1}^{-1}-L_{\delta,n}^{-1})\partial_{x_2}T_{\delta,n+1}]
 +\mathcal T_{\alpha^{[n]}}^{-1}[L_{\delta,n}^{-1}\partial_{x_2}(T_{\delta,n+1}-T_{\delta,n})],\\
 &=(\widetilde{\mathscr E}_n^{-1}-\mathscr E_n^{-1})(b_n^{-1}\mathcal T_{\alpha^{[n]}}^{-1}\partial_{x_2}T_{\delta,n+1})\\
 &\quad+\mathscr E_n^{-1}(b_n^{-1}\mathcal T_{\alpha^{[n]}}^{-1}\partial_{x_2}(T_{\delta,n+1}-T_{\delta,n})).
 \end{aligned}
\end{equation}
By \eqref{eq:nm-elliptic-column-difference}, the two inverses and their difference are bounded
at the same width. Finally, \eqref{eq:nm-physical-field-difference},
\eqref{eq:nm-transport-coefficient-identity} and \(\sigma_n^{-1}H_n\lesssim1\) give
\begin{equation}\label{eq:nm-physical-transport-difference}
 \|\mathcal T_{\alpha^{[n]}}^{-1}(a_{\delta,n+1}-a_{\delta,n})\|_{\rho_n-\sigma_n}^{q,\gamma}
 \lesssim(\varepsilon^2+\varepsilon)\sigma_n^{-1}H_n\lesssim\varepsilon\sigma_n^{-1}H_n.
\end{equation}
Multiplication by the bounded function \(b_n\) proves \eqref{eq:nm-transport-coefficient}.
\end{proof}

\begin{lemma}\label{lem:nm-perturbation-hessian}
We have the following estimate for the perturbation in \eqref{eq:Halpha}:
\begin{equation}\label{eq:nm-hessian-difference}
 \left\|\mathcal T_{\alpha^{[n]}}^{-1}[D^2P(i_{\delta,n+1})-D^2P(i_{\delta,n})]u\right\|_\rho^{q,\gamma}
 \lesssim\varepsilon\sigma_n^{-1}H_n\|\mathcal T_{\alpha^{[n]}}^{-1}u\|_\rho^{q,\gamma},\quad0<\rho\le\rho_n-\sigma_n,
\end{equation}
and
\begin{equation}\label{eq:nm-hessian-bound}
 \|\mathcal T_{\alpha^{[n]}}^{-1}D^2P(i_{\delta,n})u\|_\rho^{q,\gamma}
 \lesssim\varepsilon\|\mathcal T_{\alpha^{[n]}}^{-1}u\|_\rho^{q,\gamma},\quad0<\rho\le\rho_{n-1}-6\sigma_{n-1}.
\end{equation}
\end{lemma}
\begin{proof}
By \eqref{eq:nm-jacobian-bound}, \eqref{eq:nm-finite-mode-bound}, and Lemma \ref{lem:nm-physical-increment}, we can apply Lemma~\ref{lem:P-hessian-pullback-difference} with
\[
 \vartheta=\alpha^{[n]},\qquad r=\rho_n-\sigma_n,\qquad
 (i^{(1)},i^{(2)})=(i_{\delta,n},i_{\delta,n+1}).
\]
By \eqref{eq:nm-physical-increment-bound} and \eqref{eq:nm-physical-increment-derivative}, we obtain \eqref{eq:nm-hessian-difference}.
Estimate~\eqref{eq:nm-hessian-bound}
follows from \eqref{eq:nm-hessian-difference} and \eqref{eq:nm-step-displacement}.
\end{proof}

\begin{lemma}\label{lem:nm-integral-remainder}
For the integral remainder in \eqref{eq:nm-before-straightening-remainder}, one has
\begin{equation}\label{eq:nm-before-straightening-integral-bound}
 \|\widetilde{\mathscr F}_{n+1}-\mathscr F_n\|_{\rho_n-2\sigma_n}^{q,\gamma}
 \lesssim\varepsilon\sigma_n^{-2}H_n.
\end{equation}
\end{lemma}
\begin{proof}
In this proof, denote the last two terms of \eqref{eq:nm-before-straightening-remainder} by \(S\).
In its integral finite-rank representation, the output and input defining vectors, in that order, are pairs
\[
 \begin{gathered}
 ((U^{(n)})^{-1}\Pi_{\mathbb S}^{\perp}\mathcal A_{\alpha^{[n]}}e^{\mathrm i j\cdot x},
 \Pi_{\mathbb S}^{\perp}(\Delta\widetilde{\mathcal M}_n)^*e^{\mathrm i j\cdot x}),\qquad
 (-(U^{(n)})^{-1}\Pi_{\mathbb S}^{\perp}\Delta\mathcal M_ne^{\mathrm i j\cdot x},
 \Pi_{\mathbb S}^{\perp}\mathcal T_{\alpha^{[n]}}^{-1}e^{\mathrm i j\cdot x}),\quad j\in\mathbb S,\\
 ((U^{(n)})^{-1}\Pi_{\mathbb S}^{\perp}\Delta\mathcal M_nv_i^{(n)}(t),u_i^{(n)}(t)),\qquad
 (-(U^{(n)})^{-1}v_i^{(n)}(t),\Pi_{\mathbb S}^{\perp}(\Delta\widetilde{\mathcal M}_n)^*\Pi_{\mathbb S}^{\perp}u_i^{(n)}(t)).
 \end{gathered}
\]
By \eqref{eq:nm-elliptic-column-difference}, \eqref{eq:nm-transport-coefficient},
and the definitions of \(\Delta\mathcal M_n,\Delta\widetilde{\mathcal M}_n\) in
\eqref{eq:nm-physical-normal-difference} and \eqref{eq:nm-conjugated-difference}, we have
\begin{equation}\label{eq:nm-conjugated-difference-bound}
 \|\Delta\widetilde{\mathcal M}_nh\|_{\rho_n-2\sigma_n}^{q,\gamma}
 +\|(\Delta\widetilde{\mathcal M}_n)^*h\|_{\rho_n-2\sigma_n}^{q,\gamma}
 \lesssim\varepsilon\sigma_n^{-2}H_n\|h\|_{\rho_n-\sigma_n}^{q,\gamma},
\end{equation}
and
\begin{equation}\label{eq:nm-physical-difference-conjugated-bound}
 \begin{aligned}
 \|\mathcal T_{\alpha^{[n]}}^{-1}\Delta\mathcal M_nh\|_{\rho_n-2\sigma_n}^{q,\gamma}
 &=\|b_n\Delta\widetilde{\mathcal M}_n(b_n^{-1}\mathcal T_{\alpha^{[n]}}^{-1}h)\|_{\rho_n-2\sigma_n}^{q,\gamma}\\
 &\lesssim\varepsilon\sigma_n^{-2}H_n\|\mathcal T_{\alpha^{[n]}}^{-1}h\|_{\rho_n-\sigma_n}^{q,\gamma}.
 \end{aligned}
\end{equation}
Consequently the preceding formula, \eqref{eq:nm-map-composition-bound}, and
\eqref{eq:nm-physical-difference-conjugated-bound} control each output vector involving
\((U^{(n)})^{-1}\Pi_{\mathbb S}^{\perp}\Delta\mathcal M_n\) at the stated width.
The last two pairs are summed using \eqref{eq:nm-cumulative-integral-bound}; the first two use
the finite-mode bound \eqref{eq:nm-finite-mode-bound}. Thus
\[
 \|S\|_{\rho_n-2\sigma_n}^{q,\gamma}\lesssim\varepsilon\sigma_n^{-2}H_n.
\]
It remains to estimate the finite-rank Hessian correction
\((U^{(n)})^{-1}(\mathscr F_{\delta,n+1}-\mathscr F_{\delta,n})U^{(n)}\).
The representation in \eqref{eq:normal-elliptic-coefficients} gives
\[
 \begin{aligned}
 (U^{(n)})^{-1}(\mathscr F_{\delta,n+1}-\mathscr F_{\delta,n})U^{(n)}h
 ={}&-\sum_{i=1}^{2\nu}\langle h,(U^{(n)})^*\Delta g_{\delta,i}\rangle_{L_x^2}
 (U^{(n)})^{-1}\beta\partial_1\chi_{\delta,n+1,i}\\
 &-\sum_{i=1}^{2\nu}\langle h,(U^{(n)})^*g_{\delta,n,i}\rangle_{L_x^2}
 (U^{(n)})^{-1}\beta\partial_1\Delta\chi_{\delta,i},
 \end{aligned}
\]
where the increments are
\[
 \Delta g_{\delta,i}:=g_{\delta,n+1,i}-g_{\delta,n,i},\qquad
 \Delta\chi_{\delta,i}:=\chi_{\delta,n+1,i}-\chi_{\delta,n,i},\qquad i=1,\ldots,2\nu.
\]
By the definitions \eqref{eq:normal-finite-rank-vectors} and \eqref{eq:normal-elliptic-coefficients}
of the defining vectors for \(\mathscr F_{\delta,n},\mathscr F_{\delta,n+1}\), it is equivalent to prove the following bounds:
\begin{equation}\label{eq:nm-defining-input-bound}
 \sum_{i=1}^{\nu}\|(U^{(n)})^*g_{\delta,m,i}\|_{\rho_n-\sigma_n}^{q,\gamma}\lesssim1,\qquad
 \sum_{i=1}^{\nu}\|(U^{(n)})^*\Delta g_{\delta,i}\|_{\rho_n-\sigma_n}^{q,\gamma}\lesssim\sigma_n^{-1}H_n,\quad m=n,n+1,
\end{equation}
and
\begin{equation}\label{eq:nm-defining-output-bound}
 \sum_{i=1}^{\nu}\|(U^{(n)})^*\chi_{\delta,m,i}\|_{\rho_n-\sigma_n}^{q,\gamma}\lesssim\varepsilon,\qquad
 \sum_{i=1}^{\nu}\|(U^{(n)})^*\Delta\chi_{\delta,i}\|_{\rho_n-\sigma_n}^{q,\gamma}\lesssim\varepsilon\sigma_n^{-1}H_n,\quad m=n,n+1.
\end{equation}
The definition \eqref{eq:normal-finite-rank-vectors} shows
\[
 \begin{aligned}
 (U^{(n)})^*\Delta g_{\delta,k}={}&-\mathcal J_0^{-1}(U^{(n)})^{-1}D_\varphi(w_{n+1}-w_n)(D_\varphi\theta_{n+1})^{-1}e_k\\
 &-\mathcal J_0^{-1}(U^{(n)})^{-1}D_\varphi w_n[(D_\varphi\theta_{n+1})^{-1}-(D_\varphi\theta_n)^{-1}]e_k.
 \end{aligned}
\]
Equations~\eqref{eq:nm-physical-increment-derivative}, \eqref{eq:nm-cumulative-normal-derivative},
and \eqref{eq:nm-angle-inverse-difference} therefore give the bounds \eqref{eq:nm-defining-input-bound}.
The bounds \eqref{eq:nm-defining-output-bound} follow from Lemma~\ref{lem:nm-perturbation-hessian}
and \eqref{eq:nm-defining-input-bound}. Finally, one Cauchy estimate, from \(\rho_n-\sigma_n\) to
\(\rho_n-2\sigma_n\), yields
\[
 \|(U^{(n)})^{-1}(\mathscr F_{\delta,n+1}-\mathscr F_{\delta,n})U^{(n)}\|_{\rho_n-2\sigma_n}^{q,\gamma}
 \lesssim\varepsilon\sigma_n^{-2}H_n.
\]
Together with the bound for \(S\), this proves \eqref{eq:nm-before-straightening-integral-bound}.
\end{proof}
~\\
\textbf{Proof of Proposition~\ref{prop:nm-normal-step}}
\begin{proof}
We prove the assertions at index \(n+1\) from the construction through \(n\).
The operator to be straightened is \(\mathscr N_{n+1}\) given in \eqref{eq:nm-before-straightening}.
By Lemma~\ref{lem:nm-transport-coefficient}, its transport coefficient \(\mathfrak{a}_{n+1}\)
is available on \(\rho_n-\sigma_n\), with norm \(\lesssim\varepsilon\sigma_n^{-1}H_n\).
Apply Proposition~\ref{prop:complete-normal-conjugation} with
\[
 \mathcal N=\mathscr N_{n+1},\qquad\widetilde r=\rho_n-\sigma_n,\qquad\widetilde\sigma=\sigma_n,
\]
and the initial inner cutoff \(N_{n,0}:=N_0 4^n\). Its smallness condition is
\[
 \varepsilon\gamma^{-1}\sigma_n^{-(\kappa+2)}(N_0 4^n)^pH_n\le c,
\]
which is satisfied by the definition of \(H_n\). Also
\[
 |\mathfrak m_n|^{q,\gamma}\lesssim\varepsilon+\varepsilon\sum_{k<n}\sigma_k^{-1}H_k\lesssim\varepsilon\le\gamma/2.
\]
Proposition~\ref{prop:transport} gives \eqref{eq:nm-step-displacement} and \eqref{eq:nm-drift-increment}
at the new index. Lemma~\ref{lem:elliptic-column}, applied to \(\widetilde{\mathscr E}_n\),
together with Lemma~\ref{lem:nm-elliptic-coefficients}, gives \eqref{eq:nm-normal-geometric-increments}
and the divergence form in \eqref{eq:nm-normal-straightening}.
The displacement \(\vartheta_{n+1}\) is small relative to \(\sigma_n\), with
\begin{equation}\label{eq:nm-new-displacement}
 \|\vartheta_{n+1}\|_{\rho_n-3\sigma_n}^{q,\gamma}\lesssim\varepsilon\gamma^{-1}\sigma_n^{-(\kappa+1)}H_n,
\end{equation}
and the new normal map \(U_{n+1}:=\Pi_{\mathbb S}^{\perp}\mathcal A_{\vartheta_{n+1}}\Pi_{\mathbb S}^{\perp}
+\mathcal K_{n+1}\) is the symplectic repair of Lemma~\ref{lem:normal-repair}.
The last estimate in Proposition~\ref{prop:complete-normal-conjugation} gives the difference
\[
 \|\mathscr F_{k+1}-\widetilde{\mathscr F}_{k+1}\|_{\rho_k-7\sigma_k}^{q,\gamma}
 \lesssim\sigma_k^{-1}\|\vartheta_{k+1}\|_{\rho_k-3\sigma_k}^{q,\gamma}
 (1+\|\mathfrak{a}_{k+1}\|_{\rho_k-\sigma_k}^{q,\gamma}+\|\widetilde{\mathscr F}_{k+1}\|_{\rho_k-6\sigma_k}^{q,\gamma}).
\]
Together with \eqref{eq:nm-before-straightening-integral-bound} and the old increment bounds,
this proves \eqref{eq:nm-saved-integral-increment}. In particular the incoming integral remainder
\(\mathscr F_{n+1}\) is uniformly bounded.

For the KAM reduction, reuse the retained identity
\(\Phi_n^{-1}\mathfrak N_n\Phi_n=D_\omega+\operatorname{diag}_j(\mathrm i d_{n,j})\)
on \(\mathcal C_{n+1}\). It gives
\[
 \begin{aligned}
 \Phi_n^{-1}\mathfrak N_{n+1}\Phi_n&=D_\omega+\operatorname{diag}_j(\mathrm i[d_{n,j}+(\mathfrak m_{n+1}-\mathfrak m_n)j_1])+\widehat{\mathfrak R}_{n+1},\\
 \widehat{\mathfrak R}_{n+1}&:=\Phi_n^{-1}(\mathfrak R_{n+1}-\mathfrak R_n)\Phi_n
 +(\mathfrak m_{n+1}-\mathfrak m_n)\Phi_n^{-1}[\partial_{x_1},\Phi_n].
 \end{aligned}
\]
The commutator coefficients are
\[
 [\partial_{x_1},\Phi_n]_j^k(\ell)=\mathrm i(j_1-k_1)(\Phi_n-\operatorname{Id})_j^k(\ell),
\]
so one Cauchy estimate gives
\[
 |[\partial_{x_1},\Phi_n]|_{-1,\rho_n-8\sigma_n}^{q,\gamma}
 \lesssim\sigma_n^{-1}|\Phi_n-\operatorname{Id}|_{-1,\rho_n}^{q,\gamma}.
\]
By the geometric and integral increments \eqref{eq:nm-normal-geometric-increments},
\eqref{eq:nm-saved-integral-increment} and \eqref{eq:elliptic-inverse-difference}, we get
\[
 |\beta\partial_{x_1}(\mathscr E_{n+1}^{-1}-\mathscr E_n^{-1})|_{-1,\rho_n-6\sigma_n}^{q,\gamma}
 \lesssim\varepsilon\gamma^{-1}\sigma_n^{-(\kappa+2)}H_n,
\]
and
\[
 \begin{aligned}
 |\mathscr F_{n+1}-\mathscr F_n|_{-1,\rho_n-8\sigma_n}^{q,\gamma}
 &\lesssim\sigma_n^{-1}\|\mathscr F_{n+1}-\mathscr F_n\|_{\rho_n-7\sigma_n}^{q,\gamma}\\
 &\lesssim\varepsilon\gamma^{-1}\sigma_n^{-(\kappa+3)}H_n.
 \end{aligned}
\]
Thus \eqref{eq:nm-uniform-KAM-bound} and \eqref{eq:nm-saved-integral-increment} imply
\[
 |\widehat{\mathfrak R}_{n+1}|_{-1,\rho_n-8\sigma_n}^{q,\gamma}\lesssim\varepsilon\gamma^{-1}\sigma_n^{-(\kappa+3)}H_n.
\]
Apply Proposition~\ref{thm:KAM-reduction} to this remainder, with initial diagonal frequencies
\[
 d_{n,j}+(\mathfrak m_{n+1}-\mathfrak m_n)j_1=\mathfrak m_{n+1}j_1-\frac{\beta j_1}{|j|_2^2+\mu}+\mathfrak r_{n,j}.
\]
On \(\Gamma_{n+1}\), the resulting relative symplectic map satisfies
\begin{equation}\label{eq:nm-relative-KAM}
 |\Psi_{n+1}^{\pm1}-\operatorname{Id}|_{-1,\rho_n-9\sigma_n}^{q,\gamma}
 \lesssim\varepsilon\gamma^{-2}\sigma_n^{-(2\kappa+3)}H_n.
\end{equation}
Set \(\Phi_{n+1}=\Phi_n\Psi_{n+1}\). It conjugates
\[
 \Phi_{n+1}^{-1}\mathfrak N_{n+1}\Phi_{n+1}=D_\omega+\operatorname{diag}_{j\in\mathbb S^\perp}(\mathrm i d_{n+1,j}),\qquad
 d_{n+1,j}=\mathfrak m_{n+1}j_1-\frac{\beta j_1}{|j|_2^2+\mu}+\mathfrak r_{n+1,j}.
\]
Summing its spectral increments proves \eqref{eq:nm-normal-spectral-increments} and
\(|\mathfrak r_{n+1}|_{-1}^{q,\gamma}\lesssim\varepsilon\gamma^{-1}\sigma_0^{-(\kappa+2)}\).
The bounds \eqref{eq:nm-relative-KAM}, together with the induction assumption for \(\Phi_n\),
prove \eqref{eq:nm-uniform-KAM-bound}. The normal inverse estimate
\begin{equation}\label{eq:nm-new-normal-inverse}
 \|\mathfrak N_{n+1}^{-1}h\|_{\rho-\sigma_n}^{q,\gamma}\lesssim\gamma^{-1}\sigma_n^{-\kappa}\|h\|_\rho^{q,\gamma},\quad
 \sigma_n<\rho\le\rho_n-9\sigma_n,
\end{equation}
follows from Proposition~\ref{prop:normal-inversion} on \(\Lambda_{n+1}\).

Next we prove the existence of an approximate right inverse of the new linearization
\(L_{n+1}=T_{n+1}^{-1}(L_n+dQ_n(h_n))\widehat T_{n+1}\). Set
\begin{equation}\label{eq:nm-transported-triangular-data}
 \begin{aligned}
 \overline V_{n+1}&:=(T^{(n+1)})^{-1}V_{n+1}T^{(n+1)},\\
 \overline{\mathbb D}_{n+1}&:=(T^{(n+1)})^{-1}\mathbb D(i_{n+1},\alpha_{n+1})\widehat T^{(n+1)},\\
 \overline{\mathcal E}_{n+1}&:=(T^{(n+1)})^{-1}\mathcal E(i_{n+1},\alpha_{n+1})\widehat T^{(n+1)}.
 \end{aligned}
\end{equation}
By our construction,
\begin{equation}\label{eq:nm-new-triangular-factorization}
 L_{n+1}=\overline V_{n+1}\overline{\mathbb D}_{n+1}\widehat{\overline V}_{n+1}^{-1}+\overline{\mathcal E}_{n+1},
\end{equation}
where
\begin{equation}\label{eq:nm-new-frame}
 \overline V_{n+1}=\begin{pmatrix}
 D_\varphi\theta_{n+1}&0&0\\
 D_\varphi I_{\delta,n+1}&(D_\varphi\theta_{n+1})^{-T}&(D_\varphi\theta_{n+1})^{-T}Q_{n+1}U^{(n+1)}\\
 (U^{(n+1)})^{-1}D_\varphi w_{n+1}&0&\operatorname{Id}_{\mathcal H_{\mathbb S}^{\perp}}
 \end{pmatrix},
\end{equation}
and by \eqref{eq:counterterm-coefficients},
\begin{equation}\label{eq:nm-new-triangular-system}
 \overline{\mathbb D}_{n+1}\begin{pmatrix}p\\y\\z\\\mathrm{a}\end{pmatrix}
 =\begin{pmatrix}
 D_\omega p-K_{20}y-K_{11}^*U^{(n+1)}z-(D_\varphi\theta_{n+1})^{-1}\mathrm{a}\\
 D_\omega y+(D_\varphi I_{\delta,n+1})^Ta\\
 \mathfrak N_{n+1}z-(U^{(n+1)})^{-1}\mathcal J_0 K_{11}y
 +(U^{(n+1)})^{-1}D_\varphi w_{n+1}(D_\varphi\theta_{n+1})^{-1}\mathrm{a}
 \end{pmatrix}.
\end{equation}
Here \(Q_{n+1}\) is the chart coefficient \eqref{eq:Q} at step \(n+1\),
and the normal operator \(\mathfrak N_{n+1}\) has been proved invertible with its inverse well controlled.
We will prove that \(\overline V_{n+1}^{\pm1}\) is bounded. We have proved that the entries
in \(\overline V_{n+1}^{\pm1}\) are all bounded on the strip \(\rho_n-\sigma_n\),
except for \(Q_{n+1}U^{(n+1)}\). By \eqref{eq:Q} and symplecticity of \(U^{(n+1)}\),
\[
 (Q_{n+1}U^{(n+1)}z)_k=-\mathbb W_\perp(\partial_{\varphi_k}w_{n+1},U^{(n+1)}z)
 =-\mathbb W_\perp((U^{(n+1)})^{-1}\partial_{\varphi_k}w_{n+1},z).
\]
Hence, by \eqref{eq:nm-physical-increment-derivative}, \eqref{eq:nm-step-displacement}, and \eqref{eq:normal-map-bound}, we have
\[
 \|Q_{n+1}U^{(n+1)}z\|_\rho^{q,\gamma}\lesssim\left(\sum_{k=0}^n\sigma_k^{-1}H_k\right)\|z\|_\rho^{q,\gamma},
 \qquad0<\rho\le\rho_n-6\sigma_n,
\]
and then we obtain the boundedness of \(\overline V_{n+1}\) on \(\rho_n-6\sigma_n\):
\begin{equation}\label{eq:nm-retained-frame-bound}
 \|(\overline V_{n+1}-\operatorname{Id})u\|_\rho^{q,\gamma}
 \lesssim\left(\sum_{k=0}^n\sigma_k^{-1}H_k\right)\|u\|_\rho^{q,\gamma},\quad0<\rho\le\rho_n-6\sigma_n.
\end{equation}
For the coefficients of \(\overline{\mathbb D}_{n+1}\), \eqref{eq:bridge-Hessian-blocks} and \eqref{eq:Q} give
\[
 \begin{aligned}
 K_{20,n+1}&=(D_\varphi\theta_{n+1})^{-1}P_{II}(i_{\delta,n+1})(D_\varphi\theta_{n+1})^{-T},\\
 (U^{(n+1)})^{-1}\mathcal J_0 K_{11,n+1}
 &=(U^{(n+1)})^{-1}\mathcal J_0 P_{wI}(i_{\delta,n+1})(D_\varphi\theta_{n+1})^{-T}\\
 &\quad-(U^{(n+1)})^{-1}D_\varphi w_{n+1}K_{20,n+1}.
 \end{aligned}
\]
Lemma~\ref{lem:nm-perturbation-hessian} and \eqref{eq:nm-step-displacement} with \(n\) replaced by \(n+1\) give
\[
 \|P_{II}(i_{\delta,n+1})\|_{\rho_n-\sigma_n}^{q,\gamma}
 +\|\mathcal T_{\alpha^{[n+1]}}^{-1}P_{wI}(i_{\delta,n+1})\|_{\rho_n-6\sigma_n}^{q,\gamma}\lesssim\varepsilon.
\]
Then by \eqref{eq:nm-step-displacement}, \eqref{eq:nm-map-composition-bound}, and \eqref{eq:nm-physical-increment-bound}, we get
\begin{equation}\label{eq:nm-retained-coupling-bound}
 \begin{aligned}
 \|K_{20}y\|_\rho^{q,\gamma}+\|(U^{(n+1)})^{-1}\mathcal J_0 K_{11}y\|_\rho^{q,\gamma}&\lesssim\varepsilon\|y\|_\rho^{q,\gamma},\\
 \|K_{11}^*U^{(n+1)}z\|_\rho^{q,\gamma}&\lesssim\varepsilon\|z\|_\rho^{q,\gamma},\qquad0<\rho\le\rho_n-6\sigma_n.
 \end{aligned}
\end{equation}
Thus the triangular system \eqref{eq:nm-new-triangular-system},
\(\overline{\mathbb D}_{n+1}(p,y,z,\mathrm{a})=(g_\theta,g_I,g_w)\), can be solved as
\begin{equation}\label{eq:nm-triangular-solution}
 \begin{aligned}
 y&=D_\omega^{-1}[g_I-(D_\varphi I_{\delta,n+1})^Ta],\\
 z&=\mathfrak N_{n+1}^{-1}[g_w+(U^{(n+1)})^{-1}\mathcal J_0 K_{11}y
 -(U^{(n+1)})^{-1}D_\varphi w_{n+1}(D_\varphi\theta_{n+1})^{-1}\mathrm{a}],\\
 p&=D_\omega^{-1}[g_\theta+K_{20}y+K_{11}^*U^{(n+1)}z+(D_\varphi\theta_{n+1})^{-1}\mathrm{a}],
 \end{aligned}
\end{equation}
where we take
\[
 \begin{aligned}
 \mathrm{a}=M_{n+1}^{-1}\Bigl\langle&g_\theta+K_{20}D_\omega^{-1}g_I\\
 &+K_{11}^*U^{(n+1)}\mathfrak N_{n+1}^{-1}[g_w+(U^{(n+1)})^{-1}\mathcal J_0 K_{11}D_\omega^{-1}g_I]\Bigr\rangle_\varphi,
 \end{aligned}
\]
with
\begin{equation}\label{eq:nm-counterterm-matrix}
 \begin{aligned}
 M_{n+1}:=\Bigl\langle&-(D_\varphi\theta_{n+1})^{-1}+K_{20}D_\omega^{-1}(D_\varphi I_{\delta,n+1})^T\\
 &+K_{11}^*U^{(n+1)}\mathfrak N_{n+1}^{-1}[(U^{(n+1)})^{-1}D_\varphi w_{n+1}(D_\varphi\theta_{n+1})^{-1}\\
 &\hspace{35mm}+(U^{(n+1)})^{-1}\mathcal J_0 K_{11}D_\omega^{-1}(D_\varphi I_{\delta,n+1})^T]\Bigr\rangle_\varphi,
 \end{aligned}
\end{equation}
so that the third expression in \eqref{eq:nm-triangular-solution} is well defined.
Using \eqref{eq:nm-retained-coupling-bound}, \eqref{eq:nm-cumulative-torus-bound},
and \eqref{eq:nm-new-displacement} and noting that the normal inverse also satisfies
\[
 \|\mathfrak N_{n+1}^{-1}h\|_{\rho_\infty-\sigma_0}^{q,\gamma}
 \lesssim\gamma^{-1}\sigma_0^{-\kappa}\|h\|_{\rho_\infty}^{q,\gamma},
\]
we have \(|M_{n+1}+\operatorname{Id}|^{q,\gamma}\lesssim\varepsilon_0\sigma_0^{-1}\).
Hence \(M_{n+1}\) has a bounded inverse, and we conclude that \(\overline{\mathbb D}_{n+1}\)
admits a right inverse and the operator
\(R_{n+1}:=\widehat{\overline V}_{n+1}\overline{\mathbb D}_{n+1}^{-1}\overline V_{n+1}^{-1}\) satisfies
\begin{equation}\label{eq:nm-general-inverse-bound}
 \|R_{n+1}g\|_{\rho-3\sigma_n}^{q,\gamma}\lesssim\gamma^{-1}\sigma_n^{-3\kappa}\|g\|_\rho^{q,\gamma},\quad
 3\sigma_n<\rho\le\rho_n-9\sigma_n.
\end{equation}
In order to prove that \(R_{n+1}\) is an approximate right inverse for \(L_{n+1}\), it remains to
show that \(\overline{\mathcal E}_{n+1}\) is controlled by the error \(f_{n+1}\) defined in \eqref{eq:nm-residual-recursion}.
An argument similar to that for the second estimate in \eqref{eq:nm-isotropic-difference} gives
\begin{equation}\label{eq:nm-new-isotropic-error}
 \|I_{\delta,n+1}-I_{n+1}\|_{\rho_n-10\sigma_n}^{q,\gamma}
 \lesssim\gamma^{-1}\sigma_n^{-\kappa}\|f_{n+1}\|_{\rho_n-9\sigma_n}^{q,\gamma}.
\end{equation}
Then the three errors of \eqref{eq:error-terms} and \eqref{eq:nm-transported-triangular-data} give
\begin{equation}\label{eq:nm-retained-error-split}
 \overline{\mathcal E}_{n+1}=(T^{(n+1)})^{-1}(\mathcal E^{(0)}+\mathcal E^{(1)}
 +V_{n+1}\mathcal R_{Z_{n+1}}\widehat V_{n+1}^{-1})\widehat T^{(n+1)}.
\end{equation}
The first term reads
\begin{equation}\label{eq:nm-retained-isotropic-error}
 \begin{aligned}
 (T^{(n+1)})^{-1}\mathcal E^{(0)}\widehat T^{(n+1)}
 &=(T^{(n+1)})^{-1}(\mathcal L(i_{n+1},\alpha_{n+1})-\mathcal L(i_{\delta,n+1},\alpha_{n+1}))\widehat T^{(n+1)}\\
 &=J(T^{(n+1)})^*(D^2P(i_{n+1})-D^2P(i_{\delta,n+1}))\widehat T^{(n+1)}.
 \end{aligned}
\end{equation}
By \eqref{eq:nm-new-displacement},
\eqref{eq:nm-map-composition-bound}, and \eqref{eq:nm-new-isotropic-error}, we can apply Lemma \ref{lem:P-hessian-pullback-difference} with 
\[
r=\rho_n-10\sigma_n,\qquad i^{(1)}=i_{\delta,n+1},\qquad
i^{(2)}=i_{n+1},\qquad
\mathcal{T}_\vartheta=\mathcal{T}_{\alpha^{[n+1]}},
\]
and obtain
\begin{equation}\label{eq:nm-retained-hessian-error-bound}
 \begin{aligned}
 &\|(T^{(n+1)})^*[D^2P(i_{n+1})-D^2P(i_{\delta,n+1})]\widehat T^{(n+1)}[u,\mathrm{a}]\|_\rho^{q,\gamma}\\
 &\quad\lesssim\|\mathcal T_{\alpha^{[n+1]}}^{-1}[D^2P(i_{n+1})-D^2P(i_{\delta,n+1})]\widehat T^{(n+1)}[u,\mathrm{a}]\|_\rho^{q,\gamma},\\
 &\quad\lesssim\varepsilon\|I_{n+1}-I_{\delta,n+1}\|_{\rho_n-10\sigma_n}^{q,\gamma}\|u\|_\rho^{q,\gamma},\\
 &\quad\lesssim\varepsilon\gamma^{-1}\sigma_n^{-\kappa}\|f_{n+1}\|_{\rho_n-9\sigma_n}^{q,\gamma}\|u\|_\rho^{q,\gamma},
 \end{aligned}
\end{equation}
for \(0<\rho\le\rho_n-10\sigma_n\). 
By \eqref{eq:ZK} and \eqref{eq:error-terms}, the second term in \eqref{eq:nm-retained-error-split} is
\[
 \begin{aligned}
 &(T^{(n+1)})^{-1}\mathcal E^{(1)}\widehat T^{(n+1)}[u,\mathrm{a}]\\
 &\quad=(T^{(n+1)})^{-1}D^2G_\delta(i_0)[V_{n+1}^{-1}T^{(n+1)}u,V_{n+1}^{-1}Z_{\delta,n+1}].
 \end{aligned}
\]
Then by \eqref{eq:nm-retained-frame-bound} and \eqref{eq:nm-transported-triangular-data}, for
\(\sigma_n<\rho\le\rho_n-6\sigma_n\),
\[
 \begin{aligned}
 \|(T^{(n+1)})^{-1}\mathcal E^{(1)}\widehat T^{(n+1)}[u,\mathrm{a}]\|_{\rho-\sigma_n}^{q,\gamma}
 &\lesssim\sigma_n^{-2}\|\overline V_{n+1}^{-1}u\|_\rho^{q,\gamma}
 \|\overline V_{n+1}^{-1}(T^{(n+1)})^{-1}Z_{\delta,n+1}\|_\rho^{q,\gamma},\\
 &\lesssim\sigma_n^{-2}\|(T^{(n+1)})^{-1}Z_{\delta,n+1}\|_\rho^{q,\gamma}\|u\|_\rho^{q,\gamma},
 \end{aligned}
\]
where, by \eqref{eq:corrected-defect-identity}, \eqref{eq:nm-new-isotropic-error},
and \eqref{eq:nm-retained-hessian-error-bound},
\begin{equation}\label{eq:nm-retained-corrected-defect}
 \|(T^{(n+1)})^{-1}Z_{\delta,n+1}\|_{\rho_n-11\sigma_n}^{q,\gamma}
 \lesssim\gamma^{-1}\sigma_n^{-(\kappa+1)}\|f_{n+1}\|_{\rho_n-9\sigma_n}^{q,\gamma}.
\end{equation}
Thus the second term satisfies
\begin{equation}\label{eq:nm-retained-chart-error}
 \begin{split}
 &\|(T^{(n+1)})^{-1}\mathcal E^{(1)}\widehat T^{(n+1)}[u,\mathrm{a}]\|_{\rho-\sigma_n}^{q,\gamma}
 \lesssim\gamma^{-1}\sigma_n^{-(\kappa+3)}\|f_{n+1}\|_{\rho_n-9\sigma_n}^{q,\gamma}\|u\|_\rho^{q,\gamma},\quad
 \sigma_n<\rho\le\rho_n-11\sigma_n.
 \end{split}
\end{equation}
The third term in \eqref{eq:nm-retained-error-split} is
\[
 (T^{(n+1)})^{-1}V_{n+1}\mathcal R_{Z_{n+1}}\widehat V_{n+1}^{-1}\widehat T^{(n+1)}
 =\overline V_{n+1}(T^{(n+1)})^{-1}\mathcal R_{Z_{n+1}}T^{(n+1)}\widehat{\overline V}_{n+1}^{-1}.
\]
Then by \eqref{eq:error-terms}, \eqref{eq:chart-defect-coefficients}, \eqref{eq:nm-retained-frame-bound},
and \eqref{eq:nm-retained-corrected-defect}, we obtain for \(\sigma_n<\rho\le\rho_n-11\sigma_n\),
\begin{equation}\label{eq:nm-retained-triangular-error}
 \begin{aligned}
 &\left\|(T^{(n+1)})^{-1}V_{n+1}\mathcal R_{Z_{n+1}}\widehat V_{n+1}^{-1}\widehat T^{(n+1)}[u,\mathrm{a}]\right\|_{\rho-\sigma_n}^{q,\gamma}\\
 &\quad\lesssim\sigma_n^{-1}\|(T^{(n+1)})^{-1}Z_{\delta,n+1}\|_\rho^{q,\gamma}\|u\|_\rho^{q,\gamma},\\
 &\quad\lesssim\gamma^{-1}\sigma_n^{-(\kappa+2)}\|f_{n+1}\|_{\rho_n-9\sigma_n}^{q,\gamma}\|u\|_\rho^{q,\gamma}.
 \end{aligned}
\end{equation}
Finally, by \eqref{eq:nm-retained-hessian-error-bound}, \eqref{eq:nm-retained-chart-error},
and \eqref{eq:nm-retained-triangular-error}, we get
\begin{equation}\label{eq:nm-general-error-bound}
 \|\overline{\mathcal E}_{n+1}[u,\mathrm{a}]\|_{\rho-\sigma_n}^{q,\gamma}
 \lesssim\gamma^{-1}\sigma_n^{-(\kappa+3)}\|f_{n+1}\|_{\rho_n-9\sigma_n}^{q,\gamma}\|u\|_\rho^{q,\gamma},\quad
 \sigma_n<\rho\le\rho_n-11\sigma_n.
\end{equation}
The formula
\[
 L_{n+1}R_{n+1}-\operatorname{Id}=\overline{\mathcal E}_{n+1}R_{n+1},
\]
combined with \eqref{eq:nm-general-error-bound} and \eqref{eq:nm-general-inverse-bound}
gives \eqref{eq:nm-normal-step-defect} with \(n\) replaced by \(n+1\). For the quadratic estimate of $Q_{n+1}$, one has 
\[
Q_{n+1}(u,\mathrm a)
=-(T^{(n+1)})^{-1}\mathcal J_0
\int_0^1
\bigl[D^2P(i_{n+1}+tT^{(n+1)}u)-D^2P(i_{n+1})\bigr]T^{(n+1)}u\,\mathrm dt.
\]
For \(\sigma_{n+1}^{-1}\|u\|_{\rho_{n+1}}^{q,\gamma}\) small enough, one can apply Lemma 
\ref{lem:P-hessian-pullback-difference} with
\[
\vartheta=\alpha^{[n+1]},\qquad
r=\rho_{n+1}-\sigma_{n+1},\qquad
i^{(1)}=i_{n+1},\qquad i^{(2)}=i_{n+1}+tT^{(n+1)}u,
\]
and we conclude that 
\[
\bigl\|\mathcal T_\vartheta^{-1}
[D^2P(i_{n+1}+th)-D^2P(i_{n+1})]h\bigr\|_{\rho-\sigma_{n+1}}^{q,\gamma}
\lesssim
\varepsilon\sigma_{n+1}^{-1}
\bigl(\|u\|_\rho^{q,\gamma}\bigr)^2.
\]
This gives \eqref{est. Q n} by using \eqref{eq:nm-map-composition-bound}.
\end{proof}

\enlargethispage{2\baselineskip}

\end{document}